\documentclass[10pt,a4paper,reqno]{amsart}
\usepackage[T1]{fontenc}
\usepackage{lmodern}
\ifdefined\pdfinfoomitdate
\fi
\ifdefined\pdfglyphtounicode
  \pdfglyphtounicode{parenleftbig}{0028}
  \pdfglyphtounicode{parenrightbig}{0029}
  \pdfglyphtounicode{bracketleftbig}{005B}
  \pdfglyphtounicode{bracketrightbig}{005D}
  \pdfglyphtounicode{parenleftBigg}{0028}
  \pdfglyphtounicode{parenrightBigg}{0029}
  \pdfglyphtounicode{bracketleftBigg}{005B}
  \pdfglyphtounicode{bracketrightBigg}{005D}
  \pdfglyphtounicode{vextendsingle}{007C}
  \pdfglyphtounicode{slashbigg}{002F}
  \pdfglyphtounicode{integraltext}{222B}
  \pdfglyphtounicode{integraldisplay}{222B}
  \pdfglyphtounicode{summationdisplay}{2211}
  \pdfglyphtounicode{hatwidest}{005E}
  \pdfglyphtounicode{tildewide}{02DC}
  \pdfglyphtounicode{tildewidest}{02DC}
  \pdfglyphtounicode{radicalbig}{221A}
  \pdfglyphtounicode{radicalBig}{221A}
\fi
\usepackage[left=25mm,right=25mm,top=26mm,bottom=25mm,headsep=7mm]{geometry}
\usepackage{mathtools,amssymb,amsthm}
\usepackage{mathrsfs}
\IfFileExists{stix.sty}{%
\DeclareFontFamily{U}{avgint}{}
\DeclareFontShape{U}{avgint}{m}{n}{<-> stix-mathcal}{}
\DeclareSymbolFont{avgint}{U}{avgint}{m}{n}
\DeclareMathSymbol{\fintop}{\mathop}{avgint}{"9F}
}{%
\DeclareSymbolFont{avgint}{U}{esint}{m}{n}
\DeclareMathSymbol{\fintop}{\mathop}{avgint}{'037}
}
\newcommand{\fint}{\fintop\nolimits}
\usepackage[expansion=false]{microtype}
\usepackage{enumitem}
\usepackage{xcolor}
\definecolor{inkblue}{RGB}{18,66,98}
\usepackage[unicode,colorlinks,linkcolor=inkblue,citecolor=inkblue,urlcolor=inkblue]{hyperref}
\hypersetup{pdftitle={Scalar curvature distribution, collapse and mixed tangent cones under lower Ricci bounds},
  pdfauthor={Xin Hu, Zhelei Huang, Yutong Liu},
  pdfsubject={Scalar curvature and volume collapse under a lower Ricci curvature bound},
  bookmarksnumbered=true}
\numberwithin{equation}{section}
\newtheorem{theorem}{Theorem}[section]
\newtheorem{proposition}[theorem]{Proposition}
\newtheorem{lemma}[theorem]{Lemma}
\newtheorem{corollary}[theorem]{Corollary}
\newtheorem{mainthm}{Theorem}

\DeclareMathOperator{\Ric}{Ric}
\DeclareMathOperator{\Vol}{Vol}
\DeclareMathOperator{\diam}{diam}
\DeclareMathOperator{\tr}{tr}
\DeclareMathOperator{\Div}{div}
\newcommand{\R}{\mathbb R}
\newcommand{\Z}{\mathbb Z}
\newcommand{\T}{\mathbb T}
\newcommand{\HH}{\mathcal H}
\newcommand{\dd}{\mathrm{d}}
\newcommand{\restr}{\mathbin{\vrule height 1.4ex depth 0pt width .09ex\vrule height .09ex depth 0pt width .65ex}}
\newcommand{\arxivref}[1]{\href{https://arxiv.org/abs/#1}{arXiv:\textup{#1}}}
\setlist[enumerate]{leftmargin=2.15em,itemsep=3pt,topsep=4pt,label=\textup{(\roman*)}}
\allowdisplaybreaks[2]
\newcommand{\Vrat}{\mathcal V}
\newcommand{\RCD}{\mathrm{RCD}}
\hypersetup{bookmarksdepth=2}
\title[Scalar curvature distribution, collapse and mixed tangent cones]
{Scalar curvature distribution, collapse\\
and mixed tangent cones under lower Ricci bounds}
\author{Xin Hu}
\address{Xin Hu, School of Mathematical Sciences, Capital Normal University, 105 West Third Ring Road North, Haidian District, Beijing, 100048, China}
\email{huxinhn@foxmail.com}

\author{Zhelei Huang}
\address{Zhelei Huang, School of Mathematical Sciences, Capital Normal University, 105 West Third Ring Road North, Haidian District, Beijing, 100048, China}
\email{2260501005@cnu.edu.cn}

\author{Yutong Liu}
\address{Yutong Liu, School of Mathematical Sciences, Capital Normal University, 105 West Third Ring Road North, Haidian District, Beijing, 100048, China}
\email{2240502084@cnu.edu.cn}

\hypersetup{pdfkeywords={MSC 2020: 53C21, 53C23,
  Lower Ricci curvature bounds, scalar curvature distribution, collapse, mixed tangent cones, Ricci limit spaces}}

\makeatletter
\renewcommand{\paragraph}{\@startsection{paragraph}{4}
  {\z@}{.38\linespacing\@plus.15\linespacing}{-.6em}
  {\normalfont\itshape}}
\makeatother

\begin{document}

\begin{abstract}
Let $M^n$ be a complete Riemannian manifold with $n\ge3$ and
$\Ric\ge-\Lambda g$, where $\Lambda\ge0$. On each ball $B_r(p)$
with $\Lambda r^2\le L$, we estimate the fractional moments of
$R+n\Lambda$ of order $0<q<1/2$. If $R+n\Lambda\ge T>0$ on a fraction
$\eta>0$ of the ball by volume, then
$T|B_r(p)|\le C(n,L,q)\eta^{-1/q}r^{n-2}$.
The full integral satisfies
$|B_r(p)|\int_{B_r(p)}(R+n\Lambda)\,\dd V_g\le C(n,L)r^{2n-2}$,
and collapsing spheres show that the inverse dependence on volume is sharp.
On noncollapsed limits we determine the sharp interval
$[4\pi(1-a),2\pi(a^{-1}-a)]$ of codimension-two densities of limiting
scalar curvature measures at cone angle $2\pi a$. For each $0<a<1$ we
realize the entire interval on a fixed limit space. We also construct
diffuse singular curvature on an everywhere regular limit and exhibit a
single measure whose blow-ups along distinct tangent cones have equal
mass on every vertex ball but different singular parts.
\end{abstract}
\maketitle
{\setlength{\parskip}{1.3pt}\tableofcontents}
\clearpage

\section{Introduction}\label{sec:intro}
\subsection{Superlevel sets and local integrals}\label{yg:overview}
On a manifold with nonnegative Ricci curvature, a positive lower bound
for scalar curvature on a fixed fraction of a ball of radius $r$
bounds its volume by a constant times $r^{n-2}$. The full integral
estimate alone gives the weaker growth rate $r^{n-1}$ at large radii. We prove the stronger
bound using fractional moments and determine the sharp dependence
of the full integral on volume under a general lower Ricci bound.
On noncollapsed Ricci limit spaces, we determine the sharp range of
codimension-two densities for limiting scalar curvature measures and
give an example in which blow-ups of the same measure along mixed
tangent cones have different singular parts.

Let $M^n$ be a smooth, complete, connected Riemannian manifold without boundary, where $n\ge3$ and $\Ric_g\ge-\Lambda g$ for some $\Lambda\ge0$.
Our convention $R=\tr_g\Ric_g$ gives $R=2K$ on a surface and ensures that $R+n\Lambda\ge0$.
We write $R^\pm=\max\{\pm R,0\}$ and use $|B_r(p)|$ for the volume of the geodesic ball $B_r(p)$.
Hausdorff measure is normalized to agree with Euclidean volume,
and $\omega_j$ denotes the volume of the unit $j$-ball.

\begin{mainthm}\label{intro:U}
For every $p\in M$, $r>0$ with $\Lambda r^2\le L<\infty$, and $0<q<1/2$, we have
\begin{align}
 \int_{B_r(p)}(R+n\Lambda)^q\,\dd V_g
   &\le C(n,L,q)\,r^{(n-2)q}|B_r(p)|^{1-q},\label{intro:Ueq}\\
 |B_r(p)|\int_{B_r(p)}(R+n\Lambda)\,\dd V_g
   &\le C(n,L)\,r^{2n-2}.\label{intro:bound}
\end{align}
\end{mainthm}

Suppose that $T>0$ and $|\{R+n\Lambda\ge T\}\cap B_r(p)|\ge\eta|B_r(p)|$ for some $0<\eta\le1$. Integrating over the
superlevel set alone in \eqref{intro:Ueq} gives
\begin{equation}\label{intro:Uquant}
 T|B_r(p)|\le C(n,L,q)\eta^{-1/q}r^{n-2}.
\end{equation}
A direct argument in Theorem~\ref{yg:quant} gives the same bound
with a constant depending only on $n,L,\eta$. The distinction between the superlevel bound and the
full integral bound is already visible when $\Lambda=0$, $\eta=1$ and $R\ge\sigma>0$.
The superlevel estimate gives $|B_r(p)|\le C(n)\sigma^{-1}r^{n-2}$, whereas the same substitution in
\eqref{intro:bound} gives only $|B_r(p)|\le C(n)\sigma^{-1/2}r^{n-1}$. On the other hand,
fractional moments allow arbitrarily high peaks on sets of small volume.
The full integral estimate controls their contribution and,
whenever $|B_r(p)|\ge vr^n$, yields
\begin{equation}\label{intro:UY}
 \int_{B_r(p)}(R+n\Lambda)\,\dd V_g\le C(n,L)v^{-1}r^{n-2}.
\end{equation}

For $\Ric\ge0$, both Gromov's volume growth bound and the local estimate
suggested by Yau's integral question follow from \eqref{yg:mix} in
Proposition~\ref{yg:unified} with $\eta=1/2$. If $R\ge\sigma>0$, the integral
remaining after the removal of any half of the ball by volume is at
least $\sigma|B_r(p)|/2$, which gives the growth bound. If $|B_r(p)|\ge vr^n$, the weight
on the removed mass has a positive lower bound, so the same inequality
gives \eqref{intro:UY} for the full integral.

Gromov \cite[p.~114, $(5')$ and \S 2.A(b)]{YGGromov} asked whether
the volume growth bound for nonnegative sectional curvature extends
to manifolds of nonnegative Ricci curvature. Under a uniform positive
lower bound on scalar curvature, Munteanu and Wang \cite{MW} proved
linear volume growth in dimension three. Chodosh, Li and Stryker
\cite{CLS} gave a second proof, while Wei, Xu and Zhang \cite{WXZ}
studied sharp asymptotics and rigidity. In higher dimensions
Wang, Xie, Zhu and Zhu
\cite[Theorem~1.9]{WXZZ} obtained a bound after taking the infimum over
centers at each radius. Ge \cite{YGGe}, Kong and Zhu \cite{YGKZ}, and
Antonelli \cite{YGAn} gave proofs of the codimension-two bound for all
centers. Ge uses heat kernels and entropy, Kong and Zhu use heat
transport, and Antonelli gains independent directions by projecting
with splitting coordinates. For $\Ric\ge-kg$ with $k\ge0$, Koirala \cite[Theorem~1.1]{YGKo}
obtains the same growth order on scales $kr^2\le1$. L.~Qin \cite{YGQL} treats, in particular, a subthreshold
set of finite total volume.

On a complete noncompact manifold with $\Ric\ge0$ and $R\ge\sigma>0$ everywhere,
Li and Li \cite[Theorem~1.1]{LL} obtain the sharp upper bound
$8\pi\omega_{n-2}/\sigma$ for the limsup of $r^{2-n}|B_r(p)|$ at a fixed center. Estimate
\eqref{intro:Uquant} concerns a single prescribed
ball of finite radius. The Ricci lower bound holds globally, while the
scalar lower bound is imposed on a prescribed volume fraction of the ball.
Our proof is independent of the asymptotic bound.
We compute the coefficient in product examples, which also show
what is lost when the volume fraction is less than one.

The volume factor in the fractional moment estimate is especially
relevant under collapse. Smith \cite[Theorem~1.1]{YGSm} assumes
$\Ric\ge-g$ on $B_5$ and proves $\int_{B_1}|\Ric|^q\,\dd V_g\le C(n,q)|B_1|^{1-2q}$ for $0<q<1/2$.
Under a global lower bound, combining $|\Ric|\le R+n\Lambda+\sqrt n\,\Lambda$ with volume comparison
and \eqref{intro:Ueq} gives the exponent $1-q$ at unit scale.
Collapsing products show that this exponent is optimal.
Whether the same volume dependence holds at $q=1/2$ remains open.

\subsection{Yau's problem and two conjectures of Naber}\label{intro:related-local}
Yau \cite{Yau} asked about the growth of integrals of elementary symmetric functions
of the Ricci eigenvalues. For the first of these, scalar curvature, the
question \cite[Question~1.1]{Yang} is whether
$r^{2-n}\int_{B_r(p)}R\,\dd V$ remains bounded at infinity on a complete noncompact manifold
with $\Ric\ge0$. In dimension three, Hao and Zhu \cite{HZ} obtained an
infinite limsup and Xu \cite[Theorem~1.1]{Xu} proved divergence on $\R^3$.
H.~Cheng \cite{YGCh} constructed examples in every dimension $n\ge4$.
Xu's collapsing spheres also disprove the local conjecture
\cite[Conjecture~3.5]{Naber} in the absence of a volume lower bound.
For manifolds with a lower sectional curvature bound, Petrunin
\cite{Petrunin} proved a local integral estimate, and in the
noncollapsed case Lebedeva and Petrunin \cite[Corollary~1.2]{LP}
showed that the limit metric determines the limiting measure.

The concentric case of Naber's conjecture \cite[p.~6, Conjecture~2.18]{Naber} asks for control
of $\int_{B_1(p)}R\,\dd V_g$ under the assumptions
\begin{equation}\label{eq:assume}
 \Ric_g\ge-\Lambda g,\qquad |B_1(p)|\ge v_0>0 .
\end{equation}
If the volume lower bound holds at $p$ and the integral is taken over the unit ball
centered at $x$, volume comparison extends the estimate for $x=p$ to $d(p,x)\le D$,
with a constant that also depends on the distance bound.
Since $R^-\le n\Lambda$ and $|\Ric|\le R+2n\Lambda$, the resulting integral bounds for $R$,
$R^+$ and $|\Ric|$ are equivalent.

For exponents below one the estimate of Jiang and Naber was announced
in \cite[p.~5, Theorem~2.17]{Naber} and proved in
\cite[Theorem~5.15]{YGCM}. In the K\"ahler setting, Liu and
Sz\'ekelyhidi \cite[Proposition~1.1]{LS} proved local integral bounds
under a polarization, while Jiang and Liu \cite{JL} treated the
unpolarized case by neck decomposition and local complex geometry.
Z.~Qin \cite[Theorem~A]{YGQZ} proved the three-dimensional
estimate under a general lower Ricci bound by local Ricci flow.

For $n\ge3$, assuming $\Ric\ge0$ on $B_{2r}(p)$ and
$|B_r(p)|\ge vr^n$ with $v>0$, Xu \cite[Theorems~1.1 and~1.2]{YGXu} proved a local integral bound
and controlled the integral over $B_{\alpha r}(p)$, $0<\alpha<1$, by the
volume deficit of $B_r(p)$. Under a global lower Ricci bound, \eqref{intro:UY} also
quantifies the dependence on $v$ as it tends to zero.

Xu's volume deficit estimate and the sharp dependence on volume in
Theorem~\ref{intro:U} describe two complementary regimes of the scalar
curvature integral. For $\Ric\ge0$ on $M$, set
$\Theta_p(r)=|B_r(p)|/(\omega_n r^n)$. Then for every $p\in M$ and $r>0$,
\[
 r^{2-n}\int_{B_{r/2}(p)}R\,\dd V_g
 \le C(n)\frac{1-\Theta_p(r)}{\Theta_p(r)}.
\]
If $1-\Theta_p(r)$ is small enough in terms of $n$, we rescale to $r=1$
and sum the interior estimate \eqref{t:growth} of Section~\ref{t:section}
over a cover of $B_{1/2}(p)$ by at most $C(n)$ balls of radius $r_0(n)$.
Otherwise $1-\Theta_p(r)$ has a positive dimensional lower bound,
so the result follows from \eqref{intro:bound} and $R\ge0$.
Thus the bound decays linearly with the deficit near maximal volume.
Its inverse-volume growth under collapse is sharp, as the spheres of
diameter less than $1/2$ in Theorem~\ref{intro:local} show for $r=1$.

Two related questions on almost Euclidean balls are local
isoperimetry under a lower Ricci bound \cite{tCM} and
pseudolocality for Ricci flow on incomplete manifolds
\cite{tCheng}.
The covering argument requires control of the curvature carried
by the set where a prescribed harmonic map has a Gram matrix
far from the identity. Section~\ref{t:section} establishes
this control on a fixed metric. To treat a general lower
Ricci bound, we lift the local problem to a warped product
in one higher dimension. A cosine warping function gives
nonnegative Ricci curvature on a strip, and integration over
a cylinder yields the estimate on the original manifold.

For noncollapsed limits, Naber \cite[p.~6, Conjecture~2.20]{Naber}
predicts convergence of scalar curvature measures and a decomposition
into a volume density, a measure on a rectifiable hypersurface and an
angle-deficit term on the top singular stratum. Example~2.19 and
Conjecture~2.20 there give $2\pi(1-a)$ for cone ratio $a$, whereas
with $R=2K$ transverse smoothing gives $4\pi(1-a)$.
Theorem~\ref{thm:main} tests two features independent of normalization,
namely whether the angle determines the density and whether the hypersurface
and the top stratum exhaust the singular mass.

\subsection{Blow-ups along mixed tangent cones}
Colding and Naber \cite[Theorem~1.2]{CNcones} exhibited a point
whose tangent cones have different splitting ranks. In a three-dimensional
noncollapsed limit, Hu, Huang and Liu \cite[Theorem~1.1]{HHL}
constructed a compact set of Hausdorff dimension one and zero $\HH^1$
measure on which every point admits tangent cones of ranks zero and one. The two cones belong to a continuous family
described in \cite[Proposition~4.2]{MT}. In Section~\ref{mt:tangents}
we recover this family directly from the neck metrics of \cite{HHL}
and compute the blow-ups of a single scalar curvature measure along it.

We use the finite-stage metrics of \cite[Proposition~4.1 and
\S5]{HHL}, with the scale conventions of \cite[\S4, (4.1)--(4.4)]{MT}.
A rotationally symmetric cap closes the first block to form $S^3$.
Stopping at generation $j$ with the caps intact gives a smooth
metric $g_j$ with $\Ric_{g_j}\ge0$. We use these metrics before the short-time
Ricci flow of \cite[proof of Corollary~8.1]{HHL}
(see also \cite[Remark~4.1]{MT}). The scalar curvature measures
therefore agree on the open regions where successive metrics coincide.

From generation $j$ to $j+1$, a scaled copy of the next block with
its reverse neck replaces the inner ball of radius $t_j$ in each cap.
The successive correspondences fix unchanged points and pair every
removed point with every point inserted at the same site.
Their distortions are summable. Gluing with summable bounds on the
distances between paired points embeds $(S^3,d_{g_j})$ and their
Gromov--Hausdorff limit $(X,d)$ isometrically in a common compact
space via $\iota_j$ and $\iota$, respectively.

Each infinite address selects an initial cap and then a cap in each
successive replacement at that site. The centers on the rotation axis
converge along each address. Let $E\subset X$ be the compact set of
their limits.

\begin{mainthm}\label{intro:MT}
There is a finite Radon measure $\mu$ on $X$ for which the full
sequence of scalar curvature measures satisfies
\[
 (\iota_j)_\#(R_{g_j}\,\dd V_{g_j})\rightharpoonup\iota_\#\mu
 \quad (j\to\infty),\qquad \mu(E)=0 .
\]

The space $X$ constructed above has constant volume density
$a\in(1/4,1/2)$ along $E$.
For every $b\in[a,1]$ there is a sequence $\ell_i\downarrow0$, common to all
$x\in E$, along which the pointed spaces $(X,\ell_i^{-1}d,x)$ converge to a
metric cone pointed at its vertex, with link the completion of
\[
 h_b=\frac{a}{b}\big(\dd\vartheta^2+b^2\sin^2\vartheta\,\dd\varphi^2\big),
 \qquad 0<\vartheta<\pi,\quad\varphi\in\R/(2\pi\Z).
\]
At these scales the measures $\ell_i^{-1}\mu$ converge weakly on bounded balls to
\begin{equation}\label{intro:measure}
 2(b/a-1)s^{-2}\HH^3+4\pi(1-b)\HH^1\restr\Gamma_b .
\end{equation}
Here $s$ is distance from the vertex and $\Gamma_b$ is the union
of the two polar rays. Every limit gives mass $8\pi(1-a)t$ to the
vertex ball of radius $t$.
\end{mainthm}

The masses of all vertex balls thus agree even at the two extremes.
At $b=a$ the entire measure lies on the axis,
whereas at $b=1$ it is absolutely continuous with respect to volume.
Only the scale of observation has changed. In the first part of
Theorem~\ref{thm:main} we instead keep the limit metric fixed
and vary the smoothing sequence, as in Conjecture~2.20.

\subsection{Collapse and limiting densities}

For $n\ge3$, $\Lambda\ge0$ and $v>0$ put
\[
 C_*(n,\Lambda,v)=
 \sup_{\Ric_g\ge-\Lambda g,\ |B_1(p)|\ge v}
                  \int_{B_1(p)}R^+\,\dd V_g .
\]
We set the supremum to zero when the admissible class is empty.
Let $H$ be the closed unit round hemisphere with metric
$\dd t^2+\cos^2t\,\dd\phi^2$, $0\le t\le\pi/2$. Its equator
$t=0$ has length measure $\dd\phi$.

\begin{mainthm}\label{intro:local}\label{intro:product}\label{thm:hemisphere}
Under \eqref{eq:assume}, for $d(p,x)\le D$ and $0<r\le1$,
\[
 \int_{B_r(x)}|\Ric|\,\dd V\le C(n,\Lambda,v_0,D)r^{n-2},\qquad
 C_*(n,\Lambda,v)\asymp_{n,\Lambda}v^{-1}\quad(v\downarrow0).
\]
For every sufficiently small volume $v$, this order is attained
on $S^n$ by a metric of that volume with $\Ric\ge(n-1)g$ and
diameter less than $1/2$.

Moreover, for every measurable function $0\le h\le1$ on the equator there
are smooth metrics $\widehat g_i$ on $S^3$ with $\Ric\ge\widehat g_i$ and volumes $V_i\to0$
such that the spheres converge to $H$ in the Gromov--Hausdorff
sense. Under the same approximations the rescaled measures satisfy
\begin{equation}\label{eq:hemisphere}
 V_i^{-1}\,\dd V_{\widehat g_i}
 \rightharpoonup \pi^{-1}\sin t\cos t\,\dd t\,\dd\phi,\qquad
 V_i R_{\widehat g_i}\,\dd V_{\widehat g_i}
 \rightharpoonup 4\pi^3 h\,\dd\phi .
\end{equation}
The metrics admit an isometric circle action whose horizontal distribution
is integrable on the principal orbit set. For constant $h$ they can be chosen
to admit two commuting circle actions.
\end{mainthm}

In \eqref{eq:hemisphere}, the normalized volume on $H$ is
independent of the distribution of the leading scalar mass along
the equator. Whenever $\int h\,\dd\phi>0$, a fixed further rescaling makes
each unit ball the entire sphere while preserving the order $V_i^{-1}$.

We next consider sequences $(M_i^n,g_i,p_i)$ satisfying $\Ric_i\ge-\Lambda g_i$ and $|B_1(p_i)|\ge v>0$ that
converge to $(X,p)$ in pointed Gromov--Hausdorff distance. Write $m=\HH^n_X$
for the limit volume and $\Theta(x)=\lim_{r\downarrow0}m(B_r(x))/(\omega_n r^n)$ for its density. The regular set
$\mathcal R$ consists of the points all of whose tangent cones are
Euclidean. We use $\mathcal S_*=\mathcal S^{n-2}\setminus\mathcal S^{n-3}$ for the top singular stratum, where
$\mathcal S^j$ consists of points at which no tangent cone splits $\R^{j+1}$.

\begin{mainthm}\label{intro:limits}
The measures $R_i\,\dd V_i$ admit subsequential weak limits on bounded sets.
Each such limit has a unique decomposition of the form
\[
  \mu=f_\mu m+\tau_\mu+c_\mu\HH^{n-2}\restr\mathcal S_* .
\]
Here $f_\mu\in L^1_{\mathrm{loc}}(m)$ with $f_\mu\ge-n\Lambda$, and the positive singular measure $\tau_\mu$ on $\mathcal R$
vanishes on every set of $\sigma$-finite $\HH^{n-2}$ measure.
At every regular point $|\mu|(B_r(x))=o(r^{n-2})$, and the set of points with nonunique
tangent cones has zero $|\mu|$ measure. For $\HH^{n-2}$-almost every
$x\in\mathcal S_*$ with $a=\Theta(x)$ we have
\begin{equation}\label{intro:angle}
  4\pi(1-a)\le c_\mu(x)
   =\lim_{r\downarrow0}\frac{\mu(B_r(x))}{\omega_{n-2} r^{n-2}}
   \le 2\pi(a^{-1}-a).
\end{equation}
\end{mainthm}

Although different sequences can give different weak limits, the
tangent cone constrains the density of each one.
The interval in \eqref{intro:angle} has width $2\pi(1-a)^2/a$, so the cone
determines the linear term in the angle deficit. The following
example shows that even the quadratic error has the best possible
coefficient.

For $0<a<1$ let $X_a$ be the completion of
\begin{equation}\label{eq:model}
 \dd r^2+a^{-2}\cos^2(ar)\,\dd\phi^2+\sin^2(ar)\,\dd\theta^2,
 \qquad 0<r<\frac{\pi}{2a},
\end{equation}
with both angles of period $2\pi$. The singular set is the circle
$\Gamma=\{r=0\}$. At each of its points the unique tangent cone is the product
of a line with a flat cone of angle $2\pi a$, so the volume density
along $\Gamma$ is $a$.

\begin{mainthm}\label{thm:main}\label{thm:diffuse}
\begin{enumerate}
\item
For every measurable $\xi$ on $\Gamma$ with
\begin{equation}\label{eq:interval}
 4\pi(1-a)\le\xi\le2\pi(a^{-1}-a)
\end{equation}
there exist smooth metrics $g_i$ on $S^3$ such that
\[
 \Ric_{g_i}\ge a^2 g_i,\qquad \diam_{g_i}S^3\le D_a,\qquad
 \inf_p\Vol_{g_i}B_1(p)\ge v_a>0.
\]
Their distances converge uniformly to the distance of $X_a$ in
the common polar identification. Off shrinking neighborhoods of
$\Gamma$ the metrics agree with \eqref{eq:model}, and
\begin{equation}\label{eq:target}
 R_{g_i}\,\dd V_{g_i}\ \rightharpoonup\
  6a^2\HH^3_{X_a}+\xi\,\HH^1\restr\Gamma .
\end{equation}
For each fixed $1<x<1/a$ one may in addition prescribe
$g_i|_{\Gamma}=x^2\,\dd\phi^2/a^2$ for every $i$ if
\begin{equation}\label{eq:fixed}
 2\pi(x+x^{-1}-2a)\le\xi\le2\pi(2x-ax^2-a).
\end{equation}
\item For every $n\ge3$ there are noncollapsed metrics on $S^n$
with $\sec\ge\kappa>0$ converging to a $C^1$ metric with every point
regular, for which the limiting scalar measure has a nonzero
singular part vanishing on every Borel set of $\sigma$-finite
$\HH^{n-1}$ measure. On $S^2\times\T^{n-2}$ with $\sec\ge0$ the entire
limit measure can be singular and have this property.
\end{enumerate}
\end{mainthm}

Each part of Theorem~\ref{thm:main} contradicts
\cite[p.~6, Conjecture~2.20]{Naber} for a different reason.
For fixed $x$ the interval in \eqref{eq:fixed} has width
$2\pi(x^2-1)(1/x-a)>0$. Alternating between the two endpoints gives a sequence whose
distances converge uniformly but whose total scalar curvatures
have two distinct subsequential limits. Since the volume and
hypersurface terms both vanish on $\Gamma$, the discrepancy persists
under any change in the angle normalization. Taking a product with
a fixed flat torus gives the same obstruction in every higher
dimension.

In the second example, the limit measure is intrinsic by \cite{LP},
yet its singular part cannot be carried by a countably rectifiable
hypersurface. The first example leaves open whether the freedom to
prescribe densities on $X_a$ for each $a$ extends to an arbitrary
fixed limit.

\subsection{Outline of the proofs}
The estimates in Theorems~\ref{yg:q} and~\ref{k:sharp} give
Theorem~\ref{intro:U} by scaling, but they reflect different ways
in which curvature can concentrate. To prove Theorem~\ref{yg:quant}
we change centers and scales while retaining a fixed proportion of
the superlevel set. For fractional moments the measure that must
survive these changes is the curvature-weighted volume. Both
arguments gain a Euclidean direction whenever a projection shortens
distances too much. Section~\ref{yg:combine} shows what these
estimates say about the integral after a set of small volume is
removed, and why a weak $L^1$ bound can fail.

For a fixed volume lower bound we combine the weighted covering of
Section~\ref{d:section}, based on harmonic slicing \cite{fStern} on the necks
of Cheeger, Jiang and Naber \cite{CJN}, with the harmonic bad-set estimate
\eqref{t:hbad} in Section~\ref{t:section}. This gives \eqref{g:66}.
On almost Euclidean balls we derive static estimates for
prescribed harmonic projections. We use \eqref{t:directional} both on collapsing charts and
to bound the densities of limiting scalar curvature measures.
Only the comparison for arbitrary smooth maps uses the projection
argument in Appendix~\ref{ap:projection}. To obtain the sharp dependence on
volume, Section~\ref{k:packing} rescales volume and scalar mass separately.
The Green flux comparison there keeps coefficient one in the logarithms
of both the Jacobian and the volume ratio.

Sections~\ref{sec:prescription} and~\ref{sec:diffuse} construct the
examples in Theorems~\ref{intro:local} and~\ref{thm:main}.
For the density interval in Sections~\ref{sec:mixed} and~\ref{u:cone},
we return to the local flux comparison on a product cone.
Together with the local integral estimate and the topology of the
fibers, this gives Theorem~\ref{intro:limits}. Finally,
Section~\ref{mt:section} proves Theorem~\ref{intro:MT}. For
nonsplitting balls, Section~\ref{mt:balls} proves both the logarithmic
packing bound of \cite[Proposition~3.10]{MT} and the energy bound
for arbitrary subfamilies implicit in its proof. The latter controls the
discrete potentials in Proposition~\ref{mt:exp}.

Throughout the paper, $\Vrat_r(x)=|B_r(x)|/V_{-\Lambda/(n-1)}(r)$ denotes the volume ratio relative to
the simply connected space form with the same Ricci lower bound
attained in every direction. A bar through the integral sign denotes the
average with respect to the indicated measure.
For a matrix $A$ we write $|A|=(\tr AA^*)^{1/2}$ for its Hilbert--Schmidt
norm and $\|A\|=\|A\|_{\mathrm{op}}$ for its operator norm.
Unless otherwise indicated, theorem and equation numbers in citations
refer to the arXiv versions listed in the bibliography. In particular, we use the numbering of
\arxivref{1805.07988v1} for Cheeger, Jiang and Naber \cite{CJN}.

\section{Superlevel sets and volume growth}\label{yg:single}
Throughout this section and Sections~\ref{yg:moments} and~\ref{yg:combine},
we assume $\Ric\ge-\Lambda g$ on the whole manifold and consider balls $B_r(p)$ with $\Lambda r^2\le L$.
Replacing $g$ by $r^{-2}g$ multiplies $R+n\Lambda$ by $r^2$ and divides volume by $r^n$,
so scaling the threshold in the same way as curvature preserves the
relative volume of its superlevel set.

\begin{theorem}\label{yg:quant}
Let $0<\eta\le1$. If $T>0$ and
\begin{equation}\label{yg:high}
 |B_r(p)\cap\{R+n\Lambda\ge T\}|\ge \eta |B_r(p)|,
\end{equation}
then $T|B_r(p)|\le C(n,L,\eta)r^{n-2}$. The superlevel set outside $B_r(p)$ is unrestricted.
\end{theorem}

In his proof of the volume growth bound, Antonelli
\cite[Propositions~4.4 and 4.5, Remark~4.6]{YGAn} uses the distance
distortion of splitting maps to locate critical scales. Under a Ricci
lower bound, he passes from an almost splitting to one of higher rank.
The pointwise lower bound on intermediate curvature enters in
Proposition~3.1, which leads to the upper bound on the radius of the
final ball in Corollary~3.2. In our setting, each
change of center and scale must preserve both a positive fraction
of the superlevel set and the divergence of the product of the threshold
and the volume. The proof below is independent of both estimates in
Theorem~\ref{intro:U}. We first establish a frame estimate that we will
also use in the proof of the fractional moment bound.

\begin{lemma}\label{yg:frame}
At unit scale let $\Lambda\le L$ and $m=\dd V_g/|B_1(o)|$. Suppose that a smooth map $u:B_3(o)\to\R^{n-1}$ satisfies
\[
 |\nabla u|\le A,\qquad \int_{B_3(o)}|\nabla^2u|^2\,\dd m\le A.
\]
For the Gram matrix $G=(\langle\nabla u^\alpha,\nabla u^\beta\rangle)_{\alpha\beta}$ and every $a>0$ we have
\[
 \int_{B_1(o)\cap\{G\ge aI\}}(R+n\Lambda)\,\dd m\le C(n,L,A,a).
\]
\end{lemma}
\begin{proof}
On $\{G>(a/2)I\}$ the fields $e_\alpha=\sum_\beta(G^{-1/2})_{\alpha\beta}\nabla u^\beta$ form an orthonormal frame, which we complete
locally by a unit normal $e_n$. Writing $H=|\nabla^2u|$, we have $|\nabla G|\le 2AH$. The bounded
differential of the inverse square root then gives $|\nabla e_b|\le CH$ for $b<n$,
and the analogous estimate for $e_n$ follows from $\langle\nabla e_n,e_\alpha\rangle=-\langle e_n,\nabla e_\alpha\rangle$. For $b<d$ let
\[
 Y_{bd}=\langle\nabla_{e_d}e_d,e_b\rangle e_b
         -\langle\nabla_{e_b}e_d,e_b\rangle e_d.
\]
Reversing the normal leaves this field unchanged. In its divergence
the second derivatives combine to give $\langle(\nabla_{e_b}\nabla_{e_d}-\nabla_{e_d}\nabla_{e_b})e_d,e_b\rangle$.
The commutator correction involving $\nabla_{[e_b,e_d]}e_d$ and all remaining products
of first derivatives are $O(H^2)$, whence
$|R-2\sum_{b<d}\Div Y_{bd}|\le C H^2$.
We multiply a spatial cutoff equal to one on $B_1$ and supported in $B_2$
by a Lipschitz function of $\lambda_{\min}(G)$ that vanishes on $[0,3a/4]$ and equals one on $[a,\infty)$.
The product satisfies $0\le\chi\le1$ and $|\nabla\chi|\le C(1+H)$. Since $R+n\Lambda\ge0$, integration by parts gives
\[
 \int_{B_1\cap\{G\ge aI\}} (R+n\Lambda)\,\dd m
 \le \int\chi (R+n\Lambda)\,\dd m\le C\int_{B_2}(1+H^2)\,\dd m\le C .
\]
\end{proof}

\subsection{Maximal splitting and the superlevel bound}
\begin{proof}[Proof of Theorem~\ref{yg:quant}]
Suppose to the contrary that there is a sequence of counterexamples.
After rescaling the balls to unit radius, we have
\[\begin{gathered}
 F_i=\{R_i+n\Lambda_i\ge T_i\},\qquad m_i=\frac{\dd V_{g_i}}{|B_1(p_i)|},\\
 Q_i=T_i|B_1(p_i)|\longrightarrow\infty,
 \qquad m_i(F_i\cap B_1)\ge\eta .
\end{gathered}\]
Local doubling gives a subsequence converging in the pointed measured
Gromov--Hausdorff sense. In a common ambient space we may also assume
that $\mathbf1_{F_i}m_i$ converges locally weakly to $\xi$. For the limit volume measure $m$
we then have $0\le\xi\le m$ and $\xi(\overline B_1)\ge\eta$.

There is a Lebesgue point $z$ of $\dd\xi/\dd m$ with positive density and a
Euclidean tangent, by the regularity theorem of Mondino and Naber
\cite[Theorem~1.1 and Corollary~1.2]{cMN}. We include the one-point
limit as $\R^0$. Let $s_\ell\downarrow0$ realize the tangent, with $m(\partial B_{s_\ell}(z))=0$.
For each fixed $\ell$ and any approximating sequence $z_i\to z$, the rescaled
product satisfies
\[
 Q_i\,\frac{m_i(B_{s_\ell}(z_i))}{s_\ell^{n-2}}\longrightarrow\infty.
\]
The superlevel fraction converges to $\xi(B_{s_\ell}(z))/m(B_{s_\ell}(z))$, which tends to a positive number as $\ell\to\infty$. A diagonal choice, taking $i$ sufficiently large for each $\ell$, gives a sequence with Euclidean limit, divergent product, a uniform positive superlevel fraction and Ricci lower bound tending to zero. Both $T_i$ and $\Lambda_i$ scale as curvatures, so the sets $F_i$ are unchanged.

Among all such sequences choose one of maximal limit dimension $j$, allowing the positive fraction to vary between sequences. Retain the notation $Q_i,F_i,m_i$ and denote this new lower bound by $\eta_0>0$. If $j>0$, Cheeger--Colding harmonic approximation gives uniformly Lipschitz harmonic maps $u_i$ on $B_{10}(p_i)$ converging uniformly on interior balls to the Euclidean projection, with $G_i-I$ and $|\nabla^2u_i|$ tending to zero in $L^2(m_i)$ there. See \cite{cCC} and \cite[Proposition~2.2 and Remark~2.3]{YGAn}. If $j\ge n-1$, retain just $n-1$ components. By Lemma~\ref{yg:frame}, outside a subset of $B_1$ of relative volume $o(1)$, the $m_i$-integral of $R_i+n\Lambda_i$ is uniformly bounded. Volume comparison gives $|B_1(p_i)|\le C$, so $T_i\to\infty$, contradicting the fraction bound. Thus $j\le n-2$.

We need control of the harmonic coordinates and the superlevel
fraction at the same centers, down to arbitrarily small scales.
Using all $j$ components, write $f_i=|G_i-I|^2+|\nabla^2u_i|^2$, with $f_i=0$ if $j=0$. The local weak
type estimate for the maximal function allows us to remove a set of
measure $o(1)$ with respect to $m_i$ from $B_1$ so that all averages of $f_i$ at the
remaining points, over balls of radius at most one, are uniformly $o(1)$.
We also remove the points of $F_i\cap B_1$ for which some $s\le1$ satisfies
$m_i(F_i\cap B_s(x))<b\,m_i(B_s(x))$. To bound the mass lost in this second step, we assign one
such ball to each point and apply the $5r$-covering lemma to
the concentric balls of one-fifth the radius. The selected smaller balls are
disjoint, while the corresponding original balls cover the removed
points. By doubling and the low fraction in those original balls,
the loss of $F_i$-mass is at most $Cb$. For sufficiently small $b$ we
are left with $G_i^*\subset F_i\cap B_1$ satisfying $m_i(G_i^*)\ge\eta_0/2$ and
\begin{equation}\label{yg:kept}
 \fint_{B_s(x)} f_i\,\dd V_i=o(1),\qquad
 m_i(F_i\cap B_s(x))\ge b\,m_i(B_s(x))
 \quad (x\in G_i^*,\ 0<s\le1).
\end{equation}

The dimension bound allows us to pack the images of balls whose
radii are determined by the product of curvature threshold and volume.
For $x\in G_i^*$ let $s_x\le1$ be the largest radius for which $T_i|B_{s_x}(x)|/s_x^{n-2}=\sqrt{Q_i}$.
Such a radius exists by continuity, since the left-hand side tends
to zero with the radius at each smooth point and is at least $cQ_i$
at radius one by volume comparison. At every $s_x\le d\le1$ the product is
therefore at least $\sqrt{Q_i}$.

We claim that for large $i$, if $x,x'\in G_i^*$ and $d=d(x,x')\ge s_x$, then
\begin{equation}\label{yg:sep}
 |u_i(x)-u_i(x')|\ge d/2.
\end{equation}
If the claim fails along a sequence of pairs, then $d\to0$ because the
maps approximate distances on $B_1$ with vanishing additive error.
After recentering at $x$, we divide distances and coordinates by $d$
and translate the maps to vanish at the center. By \eqref{yg:kept}
and the choice of stopping radius, the new unit ball retains both a
positive superlevel fraction and a divergent product. On each fixed
ball the averages of the squared Gram error and of the squared norm
of the rescaled Hessian tend to zero. The product lemma of Kapovitch
and Wilking \cite[Lemma~2.1]{YGKW} therefore gives a splitting
$\R^j\times Y$ in which the maps converge to the Euclidean projection.

When $j=0$ we take $Y$ to be the entire limit. The pairs violating
the claim force $Y$ to contain at least two points. Moreover, $Y$
is geodesic, since a minimizing segment whose endpoints have the same
Euclidean component has constant Euclidean projection. From the
$Y$-component of any point there is thus a minimizing segment of
positive length. Every Euclidean tangent at that point contains an
isometric copy of $\R^j\times[0,\infty)$ and hence has dimension at least $j+1$.
Repeating the regular-point selection with the superlevel measures
contradicts the maximality of $j$.

We can now select disjoint stopping balls $B_{s_x}(x)$ whose concentric
$5$-dilates cover $G_i^*$. For $j>0$, \eqref{yg:sep}
makes the image balls of radii $s_x/3$ disjoint in a bounded region,
whereas for $j=0$ at most one ball is selected. In either case
$\sum s_x^{n-2}\le\sum s_x^j\le C$, so volume doubling gives
\[
 \tfrac12\eta_0Q_i\le T_i|G_i^*|
 \le C T_i\sum_x |B_{s_x}(x)|
 = C\sqrt{Q_i}\sum_x s_x^{n-2}\le C'\sqrt{Q_i}.
\]
This contradicts $Q_i\to\infty$.
\end{proof}

\subsection{Volume growth and product examples}
\begin{corollary}\label{yg:gromov}
If $\Ric\ge0$ on $M$ and $R\ge\sigma>0$ on at least a fraction $\eta$ of $B_r(p)$ by volume, then
\[
 |B_r(p)|\le C(n,\eta)\sigma^{-1}r^{n-2}.
\]
In particular, on a complete noncompact manifold with $\Ric\ge0$ and $R\ge\sigma$ everywhere, the same constant $C(n,1)$ works at all centers and radii.
\end{corollary}
\begin{proof}
The conclusion follows from Theorem~\ref{yg:quant} with $\Lambda=L=0$ and
$T=\sigma$, since in the global case we may take $\eta=1$ on every ball.
\end{proof}
For $\eta=1$ this recovers the growth exponent in Gromov's question \cite[\S2.A]{YGGromov}. See also Ge \cite{YGGe}, Kong and Zhu \cite{YGKZ}, and Antonelli \cite{YGAn}. Products illustrate the roles of the exponent and the coefficient.
Let $\Sigma$ be a closed connected surface and $M=\Sigma\times\R^{n-2}$. For $p=(z,0)$, Fubini's theorem yields
\begin{equation}\label{yg:model}
 \frac{|B_r(p)|}{r^{n-2}}
 =\omega_{n-2}\int_\Sigma (1-d_\Sigma(z,w)^2/r^2)_+^{(n-2)/2}\,\dd A(w)
 \longrightarrow\omega_{n-2}|\Sigma|.
\end{equation}
If $R\ge\sigma$, Gauss--Bonnet gives
$\sigma|\Sigma|\le\int_\Sigma 2K\,\dd A=4\pi\chi(\Sigma)\le8\pi$.
The round sphere of radius $\sqrt{2/\sigma}$ attains $8\pi\omega_{n-2}/\sigma$. Its product with
Euclidean space therefore gives a necessary lower bound on any
universal coefficient and shows that the exponent $n-2$ is optimal.

A positive volume fraction alone cannot preserve this coefficient,
even for products. On an ellipsoid of area $A$ with positive,
nonconstant Gauss curvature, the average of $2K$ is $8\pi/A$.
For any $8\pi/A<\sigma<2\max K$ the set $\{2K\ge\sigma\}$ has area $a_\sigma>0$. When $r\ge2\diam\Sigma$, its product with the
Euclidean ball of radius $\sqrt3\,r/2$ lies in $B_r(p)$, so \eqref{yg:high} holds
with $\eta=(3/4)^{(n-2)/2}a_\sigma/A$. Nevertheless, the limit in \eqref{yg:model} is $\omega_{n-2}A>8\pi\omega_{n-2}/\sigma$.

\section{Fractional moments under collapse}\label{yg:moments}
\begin{theorem}\label{yg:q}
Suppose $\Ric\ge-\Lambda g$ and $\Lambda r^2\le L$. For $0<q<1/2$ we have
\begin{equation}\label{yg:qest}
 \int_{B_r(p)} (R+n\Lambda)^q\,\dd V_g\le C(n,L,q)\,r^{(n-2)q}|B_r(p)|^{1-q}.
\end{equation}
\end{theorem}
On the superlevel set the integrand is at least $T^q$, which gives the
constant $C(n,L,q)\eta^{-1/q}$ in Theorem~\ref{yg:quant}. Unit balls in $S^2(a)\times\R^{n-2}$ with $\Lambda=0$ show
that the exponent of the volume ratio in $C r^{n-2q}(|B_r(p)|/r^n)^{1-q}$
is optimal. Here $|B_1(p)|\asymp a^2$ and $R=2/a^2$, so as
$a\downarrow0$ the left-hand side has order $|B_1(p)|^{1-q}$.

We now need to retain a definite amount of $(R+n\Lambda)^q\,\dd V$ when passing to
smaller balls. Since the growth estimate below does not ensure absolute
continuity of the normalized weak limit with respect to the limit volume, we look for
independent directions on the smooth manifolds themselves.

\subsection{Curvature weights and maximal rank}
Suppose that the quotient of the left-hand side of \eqref{yg:qest}
by $r^{(n-2)q}|B_r(p)|^{1-q}$ tends to infinity along a sequence of balls. After rescaling
to unit radius we have $\Lambda_i\le L$. For each manifold we truncate the
curvature at a level high enough that the quotient still diverges
with $W_i=\min\{R_i+n\Lambda_i,T_i\}$ in place of the shifted scalar curvature.
Taking the supremum over all centers and radii $0<s\le1$ defines
\[
 A_i=\sup_{x,s}\frac{\int_{B_s(x)}W_i^q\,\dd V_i}{s^{(n-2)q}|B_s(x)|^{1-q}} .
\]
Since $W_i\le T_i$, volume comparison bounds the quotient by $C T_i^q s^{2q}$, so $A_i$
is finite. We rescale a ball realizing at least half the supremum
to unit radius. Both $W_i$ and $\Lambda_i$ scale as curvatures and the
inequality $0\le W_i\le R_i+n\Lambda_i$ is preserved. Suppressing the index, we write
\[
 m=\frac{\dd V}{|B_1(o)|},\qquad
 \nu=\frac{W^q\,\dd V}{A_i |B_1(o)|^{1-q}}.
\]
Then $A_i\to\infty$ and $\nu(B_1)\ge1/2$. For $0<s\le1$ we have
\begin{equation}\label{yg:mass}
 \nu(B_s)\le s^{(n-2)q}m(B_s)^{1-q},
 \qquad
 \nu(B_s)\le C s^{-2q}m(B_s).
\end{equation}
The first inequality holds at every center by the definition of $A_i$.
For centers in a fixed bounded region, Bishop--Gromov comparison gives
$m(B_s)\ge c s^n$, which yields the second inequality.
A further rescaling by the reciprocal of $h\le1$, keeping the original
$A_i$, gives $m'=m/m(B_h)$ and $\nu'=\nu/[h^{(n-2)q}m(B_h)^{1-q}]$. Since every ball of radius at most one in
the new metric lies in the range of the original supremum,
\eqref{yg:mass} still holds.

Allowing passage to subsequences and repeated rescaling as above,
we call a rank $j$ admissible if there are smooth maps $u:B_{100}(o)\to\R^j$ and
sets $E\subset B_1$ along the sequence, with uniform constants $C<\infty$ and $a,c>0$,
such that
\begin{equation}\label{yg:rank}
 |\nabla u|\le C,\quad \int_{B_{100}}|\nabla^2u|^2\,\dd m\le C,\quad
 \nu(E)\ge c,\quad G:=\dd u\,\dd u^*\ge aI\quad\text{on }E.
\end{equation}
Since rank zero is admissible, there is a largest admissible rank
in $\{0,\ldots,n-1\}$. If $j=n-1$, then Lemma~\ref{yg:frame} gives $\int_E(R+n\Lambda)\,\dd m\le C$.
Together with $W\le R+n\Lambda$, $m(E)\le1$ and $|B_1(o)|\le C(n,L)$, H\"older's inequality yields
\[
 \nu(E)=\frac{|B_1(o)|^q}{A_i}\int_E W^q\,\dd m
 \le\frac{|B_1(o)|^q}{A_i}\left(\int_E (R+n\Lambda)\,\dd m\right)^qm(E)^{1-q}
 \longrightarrow0.
\]
We conclude that $j\le n-2$. To contradict maximality, we will construct
$j+1$ functions satisfying \eqref{yg:rank}, allowing the constants
to depend on the uniform bounds at the current rank.

\subsection{Distance distortion and ellipsoid packing}
Write $H=|\nabla^2u|$ and fix $0<\gamma<1-q$. There is $G_*\subset E$ with $\nu(G_*)\ge c/2$ and
\begin{equation}\label{yg:good}
 s^2\fint_{B_s(z)} H^2\le C_* s^{2\gamma}\quad
 (z\in G_*,\ 0<s\le1).
\end{equation}
At each dyadic scale $s$, the exceptional set is covered by the
concentric $5$-dilates of disjoint balls of radius $s$.
By \eqref{yg:mass} and doubling, the discarded $\nu$-mass is bounded
by $C C_*^{-1}s^{2-2q-2\gamma}\int H^2\,\dd m$. For radii larger than $1/5$ the volume lower bound suffices.
The geometric series converges, so increasing $C_*$ gives the desired
estimate at every scale. Since $|\nabla G|\le CH$, the Poincar\'e inequality and
a telescoping sum of dyadic averages give, for $z\in G_*$,
\[
 \fint_{B_s(z)}|G-G(z)|^2\le C s^{2\gamma}\quad (s\le1/4).
\]
Comparing the averages at two good points with the average on a
common ball of comparable radius bounds the difference of their
Gram matrices by $O(d^\gamma)$.

We fix $\delta<1/1000$ sufficiently small in terms of the constants in
\eqref{yg:rank} and \eqref{yg:good}. For $x\in G_*$ let $t_x\le\delta$ be the
largest radius at which some $y$ satisfies
\begin{equation}\label{yg:last}
 d(x,y)=t_x,\qquad
 |G(x)^{-1/2}(u(x)-u(y))|\le t_x/4 .
\end{equation}
The point $y$ may lie outside $G_*$. Since $j<n$, a short geodesic
starting in a unit direction in $\ker \dd u(x)$ gives a positive admissible
radius, and compactness gives a maximum even if the diameter is
less than $\delta$. At rank zero the left-hand side of the second
inequality vanishes.

We partition $G_*$ into at most $C\delta^{-n}$ sets of diameter less than $\delta$
to pack the projected balls separately on each piece.
The norm in \eqref{yg:last} defines an ellipsoid at each image point.
Since $G(x)\ge aI$, the ellipsoid of radius $t_x/4$ in this norm contains
the Euclidean ball of radius $\sqrt a\,t_x/4$ with the same center.
Within a piece we select disjoint balls $B_{t_x}(x)$ whose concentric
$5$-dilates cover the piece. The selected
centers are at least $t_x+t_{x'}$ apart. By maximality of $t_x$, their images
are at least $\sqrt a\,(t_x+t_{x'})/4$ apart in a set of diameter at most $C\delta$.
Thus these Euclidean balls are disjoint, giving
$\sum t_x^j\le C\delta^j$ in each piece. At rank zero there is at most one selected
ball per piece. Summing over the partition gives, for $h_x=5t_x$,
\[
 \sum h_x^{n-2}\le C\delta^{-2},\qquad
 \sum m(B_{h_x}(x))\le C\delta^{-n}.
\]
For the first estimate we sum $\sum h_x^{n-2}\le C\delta^{n-2-j}\sum t_x^j\le C\delta^{n-2}$ over the pieces, while the
second uses doubling and disjointness within each piece.
H\"older's inequality now gives $\sum h_x^{(n-2)q}m(B_{h_x}(x))^{1-q}\le C_\delta$. Since the enlarged balls
cover a set of $\nu$-mass at least $c/2$, one of them, say $B_h(x)$,
satisfies
\begin{equation}\label{yg:chosen}
 \nu(G_*\cap B_h(x))\ge c_\delta h^{(n-2)q}m(B_h(x))^{1-q}.
\end{equation}
The smallness required of $\delta$ in the next two lemmas depends only
on \eqref{yg:rank} and \eqref{yg:good}. Having fixed it, we obtain
$c_\delta$ from the packing argument and keep this value of $c_\delta$ for the
subsequent smoothing step.

\subsection{Splitting and secant slopes}
\begin{lemma}\label{yg:trans}
Write $t=t_x$ and take $x,y$ as in \eqref{yg:last}. There is a fixed $\kappa>0$ such that for sufficiently small $\delta$ and every $z\in G_*\cap B_{5t}(x)$, one can choose $b\in\{x,y\}$ with
\begin{equation}\label{yg:dist}
 t/4\le d(z,b)\le6t,\qquad
 |G(z)^{-1/2}(u(z)-u(b))|\le (1-\kappa)d(z,b).
\end{equation}
\end{lemma}
\begin{proof}
Suppose the conclusion fails along a sequence with $t\to0$.
After dividing distances by $t$ and replacing the functions by $G(x)^{-1/2}(u-u(x))/t$,
we see from \eqref{yg:good} and the subsequent Gram estimate that
the averages of the squared Gram error and the squared Hessian norm
tend to zero on every fixed ball. We justify below the resulting
splitting $\R^j\times Y$, with the functions converging to the Euclidean
projection. The $Y$-components of the two endpoints are at least
$\sqrt{15}/4$ apart, so the transverse distance from $z$ to one of the endpoints
is at least $\sqrt{15}/8$. Since the total distance is at most $6$, $G(z)-G(x)=o(1)$ and
$\sqrt{1-15/(64\cdot36)}<0.999$, we obtain \eqref{yg:dist}, for instance with $\kappa=10^{-3}$. At rank zero the triangle inequality suffices.

Let $v_i$ denote the rescaled functions and
suppose $j>0$. Bounded rescaled diameters would put the whole compact
manifold in a fixed ball and give a uniform bound on $v_i$. Integration
by parts together with $\fint|\Delta v_i|^2=o(1)$ would then imply $\fint|\nabla v_i|^2=o(1)$, contrary to the
convergence of the Gram matrices. We may therefore assume that the
diameters tend to infinity. For fixed $D\ge10$ let $b_i$ be the harmonic
replacement of $v_i$ on $B_{4D}$. The difference $w_i=v_i-b_i\in W^{1,2}_0(B_{4D})$ satisfies
\[
 \int_{B_{4D}}|\nabla w_i|^2=-\int_{B_{4D}}w_i\Delta v_i .
\]
After extending $w_i$ by zero and rescaling distances by the reciprocal
of $D$, we apply the Poincar\'e inequality with the average subtracted
on the original $B_{8D}$. Since $B_{8D}\setminus B_{4D}$ contains a ball of radius $D$,
volume comparison gives a positive lower bound for the relative
volume of the zero set, yielding the zero-boundary inequality
of \cite[Theorem~4.23]{CJN}.
The averages of the squares of $w_i$ and $\nabla w_i$ are therefore $o_D(1)$
on $B_{4D}$. With a cutoff between $B_{3D}$ and $B_{4D}$, integration by parts
in the $\nabla\Delta w_i$ term of Bochner's formula and Young's inequality give
\[
 \fint_{B_{3D}}|\nabla^2w_i|^2
 \le C_D\fint_{B_{4D}}(|\Delta v_i|^2+|\nabla w_i|^2)=o_D(1).
\]
The maximum principle bounds the oscillation of $b_i$ by $O(D)$. For $i$ large the rescaled Ricci lower bound is at least $-D^{-2}$. We apply the Cheng--Yau gradient estimate \cite{cCY}, in the form
given in \cite[(1.1)]{fSoupletZhang}, to $b_i-\inf_{B_{4D}} b_i+D$.
This positive harmonic function is $O(D)$ on $B_{4D}$, so
$|\nabla b_i|\le C$ on $B_{2D}$ with $C$ independent of $D$. Minimizing segments joining points of $B_D$ stay in $B_{2D}$, giving a uniform Lipschitz bound on $B_D$ for ambient distances. By doubling, convergence in quadratic mean then implies $w_i\to0$ uniformly on $B_D$. Let $D\to\infty$ sufficiently slowly and subtract the values of $b_i$ at the basepoint. Taking $B_D$ as the domain, the product lemma \cite[Lemma~2.1]{YGKW} applies to the harmonic replacements, and the same limit projection is obtained from the original functions.
\end{proof}

\begin{lemma}\label{yg:secant}
There is $\alpha>0$ such that for every $z\in G_*$ and every unit-speed minimizing geodesic $\zeta$ starting at $z$ of length $0<s\le6\delta$,
\begin{equation}\label{yg:dyad}
 \left|\dd u_z(\dot\zeta(0))-\frac{u(\zeta(s))-u(z)}s\right|\le Cs^\alpha .
\end{equation}
\end{lemma}
\begin{proof}
With $b=\zeta(s)$ and $w=\zeta(s/2)$, we divide distances and function values by $s$.
For sufficiently small $\delta$ the rescaled metric satisfies $\Ric\ge-(n-1)g$, and
all fixed multiples of the scale used below lie in the range of
\eqref{yg:good}. For $0<\epsilon\ll1$ the excess $e=d_z+d_b-1$ has average $O(\epsilon^2)$ on $B_{2\epsilon}(w)$
by the integral excess estimate of Colding and Naber
\cite[Theorem~2.8, p.~1196 (arXiv~v2, Theorem~2.6)]{YGCN}. The endpoints are one unit apart,
the separation parameter can be taken to be $1/4$, and the excess
vanishes at $w$. The Lipschitz bound and volume comparison yield
$\sup_{B_\epsilon(w)}e\le C\epsilon^{1+\beta}$ with $\beta=1/(n+1)$.

In fact the supremum $H_0$ is at most $2\epsilon$, and $e\ge H_0/2$ on a ball of radius $H_0/4$ about a maximum point
in the closure. Integrating on that ball gives $H_0(H_0/\epsilon)^n\le C\epsilon^2$.

Perturbing the endpoints inside their $\epsilon^2$-balls gives an excess
$\tilde e$ which is still bounded by $M=C\epsilon^{1+\beta}$ and satisfies $\Delta\tilde e\le C$. For a cutoff
$\chi$ supported in $B_\epsilon(w)$, equal to one on the concentric half-ball
and satisfying $|\nabla\chi|\le C/\epsilon$, the distributional comparison inequality
tested against $\chi^2(M-\tilde e)$ gives
\[
 \int\chi^2|\nabla\tilde e|^2
 \le C M |B_\epsilon(w)|+2M\int|\chi||\nabla\chi||\nabla\tilde e|.
\]
In particular, $\fint_{B_{\epsilon/2}(w)}|\nabla\tilde e|^2\le C(M+M^2/\epsilon^2)\le C\epsilon^{2\beta}$. We sample the two endpoints and the midpoint
independently and uniformly in the endpoint balls and $B_{\epsilon/2}(w)$,
respectively. By the Cheeger--Colding segment inequality
\cite[Theorem~2.11]{cCC}, the expected sum of the integrals of
the Hessian norm along the two segments to the perturbed midpoint
is at most $C\epsilon^{-3n}s^\gamma$. Here \eqref{yg:good} and Cauchy--Schwarz control
the integral on a fixed large ball. The power lost in averaging
comes from the relative volume lower bounds $c\epsilon^{2n}$ for each endpoint
ball and $c\epsilon^n$ for the midpoint ball.

Applying Markov's inequality to the angle error and both line
integrals, we can choose three points $b_\pm,w'$ away from the relevant
cut loci, which have measure zero. The terminal unit vectors $v_\pm$
of the segments from $b_\pm$ to $w'$ then satisfy $|v_++v_-|=|\nabla\tilde e(w')|\le C\epsilon^\beta$, while the
derivatives along each segment vary by at most $C\epsilon^{-3n}s^\gamma$.
The lengths are $l_\pm=1/2+O(\epsilon)$, so in rescaled units we have
\[
 u(w')-u(b_\pm)=l_\pm \dd u_{w'}(v_\pm)+O(\epsilon^{-3n}s^\gamma).
\]
Adding these identities, using $|l_+-l_-|\le C\epsilon$ and the gradient bound to undo
the perturbations, and restoring the original units yields $|2u(w)-u(z)-u(b)|\le Cs(\epsilon^\beta+\epsilon^{-3n}s^\gamma)$.
With $\epsilon=s^{\gamma/(6n+2)}$ and $\alpha=\min\{\gamma\beta/(6n+2),\gamma-3n\gamma/(6n+2)\}>0$, the secant slope $D(s)=(u(\zeta(s))-u(z))/s$ therefore satisfies $|D(s)-D(s/2)|\le Cs^\alpha$.
Since every bisection retains the initial point $z$, we can apply
\eqref{yg:good} at each stage and sum the resulting geometric series.
Smoothness gives $\lim_{\ell\to\infty}D(2^{-\ell}s)=\dd u_z(\dot\zeta(0))$ and proves \eqref{yg:dyad}.
\end{proof}

\subsection{Increasing the rank by heat flow}
\begin{proof}[Conclusion of the proof of Theorem~\ref{yg:q}]
For sufficiently small $\delta$ we partition the set in \eqref{yg:chosen}
by the two closed conditions in \eqref{yg:dist} once
overlaps are assigned to the first endpoint. One endpoint $b$
accounts for at least half the $\nu$-mass. By Lemmas~\ref{yg:trans}
and~\ref{yg:secant} and the bound $G\ge aI$, we have almost everywhere
on this part of the set
\[
 |G(z)^{-1/2}\dd u_z(\nabla d_b)|\le 1-\kappa/2 .
\]
The cut locus is negligible because $\nu\ll m$ on each smooth manifold.
The left-hand side is the length of the projection of the unit
vector onto the span of the original gradients, so the Schur
complement corresponding to the new gradient satisfies $1-|G^{-1/2}\dd u(\nabla d_b)|^2\ge1-(1-\kappa/2)^2$.
In view of the determinant lower bound, the gradient upper bound
and \eqref{yg:rank}, the Gram matrix obtained by adjoining $d_b$
has smallest eigenvalue bounded away from zero.

We now rescale distances by the reciprocal of $h=5t$ and divide
$u$ by $h$, omitting primes. The chosen group has $\nu$-mass at
least $c_\delta/2$ in $B_1(x)$ and satisfies $1/20\le d_b\le6/5$. Since $t=t_x\le\delta<1/1000$, the new ball $B_{100}(x)$
has radius $100h=500t_x\le500\delta<1$ in the original units. We may therefore use
\eqref{yg:good} at $x$. Scaling and doubling give uniform bounds
for the gradients of the original coordinates and for the average
of the squared norms of their rescaled Hessians on $B_{100}(x)$.

The distance function supplies a new direction, but the rank
condition requires a smooth function with a controlled Hessian.
We obtain one by smoothing at a fixed scale.
Let $\phi$ be smooth and nondecreasing, with derivative one on $[1/20,6/5]$,
constant near zero and vanishing on $[3,\infty)$. For $f=\phi(d_b)$ we consider
$f_\rho=P_{\rho^2}f$, where $P_t=e^{t\Delta}$. By Laplacian comparison $\Delta f\le C\mathbf1_{B_3(b)}$, and compact support
forces the total mass of $\Delta_m f$ to vanish. Its total variation is
therefore bounded. The heat semigroup satisfies
\begin{equation}\label{yg:heat}
 \|\nabla f_\rho\|_\infty\le C,\qquad
 \|f_\rho-f\|_\infty\le C\rho,\qquad
 \int\big(|\nabla(f_\rho-f)|^2+\rho^2|\nabla^2 f_\rho|^2\big)\,\dd m\le C\rho.
\end{equation}
The first two bounds use the gradient estimate for heat flow under a lower Ricci bound and a second moment bound for the heat kernel. The latter comes from summing the Gaussian bounds of Jiang, Li and Zhang \cite[Theorems~1.1 and~1.2]{kJLZ} over annuli. To prove the third bound, first replace the Hessian by $\Delta f_\rho$. Since $(1-e^{-s})^2+se^{-2s}\le C(1-e^{-s})$, the spectral theorem bounds the resulting integral by a constant times
\[
 \int_0^\infty\lambda(1-e^{-\rho^2\lambda})\,\dd\langle E_\lambda f,f\rangle
 =\int(f_\rho-f)\,\dd(\Delta_m f)\le C\rho,
\]
where $E_\lambda$ is the spectral resolution of $-\Delta$ and $\Delta_m f$ is the measure-valued Laplacian of $f$ relative to $m$.
To justify the equality, first integrate by parts for $f_\rho-f_\tau$ and use uniform and energy convergence as $\tau\downarrow0$, with a compact cutoff equal to one near the support of $f$. The integrated Bochner inequality bounds the Hessian with an additional term $C\Lambda\rho^2\int|\nabla f_\rho|^2\,\dd m$. On a noncompact manifold use an exhaustion by cutoffs.

A trace estimate for the curvature-weighted measure preserves the new
direction under smoothing.
For locally Lipschitz $w$ and small $\rho$, \eqref{yg:mass} gives
\begin{equation}\label{yg:trace}
 \|w\|_{L^2(\nu,B_1)}
 \le C\big(\rho^{-q}\|w\|_{L^2(m,B_2)}+
           \rho^{1-q}\|\nabla w\|_{L^2(m,B_2)}\big).
\end{equation}
Write $w$ as its average at radius $\rho$ plus differences of consecutive dyadic averages. For $g\ge0$ and $s\le1/8$, Fubini, doubling and \eqref{yg:mass} give
\[
 \int_{B_1}\frac{\int_{B_s(z)}g\,\dd m}{m(B_s(z))}\,\dd\nu(z)
 \le C\int_{B_2}g(y)\frac{\nu(B_s(y))}{m(B_s(y))}\,\dd m(y)
 \le C s^{-2q}\int_{B_2}g\,\dd m .
\]
For the average at the initial radius we use $g=|w|^2$ and Jensen's
inequality. At radius $s$ the Poincar\'e inequality bounds each
difference by $Cs$ times the square root of the average of the
square of $|\nabla w|$ on the doubled ball. The preceding estimate bounds
the resulting $L^2(\nu)$ norm by $Cs^{1-q}\|\nabla w\|_2$. Summation gives \eqref{yg:trace}.

Take $w=|\nabla(f_\rho-f_{\rho/2})|$. By \eqref{yg:heat}, \eqref{yg:trace} and $|\nabla|\nabla h||\le|\nabla^2 h|$, we have $\|w\|_{L^2(\nu,B_1)}\le C\rho^{1/2-q}$. Here we use $q<1/2$, since
\[
 \sum_{\ell=0}^{\infty}(\rho\,2^{-\ell})^{1/2-q}
   =\frac{\rho^{1/2-q}}{1-2^{-(1/2-q)}} .
\]
At the endpoint $q=1/2$ the majorant ceases to be summable.
Summing the successive gradient differences gives $\|\nabla(f_\rho-f)\|_{L^2(\nu,B_1)}\le C_q\rho^{1/2-q}$.
We identify the limit using the $L^2(m)$ convergence in \eqref{yg:heat}
and the absolute continuity $\nu\ll m$ on each manifold. We may now fix
$\rho$ so small that replacing $d_b$ by $f_\rho$ preserves a uniform positive
Gram lower bound on a set of mass at least $c_\delta/4$. Since the remaining
bounds in \eqref{yg:rank} follow from \eqref{yg:heat}, the rank $j+1$
is admissible, contrary to maximality.
\end{proof}
Here $\rho$ depends on $c_\delta$ and is independent of $i$, so the $\rho$-dependent Hessian energy bound in \eqref{yg:heat} is available at the next rank. The restriction $q<1/2$ comes from the gradient trace series. Even using Theorem~\ref{k:sharp}, Cauchy--Schwarz directly gives only $\int_{B_r(p)}\sqrt{R+n\Lambda}\,\dd V\le Cr^{n-1}$. At $q=1/2$, \eqref{yg:qest} would require an additional factor $(|B_r(p)|/r^n)^{1/2}$.

\section{Concentration and failure of weak \texorpdfstring{$L^1$}{L\string^1} bounds}\label{yg:combine}

The fractional moment estimate has a useful consequence for the
measure $\mu=(R+n\Lambda)\,\dd V_g$. We quantify how much curvature can concentrate
on a small set by defining, for $0<\eta<1$,
\[
 M_\eta(B_r(p))=\sup\{\mu(E): E\subset B_r(p)\ \text{measurable},\ |E|\le\eta |B_r(p)|\}.
\]
Thus we allow the exceptional set to occupy at most a fraction $\eta$
of the volume, without prescribing its shape.

\begin{proposition}\label{yg:trim}
Under the assumptions of Theorem~\ref{yg:q}, for $0<\eta<1$ we have
\begin{equation}\label{yg:trim0}
 \mu(B_r(p))-M_\eta(B_r(p))\le C(n,L,q)\eta^{1-1/q}r^{n-2}.
\end{equation}
Theorem~\ref{yg:quant} alone gives the same estimate with
right-hand side $C(n,L,\eta)r^{n-2}$.
\end{proposition}
\begin{proof}
With $C_q$ the constant in \eqref{yg:qest}, let $T=(C_q/\eta)^{1/q}r^{n-2}/|B_r(p)|$.
Chebyshev's inequality gives $|E|\le\eta|B_r(p)|$ for the superlevel set $E=B_r(p)\cap\{R+n\Lambda>T\}$.
On its complement $R+n\Lambda\le T^{1-q}(R+n\Lambda)^q$, whence
\[
 \mu(B_r(p))-M_\eta(B_r(p))\le T^{1-q}\int_{B_r(p)\setminus E}(R+n\Lambda)^q\,\dd V_g
 \le C_q^{1/q}\eta^{1-1/q}r^{n-2}.
\]
If we use only Theorem~\ref{yg:quant}, the choice $T=2C(n,L,\eta)r^{n-2}/|B_r(p)|$ ensures
both $|E|<\eta|B_r(p)|$ and $\mu(B_r(p)\setminus E)\le T|B_r(p)|$.
\end{proof}

In particular, if $\mu(B_{r_i}(p_i))/r_i^{n-2}\to\infty$, then $M_\eta(B_{r_i}(p_i))/\mu(B_{r_i}(p_i))\to1$ for every fixed $0<\eta<1$.
In fact the exceptional volume fraction can tend to zero.
Writing $D_i=\mu(B_{r_i}(p_i))/r_i^{n-2}$ and taking $\eta_i=D_i^{-\beta}$ with $0<\beta<q/(1-q)$, we find that the fraction
of mass outside the corresponding superlevel sets is $O(D_i^{-1+\beta(1/q-1)})$.
These sets may oscillate with $i$, so the estimate by itself
does not imply that the limits of the probability measures obtained by restricting
$\dd V_g$ and $\dd\mu$ to the balls and dividing each by its own mass are mutually singular.

\begin{corollary}\label{yg:rh}
If $a>1$, $K\ge1$ and $(\fint_{B_r(p)}(R+n\Lambda)^a\,\dd V_g)^{1/a}\le K\fint_{B_r(p)}(R+n\Lambda)\,\dd V_g$, then
$\int_{B_r(p)}(R+n\Lambda)\,\dd V_g\le C(n,L,a,K)r^{n-2}$.
\end{corollary}
\begin{proof}
By H\"older's inequality $M_\eta(B_r(p))\le K\eta^{1-1/a}\mu(B_r(p))$. The choice $\eta=(2K)^{-a/(a-1)}$ bounds the mass of every such set
by half the total mass, so the conclusion follows
from the second assertion of Proposition~\ref{yg:trim}.
\end{proof}

\subsection{Interpolation of moments}
We compare different exponents using the dimensionless quantities
\[
 Z=\frac{|B_r(p)|}{r^{n-2}}(R+n\Lambda),\qquad
 \theta=\frac{|B_r(p)|}{\omega_n r^n},\qquad \bar\theta=\min\{1,\theta\}.
\]
\begin{proposition}\label{yg:unified}
For $0<q<1/2$ and $0<\eta<1$ we have
\begin{align}
 \sup_{q\le s\le1}\theta^{(s-q)/(1-q)}\fint_{B_r(p)} Z^s\,\dd V_g
 &\le C(n,L,q),\label{yg:int}\\
 \mu(B_r(p))-(1-\bar\theta)M_\eta(B_r(p))
 &\le C(n,L,q)\eta^{1-1/q}r^{n-2} .\label{yg:mix}
\end{align}
\end{proposition}
\begin{proof}
After scaling the ball to unit radius we can use Theorem~\ref{k:sharp}
with lower bound parameter $L$. Since $\Lambda r^2\le L$, the result in the
original units is $\theta\fint_{B_r(p)} Z\,\dd V_g\le C(n,L)$, while Theorem~\ref{yg:q} gives $\fint_{B_r(p)} Z^q\,\dd V_g\le C_q$.
For $\alpha=(s-q)/(1-q)$, H\"older's inequality applied to $(Z^q)^{1-\alpha}(\theta Z)^\alpha$ gives the
first estimate. The second follows by combining the identity
\[
 \begin{aligned}
 &\mu(B_r(p))-(1-\bar\theta)M_\eta(B_r(p))\\
 &\qquad =\bar\theta\mu(B_r(p))+(1-\bar\theta)\big(\mu(B_r(p))-M_\eta(B_r(p))\big)
 \end{aligned}
\]
with \eqref{yg:trim0}.
\end{proof}

In \eqref{yg:mix}, only the mass carried by a small set requires the weight $\bar\theta$ as the volume ratio decreases. The power of the volume ratio in \eqref{yg:int} need not be optimal at intermediate exponents.

\subsection{Failure of weak \texorpdfstring{$L^1$}{L\string^1} bound under collapse}
\begin{proposition}\label{yg:weak}
For every $n\ge3$ there exist smooth complete manifolds with $\Ric\ge0$, unit balls $B_1(p_i)$ and thresholds $T_i\to\infty$ such that
\[
 T_i\,|B_1(p_i)\cap\{R\ge T_i\}|\longrightarrow\infty .
\]
In dimension three one may use three-spheres of positive Ricci curvature.
\end{proposition}
\begin{proof}
We use the logarithmic function of Xu
\cite[(2.13)]{Xu} and introduce a single concave change of slope
in one angular direction. A related construction appears in
Section~\ref{b:sec-sharp}. For $P\to\infty$ let $b=e^{-P}$, $d=1-b$, $\delta=b/8$, $\sigma(t)=b+d\,t^2$ and $f(t)=-\log\sigma(t)$.
With $\chi$ a smooth nondecreasing function equal to zero on $[0,1]$
and one on $[2,\infty)$, satisfying $\chi'\ge c_0>0$ on $[4/3,5/3]$, we define
\[
 a(t)=\int_0^t\left(1-\tfrac12\chi(y/\delta)\right)\,\dd y,\qquad
 g=\frac{\dd t^2}{f}+\frac{a^2}{P}\,\dd\phi^2+
                  \frac{f}{d^2}\,\dd\theta^2 .
\]
Here $0<t<1$ and both angles have period $2\pi$. Near the left endpoint, $a=t$ and $f$ is positive and even with $f(0)=P$. In radial arclength the first circle radius is therefore odd with initial slope one. At the right endpoint, $f(1)=0$ and $f'(1)=-2d$, so the second radius is odd in arclength from the endpoint with initial slope one. The other radius at each end is positive and even. Thus the metric closes smoothly on $S^3$.

Primes denote derivatives in $t$. The doubly warped product formulas give the three Ricci eigenvalues
\[
 \begin{aligned}
 \lambda_\phi&=-fa''/a-f'a'/a,\\
 \lambda_\theta&=-\tfrac12(f''+f'a'/a)
      =d\,[2b-\sigma(t)(a-ta')/a]/\sigma(t)^2,\\
 \lambda_{\mathrm{rad}}&=\lambda_\theta-fa''/a .
 \end{aligned}
\]
We have $t/2\le a\le t$, $a'\ge1/2$, $a''\le0$ and $0\le a-ta'\le\delta$, so the first eigenvalue is positive. If $d\,t^2\le b$, the bracket equals $b-d\,t^2+\sigma ta'/a>0$. Otherwise it is at least $2b-4\delta>0$. Hence $\Ric>0$ in the interior. All three eigenvalues have positive limits on the left where $a=t$, and on the right where $a'=1/2$ and $a''=0$.

The lower bound $f\ge d(1-t^2)$ gives a uniform bound on the length of the
orbit interval. Since we can change angles at the two endpoints,
the diameter is at most three times this length. The volume form
$a(t)\,\dd t\,\dd\phi\,\dd\theta/(d\sqrt P)$ gives $|S^3|_g\asymp P^{-1/2}$. A fixed rescaling makes the diameter less than
$1/2$, so every unit ball contains the entire sphere.

On the strip $4\delta/3\le t\le5\delta/3$ we have $f\ge cP$ and
$-a''\ge c/\delta$, so $R\ge cP/\delta^2$ on a set of volume at least $c\delta^2/\sqrt P$.
At the threshold $T_P=c'P/\delta^2$ we obtain
\[
 T_P\,|\{R\ge T_P\}|\ge c\sqrt P\longrightarrow\infty .
\]
The uniform weak $L^1$ bound $\sup_T T|\{R\ge T\}\cap B_1|\le C(n)$ therefore fails under collapse. Taking
the relative volume to be $\eta_P=c''\delta^2$ shows that the optimal
three-dimensional constant in Theorem~\ref{yg:quant} is at least
$c\,\eta_P^{-1}\sqrt{\log(1/\eta_P)}$ along this sequence.
Products with a fixed flat torus of diameter less than $1/2$ give
the higher-dimensional examples. In dimension $n\ge4$ we can also
obtain a noncompact example by taking the product with $\R^{n-3}$ and
restricting the Euclidean factor to the ball of radius $1/2$ inside
the product unit ball.
\end{proof}
Although the mass above a single threshold diverges in this example,
it leaves \eqref{yg:qest} open for $1/2\le q<1$.

\section{Harmonic slicing and weighted \texorpdfstring{$L^1$}{L\string^1} estimates}\label{d:section}
If we cover a long codimension-two neck one annulus at a time, a bound
on each ball by a constant times the $(n-2)$-th power of its radius gives
the same contribution at every scale. To sum over the annuli, we slice
many of them with a single harmonic map. Applying the Gauss--Bonnet theorem
to the fibers reduces the estimate to the regions where the cutoff varies
and introduces a Jacobian weight.
For these harmonic charts \eqref{t:hbad} suffices to remove the weight locally.
\subsection{Horizontal curvature and Gauss--Bonnet}
We use the notation $J_u=|\dd u^1\wedge\cdots\wedge \dd u^{n-2}|$ and
$G_U=(\langle\nabla U^a,\nabla U^b\rangle)_{ab}$, and write $h_{B_r(x)}$ for the
average of $h$ over $B_r(x)$. Throughout the argument we assume $\Ric\ge-\Lambda
g$. Unless otherwise stated, we integrate against the ambient volume measure. Let
$u$ be a harmonic submersion to $\R^{n-2}$, $|\dd u|\le2\sqrt n$, and let $K$ and
$A$ denote the intrinsic Gauss curvature and the second fundamental form of its
fibers.

\begin{lemma}\label{d:horizontal}
For every smooth compactly supported $\psi\ge0$, with $H=\nabla^2u$
and $J=J_u$, one has
\begin{equation}\label{d:gauss}
 \left|\int\psi J(R-2K)\right|+\int\psi J|A|^2
 \le C_n\int\big(\psi(|H|^2+\Lambda)+|\nabla\psi||H|\big).
\end{equation}
\end{lemma}

\begin{proof}
We write $\Omega=\dd u^1\wedge\cdots\wedge \dd u^{n-2}$, $\xi=\Omega/J$, $W=(\ker
\dd u)^\perp$ and $P=\Ric+\Lambda g$. Applying the rough Laplacian to the wedge and
pairing with $\xi$ gives
\[
 \Delta J=J|\nabla\xi|^2+J\tr_W\Ric+O_n(|H|^2).
\]
The terms in which both derivatives fall on a single factor contribute the Ricci
curvature, while each mixed term contains two Hessians. In singular frames
$\dd u^i=s_i e_i^\flat$, $|\nabla\xi|^2=\sum_{i\le n-2<\alpha}s_i^{-2}
|H^i(e_\alpha,\cdot)|^2\ge |A|^2$. One integration by parts bounds $\int\psi
J(|\nabla\xi|^2+\tr_W P)$ by the right-hand side of \eqref{d:gauss}.

It remains to estimate $R_W=2\sum_{i<j\le n-2}\sec(e_i,e_j)$. When $n\ge4$, we
put $D=\dd u$, $G=DD^*$, $M_X=H_XD^*$, and solve for the skew matrix of one-forms
$B$ by
\[
 GB+BG=GM-M^*G,\qquad
 B_{ij}=\frac{s_i^2 M_{ij}-s_j^2M_{ji}}{s_i^2+s_j^2}.
\]
In singular frames the second formula gives $|B_{ij}|\le2\min(s_i,s_j)|H|$.
Differentiating with respect to $D$ at fixed $H$ gives a bound of $C_n|\dot
D||H|$. The bound is uniform in the singular values since the
terms other than $G\dot M-\dot M^*G$ in the differentiated equation are $\dot
G(M-B)-(M^*+B)\dot G$, and
\[
 |\dot G_{il}|\le(s_i+s_l)|\dot D|,\qquad
 |(M-B)_{lj}|\le 2s_j^2|H|/(s_l+s_j).
\]
Their products are bounded after division by $s_i^2+s_j^2$.
In $\dd B$ the derivative in $H$ therefore leaves, up to $O_n(|H|^2)$,
the curvature commutator
$\langle\mathrm{Rm}(\cdot,\cdot)\nabla u^i,\nabla u^j\rangle$.
This matrix is skew, so the two coefficients in the formula for
$B_{ij}$ add to one on this term.

We choose the signs of the complementary wedges so that $\dd u^i\wedge
\dd u^j\wedge\Omega_{\widehat{ij}} =\Omega$ and set $\mathcal
B=\sum_{i<j}B_{ij}\wedge\Omega_{\widehat{ij}}$. Under a constant orthogonal
change of target frame, both $\mathcal B$ and $\xi$ acquire a factor equal to its
determinant. We may therefore evaluate in singular frames to obtain
\[
 |\mathcal B|^2\le C_nJ|H|^2,\qquad
 \langle \dd\mathcal B,\xi\rangle=-JR_W/2+O_n(|H|^2).
\]
The first bound follows from $\min(s_i,s_j)^2\le s_i s_j$ and the upper bound on
the remaining singular values. For the second, the omitted wedges are closed and
we use $\langle\mathrm{Rm}(X,Y)Y,X\rangle=\sec(X,Y)$ for orthonormal vectors.
Integrating against $\psi\xi$ and applying Cauchy--Schwarz with the preceding
bound for $J|\nabla\xi|^2$ controls $|\int\psi JR_W|$. For $n=3$ the term
vanishes identically. In either case the conclusion follows from the Gauss
equation in the form $R=2K+2\tr_W\Ric-R_W+|A|^2-|\tr A|^2$.
\end{proof}

We call $U=(u,w):B_r(y)\to\R^{n-2}\times\R^2$ an $\epsilon$-regular chart if it
is a harmonic diffeomorphism onto its image and
\begin{equation}\label{d:chart}
\begin{gathered}
 \Lambda r^2\le\epsilon,\qquad |B_r(y)|\ge(1-\epsilon)\omega_n r^n,\qquad
 |\dd U|\le 2\sqrt n,\\
 (|G_U-I|^2+r^2|\nabla^2 U|^2)_{B_r(y)}\le\epsilon^2 .
\end{gathered}
\end{equation}
We rescale lengths and coordinate values by the same factor. In constructing the
covering, $v_D$ is the volume lower bound after a change of center, $\eta$
excludes an extra direction of symmetry, $\rho$ is the relative Euclidean radius
off the axis, and $\gamma,\zeta$ control the splitting error and discarded center
mass. We allow each choice to depend on all earlier ones in the order
\[
\begin{gathered}
 (n,\Lambda,v,b,\epsilon,q)\longrightarrow v_D\longrightarrow\eta
 \longrightarrow(\rho,\alpha_0)\longrightarrow L_*
 \longrightarrow K_*\longrightarrow\beta,\\
 (\gamma,\zeta)\longrightarrow\delta\longrightarrow C_{\mathrm{dec}}
 \longrightarrow r_0,\qquad L_*^{-1}\ll\alpha_0,\quad
 K_*\ge8L_*,\quad 32K_*\beta<1 .
\end{gathered}
\]
In this ordering, $\alpha_0$ is a lower bound for the altitudes of the simplex,
$L_*$ sets the margin above the stopping scale, and $K_*$ is the enlargement
needed to complete the splitting. The dependence on the decomposition constant
$C_{\mathrm{dec}}$ enters only in the choice of the initial radius $r_0$.

\begin{theorem}\label{d:cover}
Suppose $n\ge3$, $\Ric\ge-\Lambda g$ and $|B_1(p)|\ge v>0$ on a complete smooth
manifold without boundary. For every $0<b<1/4$, $0<\epsilon<1$ and $1\le
q<\infty$, there are $\epsilon$-regular charts $(B_{r_i}(y_i),U_i)$ with
$B_1(p)\subset\bigcup_i B_{br_i}(y_i)$ and
\begin{equation}\label{d:sum}
 \sum_i\int_{B_{r_i}(y_i)}
 \big(J_{u_i}R^+ +|\nabla^2u_i|^2+\Lambda+J_{u_i}^{-q}\big)\,\dd V
 \le C(n,\Lambda,v,b,\epsilon,q).
\end{equation}
\end{theorem}

The inverse Jacobian term requires control of the least singular value. Consider
a prescribed full harmonic splitting $U$ on a ball tending to a Euclidean ball, with scaled lower Ricci bound
tending to zero. More precisely, on $B_4$ we assume that both the
Gromov--Hausdorff error and the splitting error tend to zero. For each prescribed
$P<\infty$, on $B_1$ the same $U$ is eventually a diffeomorphism onto its image
and
\begin{equation}\label{d:inverse}
 \int_{B_1}\sigma_{\min}(\dd U)^{-P}\le C(n,P).
\end{equation}
We use the cosine warping in \eqref{g:lift}, this time on $|t|\le8$
and interpolating to one for $8<|t|<9$. Here $\lambda$ is the rescaled
Ricci error. On $\widehat B_6$ the Ricci tensor is nonnegative. Put
\[
 z(t)=\int_0^t f(s)^{-n}\dd s,\quad \widehat U=(U,z),\quad
 j=|\det\dd U|,\quad \widehat j=|\det\dd\widehat U|=f^{-2n}j.
\]
The lifted map is harmonic. The lifted three-ball projects into $B_{7/2}$
and contains the product three-ball. Volume convergence and $f=1+O(\lambda)$
give volume ratio $1-o(1)$ and mean square Gram error $o(1)$.
We explain how the estimates before \eqref{pol:1.8} apply to this
prescribed tuple. These estimates use only local comparison and harmonic
functions and precede all scalar integral bounds. A cutoff in $\widehat B_3$
equal to one on $\widehat B_{5/2}$, tested against
$\Delta\tr G_{\widehat U}=2\,\dd\mathcal A(\widehat U)/\dd\widehat V$,
gives $\mathcal A(\widehat U)(\widehat B_{5/2})=o(1)$ after subtracting
$n+1$ from the trace. The segment argument following \eqref{pol:1.5}
on $\widehat B_1$ gives vanishing additive distortion. Segments between
its points lie in $\widehat B_2$.

For $a\in\widehat B_{5/4}$ put $Q_{a,R}=\fint_{\widehat B_R(a)}G_{\widehat U}$.
On balls of a fixed small radius the means tend uniformly to $I$ and the
scaled energies tend uniformly to zero. The volume deficit on all their
subballs is $o(1)$ by the moving-center comparison of Section~\ref{t:section}.
After the initial normalization, iterate \eqref{pol:1.6}. At an intermediate radius, restriction from the preceding radius
introduces only a bounded volume ratio and a fixed scale factor. The new mean differs from
$I$ by $O_\alpha(\sqrt\eta)$ in those coordinates by \eqref{pol:1.5}.
Thus on every $0<R\le R_*$ for a fixed small $R_*$, the tuple
$Q_{a,R}^{-1/2}\widehat U$ has scaled energy $o(1)$, uniformly in $a,R$,
since $\alpha$ is fixed and $\eta$ may be taken arbitrarily small.
In particular \eqref{pol:1.7} gives $Q_{a,R/2}\ge(3/4)Q_{a,R}$.
For each fixed unit vector $\xi$ iteration along dyadic radii yields
$\xi^t Q_{a,R}\xi\ge cR^{\log_2(4/3)}$. If $\dd\widehat U(a)^*\xi=0$,
smoothness would give $O_a(R^2)$ for the same average. Thus $\widehat U$
has full rank.

For $a,b\in\widehat B_1$ with $0<d=\widehat d(a,b)<R_*/16$ take
$8d\le R<16d$ dyadic below $R_*$. The normalized distortion on the
inner quarter is $o(R)$ by the same segment estimate. Using
$Q_{a,R/2}\ge(3/4)Q_{a,R}$ gives
\[
 |\widehat U(a)-\widehat U(b)|\ge
 \tfrac12\lambda_{\min}(Q_{a,R})^{1/2} d
 \ge c d^{1+\frac12\log_2(4/3)}\ge c d^{3/2}.
\]
The additive bound separates the remaining pairs. On the central slice,
$(1-C\lambda)d_g\le\widehat d\le d_g$, so this also proves injectivity
and the distance bound for $U$.

The following comparison will allow us to change scales. For $a=(0,x)$,
$x\in B_1$, and $2t\le R_*$ let $T$ be the horizontal block of
$Q_{a,2t}^{-1/2}$. The lifted Gram matrix is
$\operatorname{diag}(f^{-2}G_U,f^{-2n})$. The cylinder
$(-t/4,t/4)\times B_t(x)$ has a fixed positive volume fraction in
$\widehat B_{2t}(a)$. Restricting the Gram and scaled energy estimates
to it gives, uniformly even for $t\downarrow0$,
\[
 \fint_{B_t(x)} |T G_U T^*-I|=o(1),\qquad
 t^2\fint_{B_t(x)}|\nabla^2(TU)|^2=o(1).
\]
Here $f=1+O(\lambda)$, and the horizontal Hessian of $TU$ lifts unchanged.
The subharmonic mean value estimate upstairs bounds the normalized gradient
on smaller balls, so the Gram error there tends to zero also in mean square.
Applying the same estimate to the positive excess of squared directional
lengths gives the sharp gradient bounds on further interior balls.

For the inverse moment use \eqref{pol:1.7} on doubled small lifted balls.
Write $Q$ for the Gram matrix after normalization on the doubled ball.
The mean value estimate bounds the normalized gradient on the inner
half. There $|\sqrt{\det Q}-1|\le|\det Q-1|\le C_n|Q-I|$.
The constant determinant of the normalization cancels, so for any
prescribed small $h>0$ we have
\[
 \fint_B|\widehat j/\widehat j_B-1|\le h,\qquad
 \widehat j_B=\fint_B\widehat j .
\]
Start with $B=\widehat B_{r_*}(0,x)$, $r_*=R_*/100$, so $\widehat j_B\ge1/2$.
In each parent $B$ of radius $r$, at every point with
$\widehat j<\widehat j_B/2$ take the largest radius up to $r$ at which
the mean is $\widehat j_B/2$. All such radii are below $r/100$, by the
oscillation estimate on $2B$ and doubling. Select disjoint balls whose
fivefold dilates $B'$ cover these points. Their dilated means are at
least $\widehat j_B/2$, and integration of $|\widehat j-\widehat j_B|$
over $2B$ bounds $\sum |B'|$ by $C_nh|B|$. Thus
\[
 I(B)=\fint_B(\widehat j_B/\widehat j)^P
 \le 2^P+2^P\sum_{B'}\frac{|B'|}{|B|}I(B').
\]
Take $2^PC_nh<1/2$. All descendants stay in a compact interior set
where $\widehat j>0$ for the fixed metric. Iteration gives $I(B)\le2^{P+1}$.
Integrate over $(-r_*/2,r_*/2)\times B_{r_*/2}(x)$ inside the initial
ball, using $\dd\widehat V=f^n\dd t\,\dd V$. This bounds the inverse
moment of $j$ on the base. A finite cover and
$\sigma_{\min}^{-1}\le C_n/j$ give \eqref{d:inverse}. Fixed interior
margins can be changed by rescaling.

\begin{lemma}\label{d:boundary}
Let $u$ be as in Lemma~\ref{d:horizontal}, and let $0\le\chi\le1$ be a smooth
compactly supported cutoff. Suppose that no fiber has a closed component in its domain and
that $\operatorname{supp}\nabla\chi$ is covered by balls $Q_i$ of radii
$r_i\le1$. Assume also that $4Q_i$ lie in the domain, $\Lambda r_i^2\le1$, and on
$2Q_i$ there are charts $U_i=(u,w_i)$ with bounded differential and
\[
 r_i|\nabla\chi|\le C,\qquad
 \int_{2Q_i}\big(\sigma_{\min}(\dd U_i)^{-2}
     +r_i^2|\nabla^2U_i|^2+r_i^4|\nabla^2\chi|^2\big)\le Cr_i^n.
\]
Then
\begin{equation}\label{d:boundarybound}
 \int\chi J R^+\le C'\left(\int_{\operatorname{supp}\chi}
 (|\nabla^2u|^2+\Lambda)+\sum_i r_i^{n-2}\right).
\end{equation}
\end{lemma}

\begin{proof}
Cutoffs between two concentric balls of any fixed radius ratio follow from the
half-ball version of \cite[Theorem~4.12]{CJN} by summing smaller cutoffs with
bounded overlap, then composing with a smooth truncation. In \eqref{d:gauss} we
first use a cutoff in $2Q_i$ equal to one on $\tfrac32Q_i$, with gradient and
Laplacian bounded by $C/r_i,C/r_i^2$, to get $\int_{\frac32 Q_i} J|A|^2\le
Cr_i^{n-2}$. Applying \eqref{d:gauss} with $\chi$ and using $R^-\le n\Lambda$
leaves $2\int\chi JK$. By coarea and integration in $0<t<1$ this is twice the
integral over $(z,t)$ of the Gauss curvature of $u^{-1}(z)\cap\{\chi\ge t\}$.
Almost every such surface is smooth and compact, and each component has boundary,
so its Euler characteristic is at most the number of boundary circles. By
Gauss--Bonnet it suffices to bound the integrals of the number of circles and of
the absolute geodesic curvature $|\kappa|$.

On the boundary $|\kappa||\nabla_{\mathrm{fib}}\chi|\le
|\nabla^2\chi|+|A||\nabla\chi|$, so coarea and Cauchy--Schwarz give an integrated
curvature bound $C\sum r_i^{n-2}$. Each circle of length at least
$r_i/2$ meeting $Q_i$ has length at least $r_i/2$ inside $\tfrac32 Q_i$. Their contribution to
the integrated count is therefore at most $C\sum r_i^{-1}\int_{\frac32
Q_i}J|\nabla\chi|$. Shorter circles lie entirely in $\tfrac32Q_i$, and Fenchel's
theorem implies that each image curve under $U_i$ has total curvature at
least $2\pi$. The rate of change of its unit tangent with respect to the
original arclength is at most
$C\sigma_{\min}^{-1}(|\nabla^2 U_i|+|A|+|\kappa|)$. Coarea therefore bounds their
integrated count by
\[
 C\sum_i\int_{\frac32Q_i}\frac{J}{\sigma_{\min}(\dd U_i)}
 \big(|\nabla^2\chi|+|\nabla\chi|(|\nabla^2U_i|+|A|)\big)
 \le C'\sum_i r_i^{n-2}.
\]
In the last inequality we used Cauchy--Schwarz with respect to $J\,\dd V$. Since
all contributions are nonnegative, we may count a circle in every chart it meets.
\end{proof}

\subsection{Harmonic splittings and the weighted covering}
The difficulty in Theorem~\ref{d:cover} is to make the boundary estimate summable
on a single neck. We use the definition of a neck, the packing theorem and the
decomposition in \cite[Definitions~2.3 and 2.4, Theorems~2.9 and 2.12, Remark~2.13]{CJN}.
For the smooth decomposition see also \cite[(2.18)--(2.19)]{CJN}.
All auxiliary lengths in the construction will be at most one. Returning from
unit scale to scale $\ell\le1$ introduces a factor $\ell^{n-2}$ in the first
three terms of \eqref{d:sum} and $\ell^n$ in the last.

\begin{proof}[Proof of Theorem~\ref{d:cover}]
We begin with regular balls. If $B_{8r}(y)$ is sufficiently close after scaling
to a Euclidean ball and $\Lambda r^2$ is sufficiently small, there is a chart on
$B_r(y)$ as in the theorem for which the integral in \eqref{d:sum} is at most
$Cr^{n-2}$. For this we take a full harmonic splitting on $B_{4r}$ by
\cite[Theorem~4.11]{CJN}. In units of $r$ cover $B_{7/4}$ by a bounded
number of balls of radius $1/4$, with centers in $B_{7/4}$. Their fourfold
dilates lie in $B_3$ and inherit vanishing splitting and Euclidean approximation
errors. Applying \eqref{d:inverse} on these balls gives full rank, local
injectivity and the inverse moment bound on $B_{7/4}$ for
$P\ge\max(2,(n-2)q)$. The bound for $J_u^{-q}$ follows from
$J_u\ge\sigma_{\min}^{n-2}$. In fact the same map separates all pairs in
$B_{7/4}$. For distances below $1/4$ use the local result centered at one
endpoint, uniformly by the same margins. For larger distances use the
vanishing additive distortion from the segment argument, since the minimizing
segments lie in $B_{7/2}$.
A fiber component compactly contained in $B_{7/4}$ would map to a nonempty
compact open subset of a plane. We may therefore apply Lemma~\ref{d:boundary}
with a cutoff of $B_1$ in $B_{3/2}$ and a bounded number of fixed small
transition balls whose fourfold dilates lie in $B_{7/4}$. Here and below cutoffs of a half-ball in a ball
of radius $s$ have gradient and Laplacian bounded by $C/s,C/s^2$ by
\cite[Theorem~4.12]{CJN}. The integrated Bochner formula gives
$\int|\nabla^2\chi|^2\le Cs^{n-4}$ for such a cutoff.
\paragraph{A common splitting on the neck}\label{g:entropy}\label{k:neck}
Consider a smooth $(n-2,\delta,\eta)$-neck $\mathcal
N=B_2(o)\setminus\bigcup_{x\in\mathcal C} \overline{B}_{s_x}(x)$ with a fixed positive
volume lower bound at unit scale and $\Ric\ge-(n-1)\delta^2g$. The centers are
locally finite, the stopping radii satisfy $s_x>0$ and $s$ is $\delta$-Lipschitz
on $\mathcal C$. For $\nu=\sum_{x\in\mathcal C}s_x^{n-2}\delta_x$ we use
the smooth packing estimate \cite[Lemma~9.11, (9.27)]{CJN}
\begin{equation}\label{d:packing}
 A_n^{-1}r^{n-2}\le\nu(B_r(x))\le A_nr^{n-2}
 \quad(x\in\mathcal C,\ s_x\le r,\ B_{2r}(x)\subset B_2(o)).
\end{equation}
We fix $p'\in\mathcal C\cap B_{3/2}(o)$, $\ell\le1/100$, $s_{p'}\le\ell/100$, and
divide lengths and $\nu$ by $\ell$ and $\ell^{n-2}$, respectively. By retaining
the original neck, we count every center in $B_{5/2}(p')$ with its full mass. For
fixed $\gamma,\zeta>0$ there are a harmonic map $u:B_4(p')\to\R^{n-2}$ and a set
$\mathcal G\subset\mathcal C\cap B_{3/2}(p')$ satisfying
\begin{equation}\label{d:common}
\begin{gathered}
 |\dd u|\le2\sqrt n,\quad \int_{B_2(p')}|\nabla^2u|^2\le C_n,\quad
 \nu(B_{3/2}(p')\setminus\mathcal G)\le\zeta,\\
 u\ \text{is an $(n-2,\gamma)$-splitting on } B_r(g)
 \quad(g\in\mathcal G,\ L_*s_g\le r\le1/8).
\end{gathered}
\end{equation}
The fixed margin $L_*$ above the stopping radius allows us to keep the same
coordinates on successive annuli without making any further linear changes.

Along a sequence with $\delta\to0$, we write in the rescaled metric
$P=\Ric+\lambda g\ge0$, $\lambda=(n-1)\delta^2\ell^2$, and
$E(v)=|\nabla^2v|^2+\sum_j P(\nabla v^j,\nabla v^j)$. For the static heat kernel
$p_{y,t}=(4\pi t)^{-n/2}e^{-f_{y,t}}$ set
\[
 D_y(r)=\int_{r^2}^{2r^2}\!\!\int t
 \left(\left|\nabla^2 f_{y,t}-g/(2t)\right|^2+
 P(\nabla f_{y,t},\nabla f_{y,t})\right)p_{y,t}\,\dd V\,\dd t .
\]
Uniformly for the centers in $B_{5/2}(p')$ we have, over dyadic radii,
\begin{equation}\label{k:96.1}
 \sup_y\sum_{s_y\le r\le1}D_y(r)=o(1).
\end{equation}
Recall that $N(t)=\int(f_{y,t}-n/2)p_{y,t}\,\dd V$ and
$W(t)=\int(t|\nabla f_{y,t}|^2+f_{y,t}-n)p_{y,t}\,\dd V$ satisfy $(tN)'=W$.
For clarity put $p=p_{y,t}$, $f=f_{y,t}$ and $q=(t|\nabla f|^2+f-n)p$.
The heat equation and Bochner formula give
\[
 (\partial_t-\Delta)q=
 -2t\left(\left|\nabla^2 f-g/(2t)\right|^2+\Ric(\nabla f,\nabla f)\right)p+2\Delta p .
\]
On a compact time interval in $(0,4]$, integrate with a spatial cutoff
equal to one on $B_R(y)$ and supported in $B_{2R}(y)$, with uniformly
bounded Laplacian for $R\ge1$. Such cutoffs also follow by patching
fixed-radius cutoffs with bounded overlap. The boundary term is the
integral of $(q+2p)\Delta\chi_R$, which tends to zero. Here we use
\cite[Theorem~1.2]{kJLZ} and \cite[Theorem~1.1]{fSoupletZhang} as in
Appendix~A. At a distant point $x$, volume comparison gives
$|B_{\sqrt t}(x)|^{-1}\le Ct^{-n/2}\exp(Cd_y(x))$ for $0<t\le4$.
The Gaussian decay absorbs this exponential and the polynomial factors
in $d_y/\sqrt t$ from the logarithm and gradient estimates. Hence $p$,
$|q|$ and $t|\nabla f|^2p$ have uniformly integrable tails in these
units, with $t\int|\nabla f|^2p\le C$ depending only on dimension and
the fixed volume lower bound. The same cutoffs applied to $(f-n/2)p$
justify the identity for $N$. Moving the shift $\lambda$ to the right
and applying Fatou's lemma to the nonnegative dissipation gives the
integrated upper bound for $W'$ by $C\lambda$ minus twice the dissipation
integrand.

Let $s$ be the smallest radius in a nonempty sum. Along any sequence
of centers, pass to a subsequence at the scales $s$ and $1$. At either
scale $a'$ divide distances by $a'$, volumes by $(a')^n$ and time by
$(a')^2$. Condition (n3) of \cite[Definition~2.4]{CJN} at arbitrarily
large fixed multiples gives cones splitting $\R^{n-2}$ at the chosen
centers. The codimension-two cone classification used in
\cite[proof of Theorem~1.15]{CJN} identifies them as
$\R^{n-2}\times C(S^1_{2\pi a})$. Their angle ratios agree by (n2)
and volume convergence, since the model volume ratios differ from the
Euclidean ones by $O(\delta^2)$ on bounded radii in the original neck.
Noncollapse and exclusion of an extra symmetry give
$0<a_0\le a\le a_1<1$.
The vertex kernel is $a^{-1}(4\pi t)^{-n/2}e^{-d_y^2/(4t)}$
by the radial equation and normalization. At positive rescaled times
\cite[Theorem~3.3]{fAHT} and the Gaussian tails therefore give
$N=\log a+o(1)$ at $s^2/2,s^2,2,4$ in the preceding units.
The averages of $W$ on $[s^2/2,s^2]$ and $[2,4]$ are
$2N(s^2)-N(s^2/2)$ and $2N(4)-N(2)$. Average the integrated inequality
over both endpoints. The intervening dyadic time intervals have disjoint
interiors and the total shift error is $O(\lambda)$. This proves
\eqref{k:96.1} uniformly.

Let $b_x(r)=r^{2-n}\int_{B_r(x)}D_y(r)\,\dd\nu(y)$. For $r\ge L_*s_x$ and $y\in
B_r(x)\cap\mathcal C$ we have $s_y\le(L_*^{-1}+\delta)r\le r$. We may therefore
interchange the center integrals and then apply \eqref{d:packing} at $y$,
obtaining
\begin{equation}\label{k:96.2}
 \int_{\mathcal C\cap B_{3/2}}\sum_{L_*s_x\le r\le1}b_x(r)\,\dd\nu(x)=o(1).
\end{equation}
The lower restriction on the radius in the packing estimate explains the order of
integration for the atomic measure. We first choose $\alpha_0>0$ small and then
require $L_*^{-1}\ll\alpha_0$. At least half the mass in $B_r(x)$ has $D_y(r)\le
2A_n b_x(r)$. Put $m=n-2$. Among these centers choose successively
$y_0,\ldots,y_m$ with each new limiting axial point at distance at least
$\alpha_0 r$ from the affine span of its predecessors. Indeed, in units
of $r$ all limiting centers are on the axis by (n3), since an off-axis
vertex would supply an extra line. If the choice stopped early, the
centers would lie in a tube about an $(m-1)$-plane covered by
$C_n\alpha_0^{1-m}$ balls of radius $C_n\alpha_0 r$. Recenter each
nonempty ball at an atom and double its radius. Since
$s_y\le(L_*^{-1}+\delta)r$, \eqref{d:packing} bounds their total mass
by $C_nA_n\alpha_0 r^m$, a contradiction. Consider the differences
\[
 r^{-1}\fint_{r^2}^{2r^2}2t(f_{y_j,t}-f_{y_0,t})\,\dd t,\qquad 1\le j\le n-2,
\]
In units of $r$, write $(z_j,o_\perp)$ for the limiting poles.
For $1\le t\le2$ in these units the vertex kernel gives
\[
 2t(f_{y_j,t}-f_{y_0,t})\longrightarrow
 -(z_j-z_0)\cdot z+\tfrac12(|z_j|^2-|z_0|^2).
\]
This limit is independent of $t$. The matrix with rows $-(z_j-z_0)$
has row lengths at most two and absolute determinant at least $\alpha_0^m$.
Apply its bounded inverse only to these comparison functions to obtain
$V$, whose limit after scaling is $z$ up to a translation.
The two copies of $g/(2t)$ cancel in each difference. On $B_{4r}(x)$
at the indicated times $p_{y_j,t}\ge cr^{-n}$ by
\cite[Theorem~1.2]{kJLZ}. Jensen's inequality and the local estimate
\cite[Theorem~1.1]{fSoupletZhang} give
\begin{equation}\label{k:88.2}
 |\dd V|\le C,\qquad r^2\fint_{B_{4r}(x)}E(V)\le C b_x(r).
\end{equation}

We initially construct $u$ on $B_{32}(p')$ by \cite[Theorem~4.11]{CJN}, using the
surrounding neck in the original units. Its error and integrated energy on
$B_{24}(p')$ tend to zero by Bochner's formula. Write
$e_x(r)=r^2\fint_{B_r(x)}E(u)$. For some fixed dyadic $\alpha<1/32$ we claim that
\begin{equation}\label{k:96.4}
 e_x(\alpha r)\le \tfrac12 e_x(r)+Cb_x(r).
\end{equation}
The claim concerns radii in the range $L_*s_x\le r\le1$. The proof rests on the
following spectral estimate for harmonic functions on the unit cone
\begin{equation}\label{k:96.3}
 \inf_L\fint_{B_\alpha}|\nabla w-\nabla(L\cdot z)|^2
 \le C\alpha^{2\gamma_0}\fint_{B_{1/2}}|\nabla w|^2
\end{equation}
for $\gamma_0=\gamma_0(n,a_1)>0$. Logarithmic cutoffs show that the axis has zero
two-capacity on the link. In the angle-independent part only constants and
horizontal coordinates occur before eigenvalue $2n$ by spherical harmonics. For
zero angular mean the Rayleigh quotient is at least $n-1+(a_1^{-2}-1)$ by the
additional angular energy. The positive roots of $d(d+n-2)=\lambda$ after these
first modes are at least $1+\gamma_0$. Since finite energy leaves only the $r^d$
terms, orthogonal summation gives the estimate.

Fix a dyadic $\alpha<1/32$, to be chosen using only the cone bounds.
If \eqref{k:96.4} fails for arbitrarily large constants as $\delta\to0$,
take such a sequence and use $r$ as length unit, dividing the maps by $r$.
We have $e=e_x(r)>0$, since zero energy would give zero on the smaller
ball. As $e_x(\alpha r)\le C_\alpha e$ by restriction, $b_x(r)=o(e)$.
Testing Bochner's identity on the double ball with the gradient bound
gives $e\le C$, hence $b_x(r)\to0$.
After passage to a subsequence the comparison maps above converge to
axial coordinates up to translation. By \eqref{k:88.2},
$|\Delta V|^2\le n|\nabla^2 V|^2$ and
\cite[Theorem~4.4]{uAH}, their differentials converge strongly on
interior balls. In particular their mean Gram matrix on $B_{1/2}$ tends
to $I$. Thus there is a bounded constant matrix $A$ such that the rows
of $\dd w$, $w=u-AV$, are orthogonal to all rows of $\dd V$ in
$L^2(B_{1/2})$. We obtain
\[
 \int_{B_1} E(w)\le Ce,\qquad \int_{B_1}|\Delta w|^2=o(e).
\]

We claim $\int_{B_{1/2}}|\dd w|^2\le Ce$. Otherwise some component
$w^i$ has $l^2=\int_{B_{1/2}}|\dd w^i|^2$ with $l^2/e\to\infty$.
For $v=(w^i-(w^i)_{B_{1/2}})/l$, the gradient has unit $L^2$ norm on
the half-ball, while the Hessian and Laplacian tend to zero in $L^2(B_1)$.
Poincar\'e bounds $v$ in $H^{1,2}(B_{1/2})$ and makes the $L^2$
oscillation of $|\dd v|$ tend to zero. Local Rellich compactness and
\cite[Theorem~4.4]{uAH} give a harmonic limit with strong interior
gradient convergence. Applying the same result to sums and differences
with the components of $V$ gives convergence of the pairings.
The outer layer of width $h$ in the half-ball carries at most $Ch+o(1)$
of the squared gradient norm by the oscillation bound and volume
comparison. Cauchy--Schwarz bounds the omitted pairing by
$C\sqrt h+o(1)$. Letting $h$ decrease to zero after passage to the limit
preserves both the unit norm and orthogonality. On the flat regular
part the limiting gradient has constant length, so Bochner's formula
makes it parallel. Holonomy around the axis rotates the normal plane by
$\pm2\pi(1-a)$, leaving only axial parallel covectors. Orthogonality to
the axial coordinates forces this unit-norm differential to vanish,
a contradiction.

Apply the same compactness to $(w-w_{B_{1/2}})/\sqrt e$. The limit
is harmonic on the half-ball with bounded energy. Let $L_{\rm ax}$
be its matrix of linear axial slopes from \eqref{k:96.3} at $2\alpha$,
bounded for fixed $\alpha$, and set
\[
 U=(w-w_{B_{1/2}})/\sqrt e-L_{\rm ax}V .
\]
For a cutoff of $B_\alpha$ in $B_{2\alpha}$, integration by parts gives
\[
 \int\chi E(U)=\tfrac12\int\Delta\chi\,|\dd U|^2+
 \int\left(\chi|\Delta U|^2+\Delta U\cdot \dd U(\nabla\chi)
                       +r^2\lambda\chi|\dd U|^2\right).
\]
For fixed $\alpha$ the last three terms tend to zero since
$\Delta U\to0$ in $L^2$, the interior gradients are bounded in $L^2$
and $r^2\lambda\to0$. Using $|\Delta\chi|\le C\alpha^{-2}$,
strong convergence and \eqref{k:96.3} bounds the limit superior of
$\alpha^2\fint_{B_\alpha} E(U)$ by $C\alpha^{2\gamma_0}$. Moreover,
\[
 \int_{B_1} E\big((A/\sqrt e+L_{\rm ax})V\big)
 \le C(e^{-1}+|L_{\rm ax}|^2)b_x(r)=o(1).
\]
The square root of the integrated nonnegative quadratic form $E$ is a
seminorm annihilating constants. Thus the same bound holds for
$u/\sqrt e$, giving $\limsup e_x(\alpha r)/e\le C\alpha^{2\gamma_0}$.
The constant in this last bound is independent of $\alpha$, so taking
$\alpha$ small enough gives the required contradiction.

By \eqref{k:96.2} we can discard centers of mass $o(1)$ so that
$\sum b_x(r)=o(1)$ uniformly on the rest. Summing
\eqref{k:96.4} separately on the residue classes modulo
$|\log_2\alpha|$ gives $\sum_{L_*s_x\le r\le1}e_x(r)=o(1)$.
To keep the original normalization, let $w$ be a unit linear combination
of the components of $u$, and let $\chi$ cut off $B_{10}(p')$ in
$B_{20}(p')$. The derivative of
$P_t^{\mathrm{heat}}[\chi(|\dd w|^2-1)](x)$ is the heat average of
\[
 2\chi(E(w)-\lambda|\dd w|^2)+
 (\Delta\chi)(|\dd w|^2-1)+2\langle \dd\chi,\dd|\dd w|^2\rangle .
\]
The cutoff terms have integrated size $o(1)$ by Gaussian decay and
strong convergence on their fixed annulus. The shift contributes $O(\lambda)$
over the whole time range. On $[r^2,4r^2]$ the time integral cancels
the factor $r^{-2}$ from the energy scaling. Decomposing into annuli,
the resulting contribution is at most
\[
 C\sum_{j\ge0}2^{jn}e^{-c4^j}
 \begin{cases}
 e_x(2^{j+1}r),&2^{j+1}r\le1,\\
 \displaystyle\int_{B_{20}(p')} E(u),&2^{j+1}r>1 .
 \end{cases}
\]
In the second case we used the cutoff support and
$(2^{j+1}r)^{2-n}\le1$. For each $j$ at most $j+2$ dyadic radii
$r\le1$ fall in this case, so the sum of these tails is bounded by
\[
 C\sum_{j\ge0}(j+2)2^{jn}e^{-c4^j}\int_{B_{20}(p')} E(u)=o(1).
\]
For the first case interchange the sums and use the uniform sum of
$e_x$ just proved. The value at time one is $o(1)$ by the original
splitting error. For the least retained dyadic radius $r_{\min}$ we get
\[
 \sup_{r_{\min}^2\le t\le1}
 |P_t^{\mathrm{heat}}[\chi(|\dd w|^2-1)](x)|=o(1),\qquad
 \frac{P_t^{\mathrm{heat}}(\chi |\dd w|^2)(x)}{P_t^{\mathrm{heat}}\chi(x)}
          =1+o(1).
\]
For a retained radius $r$ compare $|\dd w|^2$ with its mean on $B_r(x)$.
For fixed $A>2$ and $4Ar\le1$, choose a retained dyadic radius
in $[2Ar,4Ar)$. By Poincar\'e, doubling and the energy bound at this
radius, the mean square difference on $B_{Ar}(x)$ is $o_A(1)$.
For $4Ar>1$ we use convergence on the original ball directly to
control the mean and oscillation on $B_r(x)$. In the first case,
at $t=r^2$ the Gaussian upper bound controls the interior heat average
of the difference by $o_A(1)$ and the exterior contribution by
$Ce^{-cA^2}$, using the gradient bound on the cutoff support.
The denominator is uniformly positive. Letting $A$ grow after passage
to the limit gives mean squared length $1+o(1)$ uniformly. Polarization
and the oscillation estimate give the Gram bounds.
For every $L_*s_x\le r\le1/8$, including intermediate radii, take a
retained dyadic $R\in[2r,4r)$. Apply the subsolution mean value estimate
to $(|\dd w|^2-1)^+$ on $B_R(x)$, with vanishing lower curvature error.
This bounds $|\dd w|$ by $1+o(1)$ on $B_{R/2}(x)\supset B_r(x)$.
Doubling and restriction of the Gram and scaled Hessian estimates
give \eqref{d:common} for the original map $u$.

\paragraph{Completion of the splitting off the axis}\label{d:off}
Off the axis we complete the splitting as follows. Write
$d=\operatorname{dist}(\cdot,\mathcal C)$, $D=\operatorname{dist}(\cdot,\mathcal
G)$, and $f(y)=\inf_{x\in\mathcal C}(s_x+\delta\,d(x,y))$, where $d(x,y)$ denotes
ambient distance. By construction, $f|_{\mathcal C}=s$ and $\operatorname{Lip}
f\le\delta$. There is a fixed $0<\rho<10^{-3}$, depending on $n$, the volume
lower bound and $\eta$, such that in the \emph{original neck units}, $B_{16\rho
d(y)}(y)$ is arbitrarily close to Euclidean at its scale as $\delta\to0$ if
either
\[
 y\in\mathcal N\cap B_1(o),\quad\text{or}\quad
 y\in B_{8/5}(o),\quad 0<d(y)\le1/100,\quad f(y)\le4d(y).
\]
For small $d(y)$ the nearest center $x$ has $s_x\le5d(y)$. Taking a limit based
at $x$ at scale $d(y)$, we see from the neck symmetry at arbitrarily large fixed
radii that the limit is a cone splitting $\R^{n-2}$ and hence is its own tangent
cone at the vertex. By the noncollapsed codimension-two cone classification used
in \cite[proof of Theorem~1.15]{CJN}, it is $\R^{n-2}\times C(S^1_{2\pi a})$ with
$a$ bounded away from zero and one by the volume lower bound and the excluded
$(n-1,\eta)$-symmetry. Every other center at bounded distance has bounded
rescaled stopping radius, hence is also a cone vertex in the limit and lies on
the axis. The axis approximation at radius $6d(y)$ puts a center within $6\tau_n$
of the axial projection of the limit point. Its normal radius is therefore at
least $1-6\tau_n$. For $d(y)\ge1/100$ we use the original limit based at $o$,
with $s_o\le d(o,y)<1$, and the axis approximation at unit radius, obtaining
normal radius at least $d(y)-\tau_n$. The lower bound on $a$ gives these flat
neighborhoods a uniform relative size, and their volumes converge as well.

Returning to scale $\ell$, we set $K_*=\max(100,8L_*)$ and fix
$0<\beta<\min(10^{-4},1/(32K_*))$. Let
\[
 \mathcal U=\{y\in B_{7/5}(p'):\ 0<d(y)<2\beta,\
                       f(y)<3d(y),\ D(y)<24d(y)\}.
\]
For $y\in\mathcal U$, a nearest good center $g$ has $s_g\le4d(y)$.
Consequently
\[
 L_*s_g\le4L_*d(y)\le K_*d(y)<1/8 .
\]
We may therefore apply \eqref{d:common} at radius $K_*d(y)$. At scale $d(y)$ the
limit of $u$, up to a rigid motion of the target, is axial projection as
$\gamma,\delta\to0$. We apply \cite[Theorem~4.4]{uAH} to the
harmonic components and their sums on the ball centered at $g$, after
subtracting constants. Strong interior convergence and \eqref{d:common}
give Gram matrix $I$ in the limit. The Bochner formula on the flat
regular part then makes every limiting differential parallel. Cutting
the transverse cone along a ray and developing it into the plane shows
that holonomy around the tip rotates
the normal plane by $\pm2\pi(1-a)$. Since $0<a<1$, the rotation fixes no nonzero
normal covector. The parallel differential must therefore be purely axial, with
orthonormal components.

We take a full harmonic splitting on $B_{8\rho}(y)$ and rotate its components
so that the first $n-2$ converge to the same projection. The sharp gradient bound for each rotated component on a smaller ball
follows from Bochner and the mean value inequality applied to $(|\dd\langle
e,U\rangle|^2-1)^+$, where $U$ is the full splitting. Its mean tends to zero by
the Gram estimate, uniformly in unit vectors $e$, and its Laplacian is bounded
below by a quantity tending to zero by the coarse gradient bound. The differences
of the first $n-2$ components from $u$ tend uniformly to zero and are harmonic,
so their gradients tend uniformly to zero on $B_{5\rho}$. The scaled Hessian
integral of $u$ there tends to zero by restriction of \eqref{d:common} at the
fixed radius ratio. Replacing these first components by $u$ gives an arbitrarily
accurate full splitting on $B_{4\rho}$. Returning to the original scale, we
conclude that \eqref{d:inverse} and \eqref{d:chart} hold on $B_{\rho d(y)}(y)$ with the
\emph{prescribed} first $n-2$ coordinates.

If a fiber had a closed component in $\mathcal U$, we could center this
construction at a maximum of $d$ on that component. In the limiting normal plane
we move radially outward by $\rho/10$ at fixed axial projection. All candidate
nearest centers within distance two of the starting point lie on the limiting
axis, so the distance to them increases by a uniform positive amount. The radial
segment lifts at fixed $u$ in the approximating charts, whose images contain the
ball of radius $\rho/2$ about the central image by convergence of boundary
distances and openness. The lift stays in the component, which is open in the
fiber inside $B_4(p')\cap\{\operatorname{rank} \dd u=n-2\}$ by local submersion
coordinates, and closed there by compactness, contradicting maximality for
sufficiently small errors.

\paragraph{Cutoffs and the transition region}\label{d:cutoffs}
We control the transition region by a cutoff
supported in $\mathcal U$, equal to one on
\[
 \Omega\cap B_{21/20}(p'),\qquad
 \Omega=\{y\in B_{5/4}(p'):\ 0<d(y)\le\beta,\
                            f(y)\le2d(y),\ D(y)\le12d(y)\}.
\]
For fixed $a<\rho/100$ we take a maximal disjoint family of balls
$B_{ad_i/10}(y_i)$ with $y_i\in\Omega$, $d_i=d(y_i)$. Their concentric
$5$-dilates cover $\Omega$, and the balls
$B_{10ad_i}(y_i)\subset\mathcal U$ have bounded overlap by doubling and the
Lipschitz bound on $d$. The family is finite since $f$ is bounded below on this
compact inner region for each fixed neck. We take half-ball cutoffs $\phi_i$ in
$B_{ad_i}(y_i)$, and let $\chi=\Phi(\sum_{d(p',y_i)<t}\phi_i)$ for $11/10<t<6/5$,
where $\Phi$ is smooth nondecreasing, zero below $1/4$ and one above $1$.
Write $S$ for this sum and $Q_i=B_{ad_i}(y_i)$. Only boundedly many
summands meet $2Q_i$, all with radii comparable to $ad_i$. Thus
$|\dd S|\le C/d_i$ and $|\Delta\chi|\le C/d_i^2$ there. For the
Hessian use the integrated Bochner bound for each $\phi_j$ and the
chain rule to obtain
\[
 \int_{2Q_i}|\nabla^2\chi|^2
 \le C\sum_{Q_j\cap 2Q_i\ne\varnothing}\int_{Q_j}|\nabla^2\phi_j|^2
       +C\int_{2Q_i}|\dd S|^4
 \le C d_i^{n-4}.
\]
Here the fourth power comes from $\Phi''(S)\dd S\otimes\dd S$.
Together with the prescribed charts these are the bounds in
Lemma~\ref{d:boundary}.

Every selected ball meeting $\operatorname{supp}\nabla\chi$ satisfies
at least one of
\[
 d_i\ge\beta/2,\quad f(y_i)\ge 3d_i/2,\quad D(y_i)\ge10d_i,\quad
 |d(p',y_i)-t|\le4ad_i .
\]
Otherwise the selected half-balls would cover a neighborhood of the ball and the
cutoff would be constant there. For a nearest center $x_i$, $s_{x_i}\le3d_i$, so
$d_i^{n-2}\le C_n\nu(B_{4d_i}(x_i))$. On each dyadic level $d_i\sim r$ these
latter balls have bounded overlap and $\sum d_i^{n-2}\le C$. The first case uses
boundedly many levels. In the next two, on $\mathcal C\cap B_{4d_i}(x_i)$ one has
respectively $s_x\asymp d_i$ or $5d_i\le D(x)\le17d_i$, so each atom is counted
on only a bounded number of levels. Integration in $t$ in the last case contributes at
most $C\sum_i d_i^{n-1}\le C\sum_{r\le2\beta} r$ over dyadic $r$. We can
therefore choose $t$ so that the transition balls have $\sum d_i^{n-2}\le C$.
Lemma~\ref{d:boundary} and \eqref{d:common} now give
\begin{equation}\label{d:neck}
 \int\chi J_u R^+\le C .
\end{equation}

\paragraph{Iteration of the covering estimates}\label{d:iteration}
Every $y\in\mathcal N\cap B_1(p')$ at
scale $\ell$ satisfies $f(y)\le(1+\delta)d(y)$. On the part where $d(y)<\beta/4$
and $D(y)\le4d(y)$ we use charts of radius $\rho d(y)/4$, contained in
$\{\chi=1\}$. We choose disjoint $(b/5)$-dilates so the $b$-dilates cover and the
original balls have bounded overlap. By \eqref{d:neck}, \eqref{d:common} and the
inverse moment estimate on each ball, their total contribution to \eqref{d:sum}
is bounded. Where $d(y)\ge\beta/4$ a bounded number of regular balls suffices by
the Euclidean approximation above. This last argument works even when
$s_{p'}>1/100$ in rescaled units, for then the part with $d(y)<\beta/4$ is empty
by Lipschitz continuity.

For the remaining points a nearest center $x$ satisfies $h_x=D(x)>3d(y)\ge3s_x$.
All centers in $B_{\min(h_x/2,1/8)}(x)$ are exceptional and lie in $B_{3/2}(p')$.
As $s_x\le d(y)<\beta/4$, \eqref{d:packing} first rules out the radius $1/8$ for
small $\zeta$, then gives $h_x\le C_n\zeta^{1/(n-2)}$. We select a disjoint
subfamily of the balls $B_{h_x/2}(x)$ whose concentric $5$-dilates cover the
remaining points. By the lower packing bound on the disjoint balls, the
sum of the $(n-2)$-th powers of the enlarged radii is at most $C_n\zeta$. We choose $\zeta$ so that the
sum is at most $1/2$ and each radius is at most $1/100$. These balls have centers
in $B_{11/10}(p')$.

At the original scale, a ball of radius $\ell$ contributes at most $C\ell^{n-2}$
and leaves center balls with $\sum_j\ell_j^{n-2}\le\ell^{n-2}/2$,
$\ell_j\le\ell/100$. On $\mathcal N\cap B_1(o)$ we first cover the region
$d\ge1/400$ by regular balls, then the rest by a bounded number of balls of
radius $1/100$ centered in $B_{11/10}(o)$. All descendant centers stay in
$B_{3/2}(o)$ by the geometric series for their displacements. Along each branch
the radii eventually fall below the positive minimum stopping radius in this
compact inner region, so the recursion terminates for the given smooth neck.
Summing the geometric series gives a uniform bound for the neck.

Bishop--Gromov comparison transfers the volume lower bound to a fixed neighborhood of $B_1(p)$ at all scales
at most one. We choose $\eta$ small enough that an $(n-1,2\eta)$-symmetric double
ball with small scaled Ricci lower error admits a bounded regular-ball cover of
its inner half by codimension-one rigidity and volume convergence \cite[proof of
Theorem~1.14]{CJN}. A limit as the two errors vanish is Euclidean on the
concentric ball of relative radius $3/4$, since the half-space alternative is
excluded in the noncollapsed interior. The spare annulus permits recentering at
every point of the inner half before using the regular-ball argument. Having
fixed $\rho$, we choose the splitting accuracy and the bound on the exceptional
mass before fixing $\delta$. We then apply the smooth neck decomposition to a
cover by balls of a fixed small radius $r_0$ of $B_1(p)$. The neck and symmetric
ball radii satisfy $\sum_j r_j^{n-2}\le C_{\mathrm{dec}}r_0^{n-2}$ on each parent.
Since $r_j\le C_{\mathrm{dec}}^{1/(n-2)}r_0$, we may fix $r_0$ after $C_{\mathrm{dec}}$ so
all relevant enlarged balls stay in the comparison neighborhood and all scaled
curvature errors meet the chosen thresholds. Summing the bound $Cr_j^{n-2}$ over
all pieces proves \eqref{d:sum}.
\end{proof}

\subsection{Weighted reduction and the noncollapsed bound}\label{g:section}
\begin{corollary}\label{d:reduction}
For a fixed $n$, suppose that for some $b,\epsilon$ as above and
$A<\infty$, every $\epsilon$-regular chart on $B_1(y)$ with
$\Ric\ge-\lambda g$ satisfies
\begin{equation}\label{d:transfer}
 \int_{B_b(y)}R^+\,\dd V\le A\int_{B_1(y)}
  \big(J_u^2R^+ +|\nabla^2u|^2+\lambda\big)\,\dd V .
\end{equation}
Then $\int_{B_1(p)}R^+\,\dd V\le C(n,\Lambda,v)$ under the assumptions
of Theorem~\ref{d:cover}.
\end{corollary}
\begin{proof}
Dividing lengths and map values by $r_i$ and taking $\lambda=\Lambda r_i^2$
scales both integrals by $r_i^{2-n}$. Since $J_{u_i}^2\le C_nJ_{u_i}$,
summing over the charts gives
\[
 \int_{B_1(p)}R^+\,\dd V
 \le C_n\sum_i\int_{B_{r_i}(y_i)}
       (J_{u_i}R^++|\nabla^2u_i|^2+\Lambda)\,\dd V.
\]
The desired bound on the right-hand side follows from \eqref{d:sum}.
\end{proof}
\begin{theorem}\label{g:local}
In the setting of \eqref{eq:assume}, for $n\ge3$,
\begin{equation}\label{g:66}
 \int_{B_1(p)}R^+\,\dd V\le C(n,\Lambda,v_0).
\end{equation}
In particular the noncollapsed local estimate of Theorem~\ref{intro:local} holds.
\end{theorem}
\begin{proof}
We first derive the lifting formulas for \eqref{d:inverse}.
In units in which $\Ric\ge-\lambda g$, with $\lambda$ sufficiently small depending on $n$, put
\[
 \widehat M=\R\times M,\quad \widehat g=\dd t^2+f(t)^2g,\qquad
 f(t)=\cos(\sqrt{2\lambda}\,t)\quad (|t|\le2).
\]
Interpolate to $1$ on $2<|t|<3$ by a fixed smooth cutoff. The metric is complete with a uniform Ricci lower bound since $1-C\lambda\le f\le1$ and $|f'|+|f''|\le C\lambda$. Writing $\theta=\sqrt{2\lambda}\,t$, on $|t|\le2$ we have
\begin{equation}\label{g:lift}
\begin{aligned}
 \widehat{\Ric}_{tt}&=2n\lambda,\quad \widehat{\Ric}_{tM}=0,\quad
 \widehat{\Ric}|_{TM}=\Ric+2\lambda(1-n\sin^2\theta)g,\\
 \widehat R&=f^{-2}\big[R+4n\lambda-2n(n+1)\lambda\sin^2\theta\big].
\end{aligned}
\end{equation}
Thus $\widehat{\Ric}\ge0$ there and $R^+\le R+n\lambda\le\widehat R\le C(R^++\lambda)$. A product ball centered at $(0,x)$ is contained in the warped ball of the same radius. The latter projects into the original ball of radius at most $(1-C\lambda)^{-1}$ times that radius.

To verify the hypothesis of Corollary~\ref{d:reduction}, fix $L_0=2\sqrt n$
and $\tau=1/4$ in \eqref{t:hbad}. Choose $b<\min(b_0,1/100)$ and then
$\epsilon$ in \eqref{d:chart} small enough to meet its hypotheses.
The first $n-2$ chart components form a harmonic tuple $u$ with the
required Gram error. On the set $\|G_u-I\|_{\rm op}\le1/4$ we have
$J_u^2=\det G_u\ge(3/4)^{n-2}$. On the complement in $B_b(y)$
apply \eqref{t:hbad} and use $R^+\le R+n\lambda$. Thus
\[
 \int_{B_b(y)}R^+\,\dd V
 \le (4/3)^{n-2}\int_{B_1(y)}J_u^2R^+\,\dd V
 +C_n\int_{B_1(y)}(|\nabla^2u|^2+\lambda)\,\dd V .
\]
This proves \eqref{d:transfer} for all charts in the covering and yields
\eqref{g:66}.

For $x\in B_{D+1}(p)$ and $0<r\le1$, volume comparison gives
$|B_{r/2}(x)|\ge v_D r^n$ with $v_D>0$ depending only on $n,\Lambda,v_0,D$.
Apply the bound just obtained with $r/2$ as unit, using
$\Lambda(r/2)^2\le\Lambda$. Adding $n\Lambda|B_{r/2}(x)|\le C r^n$ gives
\[
 \int_{B_{r/2}(x)}(R+n\Lambda)\,\dd V\le C(n,\Lambda,v_0,D)r^{n-2}.
\]
For $d(p,x)\le D$ cover $B_r(x)$ by balls of radius $r/2$ centered in
$B_r(x)\subset B_{D+1}(p)$. Doubling bounds their number uniformly.
Since $R+n\Lambda\ge0$, summation gives the same bound on $B_r(x)$.
Using $|\Ric|\le R+2n\Lambda$ and $n\Lambda |B_r(x)|\le Cr^n$
proves the local estimate in Theorem~\ref{intro:local}. This constant
may depend on $v_D$. Its sharp order as the volume decreases is the
subject of Section~\ref{k:packing}.
\end{proof}

\section{Static comparison of curvature integrals}\label{t:section}
We initially approached the transfer theorem for a prescribed map
(Theorem~\ref{t:transfer}) using local Ricci flow. To avoid relying on
external flow estimates, we give a self-contained, purely static proof
on a fixed metric. The application fixes the map. On a neck, for example,
we must control the curvature carried by the exceptional set of the same harmonic map
used in the weighted covering.

We first establish the static comparison on almost Euclidean balls
assuming $\Ric\ge0$ locally. The polar decomposition of the full differential
and closed cofactor forms give the weighted curvature estimate.
Finite compositions of mass-preserving ball averages yield the mixed
potential estimate (Lemma~\ref{t:mixlemma}). For a general global lower
Ricci bound, we lift the comparison to a warped product in one higher
dimension and integrate over a cylinder to recover the estimate on the
original manifold.

For the weighted covering we use \eqref{t:hbad}. The later local comparisons
in the collapse and density arguments use \eqref{t:directional}. Both
estimates are independent of Appendix~\ref{ap:projection}.

\begin{theorem}\label{t:transfer}
Let $n\ge3$ and $L_0<\infty$. There are constants $\delta,b>0$ and $C<\infty$
depending only on $n,L_0$, with $b<1/100$, having the following property. On a
complete smooth manifold without boundary satisfying $\Ric\ge-\lambda g$,
$\lambda\ge0$, suppose $B_\rho(p)$ satisfies
\[
 \lambda\rho^2\le\delta,\quad |B_\rho(p)|\ge(1-\delta)\omega_n\rho^n.
\]
Let $u:B_\rho(p)\to\R^{n-2}$ be smooth, $|\dd u|\le L_0$ and
$\fint_{B_\rho(p)}|G-I|^2\le\delta^2$, where $G=\dd u\,\dd u^*$. Then for $F=\det G$,
\begin{equation}\label{t:fixed}
 \int_{B_{b\rho}(p)}R^+\,\dd V
 \le C\int_{B_\rho(p)}\big(FR^++|\nabla^2u|^2+\lambda\big)\,\dd V .
\end{equation}
In particular, \eqref{d:transfer} holds. If $u$ is harmonic, then for any
$\varepsilon>0$ the constants may be chosen to depend also on $\varepsilon$ so
that
\begin{equation}\label{t:deficit}
 \int_{B_{b\rho}(p)}|1-F|(R+n\lambda)\,\dd V
 \le\varepsilon\int_{B_{2b\rho}(p)}(R+n\lambda)\,\dd V+
       C\int_{B_\rho(p)}(|\nabla^2u|^2+\lambda)\,\dd V .
\end{equation}
The first term on the right-hand side involves the concentric ball of twice the
radius, for every $\varepsilon>0$.
\end{theorem}

\subsection{Local estimates and a mixed potential}
Dividing lengths and map values by $\rho$ leaves the Gram matrix unchanged, replaces $\lambda$ by $\lambda\rho^2$ and multiplies the integrals by $\rho^{2-n}$. In the rescaled metric the global bound is $\Ric\ge-\delta g$, with
$\delta\le1$. We first prove the local estimates under the hypotheses
\[
 \Ric\ge-C_{\mathrm{Ric}}g\ \text{on }M,\qquad \Ric\ge0\ \text{on }B_2(p),
 \qquad |B_1(p)|\ge(1-\delta)\omega_n .
\]
Here $C_{\mathrm{Ric}}$ is dimensional. We can take $C_{\mathrm{Ric}}=1$ on the original
manifold when the local nonnegativity condition holds. The warped product
in \eqref{pol:lift} below satisfies the same hypotheses in dimension $n+1$
after a fixed rescaling and a dimensional change in the volume deficit. Write $m=n-2$. For a harmonic tuple $v$ let
\[
 \dd\mathcal A(v)=\sum_j\big(|\nabla^2 v^j|^2+\Ric(\nabla v^j,\nabla v^j)\big)\,\dd V,\quad
 \Theta_y(r)=\frac{|B_r(y)|}{\omega_n r^n},\quad
 D_y(r)=\Theta_y(r/L)-\Theta_y(Lr).
\]
Our local tools are polar and Bishop--Gromov comparison, the Bochner formula, the segment inequality of Cheeger and Colding
\cite[Theorem~2.11]{cCC}, Sobolev--Poincar\'e and subharmonic mean value inequalities and interior cutoffs with $r|\dd\chi|+r^2|\Delta\chi|\le C$. Constants may depend on the fixed separation of the inner and outer radii. In the next estimates $L$ is fixed before the largest admissible radius $r_0$. Our goals for $y\in B_{1/2}(p)$ and $0<r\le r_0$ are
\begin{equation}\label{t:growth}
 1-\Theta_y(r)\le C_n\delta,\qquad
 \int_{B_r(y)}R\,\dd V\le C_n\delta r^m,\qquad
 \int_0^{r_0}D_y(s)\frac{\dd s}s\le C_L\delta .
\end{equation}
Only the first and third bounds will be used before the extremal argument. The same conclusions hold on any fixed $B_\rho(p)$, $\rho<1$, with constants and a largest radius depending also on the margin. Put $G_v=\dd v\,\dd v^*$.

\paragraph{Radial averages}

As the center moves along a minimizing unit-speed segment $\gamma$
from $p$ to $y$ and the radius decreases from $1$ at unit speed,
the absolute volume deficit is nonincreasing. We approximate the indicator by $\chi(d_{\gamma(t)}-r(t))$ with $\chi$ smooth, nonincreasing and zero on the nonnegative half-line. By first variation and angular symmetry the derivative of the Euclidean integral minus the actual integral is
\[
\int \chi'(\ell-r(t))(1-\langle\dot\gamma(t),\xi\rangle)
\big(\ell^{n-1}-J_{\gamma(t)}(\ell,\xi)\big)\,\dd\ell\,\dd\xi\le0 ,
\]
with $J$ extended by zero past the cut point. Pass to indicators and use comparison down from $1-d(p,y)$. This gives $1-\Theta_y(s)\le(1-d(p,y))^{-n}\delta$ for $s\le1-d(p,y)$ without accumulating losses on subballs.

Write $d_y=d(y,\cdot)$, $f_y=d_y^2/2$, $\sigma_y=n\,\dd V-\Delta f_y\ge0$ and $F_t(a)=(\omega_nt^n)^{-1}\int_{B_t(y)}a\,\dd V$. Radial integration by parts gives for smooth $a$ and almost every $t$
\begin{equation}\label{pol:1.1}
\omega_nt^{n+1} F_t'(a)=
\int_{B_t(y)}\tfrac12(t^2-d_y^2)\Delta a\,\dd V
-\int_{B_t(y)}a\,\dd\sigma_y .
\end{equation}

With $a=1$ this reads $\sigma_y(B_t(y))=-\omega_nt^{n+1}\Theta_y'(t)$. Integrate over $[Cr,2Cr]$ to obtain $\sigma_y(B_{Cr}(y))\le C' r^n D_y(r)$ for $L>2C\ge2$. Monotonicity bounds both the logarithmic integral of $D_y$ and the corresponding geometric sums with ratio at most $1/2$ by $C_L\delta$ for radii in the stated range.

For $a=|\dd v|^2=\tr G_v$ we have $\Delta a\,\dd V=2\dd\mathcal A(v)$. Integrate \eqref{pol:1.1} up to $s$, bounding the average by $\Theta_y(s)\sup a$ and the total defect by $(1-\Theta_y(s))\sup a$. This gives
\begin{equation}\label{t:potential}
\int_{B_{s/4}(y)}d(y,z)^{-m}\,\dd\mathcal A(v)(z)
\le C\big(\sup_{B_s(y)}a-a(y)\big).
\end{equation}

Here $\int_d^s(t^2-d^2)t^{-n-1}\,\dd t\ge c_n d^{-m}$ for $d\le s/4$. Bounding the kernel above by $t^2$ before integrating gives, for scalar harmonic $w$, $f=|\dd w|^2$, $\mu=\mathcal A(w)$ and $\mathcal F_s(y)=F_s(f)$,
\begin{equation}\label{t:averages}
 -\sup_{B_s(y)} f\,(1-\Theta_y(s))
 \le\mathcal F_s(y)-f(y)
 \le \frac1{\omega_n}\int_0^s\mu(B_\ell(y))\frac{\dd\ell}{\ell^{m+1}} .
\end{equation}

\paragraph{Separated centers and small energy}
For the Poisson regularization of squared distance, see
Cheeger and Colding \cite[\S4]{cCC} in the cone setting.
For the construction of splitting functions from several
centers, see
\cite[Theorem~6.3 and (6.22)]{CJN}. For the distance-squared
boundary data and the barrier used below, see also
\cite{XuZhouSplit}. We record the dependence of the
error on the volume ratio drop in \eqref{t:poisson}.

Use $r$ as length unit, dividing linear coordinates by $r$ and quadratic functions by $r^2$. Fix all required dilations first and take $L$ sufficiently large. Solve $\Delta H_y=n$ with boundary values $f_y$ on a common smooth domain $\Omega$ compactly containing the prescribed balls. On the interior balls $|\dd H_y|\le C$ and, with $D_y(r)$ in the original units,
\begin{equation}\label{t:poisson}
\begin{aligned}
&\int\big(|H_y-f_y|+|\dd H_y-\dd f_y|+|\dd H_y-\dd f_y|^2\big)\,\dd V\\
&\quad+\int \big(|\nabla^2H_y-g|^2+\Ric(\nabla H_y,\nabla H_y)\big)\,\dd V
\le C D_y(r).
\end{aligned}
\end{equation}

Choose $q$ outside $\Omega$ with $0<c\le d_q\le C$ there, using volume increase between two fixed outer radii. For $P=d_q^{4-2n}$, Laplacian comparison gives $\Delta P\ge 2(n-2)^2 d_q^{2-2n}$ distributionally. Compare $H_y$ from below with $C_1P-C_2$, and the zero-boundary solution of $-\Delta z=1$ from above with $C_2-C_1P$, choosing $C_1$ for the Laplacians and $C_2$ for the boundary data. Since $u=H_y-f_y$ has zero trace and $\Delta u=\sigma_y\ge0$, we get $-C\le u\le0$ and $0\le z\le C$. Testing against $z$ and $u$ gives $\int |u|+\int|\dd u|^2\le C\sigma_y(\Omega)$. Testing with $\min(-u,k)$ yields $\int_{|u|<k}|\dd u|^2\le CkD_y(r)$. Sobolev gives $|\{|u|\ge k\}|\le C(D_y(r)/k)^{n/(n-2)}$. By Cauchy--Schwarz below $D_y(r)$ and on dyadic layers above it, $\int|\dd u|\le CD_y(r)$, since the layer bounds decay as $2^{-j/(n-2)}$. If $D_y(r)=0$, then $u=0$.

Subharmonicity of $|\dd H_y|^2$ gives the interior gradient bound by mean value. Test
\[
\tfrac12\Delta(|\dd H_y|^2-2H_y)=
|\nabla^2 H_y-g|^2+\Ric(\nabla H_y,\nabla H_y),
\]
against a cutoff with bounded Laplacian. Since $|\dd f_y|^2=2f_y$, the preceding $L^1$ estimates prove \eqref{t:poisson}.

Suppose a fixed ball contains more than $C_*\theta^{1-l}$ points separated by $\theta/2$, with $1\le l\le n$ and $D_y(r)\le D$ at each point. If $D$ is small enough for fixed $\theta$, on a prescribed fixed large ball $U$ we obtain $l$ harmonic functions $h$ with mean Gram matrix $I$ and
\begin{equation}\label{pol:1.4}
\sup_U|\dd h|\le C_\theta,\qquad \mathcal A(h)(U)\le C_\theta D .
\end{equation}

In fact $v=H_y-H_z$ is harmonic. By \eqref{t:poisson} and the local Lipschitz bound, $H_y-f_y=o(1)$ uniformly. The gradient of $\langle \dd H_y,\dd v\rangle-v$ has $L^2$ norm $O(\sqrt D)$ by \eqref{t:poisson}. By Poincar\'e this expression differs from a constant by $O(\sqrt D)$ in $L^2$. The constant is $-v(y)+o(1)$ since $|\dd f_y|\le\epsilon$ in $B_\epsilon(y)$, first letting $D\to0$ and then $\epsilon\to0$. Subtract the counterpart with $H_z$ and the same $v$ to get
\[
\fint_U |\dd H_y-\dd H_z|^2=d(y,z)^2+o(1).
\]

Enlarge the comparison ball to include the centers with a fixed margin if needed. In the averaged inner product the bounded vectors $\dd H_y-\dd H_{y_0}$ are mutually $\theta/4$ separated. At most $C_*\theta^{1-l}$ can lie within $\theta/16$ of a plane of dimension at most $l-1$, by Euclidean packing. Successively choose $l$ directions each at distance at least $\theta/16$ from the preceding span, then normalize their mean Gram matrix. This proves \eqref{pol:1.4} by \eqref{t:poisson}.

In particular, volume comparison supplies $c\theta^{-n}$ separated points in a fixed small ball. Fixing $\theta$ small and taking $l=n$ gives a full normalized harmonic tuple on each admissible $B_r$ with $\mathcal A(h)(B_r)\le C\delta r^m$.

\paragraph{Improvement after normalization}
For successive changes of basis in harmonic splitting maps,
see \cite[Theorem~1.32]{CheegerNaber15} and
\cite[\S7]{CJN}. We obtain the normalized
oscillation estimate \eqref{pol:1.7} by proving energy decay
in a Euclidean limit.

Let $v$ have at most $n$ harmonic components on a unit ball with $\fint_{B_1}G_v=I$. Set $a=\mathcal A(v)(B_1)$. Then
\begin{equation}\label{pol:1.5}
\fint_{B_1}|G_v-I|\le C\sqrt a,\qquad
\sup_{B_{3/4}}|\dd v|\le C,\qquad
\int_{B_{2/3}}|G_v-I|^2\le Ca.
\end{equation}

The first estimate uses $L^1$ Poincar\'e and Cauchy--Schwarz, the second subharmonicity and the third interior $L^2$ Poincar\'e with the first estimate controlling the mean. Same-ball Poincar\'e follows by contracting radially into the half ball, using polar comparison and applying the segment inequality there.

For $n$ components and $a\to0$, the distance distortion tends uniformly to zero on fixed small interior balls whose doubles lie in the region of the estimates. Expansion along each minimizing segment bounds the error by $C|G_v-I|$ at the first endpoint plus $C\int_\gamma|\nabla^2 v|$. The segment inequality gives convergence in pair average, hence uniformly by Lipschitz control and lower volume bounds. The same applies if the mean Gram matrix tends to $I$.

There are dimensional $0<\alpha<1/8$ and $\eta_0>0$ with the following property. For fixed $0<\eta\le\eta_0$ and volume deficit sufficiently small depending on $\eta$, if $a\le\eta$, then $Q=\fint_{B_\alpha}G_v$ satisfies $\tfrac34 I\le Q\le\tfrac54 I$ and
\begin{equation}\label{pol:1.6}
\alpha^{-m}\mathcal A(Q^{-1/2}v)(B_\alpha)\le\eta/2.
\end{equation}

Choose $b_0$ small enough to construct auxiliary full tuples on $B_{10b_0}$ by \eqref{pol:1.4}. As the deficit tends to zero they give maps $z_i$ on $B_{2b_0}$ with vanishing distortion and $z_i(o_i)=0$. The pushforwards of volume converge weakly to Euclidean volume there. Every subsequential limit is supported on the closed ball. Each radius $t$ ball centered on the support has mass at most $\omega_nt^n$ by approximation by image points, the distortion bound and volume comparison. Covering and Lebesgue differentiation give absolute continuity and density at most one. Equality of total volumes identifies the limit.

If \eqref{pol:1.6} fails along a sequence, translate $v_i$ to vanish at the center. Uniform Lipschitz control gives subsequential local uniform convergence in the $z_i$ approximations to a Euclidean tuple $v_\infty$, by lifting a countable dense set and diagonalizing. For smooth compactly supported tests $\phi$,
\[
\Delta(\phi(z_i))=(\Delta_{\mathbb R^n}\phi)(z_i)+o_{L^1}(1)
\]
by harmonicity and \eqref{pol:1.5}, and the tests vanish in the outer annulus. Testing successively against $v_i$, $v_i^a v_i^b$ and $\tr G_{v_i}$ shows that $v_\infty$ is harmonic and that the Gram measures and $\mathcal A(v_i)$ converge weakly to $G_{v_\infty}\,\dd x$ and $|\nabla^2v_\infty|^2\,\dd x$, respectively. The interior trace bound controls the last test error. By positivity the limiting Hessian energy on $B_{b_0}$ is at most $\eta$. Euclidean interior estimates yield $\sup_{B_{b_0/2}}|\nabla^2v_\infty|^2\le C_{b_0}\eta$. Choose $\alpha$ with $2C_{b_0}\omega_n\alpha^2<1/2$, then $\eta_0$ small enough for the matrix bounds by \eqref{pol:1.5}. The limiting measures charge no sphere, giving a contradiction to failure of \eqref{pol:1.6}.

\paragraph{An inverse moment}

Assume $a$ sufficiently small. At every center in $B_{1/2}$ normalize on a fixed small initial ball by \eqref{pol:1.5} to get energy below $\eta$, and iterate \eqref{pol:1.6}. Successive and direct normalizations differ only by an orthogonal map. By \eqref{pol:1.5} and volume comparison at intermediate radii, all such small balls $B$ satisfy
\begin{equation}\label{pol:1.7}
G_B=\fint_B G_v>0,\qquad
\fint_B |G_B^{-1/2}G_vG_B^{-1/2}-I|\le\xi
\end{equation}
for any prescribed $\xi>0$ by choosing successively $\eta$, the volume deficit and initial energy small. In particular $G_{B_{r/2}}\ge(3/4)G_{B_r}$. A nonzero kernel vector at a point would have mean squared gradient $O(r^2)$, contradicting this iteration. Thus the tuple has full rank throughout the inner ball.

For its smallest singular value we have
\begin{equation}\label{pol:1.8}
\int_{B_{1/4}}s_{\min}^{-n}\,\dd V\le C(n).
\end{equation}

Cover $B_{1/4}$ by finitely many fixed small balls with mean matrices at least $I/2$. On each parent $B=B_r$ normalize by $G_B$. The average deviation on $2B$ is at most $C\xi$ by comparing $B$ and $2B$ in \eqref{pol:1.7}. At each point in $B$ where the normalized least eigenvalue is below $1/2$, take the largest centered radius $s\le r$ at which the mean matrix has least eigenvalue $1/2$. The deviation bound on $2B$ forces $s<r/100$. Select disjoint balls and use their fivefold enlargements as children covering these points. On each disjoint ball the mean deviation is at least $1/2$, so the total child volume is at most $C\xi|B|$. Each child mean matrix dominates half the parent mean. Children need not lie in the parent. Continue only on unestimated parent points, with total center displacement bounded by a geometric series. The integral on points exiting at generation $j$ is bounded by $C2^{jn/2}(C\xi)^j$, and the infinite residual set is null. Take $2^{n/2}C\xi<1$ to obtain \eqref{pol:1.8}.

For orientation take an independent full harmonic tuple by \eqref{pol:1.4} on a larger ball, with \eqref{pol:1.7} holding throughout the whole domain of the ensuing construction. Its nonvanishing top form orients that domain. All initial radii are restricted in advance so that these outer balls and the Poisson domains remain a fixed distance from the boundary.

\paragraph{Curvature weighted by a polar factor}
On an admissible unit ball take $k=n$, $m=n-2$, a harmonic tuple $v=(v_1,\ldots,v_k)$ and the matrix $D\colon\mathbb R^k\to TM$ with columns $Y_i=\nabla v_i$. Set $G_v=D^*D$, $S=G_v^{1/2}$. Assume $\fint_{B_1}G_v=I$ and that
\[
A=\mathcal A(v)(B_1)=\int_{B_1}\left(|\nabla^2v|^2+
\sum_{i=1}^k\Ric(Y_i,Y_i)\right)\,\dd V
\]
is sufficiently small. Write $s_i$ for the eigenvalues of $S$, $s_{\min}=\min_i s_i$ and $\sigma_l(S)$ for the elementary symmetric polynomials. Superscripts $i$ or $ij$ omit those indices. Set $\sigma_0=1$, $\sigma_l=0$ for $l<0$. We claim
\begin{equation}\label{pol:2.1}
\int_{B_{1/8}}R\,\sigma_m(S)\,\dd V\le C A .
\end{equation}
The weight in \eqref{pol:2.1} is the $m$th elementary
symmetric function of the singular values of the full
differential. It dominates the Jacobian of any choice of
$m$ components. We use closed cofactor forms to integrate
the connection terms by parts.

We use the interior bounds just proved,
\begin{equation}\label{pol:2.2}
s_{\min}>0,\qquad |D|\le C,\qquad
\int_{B_{1/4}}s_{\min}^{-n}\,\dd V\le C,\qquad
\int_{B_{1/4}}|G_v-I|^2\,\dd V\le CA .
\end{equation}

\paragraph{Weighted frame energy}

On $B_{1/4}$ write $D=ES$, $E^*E=I$, with columns $e_1,\dots,e_k$. Our conventions are
\[
\mathcal R(X,Z)=[\nabla_X,\nabla_Z]-\nabla_{[X,Z]},\qquad
K_{ab}=\langle\mathcal R(e_a,e_b)e_b,e_a\rangle ,
\qquad R=2\sum_{a<b}K_{ab}.
\]
The connection and curvature forms are
\[
\omega_{ab}=\langle\nabla e_b,e_a\rangle,\qquad
\Omega_{ab}=\dd\omega_{ab}+\sum_c\omega_{ac}\wedge\omega_{cb},
\qquad \Omega_{ab}(e_a,e_b)=K_{ab}.
\]
Indices run from $1$ to $n$. In pointwise calculations involving $s_i$ we simultaneously rotate the tuple and frame by a constant orthogonal matrix diagonalizing $S$ at the point. This avoids any differentiation of eigenvectors.

Put $H=|\nabla^2v|$. Differentiating $D=ES$ and using symmetry of $\dd S$ and skew symmetry of $E^*\nabla E$ gives
\[
(s_i+s_j)\omega_{ij}
=\langle\nabla Y_j,e_i\rangle-\langle\nabla Y_i,e_j\rangle .
\]
Thus $|\nabla e_i|\le CH/s_i$. Differentiating $S^2=D^*D$ gives $|\dd S|\le CH$, since the $ij$ numerator has norm at most $(s_i+s_j)H$ and the denominator is $s_i+s_j$.

With $\Delta=\Div\nabla$, use $\dd\tr S=\langle E,\nabla D\rangle$ and the Bochner formula for gradients to get
\begin{equation}\label{pol:2.3}
\begin{aligned}
\Delta\tr S
&=\sum_i\Ric(e_i,Y_i)+\sum_i\langle\nabla e_i,\nabla Y_i\rangle\\
&=\sum_i s_i\Ric(e_i,e_i)
+\sum_{1\le i<j\le k}(s_i+s_j)|\omega_{ij}|^2 .
\end{aligned}
\end{equation}
Here $\langle\nabla E,E\,\dd S\rangle=0$. All terms on the right are nonnegative. Also
\[
\tfrac12\Delta\tr G_v=\frac{\dd\mathcal A(v)}{\dd V},
\qquad
\left|\dd\left(\tr S-\tfrac12\tr G_v\right)\right|
=|\langle E-D,\nabla D\rangle|
\le C|G_v-I|H .
\]
Test with a nonnegative cutoff supported in $B_{1/4}$ and equal to one on $B_{3/16}$, with bounded gradient. Integrate by parts once and use \eqref{pol:2.2} to obtain
\begin{equation}\label{pol:2.4}
\int_{B_{3/16}}\Delta\tr S\,\dd V\le CA .
\end{equation}

\paragraph{Curvature decomposition and localization}

Set $q_{ij}=\prod_{a\notin\{i,j\}}s_a$, with $1\le a\le k$. In the diagonal basis,
\begin{equation}\label{pol:2.5}
\tfrac12\sigma_m(S)R=
\sum_{1\le i<j\le k} q_{ij} K_{ij}
+\sum_{i=1}^k s_i\sigma_{m-1}^{i}\Ric(e_i,e_i)
-\sum_{1\le i<j\le k}s_i s_j\sigma_{m-2}^{ij}K_{ij}.
\end{equation}
The coefficient of $K_{ij}$ is
\[
q_{ij}+s_i\sigma_{m-1}^i+s_j\sigma_{m-1}^j-s_i s_j\sigma_{m-2}^{ij}=\sigma_m
\]
by inclusion--exclusion, since exactly one square-free monomial of degree $m$ omits both indices. The integral of the middle term over $B_{3/16}$ is controlled by \eqref{pol:2.3} and \eqref{pol:2.4}.

Choose $0\le\eta\le1$ supported in $B_{3/16}$, equal to one on $B_{1/8}$, with $|\dd\eta|\le C$. Take a smooth cutoff $0\le\chi(G_v)\le1$ equal to zero for $|G_v-I|\le1/4$ and one for $|G_v-I|\ge1/2$. Set $\xi=\eta\chi$ and
\[
E_{\rm bad}=B_{3/16}\cap\{|G_v-I|>1/4\}.
\]
Where $1-\chi$ is nonzero, $G_v\ge I/2$, so $R\le2\sum_i\Ric(Y_i,Y_i)$ and $\int\eta(1-\chi)R\,\sigma_m(S)\,\dd V\le CA$. It remains to estimate the part with $\xi$.

Interior Sobolev, $|\dd G_v|\le CH$ and \eqref{pol:2.2} give
\[
|E_{\rm bad}|^{(n-2)/n}\le C\|G_v-I\|_{L^{2n/(n-2)}(B_{3/16})}^2\le CA .
\]
Hence H\"older yields
\begin{equation}\label{pol:2.6}
\int_{E_{\rm bad}} H s_{\min}^{-1}\,\dd V
\le\|H\|_2\|s_{\min}^{-1}\|_n|E_{\rm bad}|^{(n-2)/(2n)}\le CA .
\end{equation}
This is the sole use of the inverse moment.

\paragraph{Cofactors and curvature forms}

Orient $B_{1/4}$ by $e_1,\ldots,e_n$ and also denote the volume form by $\dd V$. For $i<j$, list the remaining indices $a_1<\cdots<a_m$ and define the closed forms
\[
\beta_{ij}=\operatorname{sgn}(a_1,\ldots,a_m,i,j)\,
\dd v_{a_1}\wedge\cdots\wedge \dd v_{a_m}.
\]
Under a constant orientation-preserving orthogonal change of components both $\beta_{ij}$ and $\Omega_{ij}$ transform by its second exterior power, preserving the contraction. Diagonalizing pointwise gives
\[
\sum_{i<j}\beta_{ij}\wedge\Omega_{ij}
=\bigg(\sum_{i<j}q_{ij} K_{ij}\bigg)\,\dd V .
\]
Expand the curvature forms. For $l\notin\{i,j\}$ we have $q_{ij}\le Cs_l$, so in the diagonal basis
\[
|\beta_{ij}\wedge\omega_{il}\wedge\omega_{lj}|
\le C\big((s_i+s_l)|\omega_{il}|^2+(s_l+s_j)|\omega_{lj}|^2\big)\,\dd V.
\]
The other terms vanish. Integrate the $\dd\omega_{ij}$ term by parts. Since $\dd\beta_{ij}=0$, only $\xi$ is differentiated. On the support of $\dd\chi$ we have $s_{\min}\ge1/\sqrt2$ and $|\dd\chi|\le CH$, giving an integrand bounded by $CH^2$. The $\chi\,\dd\eta$ part is bounded by $CH/s_{\min}$. By \eqref{pol:2.4} and \eqref{pol:2.6},
\begin{equation}\label{pol:2.7}
\left|\int\xi\sum_{i<j}q_{ij} K_{ij}\,\dd V\right|\le CA .
\end{equation}

\paragraph{Matrix multiplier for the remaining sectional terms}

For $m=1$ the final term of \eqref{pol:2.5} vanishes, giving \eqref{pol:2.8} directly. For $m\ge2$ define on $\mathbb R^k\otimes\mathbb R^k$
\[
L=S\otimes I,\qquad J=I\otimes S,\qquad T=(L^{-1}+J^{-1})^{-1}.
\]
With $[z^d]$ denoting coefficient extraction put
\[
B=T\,[z^{m-2}]\left\{\det(I+zS)
\big((I+zS)^{-1}\otimes(I+zS)^{-1}\big)\right\}.
\]
The indicated coefficient inside braces is polynomial in $S$. In every direction,
\[
\dd T=TL^{-1}(\dd L)L^{-1}T+TJ^{-1}(\dd J)J^{-1}T .
\]
Since $L,J$ diagonalize simultaneously, $TL^{-1}$ and $TJ^{-1}$ have operator norm at most one. Thus $|B|\le C$ and $|\dd B|\le C|\dd S|\le CH$, also at repeated singular values.

In the diagonal basis $B_{ij,ab}=b_{ij}\delta_{ia}\delta_{jb}$, where
\[
b_{ij}=\frac{s_i s_j}{s_i+s_j}\sigma_{m-2}^{ij}\quad(i\ne j),
\qquad |b_{ij}|\le C\min(s_i,s_j)\quad(1\le i,j\le k).
\]
The final bound also holds for $i=j$ by the tensor definition. These terms drop out of the alternating contraction. Equivariance and commutation give
\[
\begin{aligned}
\sum_{i<j\le k}s_i s_j\sigma_{m-2}^{ij} K_{ij}
&=\sum_{i,j,a,b=1}^k B_{ij,ab}
\langle\mathcal R(e_i,e_j)Y_b,e_a\rangle\\
&=\sum_b\langle\mathcal T_b,\nabla(\nabla^2v_b)\rangle ,
\end{aligned}
\]
where
\[
\mathcal T_b=\sum_{i,j,a=1}^k B_{ij,ab}
(e_i\otimes e_j-e_j\otimes e_i)\otimes e_a .
\]
For the first equality the two orders contribute the combined coefficient $(s_i+s_j)b_{ij}$. In the second, the first slot of $\nabla(\nabla^2v_b)$ denotes the derivative. The bounds on $B$ and its derivative give $|\mathcal T|\le C$ and
$|\nabla\mathcal T|\le CH$. In the pointwise diagonal basis the factor
$|b_{ij}|\le C\min(s_i,s_j)$ cancels the denominator arising
when a frame vector is differentiated.

Moving the derivative from the Hessian to $\xi\mathcal T_b$ gives
\begin{equation}\label{pol:2.8}
\left|\int\xi\sum_{i<j\le k}s_i s_j\sigma_{m-2}^{ij} K_{ij}\,\dd V\right|
\le C\int_{B_{3/16}}H^2\,\dd V+C\int_{E_{\rm bad}} H\,\dd V\le CA .
\end{equation}
Combining \eqref{pol:2.4}, \eqref{pol:2.5}, \eqref{pol:2.7} and \eqref{pol:2.8} gives
\begin{equation}\label{pol:2.9}
\int\eta\chi R\,\sigma_m(S)\,\dd V\le CA.
\end{equation}
Adding the $1-\chi$ bound proves \eqref{pol:2.1} since $R\ge0$ and $\eta=1$ on $B_{1/8}$.

\paragraph{Completing a harmonic frame}
On an admissible $B_1=B_1(o)$, let $v$ have $n-1$ harmonic components with mean Gram matrix $I$. Given a smooth $H$ with $|\dd H|\le C(n)$, put
\[
A=\mathcal A(v)(B_1),\qquad
D=\int_{B_1}\bigl(|\nabla^2H-g|^2+\Ric(\nabla H,\nabla H)\bigr)\,\dd V,\qquad E=A+D .
\]

When $E$ and the volume deficit are sufficiently small, there is a function $w$ harmonic on a neighborhood of $\overline B_\beta$ such that $P=(v,w)$ satisfies
\[
\fint_{B_\beta}G_P\,\dd V\ge\tfrac12 I,\qquad
\mathcal A(P)(B_\beta)\le CE,\qquad \beta=1/100 .
\]

No condition on the center or boundary values of $H$ is imposed. Here $i,j$ range from $1$ to $n-1$.

\paragraph{Construction of the last harmonic coordinate}
On $B_{1/2}$, \eqref{pol:1.5} gives $|\dd v|\le C$ and $\int_{B_{1/2}}|G_v-I|^2\,\dd V\le CA$. Use the independent full tuple constructed on a larger ball to orient $B_{1/2}$. Set $Y_i=\nabla v_i$ and define $W,s$ by
\[
W^\flat=*(\dd v_1\wedge\cdots\wedge \dd v_{n-1}),\qquad s=\langle W,\nabla H\rangle .
\]
For exterior products of differentials of harmonic splitting
functions, see \cite[(1.24)]{CheegerNaber15}. We construct
the last harmonic coordinate by taking the harmonic
replacement of $s=\langle W,\nabla H\rangle$. In this way
the function $H$ enters the construction from the outset.

Then $\Div W=0$, $\langle W,Y_i\rangle=0$, $|W|^2=\det G_v$. Differentiating the exterior product and $s$ gives
\[
|W|+|s|\le C,\qquad
\int_{B_{1/2}}\left(|\nabla W|^2+(|W|^2-1)^2+|\nabla s-W|^2\right)\,\dd V\le CE .
\]

On a smooth domain $B_{9/20}\Subset\Omega\Subset B_{1/2}$ let $w$ be harmonic with boundary values $s$. By the maximum principle $|w|\le C$. Since $\nabla w-W$ is divergence free and $w-s$ has zero trace,
\[
\int_\Omega|\nabla w-W|^2\,\dd V\le\int_\Omega|\nabla s-W|^2\,\dd V,\qquad
\|w-s\|_{H^1(\Omega)}\le C\sqrt E .
\]

The last bound uses Poincar\'e after extension by zero. Interior estimates give $|\nabla w|\le C$ on $B_{2/5}$. We repeatedly use the following identity for compactly supported smooth one-forms $\alpha$,
\[
\int \bigl(|\nabla\alpha|^2+\Ric(\alpha^\sharp,\alpha^\sharp)\bigr)\,\dd V
=\int\bigl(|\dd\alpha|^2+|\Div\alpha^\sharp|^2\bigr)\,\dd V .
\]

Apply this to $\dd w-W^\flat$ times a cutoff supported in $\Omega$ and equal to one on $B_{2/5}$. The right side is at most $CE$. Orthogonality of $W$ gives
\begin{equation}\label{pol:C1}
\int_{B_{2/5}}\left(|G_P-I|^2+|\nabla^2P|^2+
\Ric(\nabla w-W,\nabla w-W)\right)\,\dd V\le CE .
\end{equation}

\paragraph{Ricci estimate with weight $w^2$}
Write $B=G_v-I$ and identify symmetric tensors with self-adjoint endomorphisms. Set
\[
T=I-\sum_iY_i\otimes Y_i,\qquad Q=W\otimes W .
\]

The cofactor identity $Q=(\det G_v)I-\sum_{ij}\operatorname{adj}(G_v)_{ij}Y_i\otimes Y_j$ follows by orthogonal projection at full rank and continuity in general. Polynomial expansion gives
\begin{equation}\label{pol:C2}
Q=T+(\tr B)T+\sum_{ij}B_{ij}Y_i\otimes Y_j+O(|B|^2).
\end{equation}

In particular $|Q-T|\le C|B|$ and $|\nabla(Q-T)|\le C|\nabla^2v|$. Take $c_i$ to be the mean of $\langle Y_i,\nabla H\rangle-v_i$ on $B_{2/5}$. Differentiate this expression and use the $L^2$ bound on $\nabla^2H-g$ and Poincar\'e to get
\[
\|\langle Y_i,\nabla H\rangle-v_i-c_i\|_{H^1(B_{2/5})}\le C\sqrt E .
\]

The functions $v_i+c_i$ are bounded by control of their means and gradients. From
\[
\begin{aligned}
X&=wW-\nabla H+\sum_i(v_i+c_i)Y_i\\
&=(w-s)W+(Q-T)\nabla H+
\sum_i(v_i+c_i-\langle Y_i,\nabla H\rangle)Y_i
\end{aligned}
\]
we get $\|X\|_{H^1(B_{2/5})}\le C\sqrt E$. The undifferentiated factors are bounded. For the derivative of the second term write $\nabla^2H=g+(\nabla^2H-g)$. Apply the one-form identity to a cutoff times $X^\flat$ to get $\int_{B_{1/3}}\Ric(X,X)\,\dd V\le CE$. Positivity and the definitions of $A,D$ now imply
\begin{equation}\label{pol:C3}
\int_{B_{1/3}}w^2\Ric(W,W)\,\dd V\le CE .
\end{equation}

\paragraph{Cancellation of the linear cofactor terms}
For divergence-free $Z$, commutation gives
\[
\Div(\nabla_ZZ)=\Ric(Z,Z)+\tr((\nabla Z)^2).
\]

Integrating by parts twice against a compactly supported smooth $\varphi$ gives
\[
\int\nabla^2\varphi(Z,Z)\,\dd V
=\int\varphi\bigl(\Ric(Z,Z)+\tr((\nabla Z)^2)\bigr)\,\dd V .
\]

Take a smooth $\Phi$ supported within radius $1/8$ of $P(o)$ with
uniformly bounded $C^3$ norm. Use the segment argument following
\eqref{pol:1.5} on $\overline B_{1/6}$. It requires only bounded
$|\dd P|$ and the Gram and Hessian errors in \eqref{pol:C1}, since the
segments lie in $B_{1/3}\subset B_{2/5}$. In particular no estimate
on $\Ric(\nabla w,\nabla w)$ is used. The difference between
$|P-P(o)|$ and $d_o$ is below $1/100$ there. As $1/6-1/100>1/8$,
define $\varphi$ by $\Phi(P)$ inside $B_{1/6}$ and zero outside.
It vanishes on an inner collar of the boundary. Use this same restriction
and zero extension for all subsequent pullbacks of supported test functions.
Apply the divergence identity to $W$ and $Y_i$, using $\int\Delta\varphi\,\dd V=0$
and symmetry of $\nabla Y_i$, to obtain
\[
\int\varphi\Ric(W,W)\,\dd V
=\int \langle Q-T,\nabla^2\varphi\rangle\,\dd V+O(E).
\]

Write $\partial_a$ for Euclidean coordinate derivatives and $\Delta_0$ for the Euclidean Laplacian. By \eqref{pol:C1} and the chain rule on $B_{1/6}$,
\[
\begin{aligned}
\nabla^2\varphi(Y_i,Y_j)&=(\partial_i\partial_j\Phi)(P)+O_{L^2}(\sqrt E),\\
\langle T,\nabla^2\varphi\rangle&=(\partial_n^2\Phi)(P)+O_{L^2}(\sqrt E).
\end{aligned}
\]

The second derivative coefficients in the first formula are $(G_P)_{ia}(G_P)_{jb}$ and the first derivative terms are bounded by $C|\nabla^2P|$. The second formula also uses $\Delta\varphi=(\Delta_0\Phi)(P)+O_{L^2}(\sqrt E)$.
After substitution in the linear terms of \eqref{pol:C2}, the pairing
of the remainder with the Hessian is bounded by $C\int |B|^2(1+|\nabla^2P|)\,\dd V\le CE$ since $B$ is bounded. Thus
\begin{equation}\label{pol:C4}
\int\varphi\Ric(W,W)\,\dd V
=\sum_{ij}\int B_{ij}\big[(\partial_i\partial_j+\delta_{ij}\partial_n^2)\Phi\big](P)\,\dd V+O(E).
\end{equation}

Now set $\Phi=\Delta_0\Psi$ with $\Psi$ smooth of the same support and uniformly bounded $C^5$ norm. Set $\Lambda_{ij}=(\partial_i\partial_j+\delta_{ij}\partial_n^2)\Psi$. Commuting Euclidean constant coefficient operators, the pulled back bracket in \eqref{pol:C4} is
\[
(\Delta_0\Lambda_{ij})(P)=\Delta(\Lambda_{ij}(P))+O_{L^2}(\sqrt E).
\]

Its error paired with $B_{ij}$ is $O(E)$. Integrate by parts twice to move the Laplacian onto $B_{ij}$. By
\[
\tfrac12\Delta B_{ij}
=\langle\nabla^2v_i,\nabla^2v_j\rangle+\Ric(Y_i,Y_j)
\]
and positivity we have $\int|\Delta B_{ij}|\,\dd V\le CA$. Hence
\[
\left|\int(\Delta_0\Psi)(P)\Ric(W,W)\,\dd V\right|\le CE .
\]

\paragraph{Removal of the weight $w^2$}
Choose $0\le\zeta\le1$ supported in $B_{1/8}^{\mathbb R^n}(P(o))$ and equal to one on the concentric ball of radius $1/16$. Take $\Psi(y)=y_n^2\zeta(y)^2/2$. The bound on $|w(o)|$ ensures the required norm control. Here
\[
(\Delta_0\Psi)(P)=\zeta(P)^2+4w\zeta(P)(\partial_n\zeta)(P)
+\tfrac12 w^2(\Delta_0\zeta^2)(P)
\ge \tfrac12\zeta(P)^2-Cw^2 .
\]

By \eqref{pol:C3}, $\int\zeta(P)^2\Ric(W,W)\,\dd V\le CE$. Distance control gives $\zeta(P)=1$ on $B_{1/100}$. Together with \eqref{pol:C1} and positivity this yields $\mathcal A(P)(B_{1/100})\le CE$. By \eqref{pol:C1} and the lower volume bound on this fixed ball, the asserted lower Gram bound follows for small $E$.

We will use the following rescaled form of the curvature bound after the extremal argument. In units of a small working radius, let $v$ have $n-1$ harmonic components on $B_B(c)$ with mean Gram matrix at least $\sigma I$ on $\Omega=B_{B/2}(c)$. Assume $H$ is smooth with $|\dd H|\le C B$ on $\Omega$. Write
\[
 D_H=B^{-2}\int_\Omega\big(|\nabla^2H-g|^2+\Ric(\nabla H,\nabla H)\big)\dd V .
\]
For each fixed $K$ choose a sufficiently large fixed $B$ relative to $K$. We will prove
\begin{equation}\label{t:complete}
 \int_{B_K(c)} R\,\dd V\le C_{\sigma,B}\big(\mathcal A(v)(B_B(c))+D_H\big).
\end{equation}

The next lemma bounds the mixed potential of harmonic
energy and a submeasure of the scalar curvature measure.
We first prove \eqref{pol:3.3} under the growth and directional testing assumptions below.
The extremal argument then gives \eqref{pol:4.9}, which
allows us to verify these assumptions for the submeasures
in Lemma~\ref{t:mixlemma}.

\begin{lemma}\label{t:mixlemma}
Assume the local hypotheses of this subsection, in particular
$\Ric\ge0$ on $B_2(p)$ and $\Theta_p(1)\ge1-\delta$.
Given $L_0<\infty$ there exist $\delta_0,\kappa,C>0$, depending only
on $n,L_0$, such that the following holds when $0\le\delta\le\delta_0$.
Let $X=B_s(x)\subset B_{1/4}(p)$, let $w$ be harmonic on $2X$ with
$|\dd w|\le L_0$, and let $0\le\nu\le\mathbf{1}_X R\,\dd V$ be supported
in $\overline B_{s/4}(x)$. With $\mu=\mathcal A(w)|_X$ we have
\begin{equation}\label{t:mixed}
 \iint_{d(y,z)<\kappa s}d(y,z)^{-m}\,\dd\mu(z)\,\dd\nu(y)
 \le C\big(\mu(X)+\delta\nu(X)\big).
\end{equation}
\end{lemma}
\begin{proof}
For $\delta_0<1-2^{-n}$, volume
comparison gives a point $q$ with $1/4<d(p,q)<1/2$. Hence
$s\le d(x,q)<3/4$, and $2X\subset B_2(p)$.
We first prove a conditional estimate, writing $X=B_s(o)$.
For a harmonic tuple $w$ on $2X$ with $|\dd w|\le L_0$ set
\[
\dd\mathcal A(w)=\sum_i\bigl(|\nabla^2w_i|^2+
\Ric(\nabla w_i,\nabla w_i)\bigr)\,\dd V,
\qquad \mu=\mathbf{1}_X\mathcal A(w).
\]

Let $\nu$ be a finite positive measure supported in $\overline B_{s/4}(o)$ with $\nu(B_t(x))\le C_0\delta t^m$ at the scales used below. Assume also that for some fixed $0<c_*<1$, $C_*<\infty$, $L_*>1$, for each admissible ball $B_t(x)\subset X$, every harmonic $(n-1)$-tuple $v$ there and every $y\in B_{c_*t}(x)$,
\begin{equation}\label{pol:3.1}
\begin{gathered}
\fint_{B_t(x)}\dd v\,\dd v^*\,\dd V=I
\quad\Longrightarrow\quad
\nu(B_{c_*t}(x))\le C_*\bigl(\mathcal A(v)(B_t(x))+t^m D^*_y(t)\bigr),\\
D^*_y(t)=\Theta_y(t/L_*)-\Theta_y(L_*t).
\end{gathered}
\end{equation}

For $y\in X$ we have $B_s(y)\subset 2X$. Apply \eqref{t:potential}
there and cover $X$ by a bounded number of the resulting quarter balls.
This gives $\mu(X)\le Cs^m$, controlling the potential beyond $s/4$.
Thus
\begin{equation}\label{pol:3.2}
\mu(B_t(x))\le C t^m,
\qquad \sup_{y\in X}\int_X d(y,z)^{-m}\,\dd\mu(z)\le C.
\end{equation}

\paragraph{A conditional potential estimate}
For some $\kappa>0$ and $C<\infty$ we have
\begin{equation}\label{pol:3.3}
\iint_{d(y,z)<\kappa s}d(y,z)^{-m}\,\dd\mu(z)\,\dd\nu(y)
\le C\bigl(\mu(X)+\delta\nu(X)\bigr).
\end{equation}

The constants may depend on dimension, the gradient bound, the fixed volume and measure growth constants and the parameters of \eqref{pol:3.1}. We specify the order of auxiliary choices below.

\paragraph{Finite products of averages}
Fix $A\ge 2^{11}$ with $c_*A>8$. Choose $L\ge AL_*$ large enough for simultaneous replacements on $B_{Ar}(x)$ centered at points of $B_{2r}(x)$. Write
\[
D_y(r)=\Theta_y(r/L)-\Theta_y(Lr).
\]

Monotonicity gives $D_y^*(Ar)\le D_y(r)$. After fixing $A,L$,
take $\kappa_0>0$ so small that these enlarged balls lie in $X$ when
$d(x,\operatorname{supp}\nu)\le2r$ and $r\le\kappa_0s$.
The bound $s<3/4$ permits a uniform choice making $L\kappa_0s$ smaller
than every required fixed upper radius. For $0<\theta<1/8$ and
$\theta\kappa_0s\le r_0\le\kappa_0s$ set $r_j=\theta^jr_0$.
Monotonicity and the deficit bound give
\begin{equation}\label{pol:3.4}
\sup_{y\in\operatorname{supp}\nu}\sum_{j\ge0}D_y(r_j)\le C_L\delta.
\end{equation}

Each positive number belongs to at most $C_L$ intervals $[r_j/L,Lr_j]$.

For an arbitrary finite terminal level $J$ define for $0\le j\le J$
\[
K_j(x,z)=\frac{\mathbf{1}_{\{d(x,z)<r_j\}}}{|B_{r_j}(z)|},
\qquad L_j=K_jK_{j+1}\cdots K_J,
\]
with composition integrating intermediate variables against $\dd V$. Write $L_j\gamma(x)=\int L_j(x,z)\,\dd\gamma(z)$. Unspecified volume integrals range over the manifold. Each kernel has integral one in the first variable, hence preserves mass. Put
\[
M_j=L_j\mu,\qquad N_j=L_j\nu,\qquad
S_j=\sqrt{M_jN_j},\qquad
Y_J=\sum_{j=0}^Jr_j^2\int S_j^2\,\dd V .
\]

The displacement from a source $z$ through $K_J,\ldots,K_{j+1}$ is at most $\theta r_j/(1-\theta)$. Applying $K_j$ and comparing volumes gives
\begin{equation}\label{pol:3.5}
c_1r_j^{-n}\mathbf{1}_{\{d(x,z)<r_j/2\}}
\le L_j(x,z)
\le C_1r_j^{-n}\mathbf{1}_{\{d(x,z)<2r_j\}}.
\end{equation}

Only sources in $X$ are needed. The constants $c_1,C_1$ are independent of $J,\theta$. By the support bounds and the lower volume bound on intersections,
\begin{equation}\label{pol:3.6}
c_2r_j^{-m}\mathbf{1}_{\{d(y,z)<r_j/4\}}
\le r_j^2\int L_j(x,y)L_j(x,z)\,\dd V_x
\le C_2r_j^{-m}\mathbf{1}_{\{d(y,z)<4r_j\}} .
\end{equation}

For the lower bound when $d(y,z)<r_j/4$ integrate over $B_{r_j/4}(y)$. By Tonelli and geometric summation,
\begin{equation}\label{pol:3.7}
c_2\sum_{j=0}^Jr_j^{-m}\int\mu(B_{r_j/4}(y))\,\dd\nu(y)
\le Y_J
\le C\iint d(y,z)^{-m}\,\dd\mu(z)\,\dd\nu(y)
\le C\nu(X).
\end{equation}

The upper constant is independent of $\theta$. The lower estimate still holds if the $j$th term on the left uses $q_j\nu$ in place of $\nu$, $0\le q_j\le1$ measurable, and the middle uses $L_j(q_j\nu)$ in place of $N_j$. Allowing a fixed power loss in $\theta$, for fixed $a\ge1$ we also have
\begin{equation}\label{pol:3.8}
\sum_{j=0}^J r_j^{-m}\int\mu(B_{ar_j}(y))\,\dd\nu(y)
\le C_{a,\theta}\bigl(Y_J+\delta\mu(X)\bigr).
\end{equation}

Choose an integer $\ell\ge1$ with $a\theta^\ell\le1/4$. For $j\ge\ell$ use the lower bound at $j-\ell$. For the remaining levels interchange the integrals and use growth of $\nu$. With $\dd\mu(y)$ replacing $\dd\nu(y)$ on the left, \eqref{pol:3.2} and geometric summation give the upper bound $C_a\mu(X)$ independently of $\theta$.

\paragraph{Concentration in few balls}
At level $j$ and point $x$ abbreviate $r=r_j$ and put
\[
\dd\nu_{j,x}(y)=r^n L_j(x,y)\,\dd\nu(y),\qquad
V_j(x)=\nu_{j,x}(X)=r^n N_j(x).
\]

This measure is carried by $B_{2r}(x)$ and is dominated by $C_1\nu$. Consider only $V_j(x)>0$. Fix a large dimensional $C_{\mathrm p}$. Let $E_j$ consist of points where at most $C_{\mathrm p}\theta^{1-m}$ balls of radius $\theta r$ carry at least $3/4$ of $\nu_{j,x}$. Call these points thin. For measurability use open balls with centers in a fixed countable dense set. For a cover centered elsewhere start at radius $\theta r/2$ and move the centers into that set.

We claim
\begin{equation}\label{pol:3.9}
\sum_{j=0}^Jr_j^2\int_{E_j} S_j^2\,\dd V
\le C C_{\mathrm p}\theta Y_J+
C\sqrt{\delta\mu(X)\nu(X)}+C\delta\mu(X).
\end{equation}

Here $C$ is independent of $\theta,C_{\mathrm p},J$. For $j<J$, Cauchy--Schwarz gives
\[
\sigma_j=S_j-K_jS_{j+1}\ge0,
\qquad
\sum_{j=0}^{J-1}\int\sigma_j\,\dd V
=\int S_0\,\dd V-\int S_J\,\dd V
\le\sqrt{\mu(X)\nu(X)}.
\]

For $x\in E_j$ discard balls disjoint from $B_{2r}(x)$ and let $U$ be the union of the concentric enlargements of the covering balls to radius $3\theta r$. Finer averages move points by less than $2\theta r$ in total. Mass from the original cover thus lies in $U$ immediately before applying $K_j$. Hence
\[
\int_{U^c}K_j(x,z)N_{j+1}(z)\,\dd V_z
\le \tfrac14N_j(x).
\]

Applying Cauchy--Schwarz to $K_j S_{j+1}$ over $U^c$ gives
\[
\tfrac12 S_j(x)\le \sigma_j(x)+
\int_U K_j(x,z)S_{j+1}(z)\,\dd V_z .
\]

Since $n=m+2$, $|U|\le C C_{\mathrm p}\theta^3 r^n$. Using $K_j(x,z)\le Cr^{-n}$ and $\sigma_j\le S_j$, another Cauchy--Schwarz estimate gives
\[
r^2S_j(x)^2
\le 8r^2 S_j(x)\sigma_j(x)
+C C_{\mathrm p}\theta r_{j+1}^2 K_j(S_{j+1}^2)(x).
\]

By \eqref{pol:3.5} and both growth bounds, $r^2 S_j(x)\le C\sqrt\delta$. After integration and summation the first term telescopes through $\sigma_j$ and the second uses mass preservation. Estimate the last level separately by $r_J^2N_J\le C\delta$ to obtain \eqref{pol:3.9}.

\paragraph{Dilations and volume drops}
Fix $K\ge1$ and put
\[
H_j(K)=\{x\mid\nu(B_{8r_j}(x))>K V_j(x)\},
\quad
P_j(K)=\{x\mid\mu(B_{Ar_j}(x))>K V_j(x)\}.
\]

From \eqref{pol:3.5}, \eqref{pol:3.8} and \eqref{pol:3.2},
\begin{equation}\label{pol:3.10}
\begin{aligned}
\sum_{j=0}^J r_j^2\int_{H_j(K)} M_jN_j\,\dd V
&\le \frac{C_\theta}{K}\bigl(Y_J+\delta\mu(X)\bigr),\\
\sum_{j=0}^J r_j^2\int_{P_j(K)} M_jN_j\,\dd V
&\le \frac{C_A}{K}\mu(X).
\end{aligned}
\end{equation}

In the first estimate, replace $N_j(x)$ by $K^{-1}r_j^{-n}\nu(B_{8r_j}(x))$ and expand $M_j=L_j\mu$. Mass and support give the upper bound $K^{-1}\sum_jr_j^{-m}\int\nu(B_{10r_j}(z))\,\dd\mu(z)$. For the second use the analogous calculation with two $\mu$ factors.

Also set
\[
\mathcal D_j(x)=
\frac{1}{V_j(x)}\int D_y(r_j)\,\dd\nu_{j,x}(y)
\]
with value zero for $V_j=0$. By \eqref{pol:3.4} and mass preservation,
\begin{equation}\label{pol:3.11}
\sum_{j=0}^J\int N_j\mathcal D_j\,\dd V
=\int\sum_{j=0}^J D_y(r_j)\,\dd\nu(y)\le C_L\delta\nu(X).
\end{equation}

For later selection, $M_j(x)\le C K r_j^{-n}V_j(x)$ off $P_j(K)$. Thus for every $\eta>0$,
\begin{equation}\label{pol:3.12}
\sum_{j=0}^Jr_j^2
\int_{\{x\notin P_j(K),\ \mathcal D_j(x)r_j^m>\eta V_j(x)\}}
M_jN_j\,\dd V
\le \frac{C_L K\delta}{\eta}\nu(X).
\end{equation}

\paragraph{Directions away from thin points}
Suppose $x\notin E_j$ and $V=V_j(x)>0$. Set $D=\mathcal D_j(x)$ and $r=r_j$. Retain points where $D_y(r)\le 8D$, of mass at least $7V/8$ for $\nu_{j,x}$, taking $D_y(r)=0$ if $D=0$. A maximal $\theta r/2$ separated subset has more than $C_{\mathrm p}\theta^{1-m}$ points, since otherwise $x\in E_j$. Fixing $C_{\mathrm p}$ large and then $\delta$ small for fixed $\theta$, \eqref{t:poisson} and \eqref{pol:1.4} give $m$ harmonic functions $h=(h_1,\ldots,h_m)$ on $B_{Ar}(x)$ with
\begin{equation}\label{pol:3.13}
\fint_{B_{Ar}(x)} \dd h\,\dd h^*\,\dd V=I,\qquad
\sup_{B_{Ar}(x)}|\dd h|\le C_\theta,\qquad
\mathcal A(h)(B_{Ar}(x))\le C_\theta D r^m .
\end{equation}

Project each $w_i$ using the mean gradient inner product. With $B=B_{Ar}(x)$ set
\[
b_{ia}=\fint_B\langle\nabla w_i,\nabla h_a\rangle\,\dd V,\qquad
T_i=w_i-\sum_{a=1}^m b_{ia}h_a,\qquad
t_i^2=\fint_B|\nabla T_i|^2\,\dd V .
\]

When $t_i>0$, $(h_1,\ldots,h_m,T_i/t_i)$ is a normalized $(n-1)$-tuple. Choose any retained $y_0$. Then $y_0\in B_{2r}(x)\subset B_{c_*Ar}(x)$ and $D^*_{y_0}(Ar)\le 8D$. By $V\le C_1\nu(B_{2r}(x))$, \eqref{pol:3.1} and positivity,
\[
t_i^2 V\le C t_i^2\bigl(\mathcal A(h)(B)+ D r^m\bigr)+C\mathcal A(T_i)(B).
\]

This holds also for $t_i=0$. Sum before estimating the right side. Orthogonality and positivity give
\[
\begin{aligned}
 \sum_i(t_i^2+|b_i|^2)&=\fint_B |\dd w|^2\,\dd V\le L_0^2,\\
 \sum_i\mathcal A(T_i)(B)&\le 2\mu(B)+2\sum_i |b_i|^2\mathcal A(h)(B).
\end{aligned}
\]
Consequently $V\sum_i t_i^2\le C_\theta(\mu(B)+Dr^m)$ independently of the number of components. Apply subharmonic mean value to $|\nabla T_i|^2$, then \eqref{t:potential}, to get
\begin{equation}\label{pol:3.14}
\sup_{y\in B_{8r}(x)}
\int_{B_{2r}(x)}d(y,z)^{-m}\,\dd\mathcal A(T)(z)
\le C\sum_i t_i^2
\le C_\theta\frac{\mu(B)+D r^m}{V}.
\end{equation}

Here $B_{2r}(x)\subset B_{10r}(y)$ and the required dilations lie in $B_{Ar/2}(x)$. Also on $B_{2r}(x)$,
\begin{equation}\label{pol:3.15}
\mu\le C\mathcal A(h)+2\mathcal A(T).
\end{equation}

Equation \eqref{pol:3.13} controls the mass of the first term and \eqref{pol:3.14} the potential of the second.

\paragraph{Truncation and absorption}
Set $T_j^*=\{V_j>0\}\setminus(E_j\cup H_j(K))$ and rewrite its contribution using the $\mu$ variable as
\[
a_j(z)=r_j^2\int_{T_j^*}L_j(x,z)N_j(x)\,\dd V_x,\qquad
r_j^2\int_{T_j^*}M_jN_j\,\dd V=\int a_j\,\dd\mu.
\]

By \eqref{pol:3.5} and mass preservation,
\[
0\le a_j(z)\le C r_j^{-m}\nu(B_{4r_j}(z))\le C\delta .
\]

For a truncation height $H\ge\max(1,C\delta)$ put
\[
Q_j(z)=\min\left\{H,\sum_{k=j}^J a_k(z)\right\},\qquad Q_{J+1}=0 .
\]

Since $a_j\le H$, $Q_j-Q_{j+1}\ge a_j(1-Q_{j+1}/H)$. Integrating and summing gives
\begin{equation}\label{pol:3.16}
\sum_{j=0}^J\int a_j\,\dd\mu
\le H\mu(X)+\frac1H\sum_{j=0}^J\int a_jQ_{j+1}\,\dd\mu .
\end{equation}

For $x\in T_j^*$ and $z\in B_{2r}(x)$, geometric summation gives
\[
Q_{j+1}(z)\le C\int_{B_{8r}(x)}d(y,z)^{-m}\,\dd\nu(y).
\]

Here $B_{4r_k}(z)\subset B_{8r}(x)$ for all $k>j$. In \eqref{pol:3.15} use $Q_{j+1}\le H$ on the first term and this potential bound with interchanged integrals on the second. By \eqref{pol:3.13}, \eqref{pol:3.14} and $\nu(B_{8r}(x))\le KV$,
\begin{equation}\label{pol:3.17}
\int_{B_{2r}(x)}Q_{j+1}\,\dd\mu
\le C_\theta H D r^m
 + C_\theta K\bigl(\mu(B_{Ar}(x))+D r^m\bigr).
\end{equation}

The auxiliary $h,T$ are chosen at fixed $j,x$ and drop out of
\eqref{pol:3.17}, avoiding any measurable selection.

Expand $a_j$, use $L_j(x,z)\le C r^{-n}\mathbf{1}_{B_{2r}(x)}(z)$ and insert \eqref{pol:3.17} into \eqref{pol:3.16} to obtain
\begin{equation}\label{pol:3.18}
\begin{aligned}
\sum_{j=0}^J\int a_j\,\dd\mu
&\le H\mu(X)+C_\theta(1+K/H)
\sum_{j=0}^J\int N_j\mathcal D_j\,\dd V\\
&\quad+\frac{C_\theta K}{H}
\sum_{j=0}^J r_j^{-m}\int N_j(x)\mu(B_{Ar_j}(x))\,\dd V_x\\
&\le H\mu(X)+C_\theta(1+K/H)\delta\nu(X)
+\frac{C_{A,\theta}K}{H}\bigl(Y_J+\delta\mu(X)\bigr).
\end{aligned}
\end{equation}

The last bound uses \eqref{pol:3.11} and the support of $N_j=L_j\nu$ followed by \eqref{pol:3.8} at radius $(A+2)r_j$.

We combine \eqref{pol:3.9}, the first bound of \eqref{pol:3.10}
and \eqref{pol:3.18}. With $A,L,\kappa_0,C_{\mathrm p}$ fixed,
we choose $\theta$ small, then $K$ large and then $H$ large, making
each of the corresponding coefficients of $Y_J$ less than $1/8$.
We finally take $\delta$ small enough for the local constructions.
Absorbing these terms on the left and using
$2\sqrt{\delta\mu(X)\nu(X)}\le\mu(X)+\delta\nu(X)$ gives
\[
Y_J\le C\bigl(\mu(X)+\delta\nu(X)\bigr)
\]
uniformly in $J$. The left side of \eqref{pol:3.7} increases with $J$. For $0<d(y,z)<r_0/4$ the largest $j$ with $d(y,z)<r_j/4$ satisfies $r_j\le4d(y,z)/\theta$. Both measures are atomless. Monotone convergence with $\kappa=\theta\kappa_0/4$ proves \eqref{pol:3.3} under the stated conditions.

\paragraph{Removing the normalization}
We prove that for a dimensional $C$ and $c_0=1/64$, every sufficiently small interior ball $B_t(x)$ and every harmonic $n$-tuple $u$ with mean Gram matrix $I$ satisfy
\begin{equation}\label{pol:4.1}
\int_{B_{c_0t}(x)}R\,\dd V\le C\mathcal A(u)(B_t(x)).
\end{equation}

The full $n$-tuple in \eqref{pol:4.1} is auxiliary.
We take the supremum over balls and normalized harmonic
tuples together. This permits us to work with a tuple
whose ratio is close to the supremum without choosing
an energy minimizer. At this stage the scalar mass
bound in \eqref{t:growth} remains to be proved.

\paragraph{Extremal ratio and testing measures}
Fix $\rho<\rho_1<1$ and $U=B_{\rho_1}(p)$, taking $\rho\ge1/2$ as needed. On each fixed manifold let $M$ be the larger of one and the supremum of the ratio of the two integrals in \eqref{pol:4.1} over $B_t(x)\subset U$, $t\le t_0$, with $t_0$ fixed small enough for the prescribed outer dilations. Zero energy gives a parallel frame, hence zero scalar curvature, and such pairs are omitted. To verify finiteness on each manifold, we rescale to unit size. Where $G_u\ge I/2$ the directional Ricci terms control scalar curvature. Elsewhere the rescaled scalar curvature is at most $Ct^2(\sup_{\overline U}R)|G_u-I|^2$, and \eqref{pol:1.5} applies.

If the bound fails uniformly, take a sequence with $\delta\to0$, $M\to\infty$ and a ball with ratio at least $M/2$ in each manifold. Use this ball as $B_1(o)$, rescaling the tuple by length as well. All measures below are in these units. On $B_1(o)$ set
\begin{equation}\label{pol:4.2}
\dd\lambda_M=M^{-1}R\,\dd V,\qquad
\nu=\mathbf{1}_{B_{c_0}(o)}\lambda_M,\qquad
V=\nu(B_1(o)),\qquad
0<\mathcal A(u)(B_1)\le 2V .
\end{equation}

The measure $\lambda_M$ is unrelated to the original lower bound parameter. By definition of $M$ and the full test in \eqref{pol:1.4},
\begin{equation}\label{pol:4.3}
V\le C\delta,\qquad
\lambda_M(B_s(y))\le C\delta s^m
\quad (y\in B_{1/2}(o),\ 0<s\le c_0/4).
\end{equation}

For the latter use a test on $B_{s/c_0}(y)$. At larger fixed scales the bound on $V$ suffices for $\nu$.

To verify \eqref{pol:3.1}, take a normalized harmonic $(n-1)$-tuple $v$ on $B_t(x)$ and use the replacement $H_y$ of \eqref{t:poisson} at scale $t$. If the normalized energy plus volume drop is below the completion threshold, complete on $B_{\beta t}(x)$, normalize by the inverse square root of the mean Gram matrix and use $M$ to get
\begin{equation}\label{pol:4.4}
\lambda_M(B_{c_*t}(x))
\le C_*\big(\mathcal A(v)(B_t(x))+t^m D_y^*(t)\big),
\qquad c_*=\beta c_0 .
\end{equation}

Choose $L_*$ sufficiently large and any $y\in B_{c_*t}(x)$. Above threshold use \eqref{pol:4.3}. We require \eqref{pol:4.4} only on small interior balls. Energy comparison follows from positivity of the energy form and the lower mean Gram bound. Hence \eqref{pol:3.3} applies to submeasures of $\lambda_M$ of the prescribed support with constants independent of $M$. In particular, in the rescaled unit ball all testing balls for the conditional argument are subballs of the selected ball, so their original radii are at most $t_0$.

\paragraph{A scale with separated points}
For $X=B_{1/4}(o)$ and $\mu=\mathcal A(u)|_X$, \eqref{pol:4.2} gives $\mu(X)\le2V$. By \eqref{pol:1.5} the gradient is bounded on $2X$. Where $G_u\ge I/4$ the directional Ricci terms dominate $R/4$, so
\[
\nu\{G_u\ge I/4\}\le C V/M .
\]

Fix $r_{\rm top}=\kappa_0/4$ as above. For $y\in B_{c_0}(o)$, $F_{r_{\rm top}/4}(G_u)$ tends uniformly to $I$ by \eqref{pol:1.5} and the volume bound. At points with least eigenvalue below $1/4$, take the largest $s_y\le r_{\rm top}/4$ where $F_{s_y}(G_u)$ has least eigenvalue $1/2$. Test \eqref{pol:1.1} in this eigendirection to get
\[
\int_{s_y}^{r_{\rm top}/4} t^{-m}\mu(B_t(y))\,\frac{\dd t}{t}\ge c_n>0 .
\]

For dyadic $r=2^{-l}r_{\rm top}$, $l\ge0$, set $q_r(y)=\mathbf{1}_{\{F_{r/4}(G_u)\ge I/2\}}$. Use the right endpoint on each dyadic interval meeting $(s_y,r_{\rm top}/4]$ and integrate against $\nu$ to obtain
\begin{equation}\label{pol:4.5}
\sum_r r^{-m}\int q_r(y)\mu(B_{r/4}(y))\,\dd\nu(y)\ge c'_n V .
\end{equation}

The lower bound is independent of how the levels are grouped.
We retain finitely many levels carrying at least half of this bound.
Grouping $l$ by residue class modulo $N$, we apply the finite averaging
operators separately to each class with $\theta=2^{-N}$. By \eqref{pol:3.6} and \eqref{pol:3.7}, the sum over classes of
\[
\sum_jr_j^2\int M_j(x)\,L_j(q_{r_j}\nu)(x)\,\dd V_x
\]
is at least $c''_n V$. The unweighted $Y_J$ in each class is at most $CV$ independently of $N$. Three exceptional sets account for at most
\[
 CN(\theta+\sqrt\delta)V+C_ANV/K+C_LNK\sqrt\delta V.
\]
The first term bounds the contribution from thin points by \eqref{pol:3.9}.
The second bound in \eqref{pol:3.10} gives the next term for points with
$\mu(B_{Ar_j}(x))>K V_j(x)$. Among the remaining points,
those with $\mathcal D_j(x)r_j^m>\sqrt\delta V_j(x)$ contribute at most
the last term by \eqref{pol:3.12}.

Since $N2^{-N}\to0$, we can choose $N$ large, then $K$ large, and finally
$\delta$ small along the sequence so that the sum is less than $c''_nV$.
Some level therefore contains a point $x$ outside all three exceptional sets
with positive contribution. Writing $r=r_j$, $V_*=V_j(x)$ and $B=B_{Ar}(x)$, we have
\begin{equation}\label{pol:4.6}
0<V_*\le C\delta r^m,\qquad
\mu(B)\le K V_*,\qquad
\mathcal D_j(x)r^m\le\sqrt\delta V_* .
\end{equation}

This point is not thin and there is $y\in B_{2r}(x)$ with $F_{r/4}(G_u)(y)\ge I/2$. By inclusion the mean of $G_u$ on $B$ dominates $[2(4A)^n]^{-1}I$. By \eqref{pol:3.13} we have $m$ harmonic functions $h$ with
\begin{equation}\label{pol:4.7}
\fint_B G_h=I,\qquad \sup_B|\dd h|\le C_\theta,\qquad
\mathcal A(h)(B)\le C_\theta\sqrt\delta V_* .
\end{equation}

\paragraph{Comparison in the complementary directions}
Use the averaged gradient inner product on $B$. The components of $u$ span an $n$-dimensional space and the coefficients of unit combinations are bounded by the lower Gram bound. Orthogonality to the $m=n-2$ components of $h$ leaves at least two dimensions. Take two orthonormal combinations $v',v''$. Then $W=(h,v',v'')$ has mean Gram matrix $I$ and $\mathcal A(W)(B)\le C_{\theta,K}V_*$. By \eqref{pol:4.6} the normalized energy tends to zero, so \eqref{pol:2.1} applies on $B$. The sum $\sigma_m(G_W^{1/2})$ of all products of $m$ singular values dominates $|\dd h_1\wedge\cdots\wedge \dd h_m|$ by the exterior power norm.

Let $\nu_*=\nu_{j,x}/C_1$ with $C_1\ge1$ from \eqref{pol:3.5}. Then $\nu_*\le\nu$ has support in $\overline B_{2r}(x)$ and mass $V_*/C_1$. By the weighted estimate and $A/8>2$,
\begin{equation}\label{pol:4.8}
\nu_*\{G_h\ge I/4\}\le C_{\theta,K} M^{-1}V_* .
\end{equation}

Conversely take $X'=B_{Ar/2}(x)$. With $\theta$ fixed, choose
$0<\gamma<\min(1,\kappa A/4)$ using the constant of \eqref{pol:3.3}
for the gradient bound of $h$. By \eqref{pol:4.7}, \eqref{pol:1.5} and
\eqref{pol:4.6}, for all $z\in\overline B_{2r}(x)$ we have
\[
 \varepsilon_B=(Ar)^{-m}\mathcal A(h)(B)\le C_\theta\delta^{3/2},
 \quad |F_{\gamma r}(G_h)(z)-I|\le
 C(A/\gamma)^{n/2}\sqrt{\varepsilon_B}+C\delta .
\]
Thus the average tends to $I$ uniformly in the selected scale.
At each point where $G_h(z)\not\ge I/4$ use the least eigendirection
and \eqref{pol:1.1} to get
\[
c_n\le\int_{B_{\gamma r}(z)}d(z,\cdot)^{-m}\,\dd\mathcal A(h).
\]

Here $2X'=B$ and $\overline B_{2r}(x)$ lies in the quarter ball of
$X'$ since $A>16$. The integration radius $\gamma r$ is below
$\kappa Ar/2$ and the integration balls lie in $X'$. Integrate against
$\nu_*\le\lambda_M$ and use \eqref{pol:3.3} with
$\mu'=\mathcal A(h)|_{X'}$, followed by \eqref{pol:4.7}, to get
\[
\nu_*\{G_h\not\ge I/4\}\le C_\theta(\sqrt\delta+\delta)V_* .
\]

Add \eqref{pol:4.8} and divide by $V_*>0$ to obtain $1/C_1\le C_{\theta,K}(M^{-1}+\sqrt\delta+\delta)$, a contradiction. This proves \eqref{pol:4.1}.

\paragraph{Curvature bounds on interior balls}
On small interior balls we may now remove $M^{-1}$ in \eqref{pol:4.3} and \eqref{pol:4.4} by increasing the constant by a fixed factor. Thus
\begin{equation}\label{pol:4.9}
\int_{B_t(x)} R\,\dd V\le C\delta t^m,\qquad
\int_{B_{c_*t}(x)}R\,\dd V
\le C\big(\mathcal A(v)(B_t(x))+t^m D_y^*(t)\big) .
\end{equation}

The second bound holds for any harmonic $(n-1)$-tuple with a fixed positive lower mean Gram bound by normalization. One may take $y\in B_{c_*t}(x)$ or in any fixed dilation of $B_t(x)$ by enlarging $L_*$ for \eqref{t:poisson}. This proves \eqref{t:growth}. To obtain \eqref{t:complete}, apply the same completion to the given $H$ on $\Omega$, with $B/2$ as unit, normalizing $v$ there. Its normalized energy contribution is bounded by $C_\sigma B^{-m}\mathcal A(v)(B_B)$ and the contribution of $H$ by $C B^{-m}D_H$. Below threshold use \eqref{pol:4.1} on the completed ball. Above it use scalar growth. Choose $c_*B/2>K$.

Finally, \eqref{pol:4.9} verifies the growth bound and
\eqref{pol:3.1} for every submeasure of $R\,\dd V$ with the prescribed
support. For radii above the fixed small range, cover $B_{1/4}(p)$
by a bounded number of admissible balls to get $\nu(X)\le C\delta$,
which suffices for growth at these radii. With $\kappa_0$ chosen as
above, \eqref{pol:3.3} proves \eqref{t:mixed}. If an intermediate
smallness threshold $\delta_1>0$ is reduced during the argument,
the range $\delta_1\le\delta\le\delta_0$ already satisfies the estimate
by \eqref{pol:3.2}, since $C\nu(X)\le (C/\delta_1)\delta\nu(X)$.
\end{proof}

\subsection{Energy estimates for harmonic maps}
We now return to the given harmonic map. The estimate
\eqref{t:directional} has a factor $\tau^{-1}$ and retains
the directional Ricci term. For the weighted covering in
Section~\ref{d:section} we need \eqref{t:hbad}, which
eliminates that term at the cost of a factor $\tau^{-2}$.

\begin{proposition}\label{t:dirprop}
Let $v:B_\rho\to\R^k$, $1\le k\le n$, be harmonic with $|\dd v|\le L_0$, and put $P=\Ric+\lambda g$, $G_v=\dd v\,\dd v^*$ and
\[
 E_P(v)=|\nabla^2v|^2+\tr(\dd v\,P\,\dd v^*),\qquad
 \dd\Sigma=(R+n\lambda)\dd V.
\]
Under the geometric and mean Gram hypotheses of Theorem~\ref{t:transfer} with $v$ in place of $u$, there are $b_0,c_0,C>0$ depending only on $n,L_0$ such that for $0<\tau<1/2$ and $\delta\le c_0\tau$,
\begin{equation}\label{t:directional}
 \Sigma\big(B_{b_0\rho}\cap\{\|G_v-I\|_{\rm op}>\tau\}\big)
 \le\frac C\tau\int_{B_\rho}(E_P(v)+\lambda)\,\dd V .
\end{equation}
\end{proposition}
\begin{proof}
First let $\rho=1$ and $\Ric\ge0$ on $B_2$. Fix $X=B_{1/4}$ and $a<\min(1/16,\kappa/4,r_0)$. For $w=\xi\cdot v$, $|\xi|=1$, and $y\in B_{1/32}$, the mean Gram condition and \eqref{t:growth} give $|\mathcal F_a(y)-1|\le C_a\delta$. Thus \eqref{t:averages} gives $f(y)\le1+C\delta$. On $K_\xi=B_{1/32}\cap\{f<1-\tau/2\}$ it also gives
\[
 \frac\tau4\le\mathcal F_a(y)-f(y)
 \le\frac1{m\omega_n}\int_{B_a(y)} d(y,z)^{-m}\dd\mathcal A(w)(z).
\]
Integrating against $\nu=\mathbf1_{K_\xi}R\,\dd V$ and using \eqref{t:mixed} gives $\tau\nu(X)\le C(\mathcal A(w)(X)+\delta\nu(X))$. Choose $c_0$ small enough for absorption. For any symmetric matrix $M$, $\|M\|_{\rm op}\le2\max_{\xi\in\mathcal N}|\xi^t M\xi|$ on a finite $1/4$-net $\mathcal N$ of the unit sphere. The pointwise upper bound excludes the upper deviation, so summing proves the assertion.

For a general lower bound first take unit scale. On $|t|\le2$ set
\[
 \theta=\sqrt{2\lambda}\,t,\qquad f(t)=\cos\theta,\qquad
 \widehat g=\dd t^2+f^2g .
\]
For the extension to $\R$ we take
$f(t)=1+\chi(t)(\cos(\sqrt{2\lambda}\,t)-1)$, where $0\le\chi\le1$
is smooth, equal to one on $[-2,2]$ and supported in $(-3,3)$. Thus
$1-C\lambda\le f\le1$ and $|f'|+|f''|\le C\lambda$.
The product is complete. The global bound $\Ric\ge-\lambda g$ on the base
and the warped product identities
\[
 \widehat{\Ric}_{tt}=-nf''/f,\qquad
 \widehat{\Ric}|_{TM}=\Ric-\big(ff''+(n-1)(f')^2\big)g
\]
give $\widehat{\Ric}\ge-C(n)\lambda\widehat g$ everywhere, including the
transition region, since the mixed terms vanish. On $|t|\le2$ we obtain
\begin{equation}\label{pol:lift}
\begin{aligned}
 \widehat{\Ric}_{tt}&=2n\lambda,\qquad \widehat{\Ric}_{tX}=0,\\
 \widehat{\Ric}|_{TM}&=\Ric+2\lambda(1-n\sin^2\theta)g,\\
 f^2\widehat R&=R+4n\lambda-2n(n+1)\lambda\sin^2\theta .
\end{aligned}
\end{equation}
Thus on this strip, for small $\delta$, we have $\widehat{\Ric}\ge0$, $0\le R+n\lambda\le\widehat R\le C(R^++\lambda)$ and $\dd\widehat V=f^n\dd t\,\dd V$. Comparison with the constant curvature model gives $|B_s|\ge(1-C\delta)\omega_n s^n$ for $0<s\le1$. The warped ball $\widehat B_{1/2}$ contains the product ball of radius $1/2$ and projects into $B_{3/4}$. Integrating the volume bound on the product slices gives volume ratio at least $1-C\delta$ in dimension $n+1$. The lift $\widehat v(t,x)=v(x)$ is harmonic, with Gram matrix $f^{-2}G_v$. Its mean square Gram error is at most $C\delta^2$. Its mixed Hessian is $-(f'/f)\dd v$, and its tangential Hessian is the original Hessian. Thus
\[
 |\widehat\nabla^2\widehat v|^2+
 \sum_j\widehat{\Ric}(\widehat\nabla v^j,\widehat\nabla v^j)
 \le C(E_P(v)+\lambda).
\]
For $\delta\le c_0\tau$ a deviation larger than $\tau$ on the base gives a deviation larger than $\tau/2$ upstairs. Apply the preceding estimate on $\widehat B_{1/2}$, then integrate on a fixed cylinder $(-b_0,b_0)\times B_{b_0}$ inside its conclusion. The lower bound $\widehat R\ge R+n\lambda$ proves \eqref{t:directional} after restoring scale. Here $b_0$ is fixed with $\sqrt2 b_0$ smaller than the inner radius upstairs. The same comparison applies to the cylinder over any measurable subset of the base bad set.
\end{proof}

\paragraph{Removing the directional Ricci term}
For the sharper comparison in Theorem~\ref{t:transfer} we prove, on a possibly smaller fixed ball and for the same range of $\tau$ with a smaller $c_0$,
\begin{equation}\label{t:hbad}
 \Sigma\big(B_{b_0\rho}\cap\{\|G_v-I\|_{\rm op}>\tau\}\big)
 \le\frac C{\tau^2}\int_{B_\rho}(|\nabla^2v|^2+\lambda)\,\dd V .
\end{equation}
By the lifting argument just given, including its Hessian bound, it suffices to treat a scalar harmonic function $w$ under nonnegative Ricci curvature in unit scale. Put $E_w=\int_{B_1}|\nabla^2w|^2\dd V$, $f=|\dd w|^2$, $\mu=\mathcal A(w)$,
\[
 O=B_{1/2}\cap\{f<1-\tau/2\},\quad q=(1-\tau/4-f)_+,\quad
 K=B_{1/32}\cap\{f<1-\tau\}.
\]
Since the mean of $f$ on $B_{1/2}$ is at least $1-\tau/4$, Poincar\'e gives $\int_{B_{1/2}}q^2\dd V\le CE_w$. Test $\Delta f\,\dd V=2\dd\mu$ against $\chi^2 q$ with $\chi$ supported in $B_{1/2}$ and equal to one on $B_{1/4}$. Then
\[
 2\int\chi^2q\,\dd\mu
 =\int_{\{q>0\}}\chi^2|\nabla f|^2\dd V
 -2\int\chi q\langle\nabla\chi,\nabla f\rangle\dd V\le CE_w,
 \qquad \mu(O\cap B_{1/4})\le CE_w/\tau .
\]
Choose $d_*>0$ small enough that \eqref{t:growth} applies up to
radius $20d_*$. For $y\in K$, the distance $d_y=d(y,O^c)$ is at most
$d_*$ provided $\delta/\tau$ is sufficiently small, since otherwise $\int_{B_1}(f-1)^2\dd V\ge c_n\tau^2 d_*^n$. We can thus select disjoint $B_{\gamma d_i/5}(y_i)$, $d_i=d_{y_i}$, whose fivefold dilates $U_i$ cover $K$, with fixed $\gamma<1/20$. Then $X_i=B_{d_i/2}(y_i)\subset O\cap B_{1/4}$ have bounded overlap since $d(z,O^c)$ is comparable to $d_i$ on $X_i$.

If $\int_{B_{4d_i}(y_i)}|\nabla^2 w|^2\dd V>\alpha d_i^m$, select a second disjoint family among these larger balls. Their fivefold dilates cover the corresponding $U_i$, so \eqref{t:growth} bounds the scalar mass of the union by $C\delta E_w/\alpha$. For the other indices choose $x_i\in O^c$ at distance $d_i$ from $y_i$. By \eqref{t:averages}, $\mathcal F_{d_i}(x_i)\ge1-\tau/2-C\delta$. Fix $0<\sigma<\min(1/8,\kappa/2)$. Comparing the two ball averages to the average on $B_{2d_i}(y_i)$ by Poincar\'e gives, for $z\in U_i$,
\[
 \mathcal F_{\sigma d_i}(z)\ge1-\tau/2-C_\sigma\sqrt\alpha-C\delta\ge1-3\tau/4.
\]
Here $\alpha=c_\sigma\tau^2$ with $c_\sigma$ small, and then $\delta\le c_0\tau$. On $K\cap U_i$ the difference from $f(z)$ is at least $\tau/4$. Applying \eqref{t:averages} and \eqref{t:mixed} on $X_i$ with
$\nu_i=\mathbf1_{K\cap U_i}R\,\dd V$ gives
$\tau\nu_i(X_i)\le C\mu(X_i)+C\delta\nu_i(X_i)$.
For $c_0$ sufficiently small the last term is absorbed on the left.
Bounded overlap now gives
\[
 \sum_i\nu_i(X_i)\le C\tau^{-1}\mu(O\cap B_{1/4})\le CE_w/\tau^2 .
\] The finite net argument with threshold $\tau/2$ proves \eqref{t:hbad}.

\subsection{Comparison for the prescribed map}
\begin{proof}[Proof of Theorem~\ref{t:transfer}]
For harmonic $u$ the one-sided estimate $G\le(1+C\delta)I$ from \eqref{t:averages} in the nonnegative case is used only on a fixed inner ball. For a general lower bound the cylinder argument transfers \eqref{t:hbad} to the base. Choose $\tau$ so that $|1-F|\le C\tau\le\varepsilon$ on $\{\|G-I\|_{\rm op}\le\tau\}$, then take $\delta\le c_0\tau$. Since $|1-F|\le C$ by the gradient bound, for every measurable $E\subset B_{b\rho}$ with $b\le b_0$ we obtain
\begin{equation}\label{pol:subset}
\begin{aligned}
 \Sigma\big(E\cap\{\|G-I\|_{\rm op}>\tau\}\big)
 &\le C\tau^{-2}\int_{B_\rho}(|\nabla^2u|^2+\lambda)\,\dd V,\\
 \int_E |1-F|\,\dd\Sigma
 &\le \varepsilon\Sigma(E)+C_\varepsilon\int_{B_\rho}(|\nabla^2u|^2+\lambda)\,\dd V .
\end{aligned}
\end{equation}
The first line retains the intersection with the bad set. Only its energy constant incurs the cylinder length loss. Set $E=B_{b\rho}$ and use positivity to enlarge the first term on the right of the second line to $B_{2b\rho}$. This proves \eqref{t:deficit}.

For \eqref{t:fixed} we work at unit scale with $\Ric\ge0$ on $B_2$
and $\Ric\ge-C_{\mathrm{Ric}}g$ globally, where $C_{\mathrm{Ric}}$ depends only on the dimension.
In Lemma~\ref{ap:lemma} we thus take $C_*=C_{\mathrm{Ric}}$. Put $E_0=\int_{B_1}|\nabla^2u|^2\dd V$. If $E_0$ exceeds a fixed positive threshold the result follows from \eqref{t:growth}. Otherwise take the componentwise harmonic replacement $h$ with $w=u-h\in W^{1,2}_0(B_{1/2})$. We have
\begin{equation}\label{t:replacement}
 \int_{B_{1/2}}|\dd w|^2\dd V+
 \int_{B_{1/3}}(|\nabla^2w|^2+|\nabla^2h|^2)\dd V\le CE_0 .
\end{equation}
Testing $\Delta w=\Delta u$ against $w$ and applying the Dirichlet
Poincar\'e inequality gives the first bound. In the integrated Bochner formula with an interior cutoff $\chi^2$, integrate the term containing $\nabla\Delta w$ by parts. The two cutoff errors are at most
\[
 \tfrac12\int\chi^2|\nabla^2w|^2\dd V+
 C\int(\chi^2|\Delta u|^2+|\dd\chi|^2|\dd w|^2)\dd V .
\]
This proves \eqref{t:replacement}. Energy minimization and subharmonic mean value give $|\dd h|\le C$ on $B_{1/3}$. Using the original mean square Gram hypothesis for $u$ and $G_h-G=-\dd w\,\dd h^*-\dd u\,\dd w^*$ gives
\[
 \|G_h-I\|_{L^2(B_{1/3})}
 \le \|G-I\|_{L^2(B_1)}+C\|\dd w\|_{L^2(B_{1/2})}
 \le C(\delta+\sqrt{E_0}).
\]
We now take $B_{1/3}$ as the unit ball for $h$. Its volume
deficit is at most $\delta$ by comparison. The quantity
$C(\delta+\sqrt{E_0})$ bounds the root mean square Gram error for $h$.
The preceding gradient bounds for $h$ and $w$ determine
the inner fraction $b_0$ of \eqref{t:hbad}. In the
original units choose
\[
 0<b<\rho'<\rho<\min\{b_0/3,1/24\}.
\]
These radii fix the constants of Lemma~\ref{ap:lemma}. Write
$C_{\rm p}$ for its coefficient of $(\tau+\delta)V$. Choose
$0<\tau<1/8$ within its range, then $\delta$ and the threshold
$E_*$ for $E_0$ so small that
\[
 C_{\rm p}(\tau+\delta)<1/(8m),\qquad
 C(\delta+\sqrt{E_*})\le c_0\tau .
\]
Here $c_0$ may be decreased by a fixed factor. On $B_\rho$ use
\eqref{t:averages} on fixed-radius balls inside $B_{1/3}$ for each
unit combination of $h$. Its normalized average squared gradient
differs from one by at most $C'(\delta+\sqrt{E_0})$, so
$G_h\le(1+\tau)I$. By \eqref{t:hbad} the part of $B_\rho$ where
$G_h\not\ge(1-\tau)I$ has scalar mass at most $C_\tau E_0$.

At any other point with $\lambda_{\min}(G)<1/4$ take a unit $\xi$ with $|\dd u^*\xi|<1/2$. Then
\[
 |\langle\dd w^*\xi,\dd h^*\xi\rangle|
 \ge1-\tau-\tfrac12\sqrt{1+\tau}\ge\tfrac14.
\]
Since $\|\xi\|_1^2\le m$, some pair $i,j$ and one of the two signs
satisfy $\pm\langle\nabla h^i,\nabla w^j\rangle\ge1/(4m)$.
For each such choice restrict $R\,\dd V$ to the corresponding set
inside $B_b$, retaining $G_h\ge(1-\tau)I$. By continuity this last
condition persists on the support, which lies in
$\overline B_b\subset B_{\rho'}$. Apply Lemma~\ref{ap:lemma} with
the scalar component $w^j$. For the mass $V$ of this restriction,
\eqref{ap:E} gives
\[
 V/(4m)\le C\sqrt{E_0V}+CE_0+C_{\rm p}(\tau+\delta)V.
\]
Here \eqref{t:replacement} gives $E\le CE_0$, including the
$|\dd w^j|^2$ term. Our choice of $\tau,\delta$ allows us to absorb
the last term on the left, and Young's inequality yields $V\le CE_0$. Summing over the $2m^2$ choices
and adding the exceptional mass for $G_h$ bounds the scalar mass of
$\{\lambda_{\min}(G)<1/4\}\cap B_b$ by $CE_0$. On the complement
$F\ge4^{-m}$, which proves \eqref{t:fixed}.

For the general lower bound use \eqref{pol:lift} on $\widehat B_{1/2}$ with the extra component needed to keep codimension two. We have
\[
 \widehat u=\left(u,\int_0^t f(s)^{-n}\dd s\right),\quad
 G_{\widehat u}=\operatorname{diag}(f^{-2}G,f^{-2n}),\quad
 \widehat F=f^{-2m-2n}F.
\]
The added component is harmonic. The gradient is bounded, the root mean square Gram error is at most $C\delta$ and $|\widehat\nabla^2\widehat u|^2\le C(|\nabla^2u|^2+\lambda)$ since $|f'|\le C\lambda$. Taking $1/2$ as length unit upstairs puts the doubled ball
$\widehat B_1$ inside the strip of nonnegative Ricci curvature.
The global lower bound becomes $-C(n)\lambda/4$ in these units,
so the choice of $C_*$ in Lemma~\ref{ap:lemma} is uniform.
We apply the preceding case to $\widehat u$ with its values rescaled
by the same factor as lengths. In the original units upstairs, choose
$b$ so that $\sqrt2 b$ is less than the resulting inner radius.
The cylinder $(-b,b)\times B_b$ lies in the inner ball and contributes
at least $c b\int_{B_b}R^+\,\dd V$ to its scalar curvature integral.
On the right we integrate instead over $(-1/2,1/2)\times B_{3/4}$
and use \eqref{pol:lift} and $F\lambda\le C\lambda$.
Restoring the initial scale proves \eqref{t:fixed}.
\end{proof}

\section{The sharp volume--curvature product bound}\label{k:packing}
On the spheres of Theorem~\ref{b:sharp}, a single unit ball contains the whole
manifold, and its total scalar curvature grows like the reciprocal of its volume.
The matching upper bound requires us to compare volume and scalar curvature on the
same ball even when, in the limit, the two measures concentrate on sets of different
dimensions. We shall follow both measures through successive rescalings, using
Theorem~\ref{g:local} at fixed positive volume ratio and
\eqref{t:directional} for harmonic projections on almost Euclidean balls.

\begin{theorem}\label{k:sharp}
On a complete smooth $n$-manifold without boundary satisfying $\Ric\ge-\Lambda g$,
where $n\ge3$ and $\Lambda\ge0$, every geodesic ball satisfies
\begin{equation}\label{k:129.1}
 |B_r(x)|\int_{B_r(x)}(R+n\Lambda)\,\dd V
 \le C(n,\Lambda)r^{2n-2},\qquad 0<r\le1 .
\end{equation}
In particular, the optimal upper bound for the integral of $R^+$ over unit balls of
volume at least $v$ satisfies
\begin{equation}\label{k:129.2}
 c_n v^{-1}\le C_*(n,\Lambda,v)\le C(n,\Lambda)v^{-1}
 \qquad(0<v\le v_n).
\end{equation}
\end{theorem}

The proof proceeds by contradiction. We first obtain a normalized limit in which the
curvature measure assigns positive mass to the axis. The subsequent choice of
stopping thresholds depends on the additive constant $C_{\mathrm{end}}$ in the Green flux
estimate \eqref{k:121.1}, which depends only on dimension. With $C_0$ as in
\eqref{k:114.2}, $c_3$ from the packing estimate following \eqref{k:117.1}, and
$C_{\mathrm{cmp}}=2^{n-1}C_0/c$ denoting the comparison constant in the absorption
argument, we choose the parameters in the order
\[
\begin{gathered}
 C_n\tau<\omega_{n-2}/4,\qquad \log(1/c)>C_{\mathrm{end}}+1,\qquad
 \eta |B_6^{n-2}|(C_{\mathrm{end}}+|\log C_0|)<c_3c/2,\\
 K^2>2C_n C_{\mathrm{cmp}},\qquad L\ge L_0(n,\tau,c,\beta,K),\qquad
 0<\xi\ll\min\{\beta/K,1/L\}.
\end{gathered}
\]
Once the dyadic integer $K$ is fixed, the annuli required for the comparison
determine $L$. We then take $\xi$ small enough that all these annuli lie inside the
Green annulus. Although the local estimates in the charts may depend on all these
parameters, $C_{\mathrm{end}}$ is available before we choose the first stopping
threshold.

\subsection{Reduction to a weighted half-space}\label{k:max}
For $n\ge3$ and $\Ric\ge-\Lambda g$, we write the curvature integral and the normalized
volume--curvature product as
\[
 I(B_r(x))=\int_{B_r(x)}(R+n\Lambda)\,\dd V,\quad
 Q(B_r(x))=r^{-2n+2}|B_r(x)|I(B_r(x)).
\]
Suppose that $\sup Q(B_1)=\infty$. We claim that there is a sequence of pointed
manifolds satisfying $\Ric_i\ge-\lambda_i g_i$ with $\lambda_i\to0$ such that, for
$v_i=|B_1(p_i)|$ and $L_i=I_i(B_1(p_i))$, the normalized measures and the product of
the two masses satisfy
\[
 m_i=v_i^{-1}\,\dd V_i,\qquad
 \sigma_i=L_i^{-1}(R_i+n\lambda_i)\,\dd V_i,\qquad v_iL_i\to\infty.
\]
After passage to a subsequence, we obtain a limit $(X,d,p,m,\sigma)$ in the pointed
measured Gromov--Hausdorff sense for the first measure and locally in the weak
topology for the second. The limit $X$ is a nonsingleton $\RCD(0,n)$ space with
$m(B_1(p))=1$ and $\sigma(\overline B_1(p))\ge1$, and for every $r<1/2$ we have
\begin{equation}\label{k:77.1}
 \sigma(B_r(x))\le h(B_r(x))
 :=\frac{r^{2n-2}}{m(B_r(x))}
 =\frac{r^{n-2}}{m(B_r(x))/r^n}.
\end{equation}
On bounded subsets of the approximating manifolds the same inequality holds up to a
factor $1+o(1)$ uniform in $r$.

Along a sequence with $Q(B_1(x_0))\to\infty$, choose
$\delta_i\downarrow0$ so slowly that $\delta_i^2Q(B_1(x_0))\to\infty$.
Cover $B_1(x_0)$ by $O_{n,\Lambda}(\delta_i^{-n})$ balls of radius $\delta_i$ with centers in the unit
ball. Volume comparison bounds the volume ratio of each smaller ball from below by a
fixed multiple of the original ratio, so on at least one of them $Q$ is at least
$c\delta_i^2$ times its original value. With
$D(x)=2-d(x,x_0)>0$, we maximize $D(x)^2 Q(B_r(x))$ over $0<r\le\delta_i D(x)$. Such
a maximum exists because smoothness on compact sets ensures uniform decay to zero as
$r$ tends to zero. Rescaling at the maximizing radius $r_i$ gives
$\lambda_i=\Lambda r_i^2$ and $D(x)/D(p_i)=1+O(A\delta_i)$ within rescaled distance
$A$. The desired bound now follows from maximality. Doubling and a finite covering
argument give local compactness for both measures. Passing to the limit on open
balls yields \eqref{k:77.1} and excludes a singleton. The restriction on the radius
disappears after a further blow-up at scales tending to zero.

Since Theorem~\ref{g:local} forces $v_i\to0$, volume convergence and the dimension
gap \cite{kDPG} restrict the essential dimension $l$ to the range $1\le l\le n-1$.
By the constancy of dimension \cite[Theorem~2.28]{kDeng}, the regular set $\mathcal R_l$ has full measure. On its full-measure subset $\mathcal R_l^*$ we write
\[
 f(x)=\lim_{s\downarrow0}\frac{m(B_s(x))}{\omega_l s^l},
 \qquad 0<f<\infty,\qquad m=f\HH^l
\]
by rectifiability \cite{cMN,kBPS} and the density formula \cite[Theorem~4.1, (4.2)--(4.3)]{fAHT}. Dividing \eqref{k:77.1} by $m(B_r)$ leaves the exponent
$2(n-1-l)$, which implies $\sigma\perp m$ when $l<n-1$. In the critical dimension
$n-1$, differentiation alone gives only $\dd\sigma_{\mathrm{ac}}/\dd m\le\omega_l^{-2}f^{-2}$.

\paragraph{The logarithmic derivative on a collapsed space}\label{k:rays}
The sharper density estimate rests on the logarithmic derivative of the
volume density on an arbitrary nonsingleton $\RCD(0,n)$ space of essential dimension
$l<n$. Let $p_*=n-l$, and let $\eta\ge0$ be smooth, equal to a positive constant
near zero, supported in $[0,1)$ and normalized so that its radial extension has
integral one on $\R^l$. The regularizations
$f_\epsilon(x)=\epsilon^{-l}\int\eta(d(x,y)/\epsilon)\,\dd m(y)$
satisfy $f_\epsilon\to f$ almost everywhere and, for every
$V\in H^{1,2}_{C,\mathrm{loc}}(TX)$ with locally square-integrable divergence,
\begin{equation}\label{k:78.1}
 \dd\log f_\epsilon(V)\longrightarrow
 \beta(V):=\Div V-\tr\nabla V\quad\text{in }L^2_{\mathrm{loc}}(m).
\end{equation}
In this formula $H_C^{1,2}$ denotes the closure of the test vector fields in the
graph norm of covariant differentiation, and a single measurable covector field
$\beta$ represents the limit for every $V$.

Let $r=d(x,y)$, and denote by $e_s$ the unit tangent along the almost surely unique
segment $\gamma:[0,1]\to X$. For a compact ball $K$ we restrict attention to
$x\in K$ and $r<\epsilon<1$. Multiplying $V$ by a compactly supported test cutoff
equal to one on the two-neighborhood of $K$, we may assume that $V\in H_C^{1,2}(TX)$
globally. In \cite[Proposition~3.23, (29)]{kDeng} we may therefore take
$\pi=h(m\otimes m)$ with any bounded nonnegative density supported in this region.
Since $h$ is arbitrary, we obtain almost everywhere
\[
 \langle V(x),\nabla d_y(x)\rangle+
 \langle V(y),\nabla d_x(y)\rangle
 =r\int_0^1(\nabla V)_{\gamma(s)}(e_s,e_s)\,\dd s .
\]
For fixed $\epsilon$, decomposition into positive and negative parts allows the use
of signed densities. Multiplication by $\epsilon^{-1}\eta'(r/\epsilon)$ and
integration by parts in $y$ give
\[
\begin{aligned}
 \dd\log f_\epsilon(V)&=
 \frac{\int\eta(r/\epsilon)\Div V(y)\,\dd m(y)}{\int\eta(r/\epsilon)\,\dd m(y)}
 +T_\epsilon(\nabla V),\\
 T_\epsilon(A)&=
 \frac{\int (r/\epsilon)\eta'(r/\epsilon)
       \int_0^1 A_{\gamma(s)}(e_s,e_s)\,\dd s\,\dd m(y)}
 {\int\eta(r/\epsilon)\,\dd m(y)}.
\end{aligned}
\]
Doubling makes the denominator comparable to $m(B_\epsilon(x))$. We cover $K$ by
$\epsilon$-balls whose concentric $4$-dilates have bounded overlap. On each such $B_\epsilon(p)$, Cauchy--Schwarz and the segment inequality
\cite[Theorem~3.22]{kDeng} applied to $|A|^2$ give
\[
 \begin{aligned}
 \int_{B_\epsilon(p)}|T_\epsilon A|^2\,\dd m
 &\le \frac{C}{\epsilon m(B_\epsilon(p))}
 \int_{B_\epsilon(p)\times B_{2\epsilon}(p)} r\int_0^1|A|^2(\gamma(s))\,\dd s
                    \dd(m\otimes m)(x,y)\\
 &\le C\int_{B_{4\epsilon}(p)}|A|^2\,\dd m .
 \end{aligned}
\]
The estimate $|(r/\epsilon)\eta'(r/\epsilon)|^2\le C r/\epsilon$ accounts for the
length factor in the first line. Summing over the cover yields
$\|T_\epsilon A\|_{L^2(K)}\le C\|A\|_{L^2(K_4)}$, where $K_4$ denotes the
four-neighborhood. Doubling and density give strong convergence of the first
average. For the second, the operator bound reduces the proof to tensors
$A=b\,\dd u\otimes \dd w$ with $b$ bounded and Lipschitz and $u,w$ test functions with
bounded gradients.

We replace $b(\gamma(s))$ by $b(x)$ and $\dd u(e_s)$ by $(u(y)-u(x))/r$. To justify the
latter replacement for $0<a<b'<1$, we first contract $y$ toward $x$ as far as
$\gamma(b')$ and then contract $x$ toward $\gamma(b')$ as far as $\gamma(a)$. By
measure contraction and Fubini's theorem, the image of the restricted product
measure under $(x,y)\mapsto(\gamma(a),\gamma(b'))$ is bounded by
$C(a,b',n)(m\otimes m)$ on bounded regions. The endpoint formula therefore applies
to subsegments with $V=\nabla u$. For the first-order
chain rule and identification of the endpoint directions see
\cite[Corollary~3.14 and Proposition~3.23]{kDeng}. Fubini in $(a,b')$ gives,
for almost every pair of endpoints and almost all $a,b'$,
\[
 |\dd u(e_{b'})-\dd u(e_a)|
 \le r\int_a^{b'}|\nabla^2u|(\gamma(\tau))\,\dd\tau .
\]
Averaging and using $\int_0^1\dd u(e_s)\,\dd s=(u(y)-u(x))/r$ bounds the error by
$r\int_0^1|\nabla^2u|(\gamma(\tau))\,\dd\tau$. The same argument applies to $w$, so
the segment estimate bounds the local $L^2$ errors in all three replacements by
$O(\epsilon)$.

We compute the angular average at an $l$-regular point $x$ that is a common
Lebesgue point of $|\Delta u|^2$, $|\Delta w|^2$ and $\langle\dd u,\dd w\rangle$.
We rescale the distance to $\epsilon^{-1}d$ and the measure to $m/m(B_\epsilon(x))$. The
functions
$u_\epsilon=(u-u(x))/\epsilon$ have a common Lipschitz bound and
$\Delta_\epsilon u_\epsilon=\epsilon\Delta u\to0$ in $L^2$ on every fixed ball,
and likewise for $w$. By \cite[Theorems~4.4 and~4.6]{uAH} and a diagonal argument,
every sequence has a subsequence on which the limits are globally Lipschitz
harmonic functions on $\R^l$ with strong interior $H^{1,2}$ convergence.
They are linear by the Euclidean Liouville theorem applied to their derivatives.
Polarization and the Lebesgue point property identify the inner product of
the two linear differentials with $\langle\dd u,\dd w\rangle(x)$.
The difference quotients converge uniformly on the annulus supporting $\eta'$.
Thus the angular average of their product is $\langle \dd u,\dd w\rangle(x)/l$
along every such subsequence, while
radial integration by parts gives
$\int_0^1 t^l\eta'(t)\,\dd t=-l\int_0^1 t^{l-1}\eta(t)\,\dd t$. Bounded convergence
followed by density now yields $T_\epsilon A\to-\tr A$.
Passing to a common subsequence with pointwise convergence for a countable
generating family of test gradients, we may choose a basis at almost every point.
Its values determine $\beta$. For each fixed $V$, a further subsequence
converges pointwise almost everywhere in \eqref{k:78.1}. At points of
convergence, expansion in the selected basis identifies the limit as
$\beta(V)$, with an exceptional set that may depend on $V$.

For a pole $z$ the polar disintegration \cite[Theorem~3.6]{kCM} takes the form
\[
 m=\int(\gamma_q)_\#(h_q(s)\,\dd s)\,\dd\mathfrak q(q),\quad
 s=d_z\in(0,T_q),\qquad h_q^{1/(n-1)}>0\ \text{concave}.
\]
On almost every ray there is a representative satisfying
\begin{equation}\label{k:78.2}
 \log f\circ\gamma_q\in W^{1,2}_{\mathrm{loc}},\qquad
 (\log f\circ\gamma_q)'=\beta(\nabla d_z)\circ\gamma_q.
\end{equation}
We avoid the cut locus by restricting to a band $0<a<b<B$ of rays with $T_q>B$. Let
$S_B=\{d_z=B\}$ and let $F$ be smooth and nondecreasing, equal to zero up to $a/2$,
with derivative one on $[a,b]$ and constant beyond $(B+b)/2$. The two obstacles are
obtained from $U=F(d_z)$ and $L_y=F(B-d_y)$ for $y\in S_B$. By the triangle
inequality, $L=\sup_{y\in S_B}L_y=F(B-d(\cdot,S_B))\le U$.
On the support of $F'(B-d_y)$ we have $d_y\ge(B-b)/2$, so distance comparison
with compactly supported tests \cite[Theorem~2.29 and Remark~2.30]{kDeng} yields
\[
 \Delta L_y=F''(B-d_y)|\nabla d_y|^2m-F'(B-d_y)\Delta d_y\ge-Cm .
\]
The maxima over finite nets in $S_B$ converge uniformly to $L$. Approximating each
maximum by smooth convex functions whose partial derivatives are nonnegative and sum
to one preserves the lower bound independently of the size of the net. The uniform
Lipschitz estimate then permits passage to a local weak $W^{1,2}$ limit, giving
$\Delta L\ge-Cm$. Similarly, $\Delta U\le Cm$ because $F'(d_z)$ vanishes near the
pole. We solve the following equation on $\Omega=B_{3B}(z)$ with zero boundary
values,
\[
 (1-\Delta)w_j=j(L-w_j)^+-j(w_j-U)^+ .
\]
Equivalently, the solution minimizes
$\int_\Omega [|\nabla w|^2+w^2+j(L-w)_+^2+j(w-U)_+^2]\,\dd m$ in $W^{1,2}_0(\Omega)$,
with the global space understood when $\Omega=X$.
For $C'>C+\|F\|_\infty$, the functions $L-C'/j$ and $U+C'/j$ are respectively a
subsolution and a supersolution. Since the former is nonpositive near the outer
boundary, testing with the positive parts of the differences gives
$L-C'/j\le w_j\le U+C'/j$. The right-hand side is therefore bounded in absolute
value by $C'$, and testing against $w_j$ before passing to a weak limit yields
$L\le w\le U$ and $\Delta w\in L^\infty_{\mathrm{loc}}(\Omega)$.

A test cutoff $\chi$ supported in $\Omega$, equal to one near the ray band and with
bounded gradient and Laplacian, exists by \cite[Lemma~A.2]{kGT} after a fixed
rescaling. The extension of $u=\chi w$ by zero satisfies
\[
 \Delta u=\chi\Delta w+w\Delta\chi+2\langle\nabla\chi,\nabla w\rangle\in L^2(X).
\]
By \cite[(A.13), (A.14)]{kGT}, $u\in D(\Delta)\subset H^{2,2}$ and admits
approximation in $W^{2,2}$ by test functions. After multiplying their gradients by a
further interior cutoff, we obtain from the definition by closure that
$\nabla w\in H^{1,2}_{C,\mathrm{loc}}$ near the band, with divergence $\Delta w$,
so \eqref{k:78.1} applies. As the rays extend to $B$, we have
$d(\gamma_q(s),S_B)=B-s$ throughout the band, where the obstacles consequently
agree. It follows that $L=w=U$ almost everywhere there and $\nabla w=\nabla d_z$ by
locality.

Bounded compression follows by randomizing the starting radius. For
$[u_0,v_0]\Subset(a,b)$ we choose $0<\delta<(v_0-u_0)/2$ so that
$[u_0-\delta,v_0+\delta]\subset(a,b)$ and group the rays by a lower bound
$\min_{[a,b]}h_q\ge c>0$. We normalize $\mathfrak q$ on any such group $Q$ with
$0<\mathfrak q(Q)<\infty$ and take an independent random variable $\tau$ uniformly
distributed on $[-\delta,\delta]$. The resulting curves are
\[
 \gamma_{q,\tau}(t)=\gamma_q\big(u_0+\tau+t(v_0-u_0)\big),
 \qquad 0\le t\le1 .
\]
At each fixed time the radial density is at most $1/(2\delta)$, so polar
disintegration bounds the time-$t$ marginal by $m/(2\delta c\,\mathfrak q(Q))$. The
speed $v_0-u_0$ equals the derivative of $d_z$ along these curves, which identifies
their velocity as $(v_0-u_0)\nabla d_z$.

For any sequence $\epsilon_j\downarrow0$, each $\log f_{\epsilon_j}$ is Lipschitz on
compact balls. We can therefore apply the chain rule along this test plan and divide
by the speed. Since each point of $[u_0,v_0]$ belongs to the shifted interval with
positive probability, Fubini's theorem gives, simultaneously for all $j$ on almost
every ray and for almost every $s\in[u_0,v_0]$,
\[
 (\log f_{\epsilon_j}\circ\gamma_q)'(s)
 =\dd\log f_{\epsilon_j}(\nabla d_z)(\gamma_q(s))
 =\dd\log f_{\epsilon_j}(\nabla w)(\gamma_q(s)).
\]
Passing in \eqref{k:78.1} to a subsequence with summable squared errors in $L^2$, we
obtain from Fubini's theorem and $\min_{[a,b]}h_q>0$ convergence of the derivatives
in $L^2([u_0,v_0])$ on almost every ray. A single parameter at which the function
values have a finite limit fixes the additive constant and identifies the Sobolev
representative of $\log f\circ\gamma_q$. A countable exhaustion of the ray groups
and inner intervals proves \eqref{k:78.2}.

We next derive a transport inequality that separates the contribution of the volume
density from that of the metric. For a Wasserstein geodesic $\mu_t=\rho_t m$ joining
bounded compactly supported densities, let $v_t$ denote its minimal velocity and
$E(t)=\int \rho_t\log\rho_t\,\dd m$ its entropy. For every $c\in\R$,
\begin{equation}\label{k:79.1}
 E''+2cE'\ge
 \int\frac{(\beta(v_t)-p_*c)^2}{p_*}\,\dd\mu_t-nc^2
\end{equation}
in the sense of distributions. To prove this, we fix $0<\epsilon<1$ and an interior time $t$. For the entropic interpolation of \cite[Setting~4.1 and Proposition~4.3]{kGT}, let $\rho=\rho_t^\epsilon$ denote the density, $\theta$ the velocity potential and $D=\Delta\theta-\tr\nabla^2\theta$. Since $\rho$ is a test function and $\theta$ is locally a test function, the refined Bochner inequality \cite[Theorem~3.3]{kHan} and the identity $l+p_*=n$ give locally
\[
 \Gamma_2(\theta)\ge
 \left(|\nabla^2\theta|^2+D^2/p_*\right)m
 \ge\left(2c\Delta\theta+(D-p_*c)^2/p_*-nc^2\right)m .
\]
The second inequality follows by dropping the square $|\nabla^2\theta-cI_l|^2$, and
\eqref{k:78.1} identifies $D=\beta(\nabla\theta)$. To integrate the local
inequality, we use the cutoffs $\chi_R$ of \cite[Lemma~A.2]{kGT}, equal to one on
$B_R(z)$ and supported in $B_{R+1}(z)$. We apply the inequality to
$\chi_{R+1}\theta$ and test against $\chi_R\rho$, so that the outer cutoff is
constant near the support of the inner one. On expanding $\Delta(\chi_R\rho)$, we
can bound the sum of the absolute errors involving derivatives of the cutoff by
\[
 C\int_{X\setminus B_R(z)}
       (\rho+|\nabla\rho|)|\nabla\theta|^2\,\dd m .
\]
By \cite[Lemmas~4.5 and 4.7, (4.11)--(4.12), (4.23)]{kGT} this tail
tends to zero, and $|\Delta\rho||\nabla\theta|^2$ and
$\rho|\langle\nabla\theta,\nabla\Delta\theta\rangle|$ are integrable.
As $R\to\infty$ with $\epsilon$ fixed, Fatou's lemma applies to the nonnegative
second-order terms. By (4.22b) of the same paper,
$\int(\Delta\theta)^2\rho\,\dd m<\infty$, so integration by parts in the first
derivative formula produces a boundary error bounded by
$C\int_{X\setminus B_R(z)}\rho|\nabla\theta|\,\dd m\to0$. We conclude that
$E_\epsilon'=-\int\Delta\theta\,\rho\,\dd m$. In the second derivative
formula of \cite[Proposition~4.8, (4.24)]{kGT}, inequality (4.22a)
allows us to drop the nonnegative term
$\epsilon^2\langle\Gamma_2(\log\rho),\rho\rangle/4$. We obtain
\[
 L_c E_\epsilon\ge Q_\epsilon-nc^2,\qquad
 L_c=\partial_t^2+2c\partial_t,\qquad
 Q_\epsilon(t)=\int\frac{(\beta(\nabla\theta)-p_*c)^2}{p_*}\rho\,\dd m .
\]
Let $Q(t)$ denote the integral on the right-hand side of \eqref{k:79.1}. By
\cite[Propositions~4.6, 5.1, 5.2, 5.4 and Corollary~5.9]{kGT} we may pass to a
subsequence along which the uniformly bounded densities converge weakly-* at each
time and the gradients of both potentials converge strongly in $L^2$ on compact
interior space-time cylinders. Here the fixed Gaussian weight
$e^{-M d_z^2}$ in Corollary~5.9 has a positive lower bound on each
such cylinder. By (5.5) of the same paper and locality,
the two limiting gradients are opposite $\mu_t$-almost everywhere.
The limiting gradient of the velocity potential therefore agrees there
with $v_t$ by \cite[Proposition~5.4, Theorem~A.6(ii)--(iii) and Lemma~A.7]{kGT}. On the part of a cylinder
where $|\beta|\le A$ the linear pairings converge strongly in $L^2$,
hence their shifted squares converge strongly in $L^1$. The uniform density bound
controls the difference of squares, while weak-* convergence and dominated
convergence apply to the fixed limiting square. Exhaustion by cylinders followed by
letting $A$ increase gives lower semicontinuity of the integrals against nonnegative
continuous time weights. For entropy, lower semicontinuity follows by passing to the
finite reference measure $e^{-d_z^2}m$ and subtracting the second moment, which is
continuous under $W_2$ convergence.

On each $J=[a_0,b_0]\Subset(0,1)$ we construct a new entropic interpolation between the
endpoint measures of the original geodesic segment. This keeps the endpoint entropies
fixed. The endpoint densities remain bounded and compactly supported.
Reparametrizing
$J$ to the unit interval multiplies both the velocity and $c$ by $|J|$,
so both sides acquire the factor $|J|^2$. In the original parameter let
$G_J$ be the positive Dirichlet Green operator for $-L_c$, and $H_J$ the
$L_c$-harmonic interpolant of the endpoint entropies. The Green formula on strictly
interior intervals extends to the endpoints by continuity of the entropy and
monotone convergence for the nonnegative source, giving
\[
 E_\epsilon(t)+G_J Q_\epsilon(t)\le H_J(t)+nc^2G_J1(t).
\]
Both terms on the left-hand side admit passage to the lower limit, while the
right-hand side is fixed. The same bound therefore holds for $E,Q$. For fixed
$t\in J^\circ$ the Green kernel has a positive lower bound on each compact interior
subinterval, whence $Q\in L^1_{\mathrm{loc}}$. On any larger interior interval $I$, the
function $E+G_I(Q-nc^2)$ lies below its $L_c$-harmonic interpolant on every
subinterval. Equivalently, it is convex in the variable $\int^t e^{-2cu}\,\dd u$,
which yields \eqref{k:79.1} in distributions.

The radial form of this inequality, in terms of $H=(\log h_q)'$ and
$b=(\log f\circ\gamma_q)'$, is
\begin{equation}\label{k:79.2}
 H'+\frac{(H-b)^2}{l-1}+\frac{b^2}{p_*}\le0 .
\end{equation}
For $l=1$ the first quotient imposes $H=b$ and then vanishes.
Fix intervals $I\Subset I'\Subset(0,B)$ and restrict to rays with $T_q>B$.
Concavity of $h_q^{1/(n-1)}$ gives a nonincreasing representative of $H$ with
\[
  -\frac{n-1}{B-s}\le H(s)\le\frac{n-1}{s},\qquad
  H'=H'_{\rm ac}\,\dd s+H'_{\rm sing},\qquad H'_{\rm sing}\le0.
\]
In particular, both the sup norm and the total variation of $H$ on $I'$
are uniformly bounded. On this larger band $b$ belongs to $L^2(m)$ by
\eqref{k:78.1}--\eqref{k:78.2}, using the obstacle solution for the band.

Fix rational $u_0,A,c$ and set $w(s)=u_0+As$. For small $|t|$ the map
$x=s_t=s+tw(s)$ sends $I$ into $I'$ and $1+tA\ge1/2$. Starting from any
bounded probability density with respect to $m$ on the smaller band,
move each point along its ray to $s_t$. Between any two times the induced
coupling of the radial coordinates is monotone, hence optimal on the line.
Since $d_z$ is $1$-Lipschitz, its transport cost is a lower bound for the
cost in $X$, attained by this plan. The density multiplier
$h_q(s)/[(1+tA)h_q(s_t)]$ is uniformly bounded. The velocity at
$\gamma_q(s_t)$ is $w(s)\nabla d_z$, as the radial derivative is $w(s)$
and the speed is $|w(s)|$. In particular,
\[
 E(t)-E(0)=-\int\left(\log\frac{h_q(s_t)}{h_q(s)}
                                  +\log(1+tA)\right)\,\dd\mu_0 .
\]

For each nonnegative smooth compactly supported time test, substitute this
identity and the velocity into \eqref{k:79.1}. The bounds on the larger band
permit Fubini's theorem. Since the initial density may be a normalized
indicator of any positive-measure subset, the tested inequality holds for
$m$-almost every starting point. A countable dense family of such tests
on compact subintervals gives a distributional inequality in time at
almost every $(q,s)$. If $w(s)\ne0$, the affine map $t\mapsto x$ preserves
null sets in both directions. Taking the absolutely continuous part of
the time derivative of $-w(s)H(x)-A/(1+tA)$ therefore gives, almost everywhere,
\[
\begin{aligned}
 -w(s)^2 H'_{\rm ac}(x)+\frac{A^2}{(1+tA)^2}
 &\ge \frac{w(s)^2 b(x)^2}{p_*}-lc^2\\
 &\quad+2c\left[w(s)(H(x)-b(x))+\frac{A}{1+tA}\right].
\end{aligned}
\]
For $w(s)=0$ the term involving $H$ is identically zero and the same
inequality follows directly.

For each $t$ change variables from $s$ to $x$. The Jacobian is $1+tA$,
and $h_q$ is strictly positive. Thus for almost every ray and almost every
$x\in I^\circ$ the inequality holds for almost every sufficiently small $t$,
with $w(s)=(u_0+Ax)/(1+tA)$. Let $t$ tend to zero through these times,
keeping $x$ fixed. Intersecting the full-measure sets for rational triples
and then using continuity gives the inequality for all real triples.
At each such $x$ take $u_0=1-Ax$ to obtain
\[
 -H'_{\rm ac}+A^2
 \ge \frac{b^2}{p_*}+2c(H-b+A)-lc^2 .
\]
Maximizing over $c$ gives
\[
 -H'_{\mathrm{ac}}+A^2\ge (H-b+A)^2/l+b^2/p_* .
\]
For $l>1$, take $A=(H-b)/(l-1)$. For $l=1$, cancellation of $A^2$
forces $H=b$ since $A$ is arbitrary. Restoring $H'_{\rm sing}\le0$ and
exhausting the ray interiors by countably many bands proves \eqref{k:79.2}.

The radial inequality controls the reciprocal of the density, with a different
estimate in the critical dimension. For almost every pole $z$ and every $R>0$, let
$T=\min(T_q,2R)$ and $\tau=T-s$. We claim that
\begin{equation}\label{k:80.1}
\begin{aligned}
 p_*>1:\quad
 \int_{B_R(z)\cap\{\tau\ge r\}} f^{-2}\,\dd m
    &\le C_n R^l(R/r)^{p_*-1}/f(z), &&0<r\le R,\\
 p_*=1:\quad
 \int_{B_R(z)\cap\{\lambda\le f\le2\lambda\}} f^{-2}\,\dd m
    &\le C_n R^l/f(z), &&\lambda>0.
\end{aligned}
\end{equation}
Take a Borel representative of $\log f$, extended by zero off the regular
set of full measure. To determine the trace at the pole, first fix $y$.
By \eqref{k:78.2} and
disintegration, almost every $z$ is interior to a ray from $y$ and the continuous
representative of $\log f$ there takes the value $\log f(z)$. For almost every
pair $(z,y)$ the segment is unique in both orientations. On its open part the
two continuous representatives agree almost everywhere in arc length with the
same function, since both conditional densities are positive there. Hence
they agree throughout the open segment. Continuity on the reverse ray at $z$
gives the forward trace. This trace can be tested by limits of averages over
initial subsegments of the unique geodesic. Fubini and disintegration in $y$
now give $f(\gamma_q(0+))=f(z)$ on almost every outgoing ray for almost
every $z$. With $w=s(1-s/T)$, the function $Z$ below satisfies
\[
 \dd\log Z=w\,\dd H+
 \left[2(1-s/T)H-2b-\frac{l-1}{s}
                    -\frac{p_*}{T-s}+\frac{n-1}{T}\right]\dd s.
\]
Substitution of \eqref{k:79.2} and completion of the squares give the
measure inequality
\begin{equation}\label{k:80.2}
\begin{aligned}
 Z&=\frac{h_q}{(f\circ\gamma_q)^2}s^{1-l}(1-s/T)^{p_*}
                  \exp\{wH+(n-1)s/T\},\\
 (\log Z)'&\le-w\left\{\frac{(H-b-(l-1)/s)^2}{l-1}
                   +\frac{(b+p_*/(T-s))^2}{p_*}\right\}.
\end{aligned}
\end{equation}
The first square is absent when $l=1$. The singular term $wH'_{\rm sing}$
is nonpositive. Concavity gives $-(n-1)s/T\le wH\le(n-1)(1-s/T)$,
so the exponential lies between $1$ and $e^{n-1}$. Writing $Z_0=Z(0+)$,
we obtain
\[
 \liminf_{\epsilon\downarrow0}\epsilon^{-l}
 \int_0^{\min(\epsilon,T)} h_q\,\dd s\ge c_n f(z)^2 Z_0,\qquad
 \int Z_0\,\dd\mathfrak q\le C_n/f(z)
\]
by Fatou's lemma. Integration of $s^{l-1}(1-s/T)^{-p_*}$ up to $T-r$ gives the first
bound. For $p_*=1$ we integrate directly up to $T/2$ and then change variables to
$u=\log(T/\tau)$, writing $F=\log(f\circ\gamma_q/\lambda)$. The resulting inequality
$-\dd Z\ge Z(1+F')^2\,\dd u/2$ gives, on $J=\{0<F<\log2\}$ with $G=\min(\max(F,0),\log2)$,
\[
 \int_J Z\,\dd u=-\int Z\,\dd G+\int_J Z(1+F')\,\dd u
 \le C Z_0+\left(2Z_0\int_J Z\,\dd u\right)^{1/2}.
\]
Applying this estimate on finite intervals and then exhausting the half-line, with
the density interval widened slightly to include its endpoints, proves
\eqref{k:80.1}.

In the critical dimension $l=n-1$, on any $B_R(x)$,
\begin{equation}\label{k:80.3}
 \begin{gathered}
 m(B_R(x)\cap\{f\le\lambda\})\le C_n\frac{R^{2l}}{m(B_R(x))}\lambda^2,\\
 \int_{B_R(x)} f^{-1}\,\dd m=\HH^l(B_R(x)\cap\mathcal R_l^*)\le C_n R^l ,
 \end{gathered}
\end{equation}
where $\mathcal R_l^*$ is the regular subset of full measure introduced above. For a
pole $z\in B_R(x)$ satisfying \eqref{k:80.1}, dyadic summation at radius $2R$ bounds the first
measure by $C_n R^l\lambda^2/f(z)$. As $f(z)$ approaches its essential supremum, we
see that the supremum must be finite, since otherwise every finite sublevel set
would have zero mass. Substitution of this supremum for $\lambda$ gives
$\operatorname{ess\,sup}_{B_R(x)} f\ge c_n m(B_R(x))/R^l$ and proves the first
inequality. Integration over the level sets, split at $m(B_R(x))/R^l$, gives the
second. For a pole $z$ with the preceding ray traces and estimates,
fixed $A>1,\epsilon>0$ and $\lambda\downarrow0$, we also have
\begin{equation}\label{k:85.1}
 \lambda^{-2}m\big(B_R(z)\cap\{A^{-1}\lambda\le f\le A\lambda,\
                 \tau\le A\lambda^{1+\epsilon}\}\big)\to0 .
\end{equation}
On each ray the normalized contribution is bounded by $A^2$ times
the integral of $f^{-2}$ over the indicated band with respect to
$h_q\,\dd s$. On the final segment $u\ge u_\lambda=\log(T/(A\lambda^{1+\epsilon}))$,
once $u_\lambda>\log2$, the preceding truncation estimate on the wider
density band gives a bound $C_{n,A}R^lZ(u_\lambda-)$.
This tends to zero if $Z(T-)=0$. Otherwise,
$\int_{\log2}^\infty(1+F')^2\,\dd u<\infty$, hence
$\log(f\circ\gamma_q)=-u+o(u)$ by Cauchy--Schwarz.
For $u\ge u_\lambda$ this excludes $f\ge\lambda/A$ for small $\lambda$.
The whole-band estimate gives the integrable majorant $C_{n,A}R^lZ_0$
on all rays.

\paragraph{Harmonic projections and packing estimates}\label{k:project}
We begin by identifying the limiting projection. Suppose that the
rescaled spaces satisfy $\RCD^*(K_0,n)$ for a common $K_0$ and converge
in the pointed measured Gromov--Hausdorff sense to an $\RCD(0,n)$ space.
Let $v_i$ be $k$ harmonic coordinates on expanding balls, zero at the base
point, with uniform local Lipschitz bounds and
\[
 \fint_{B_A}|\dd v_i\,\dd v_i^*-I|\to0
 \qquad\text{for every fixed } A>0.
\]
It suffices to have these estimates on arbitrarily large fixed balls, by
inclusion and doubling. Local uniform convergence along a diagonal subsequence
and \cite[Theorems~4.4, 4.6 and Corollary~4.5]{uAH} give a harmonic limit $v$
and strong interior convergence of the gradients. Polarization yields
$\langle\dd v^a,\dd v^b\rangle=\delta_{ab}$ almost everywhere. The Bochner
inequality gives $\nabla^2v^a=0$. Applying functional splitting
\cite[Lemma~1.21]{ABSsplit} to the limit functions gives an $\R^k$ factor.
The isometric flow of $\nabla v^a$ changes $v^b$ at speed $\delta_{ab}$.
Its orbits are lines since $v^a$ is $1$-Lipschitz and increases at unit speed.
Splitting successively along these lines, we may take $v$ itself as the
Euclidean projection, up to a rigid motion. The measure splits as well,
with an $\RCD(0,n-k)$ remaining factor when $n-k\ge1$ by \cite{cGigli}.
This argument only uses convergence on each fixed ball after rescaling.

The packing estimates require convergence in total variation of the measures obtained by
harmonic projection. Suppose normalized $\RCD(-\delta_i,n)$ spaces converge on $B_4$ to an
$l$-dimensional Euclidean ball with Lebesgue measure, where $\delta_i\to0$.
Every subsequence admits a further pointed measured limit whose open ball of radius
four is isometric, as a metric measure space, to the Euclidean ball. Since the
Euclidean coordinates are harmonic, \cite[Corollary~4.12]{uAH} gives harmonic
functions $u_i^a$ on $B_{7/2}(p_i)$ converging strongly in $H^{1,2}$ to those
coordinates. Strong $L^2$ convergence gives uniform $L^2$ bounds. Applying
\cite[Theorem~1.1]{kJiangHarmonic} at a sufficiently small fixed radius on
$B_{13/4}(p_i)$, we obtain uniform interior gradient bounds by doubling and
normalization, with the local constants of the $\RCD(-1,n)$ condition.
For the locally Lipschitz representatives, integration along a minimizing geodesic
for nearby pairs and the uniform function bounds for distant pairs give a uniform
Lipschitz bound on $B_3(p_i)$. Equicontinuity and strong $L^2$ convergence yield
uniform approximation on $\overline B_3$, and translating the maps so that
$u_i(p_i)=0$ preserves the vanishing distance errors. Applying
\cite[Theorem~4.6(1)]{uAH} to the components and their pairwise sums, we see that
the identity
\[
 2(G_i)_{ab}=|\nabla(u_i^a+u_i^b)|^2
                 -|\nabla u_i^a|^2-|\nabla u_i^b|^2
\]
gives $G_i=\dd u_i\,\dd u_i^*\to I$ in $L^1(B_{5/2})$. A subsequence with errors
bounded away from zero would contradict this construction, so the maps
can be chosen on the original sequence. For any such harmonic approximations,

\begin{equation}\label{k:81.1}
 \|\nu_i-\mathcal L^l\|_{\mathrm{TV}(B_1)}\to0,\qquad
 \nu_i=(u_i)_\#(m_i\restr B_2).
\end{equation}
The approximation on $B_2$ gives weak convergence of $\nu_i$ to
$\mathcal L^l$ inside $B_{3/2}$ and $\nu_i(B_1)\to\mathcal L^l(B_1)$.
For $\phi\in C_c^\infty(B_{3/2})$ and large $i$, $\partial_b\phi(u_i)$
is compactly supported in the source ball $B_2$. Testing the harmonic
equation for $u_i^b$ and summing over $b$ gives
\[
 \Delta\nu_i=\sum_{a,b}\partial_{ab}E_i^{ab},\qquad
 E_i=(u_i)_\#((I-G_i)m_i\restr B_2),\qquad
 \|E_i\|_{\mathrm{TV}}\to0 .
\]
Let $\zeta\in C_c^\infty(B_{3/2})$ be equal to one on $B_{4/3}$, and write
$T_{ab}=\partial_{ab}\Delta^{-1}$, which is the identity in dimension one. The
distribution $H_i=\nu_i-\sum T_{ab}(\zeta E_i^{ab})$ is harmonic on $B_{4/3}$ and
converges to one in distributions, hence uniformly on $B_{6/5}$. After convolution
with a smooth nonnegative kernel $\varrho_\delta$ of unit mass supported in
$B_\delta$, with $0<\delta<1/10$, the weak $(1,1)$ estimate for double Riesz
transforms yields, for $0<t<1$,
\[
 \int_{B_1}(1-\nu_i*\varrho_\delta)^+\,\dd x
 \le |B_1|\big(\|H_i-1\|_{L^\infty(B_{6/5})}+t\big)
       +C_l t^{-1}\|E_i\|_{\mathrm{TV}}.
\]
The first term bounds the contribution where the absolute convolution error is at
most $t$. On the exceptional set, positivity bounds the negative deviation by one.
As $\delta\downarrow0$, lower semicontinuity of the positive part on open balls
gives the same estimate for $(\mathcal L^l-\nu_i)^+(B_1)$. Letting $i\to\infty$ and
then $t\downarrow0$, we conclude from convergence of the total masses on $B_1$ that
\eqref{k:81.1} holds.

When the approximating spaces also have dimension $l$, consider
$D=B_{1/2}\cap\mathcal R_{l,i}^*\cap\{f_i>C_n\}$, where $m_i=f_i\HH^l$ on the
regular set $\mathcal R_{l,i}^*$ of full measure. Since the uniform approximation
gives $u_i(D)\subset B_1$, every compact $A\subset D$ satisfies
\[
 m_i(A)\le\nu_i(u_i(A))
 \le \mathcal L^l(u_i(A)) + o(1)
 \le \operatorname{Lip}(u_i)^l m_i(A)/C_n+o(1).
\]
The error is uniform in $A$ by \eqref{k:81.1}. Taking
$C_n>2\sup_i\operatorname{Lip}(u_i)^l$ and using inner regularity gives

\begin{equation}\label{k:81.2}
 m_i(D)=o(1).
\end{equation}
In particular, if $B_{4s}(y)$ is sufficiently close to Euclidean after normalizing
distances by $s$ and measures by $m(B_s)/\omega_l$, then at least half the measure
of $B_{s/2}(y)$ lies where $f\le C_n m(B_s)/s^l$.

We first establish a packing estimate below the critical dimension. With
$H_\gamma(B_s)=s^{2n-2-\gamma}/m(B_s)$ and $h=H_0$, if the essential dimension is at
most $l\le n-2$ and $0\le\gamma<n-l-1$, every disjoint family of balls with centers
in $B_R(o)$ and radii at most $R$ satisfies
\begin{equation}\label{k:82.1}
 \sum_j H_\gamma(B_j)\le C(n,l,\gamma)H_\gamma(B_R(o)).
\end{equation}
Bounded sets also admit arbitrarily fine covers with arbitrarily small total
$H_\gamma$-weight.

We prove the covering assertion by induction on dimension, the case of a point being
immediate. In dimension $l$ we call $B_s(x)$ good if there exist $y\in B_{s/2}(x)$
and $\epsilon s\le t\le s/10$ such that $B_{4t}(y)$ satisfies the Euclidean
approximation condition of \eqref{k:81.2}. For disjoint good balls of a fixed radius
$s<1$ in a bounded region, we claim
\begin{equation}\label{k:82.2}
 \sum_j H_\gamma(B_s(x_j))\le C_{X,\epsilon}s^{p_*-1-\gamma}.
\end{equation}
By construction, on a fixed fraction of each ball we have
$f\le C_\epsilon m(B_s)/s^l$. Choose a pole as in \eqref{k:80.1} in a sufficiently
large ball. Only a bounded number of centers lie within distance $4s$ of the
pole, and the corresponding balls satisfy $H_\gamma\le C_Xs^{n-2-\gamma}$. In each of the other
balls the subset with $\tau<\delta s$ has measure at most $C_n\delta m(B_s)$. For this
estimate we move the points of the subset back toward the pole by distances in $[0,s]$.
Concavity bounds the new density below by a fixed multiple of the original density,
and all images lie in the doubled ball. Since the original parameters occupy length
at most $\delta s$ on each ray, the bound follows by Fubini's theorem. For
sufficiently small $\delta$, we thus obtain
\[
 H_\gamma(B_s)\le C_\epsilon s^{2p_*-2-\gamma}
             \int_{B_s\cap\{\tau\ge\delta s\}} f^{-2}\,\dd m,
\]
which proves \eqref{k:82.2}. By summing over dyadic radii and taking
concentric $5$-dilates, we obtain the desired covers of the points with
infinitely many good scales.

For some fixed $\epsilon>0$, the closure of every ball that is not good admits a finite
open cover by balls of radii $<s/4$ whose total $H_\gamma$-weight is at most half that of
the parent. If this were false, we could normalize a sequence of counterexamples with
$\epsilon\to0$. Harmonic approximation and the rank bound give a limit of dimension
at most $l$. An $l$-regular point in the concentric ball of half the radius would provide a good subball
of fixed relative size on the approximating spaces, so the dimension must drop. By
induction the limiting closed ball admits a finite open cover of total $H_\gamma$-weight
less than one quarter of its own. Compactness and convergence of the measures of balls
transfer
this cover to the approximating spaces, a contradiction.

We remove the points that are good at infinitely many scales for the threshold
$\epsilon/100$ and group the remaining points according to the first generation after
which all dyadic scales are bad. If a small ball of radius $r$ meeting such a group
contained an $\epsilon$-subball, the point of intersection would have an
$\epsilon/100$-subball at a dyadic scale $4r\le s<8r$. Retaining only balls that
meet the group therefore halves the total $H_\gamma$-weight at each stage.

Applying compactness once more, now to all limits of dimension at most $l$, we
obtain covers of at most half the original $H_\gamma$-weight for \emph{every} ball, with
radius ratios in
$[\delta,1/4]$ for some uniform $\delta>0$. Otherwise a finite cover of the limit
would supply a positive lower bound for the ratios, a contradiction. Along a branch
containing $x_j$ we stop when the radius first falls below $r_j$. Doubling makes the
weight of the stopping ball comparable to that of $B_j$, and disjointness bounds the
number of centers assigned to each stopping ball. As the total weight of the tree is
at most twice that of the root, we obtain \eqref{k:82.1}. In particular, any measure
satisfying \eqref{k:77.1} vanishes in these dimensions.

At the critical dimension $l=n-1$ we obtain a packing bound by restricting the
density to a fixed interval. With $\rho_s(x)=m(B_s(x))/s^l$ and the same convention
for balls, we have
\begin{equation}\label{k:83.1}
 \sum_{\lambda\le\rho(B_j)\le2\lambda} h(B_j)
 \le C_n h(B_R(o))\qquad(\lambda>0).
\end{equation}
After normalizing so that $R=m(B_R(o))=1$, we require the Euclidean approximation to be
close enough that the rank bound forces any limit containing such a subball to have
dimension at least $l$. We then choose $\epsilon$ so small that a ball with no such
subball for $10\epsilon s\le t\le s/10$ admits a cover of at most half the original
$H_{1/2}$-weight, with radius ratios in $[\delta,1/4]$. The preceding compactness argument
applies because the limiting dimension drops by at least one. We call a ball good if it
contains such a subball with $\epsilon s\le t\le s/10$. Each good ball contains a set
$P=P(x,s)$ satisfying
\begin{equation}\label{k:83.2}
\begin{gathered}
 m(P)\ge c_n m(B_s),\qquad f|_P\le C_n\rho_s(x),\\
 y\in P,\quad t<c_ns,\quad d(y,x')<10t
 \quad\Longrightarrow\quad B_t(x')\ \text{good}.
\end{gathered}
\end{equation}
An interior regular point in the limit supplies, in each good ball, a subball of
fixed relative size with any prescribed higher accuracy. On a doubled ball inside
this subball we take a $\delta$-splitting map and apply
\cite[Proposition~1.6]{kBPS}. For $\delta$ small enough that
$C_n\sqrt{\delta}\le1/4$, a set carrying at least three quarters of the measure of
the inner ball consists of points at which the same map is a $\sqrt\delta$-splitting
at every smaller scale. The required metric approximation on $B_{20t}(y)$ follows by
compactness. If the approximation failed along a sequence with errors tending to
zero, the scale of failure relative to the initial ball would tend to zero. On every fixed
enlargement of a failing scale the same map then has vanishing mean Gram
error. By the projection argument above, the blow-up splits $\R^l$ globally.
The dimension bound leaves only a point as the other factor, a contradiction.
The approximation at $20t$ includes the neighboring balls in \eqref{k:83.2}.
Using \eqref{k:81.2} in the same inner ball leaves at least one quarter of
its measure in the intersection.

At each dyadic scale $s\le1$ we take a maximal $s$-separated family of centers that
are good at $s$ and bad at $s/2$ in $B_1(o)$. The corresponding sets $P$ have
bounded overlap across all scales. If two sets intersect and
the smaller radius is $t\ll s$, the intersection point is within
$t<10(t/2)$ of the smaller center. Applying \eqref{k:83.2} to the
larger set gives goodness at $t/2$, a contradiction. Thus the radii
are comparable, and separation and doubling bound the multiplicity. It follows that
\begin{equation}\label{k:83.3}
 \sum_{\lambda'\le\rho_s\le2\lambda'} h(B_s)
 \le C_n(\lambda')^{-2}m(B_3\cap\{f\le C_n\lambda'\})\le C_n .
\end{equation}
We round the radii in \eqref{k:83.1} down to dyadic radii $r$. For good balls the
assertion follows directly from \eqref{k:83.2} and \eqref{k:80.3}.
For a bad ball having a good ancestor let $s=2^jr$ be the first good
dyadic radius as we increase from $r$ to $1$. Assign its center to a
representative $x_*$ within distance $s$ in the preceding separated
family. For each group with fixed $j,s,x_*$ we obtain
\begin{equation}\label{k:83.4}
 \sum h(B_r)\le C_n2^{-j/2}h(B_s(x_*)).
\end{equation}
Starting with a cover at radius $s/32$, we iterate the covering construction down to
$r$, retaining only balls that meet the group. At an intermediate radius $t$ a
qualifying subball of radius at least $10\epsilon t$ would give a good dyadic scale
in $[4t,8t)$ for a member of the group, strictly between $r$ and $s$.
We can therefore halve the total $H_{1/2}$-weight until the covering radii first drop
below $r$. The uniform lower bound for the child-to-parent radius ratio
and disjointness give bounded multiplicity at the final scale. For bounded
$j$ doubling suffices. Multiplying by $r^{1/2}$ converts $H_{1/2}$ to $h$.
For fixed $j$, doubling puts the representative densities in
$[c_n2^{-nj}\lambda,C_n2^{nj}\lambda]$. Summing \eqref{k:83.3} over $O_n(1+j)$ intervals
and applying \eqref{k:83.4}, we bound the contribution by $C_n(1+j)2^{-j/2}$.

If there is no good ancestor, cover $B_1(o)$ by a bounded number of
balls of radius $1/32$ and iterate the same $H_{1/2}$ estimate down to
$r=2^{-j}$. For each $j$ this gives
\[
 \sum_{\substack{r=2^{-j}\\\text{no good ancestor}}} h(B_r)
 \le C_n 2^{-j/2}h(B_1(o)).
\]
Both bounds are summable in $j$, proving \eqref{k:83.1}.
Selecting disjoint balls that satisfy the density condition, taking their
concentric $5$-dilates, and summing over dyadic density intervals, we obtain
\begin{equation}\label{k:83.5}
 m\{x\in B_R(o):\inf_{s\le R}\rho_s(x)<\lambda\}
 \le C_n\lambda^2 h(B_R(o)).
\end{equation}

\paragraph{Exclusion of concentration at Euclidean tangents}\label{k:euclidean}
We now exclude concentration of the curvature
measure at Euclidean tangents of critical dimension. Consider a sequence of smooth
balls converging on every fixed enlargement to $(\R^l,\mathcal L^l,0)$, where
$l=n-1$, with $m_i=c_i\,\dd V_i$, $\Ric_i\ge-\lambda_i g_i$ and $\lambda_i\to0$. Suppose
that $M_i\to\infty$ and that on every interior ball of radius at most one we have
\begin{equation}\label{k:84.1}
 I_i(B_s)\le M_i s^{2l}/|B_s|.
\end{equation}
Then
\begin{equation}\label{k:84.2}
 I_i(B_{1/8})/(M_i c_i)\to0 .
\end{equation}
For $l$ harmonic splitting coordinates let $J=|\bigwedge^l \dd u_i|$. On the set of
full rank the vertical space is one-dimensional, so $R=2\tr_W\Ric-R_W$. The exterior
product and horizontal curvature calculations in the proof of
Lemma~\ref{d:horizontal} apply with $l=n-1$ horizontal factors. In the sum
$R_W=2\sum_{a<b\le l}\sec(e_a,e_b)$ one pair remains even when $n=3$.
Multiplying an interior cutoff by a function vanishing for $J\le1/4$ and equal to
one for $J\ge1/2$ bounds the integral on $B_{1/8}\cap\{J\ge1/2\}$ by $C_n/c_i$,
since $\int_{B_1}|\nabla^2u_i|^2\,\dd m_i=o(1)$ and $c_i$ has a positive lower bound.

At the remaining points we start at radius $1/100$ and halve it successively.
We stop at the first radius satisfying at least one of the inequalities
\[
 \rho_s^i\le b,\qquad
 \fint_{B_s}(|G_i-I|+s^2|\nabla^2u_i|^2)\ge\eta,\qquad
 |B_s|/s^n\ge\delta .
\]
We choose $b$ small before fixing $\eta,\delta$. For large $i$ none of the three stopping
conditions holds at the initial scale. Doubling gives $\rho_s^i\ge c_n b$ at every
stopping radius. The stopping balls admit a disjoint subfamily whose concentric
$5$-dilates cover the set. The selected balls satisfying the second condition have
vanishing total $m_i$-mass,
so \eqref{k:84.1} applies with
$s^{2l}/|B_s|=c_i m_i(B_s)/(\rho_s^i)^2$. For balls satisfying the third condition we
rescale at $5s$. The volume ratio is at
least $\delta/5^n$, so Theorem~\ref{g:local} gives $I_i(B_{5s})\le C_\delta s^{n-2}$.
Since $c_n b s^{n-1}\le m_i(B_s)\le C_n c_i s^n$, we have $s^{-1}\le C_b c_i$
and $\sum s^{n-2}\le C_b c_i\sum m_i(B_s)\le C_b' c_i$. Thus the normalized
contribution is at most $C(n,\delta,b)/M_i$. For the balls satisfying the first condition
we use the separation estimate
\begin{equation}\label{k:84.3}
 |u_i(z)-u_i(x)|\ge d(z,x)/2\quad(z\in B_2,\ d(z,x)\ge s).
\end{equation}
If separation failed, we could take $\eta,\delta\to0$ and rescale at a
distance $D_i\ge s$ for which the inequality fails. The initial approximation implies
$D_i\to0$.
For fixed $A\ge2$ choose a dyadic parent of radius in $[AD_i,2AD_i)$.
This radius precedes the stopping radius. By inclusion and doubling, the mean Gram error
tends
to zero on $B_{AD_i}$ and the actual volume ratio tends to zero at $D_i$.
The interior gradient bound persists under rescaling the coordinate
values by $D_i^{-1}$. Thus the preceding projection argument splits off
$\R^l$, and volume collapse bounds the dimension by $l$. The limit map
preserves distances, contradicting the choice of the two points. The target balls of radius $s/3$ about
the projected centers are therefore disjoint, and their preimages lie in the
corresponding stopping balls. By \eqref{k:81.1} we have
$\sum(\omega_l3^{-l}-b)s^l=o(1)$. Taking $b<\omega_l3^{-l}/2$ and applying
\eqref{k:84.1} proves \eqref{k:84.2}.

Suppose a sequence $r\downarrow0$ at $x$ gives a measured Euclidean tangent
in \eqref{k:77.1} and $\sigma(B_r(x))\ge c h(B_r(x))$.
For each fixed $r$ first choose a sufficiently good smooth approximation
with $x_i\to x$. The lower bound for open balls gives
$\sigma_i(B_{2r}(x_i))\ge\sigma(B_r(x))/2$. Put $s=16r$ and
$D_i=m_i(B_s(x_i))/\omega_l$. After scaling distances by $s^{-1}$,
the first measure $m_i/D_i$ has coefficient $c_i=s^n/(v_iD_i)$ relative
to the new volume. Choose the approximations diagonally so that
$D_i\ge m(B_s(x))/(2\omega_l)$ and the normalized balls converge on every
fixed enlargement. By scale invariance of $Q$ we may use $M_i=2v_iL_i$
in \eqref{k:84.1}, whereas
\[
 \frac{I_i^{\rm sc}(B^{\rm sc}_{1/8})}{M_i c_i}
 =\frac{D_i\,\sigma_i(B_{2r}(x_i))}{2s^{2n-2}}
 \ge c_n c .
\]
This contradicts \eqref{k:84.2}. At $m$-almost every point in the critical
dimension, $m(B_r)^2/r^{2n-2}$ has a finite positive limit. A positive
absolutely continuous density of $\sigma$ there would therefore give just
such a sequence by differentiation. Hence $\sigma\perp m$ in every case.

\paragraph{Identification of the limiting half-space}\label{k:model}
On an $\RCD(0,N)$ space of essential dimension $l=N-1$, $N\ge3$,
let $0\ne\nu\perp m$ be finite with bounded support and assume
$\nu(B_s)\le Ch(B_s)$ locally, where $h(B_s)=s^{2N-2}/m(B_s)$.
Suppose that every blow-up along a sequence of balls in the region under
consideration with $s_i\to0$ and $\liminf_i\nu(B_{s_i})/h(B_{s_i})>0$ contains no
line. Although the positive lower bound may depend on the sequence, we claim that
one can select such balls with a fixed positive threshold and
\begin{equation}\label{k:85.2}
 m(B_{Ls_i})/m(B_{s_i/L})\to L^{2N}\quad\text{for every }L>1 .
\end{equation}
We have $m(B_s)/\nu(B_s)\to0$ at $\nu$-almost every center. For the proof, cover a set of
full $\nu$-measure and zero $m$-measure by open sets of
arbitrarily small $m$-mass, select disjoint $B_{s/5}$ at scales violating the
assertion and use doubling of $m$. Since $\rho_s^2=m(B_s)/h(B_s)\le C m(B_s)/\nu(B_s)$, we have
$\rho_s\to0$ there. For $\lambda_j=2^{-j}$ take the first dyadic radius,
starting at a fixed large scale and decreasing, at which $\rho_s\le\lambda_j$.
On the bounded support the starting density is bounded below. Thus for all
large $j$ the crossing exists almost everywhere, and doubling gives
$\rho_s\asymp_N\lambda_j$. For each fixed $j$ the centers where this
first crossing ball has mass less than $\eta h$ have total $\nu$-mass
at most $C\eta$, uniformly in $j$. This follows by selecting disjoint balls of one fifth
the radius, using the small mass bound on the original balls and applying \eqref{k:83.1}
on the finitely many comparable density intervals
given by doubling. A single sufficiently small $\eta$ leaves at least half
the mass at each $j$, possibly at different centers.
This selection uses no hypothesis about lines. In particular it gives balls with
$s\to0$ and $\nu(B_s)\ge\eta h(B_s)$, since $\rho_s\ge c s$ locally by
volume comparison. On dividing the measures by $m(B_s)$ and $h(B_s)$,
respectively, the growth bound gives local compactness and the closed unit
ball retains mass at least $\eta$ for the second measure.
In each remaining ball the inequality $f\le C_\eta\lambda_j$
holds on a fixed fraction of its volume. Otherwise, blowing up a sequence of
counterexamples would give either an $l$-dimensional limit, where \eqref{k:81.2}
applies at an interior regular point, or a lower-dimensional limit carrying a
nonzero second measure, contrary to \eqref{k:82.1}.

For a pole as in \eqref{k:80.1}, outside an arbitrarily small neighborhood of the
pole, all rays through these balls satisfy $\tau\le Cs$, since longer extensions
would give a line in the limit. The local bound $h(B_s)\le Cs^{N-2}$ excludes atoms.
We claim that the centers corresponding to radii $s<\lambda_j^{1+\epsilon}$ have
total mass $o(1)$ for every $\epsilon>0$. In a disjoint subfamily, the part where
$f<\lambda_j/A$ has volume $O(\lambda_j^2/A^2)$ by \eqref{k:80.3}, while the
remainder of the fixed fraction found above has volume $o_A(\lambda_j^2)$ by
\eqref{k:85.1}. The total mass of the concentric $5$-dilates is at most a constant
times the total volume of the selected balls divided by $\lambda_j^2$.
Let first $j\to\infty$, then $A\to\infty$, and finally shrink the pole
neighborhood to zero. This proves the claim. Volume comparison supplies
the opposite bound $s\le C\lambda_j$.

For fixed dyadic $L>1$ and $\delta>0$ we count the selected balls with $J\le j\le2J$
between these two radius bounds. Each dyadic radius corresponds to only boundedly
many indices. A ratio
$\Theta_{s/L}/\Theta_{Ls}>1+\delta$ for
$\Theta_s=m(B_s)/(\omega_Ns^N)$ uses a logarithmic increment of
at least $\log(1+\delta)$. The overlapping intervals have multiplicity
$O_N(1+\log L)$ and the largest $\Theta_s$ is $O_N(2^{2\epsilon J})$.
At each point there are therefore at most $C(N,L,\delta)(1+\epsilon J)$ exceptions.
Integrating this count, choosing $\epsilon$ small and then $J$ large, and taking a
diagonal sequence in $L,\delta$ gives \eqref{k:85.2}.

By \eqref{k:82.1} the nonzero second measure in \eqref{k:77.1} forces
$l=n-1$. Choose a compact set of positive $\sigma$-mass and apply the
first part of the selection to its restriction $\nu$. This provides balls
with $s\to0$ and $\sigma(B_s(x))\ge\nu(B_s(x))\ge\eta h(B_s(x))$
before any assumption about lines. Restrictions and projections will
serve only to select the balls. On each selected ball we rescale the
full pair of measures by
\[
 D=m(B_s(x)),\qquad d'=s^{-1}d,\qquad
 m'=D^{-1}m,\qquad \sigma'=D s^{2-2n}\sigma .
\]
Writing $B'_t$ for balls in $d'$, we have, wherever the original bound holds,
\[
 m'(B'_t(y))\sigma'(B'_t(y))
 =s^{2-2n}m(B_{st}(y))\sigma(B_{st}(y))\le C t^{2n-2}.
\]
Thus the growth constant is unchanged. On bounded sets the first measure
of a ball of fixed positive radius has a uniform lower bound by volume
comparison, giving local compactness also for the second measure.
The first measures converge on balls since their limiting spheres
have zero mass at positive radii. Open balls pass the upper bound to
the limit, and the closed ball of radius $1+\epsilon$ retains at least
$\eta$ of the second mass for each $\epsilon>0$. Letting $\epsilon$
decrease to zero gives the same bound on the closed unit ball.

Consider all limits obtained by finitely many such blow-ups at bounded
centers with a positive lower bound for $\sigma(B_s)/h(B_s)$ at each
step. Every limit in this class is realized by a smooth sequence.
For each fixed ball we first approximate its center by $x_i$ and
put $D_i=m_i(B_s(x_i))\to D$. Under the above scaling the smooth
normalization constants become
\[
 v'_i=v_iD_i/s^n,\qquad L'_i=L_i s^n/D_i,\qquad
 \lambda'_i=s^2\lambda_i,\qquad v'_iL'_i=v_iL_i .
\]
Here $v_i,L_i$ denote the current divisors of the full volume and shifted
scalar curvature measures. For the $k$-th ball of a blow-up sequence,
choose the smooth index large enough to approximate both rescaled
measures locally weakly and the metric on balls of radius up to $k$
with error tending to zero, and to keep $v_iL_i\ge k$.
The product bound holds on this expanding family after slowing the
exhaustion if necessary. Repeating this diagonal choice a finite
number of times preserves the diverging product parameter.

A positive lower bound for the actual unit volumes along a subsequence
would give local noncollapse by comparison. Theorem~\ref{g:local}
would then bound the shifted scalar curvature integrals on compact
balls, while $L'_i\to\infty$ since $v'_i$ is bounded above. This would
annihilate the second measure. Thus the volumes tend to zero, the
dimension is at most $n-1$, and \eqref{k:82.1} forces equality.
The argument following \eqref{k:84.2} applies to this smooth realization,
so every such limit has $\sigma\perp m$.

Choose a member with the maximal number $j$ of Euclidean factors and
write it as $\R^j\times Y$ with $m=\dd z\,\dd m_Y$ and $N=n-j$ by
\cite{cGigli}. A purely Euclidean limit is excluded by the growth
bound and singularity. On a compact product box of positive mass,
project the restriction of $\sigma$ onto $Y$ and call the result $\nu$.
Product inclusions and doubling give
\[
 \begin{gathered}
 m(B_{2s}(z,y))\asymp s^j m_Y(B_s(y)),\\
 h(B_{2s}(z,y))\asymp s^j h_Y(B_s(y)),\qquad
 h_Y(B_s)=\frac{s^{2N-2}}{m_Y(B_s)} .
 \end{gathered}
\]
Covering the horizontal box by $O(s^{-j})$ balls of radius $s$ yields
$\nu(B_s)\le C h_Y(B_s)$. The projection is singular. At any
point of positive finite $(N-1)$-dimensional density of $m_Y$ the
entire horizontal fiber has $\liminf_{s\downarrow0}\rho_s>0$,
whereas $\rho_s\to0$ at $\sigma$-almost every point by the
differentiation argument above.

Conversely, if $\nu(B_s(y))\ge\eta h_Y(B_s(y))$, one of the covering
balls gives a horizontal center $z$ with
\[
 \sigma(B_{2s}(z,y))\ge c s^j\nu(B_s(y))
 \ge c\eta s^j h_Y(B_s(y))\ge c'\eta h(B_{2s}(z,y)).
\]
The corresponding rescaling of the full pair therefore has a limit
in the same class. As the change from $s$ to $2s$ is fixed, any line
in the base blow-up would supply a $(j+1)$-st Euclidean factor,
contrary to maximality.

For $N\ge3$ the selection \eqref{k:85.2} now applies on $Y$. Combining
it with the preceding lift and the volume cone theorem \cite{kCone}
gives a member of the class of the form $\R^j\times C(Z)$ with
radial measure proportional to $s^{N-1}\,\dd s$. Each compact part of the vertex slice
admits a cover of total $h$-weight $O(r^{n-2-j})=O(r^{N-2})$,
so the full second measure gives it zero mass. Choose a compact
product box of positive mass a positive distance from the vertex.
Apply the first part of the selection to its projection and lift the
resulting balls as above. The radial segments at these base centers
extend a fixed positive distance in both directions. They give a
line in the further blow-up, contradicting maximality once more.
Hence $N=2$.

The remaining factor is $\RCD(0,2)$. By the one-dimensional classification
\cite{cKL}, in interior arc length coordinates its measure has the form
$g(t)\,\dd t$ with $g>0$. By \cite[(2.21) and the one-dimensional characterization
following it]{kCM}, $\mathrm{CD}(0,N)$ on an interval gives concavity of
$g^{1/(N-1)}$. In our case $g$ itself is therefore concave, with the argument
applied first on short geodesically convex arcs in the circle case. Since
$\nu(B_s)\le Cs$ on every compact interior arc, singularity forces the projected
measure to be supported on the endpoints. Exhausting the product by countably many compact boxes
shows that the entire second measure is carried by the endpoint slices.
At an endpoint of positive projected mass, placed at
$t=0$, the growth bound gives $\int_0^s g\le Cs^2$ and hence $g(0+)=0$. Concavity
yields
\[
 \frac{s}{2}g(s)\le \int_0^s g(t)\,\dd t,\qquad
 0<\frac{g(s_0)}{s_0}\le\frac{g(s)}s\le 2C
       \qquad(0<s<s_0).
\]
By monotonicity, $g(t)/t$ converges to $a_0\in(0,\infty)$ as $t\downarrow0$. The
growth bound also gives $\sigma$ a locally bounded Lebesgue density on the endpoint
face. Blowing up at a Lebesgue point of positive density, we obtain
\begin{equation}\label{k:86.1}
 \R^{n-2}\times[0,\infty),\qquad m=b_n t\,\dd z\,\dd t,\qquad
 \sigma=c\,\dd z\otimes\delta_0,\quad c>0 .
\end{equation}
The constant $b_n$ gives the unit ball mass one. In what follows we normalize this
mass to $\omega_n$, so that $b_n=2\pi$.

On the smooth manifolds we use the shifted Ricci tensor and its associated energy,
\[
 P_i=\Ric_i+\lambda_i g_i,\quad
 E(u)=|\nabla^2u|^2+\tr(\dd u\,P_i\,\dd u^*),\qquad
 e^{\mathrm{av}}_x(s;u)=s^2\fint_{B_s(x)}E(u).
\]
A diagonal choice lifts \eqref{k:86.1} to the smooth sequence, where we normalize
the second measure to have unit density along the axis. In this normalization we
write
\[
\begin{gathered}
 m_i=v_i^{-1}\,\dd V_i,\quad \sigma_i=S_i^{-1}(\tr P_i)\,\dd V_i,\quad
 M_i=S_iv_i\to\infty,\quad v_i\to0,\\
 \Theta_x(s)=\frac{m_i(B_s(x))}{\omega_ns^n},\quad
 H_x(s)=\frac{\sigma_i(B_s(x))}{\omega_{n-2} s^{n-2}}.
\end{gathered}
\]
Uniformly for bounded centers and bounded radii, we can arrange
\begin{equation}\label{k:106.1}
 H_x(s)\Theta_x(s)\le C,\qquad \Theta_x(s)\ge1-o(1),
\end{equation}
and pointed convergence to
\begin{equation}\label{k:106.2}
 (\R^{n-2}\times[0,\infty),0,2\pi t\,\dd z\,\dd t,\dd z\otimes\delta_0).
\end{equation}
Dividing distances by $s$ and the two measures by
$\theta s^n,s^{n-2}/\theta$, with $\theta=\Theta_x(s)$, replaces $(v_i,S_i)$ by
$(v_i\theta,S_i/\theta)$ and leaves both $M_i$ and $H\Theta$ unchanged. The final
constant rescaling of $\sigma_i$ affects only the growth constant. Bishop--Gromov
comparison with arbitrarily large fixed balls in the limit gives the lower bound in
\eqref{k:106.1}, and a diagonal choice ensures all these bounds on a sequence of
expanding balls.

\subsection{Stopping scales and off-axis estimates}\label{k:offaxis}
We now use the horizontal projection of the limiting half-space to locate the
curvature mass on the approximating manifolds. On expanding balls we choose harmonic
maps $u=u_i$ converging to this projection, with $|\dd u|\le C_n$ and
$\int(E(u)+\lambda_i)\,\dd m_i=o(1)$ on slightly smaller expanding balls. Both
estimates follow from strong convergence of the gradients and the Bochner formula
with a cutoff. The stopping rule uses the determinant of the averaged Gram matrix.
We write
\[
 G_x(s)=\fint_{B_s(x)}\dd u\,\dd u^*,\quad J_x(s)=\sqrt{\det G_x(s)},\quad
 e_x^{\mathrm{stop}}(s;u)=\Theta_x(s)s^{2-n}\int_{B_s(x)}E(u)\,\dd m_i .
\]
Unique continuation for harmonic linear combinations ensures that $G$ is positive
definite. As the radius decreases from $16$ at a center $x\in B_4$, we denote by
$q_x$ the first radius at which equality holds in one of the inequalities
\begin{equation}\label{k:114.1}
 H_x(s)\ge\tau J_x(s),\qquad
 J_x(s)\Theta_x(s)\ge c,\qquad e_x^{\mathrm{stop}}(s;u)\le\zeta_i ,
\end{equation}
where we fix small $\tau,c>0$ and require $\int E(u)\,\dd m_i=o(\zeta_i)$ on the
expanding region, with $\zeta_i\downarrow0$. At $s=16$ the limiting axial
section has radius at least $\sqrt{16^2-4^2}$, $J_x(16)\to1$ and
$\Theta_x(16)\ge1-o(1)$ uniformly. Thus all three inequalities are initially
strict. On each smooth manifold, $\Theta_x$ is bounded on the compact region
under consideration and $H_x(s)=O_i(s^2)$ there. Since $H_x\Theta_x\ge\tau c$
as long as these inequalities hold, the stopping radii have a positive lower bound for
each $i$. By continuity of the ball integrals, $q_x$ is the largest radius of equality.
Projecting the closed equality set over each compact interval $[r,16]$, $r>0$, shows that
$x\mapsto q_x$ is Borel. For $q_x\le s\le16$ we have
\begin{equation}\label{k:114.2}
 c\le J_x(s)\Theta_x(s)\le C_0=C/\tau,\qquad
 \sup_{x\in B_4,\,q_x\le s\le16} v_i\Theta_x(s)\to0 .
\end{equation}
The first assertion follows from the stopping inequalities. For the second,
$H\Theta\ge\tau c$ throughout this interval, whereas any fixed positive lower bound
for the actual volume ratio would imply $H\Theta\le C/M_i$ by Theorem~\ref{g:local}.

At each such scale $s$ we normalize the map and the two measures by
\[
 w_{x,s}=G_x(s)^{-1/2}(u-u(x))/s,\qquad
 m_{x,s}=m_i/(\Theta_x(s)s^n),\qquad
 \sigma_{x,s}=\Theta_x(s)\sigma_i/s^{n-2} .
\]
On each fixed enlargement the rescaled maps converge to orthogonal projection onto
the horizontal factor, and every such sequence admits a subsequential limit of the
form
\begin{equation}\label{k:114.3}
 \R^{n-2}\times[0,\infty),\quad \dd m=2\pi f(t)\,\dd z\,\dd t,\quad
 c_1t\le f(t)\le C_1t,\quad 0\ne\sigma'\le C\,\dd z\otimes\delta_0 ,
\end{equation}
where $f$ is concave and the base point has height at most one.

Since $G_x(s)\le C_nI$ and $J_x(s)\Theta_x(s)\ge c$, we have
$\|G_x(s)^{-1/2}\|\le C\Theta_x(s)$. Thus, in the metric $s^{-2}g_i$,
\[
 \int_{B_1}E(w_{x,s})\,\dd m_{x,s}
 \le\frac{s^{2-n}}{\Theta_x(s)}\|G_x(s)^{-1}\|
               \int_{B_s(x)} E(u)\,\dd m_i
 \le C e_x^{\mathrm{stop}}(s;u)\le C\zeta_i .
\]
For adjacent scales in this interval we normalize first with the matrix of the larger
ball. On that ball the mean Gram matrix is $I$. Poincar\'e applied
to the gradient lengths of fixed linear combinations gives vanishing
$L^2$ oscillation, hence by squaring and polarization vanishing mean
absolute Gram error. Doubling transfers this error to the concentric half
ball and gives
$(1-o(1))G_x(2s)\le G_x(s)\le(1+o(1))G_x(2s)$.
For each fixed enlargement iterate only a bounded number of times, using
the initial convergence for radii above $16$. The mean value inequality
for subsolutions on the larger ball now gives uniform interior gradient
bounds. By inclusion and doubling, the same Gram comparison holds on
neighboring balls. In particular, whenever $d(y,x)\le C's$ and $(C')^{-1}\le r/s\le C'$,
\begin{equation}\label{k:114.4}
 G_x(s)^{-1/2}G_y(r)G_x(s)^{-1/2}=I+o_{C'}(1)
\end{equation}
without imposing any stopping condition at $y$. At concentric scales $q_x\le s\le r\le16$
and for any
$\kappa>0$, all sufficiently large $i$ satisfy
\begin{equation}\label{k:114.5}
 C^{-1}(s/r)^\kappa G_x(r)\le G_x(s)\le C(r/s)^\kappa G_x(r),
 \qquad\Theta_x(s)\le C(r/s)^\kappa\Theta_x(r).
\end{equation}
For the volume estimate we first use the exponent $\kappa/(n+1)$ in the matrix
estimate and then take determinants. The gradient estimate also gives
$G_y(r)\le C(n,C')G_x(s)$ for all $r\le s$ and $d(x,y)\le C's$.

We now identify the limit as $s\to0$. Write $\theta=\Theta_x(s)$. Under this
rescaling the constants become $v'=v_i\theta$ and $S'=S_i/\theta$, with $S'v'=M_i$
and $H'\Theta'=H\Theta$. For each fixed $A\ge1$ we have
\[
 \Theta'_x(A)=\frac{\Theta_x(As)}{\Theta_x(s)}
 \ge\frac{c}{C_0}\frac{J_x(s)}{J_x(As)}
 =\frac{c}{C_0}(1+o_A(1)).
\]
The lower bound persists even if $\theta$ diverges. The preceding fixed-ball
estimates allow us to apply the projection argument of
Section~\ref{k:max} to $w_{x,s}$. It splits off $\R^{n-2}$ with the
prescribed projection. Since $v_i\Theta_x(s)\to0$, the dimension is at
most $n-1$. Thus the growth bound at all scales forces
the remaining factor to have mass at least $c'A^2$ for large radii $A$. It therefore
cannot be compact or a line, since a nonnegative concave function on the line is
constant.
By the one-dimensional classification \cite{cKL} and the characterization
of $\mathrm{CD}(0,2)$ above, the factor is a ray with positive concave
density $2\pi f$. Concavity makes $f(t)/t$ nonincreasing, and the
quadratic lower growth forces its limit at infinity to have a uniform
positive lower bound.

Applying \eqref{k:84.2} with product constant $CM_i$ shows that the second measure
is singular, so the interior growth bound forces it to be supported on the axis. On
balls centered on the axis we have $m(B_s)\ge c's^n$, whence
$\sigma'(B_s)\le Cs^{n-2}$ and $\sigma'\le C\,\dd z\otimes\delta_0$. Since the closed
unit ball carries mass at least $\omega_{n-2}\tau c$, its intersection with the axis
contains a Lebesgue point at which the density has a fixed positive lower bound. At
this point the product structure and growth estimate give, for sufficiently small
$s$,
\[
 s^{n-2}\int_0^{s/2} f(t)\,\dd t
 \le C m(B_s)\le C\,s^{2n-2}/\sigma'(B_s)\le C' s^n .
\]
It follows that $f(0+)=0$, and the argument preceding \eqref{k:86.1} bounds the
initial limit of $f(t)/t$ from above uniformly, completing the proof of
\eqref{k:114.3}.

For each stopping radius we choose a model and denote the corresponding height in
the original metric by $h_x$. If $q_y/s\to0$ and $d(x,y)\le Cs$ with $q_x\le s\le16$, the
limiting height of $y$ is zero.
For each fixed small $a>0$, \eqref{k:114.4} compares $G_y(as)$ with
$G_x(s)$, so \eqref{k:114.2} bounds the limiting ball ratios at $y$
independently of $a$, which is impossible at an interior point. For comparable
stopping radii, neighboring models assign heights to the same point that agree up to
$o(s)$, since the metric boundary is intrinsic.

The height comparison allows us to pack ellipsoids in the horizontal image. We say
that $x$ is near the axis if $h_x\le\epsilon_0 q_x$, where $\epsilon_0(n)$ is
sufficiently small. For two such centers satisfying $r=d(x,y)\ge\max(q_x,q_y)/100$,
let $s=\max(r,q_x,q_y)$. We have
\begin{equation}\label{k:115.1}
 |G_x(s)^{-1/2}(u(x)-u(y))|\ge r/2
\end{equation}
by the height comparison, since $r/s\ge1/100$ and in units of $s$
both heights are at most $\epsilon_0+o(1)$. For a negligible stopping
radius the limiting height is zero, and for comparable radii we use
agreement of the intrinsic boundaries. Thus a dimensional choice of
$\epsilon_0$ suffices. For sufficiently small dimensional $a>0$ with
$6a<1/200$,
the ellipsoids $\mathcal{E}(x,a)=u(x)+G_x(q_x)^{1/2}B_{a q_x}(0)$ associated with
the two centers are disjoint. In the $G_x(s)^{-1/2}$ coordinates both radii are
bounded by $3as$, by \eqref{k:114.4} and dyadic iteration, with the matrix square
root contributing a factor of at most $2(s/q_x)^{1/2}$. This bound is independent
of $c,\tau$ once $i$ is sufficiently large.
We select disjoint balls $B_{q_j/100}(x_j)$, each time taking a radius at least half
the supremum of those still available. The balls $B_{q_j}$ then cover all near-axis
balls $B_{q_x/4}$, and
\begin{equation}\label{k:115.2}
 \sum_j J_{x_j}(q_j)q_j^{n-2}\le C_n,
\end{equation}
since the image and the matrix norms are bounded in terms of dimension. The selected
balls satisfying $H=\tau J$ therefore have total mass at most $C_n\tau$.

Let $\mathcal A_i$ consist of all $(z,b)$ with $z\in B_4$,
$0<b\le16$ and $e_z^{\mathrm{stop}}(b;u)\ge\zeta_i$, allowing also $b<q_z$. The same
Vitali covering argument gives a disjoint subfamily $B_{b_j}(z_j)$. Each omitted ball
meets a selected one with $b\le2b_j$.
Since $d(z,z_j)<b+b_j\le3b_j$, every $(z,b)\in\mathcal A_i$
satisfies, for fixed $A\ge1$,
\[
  B_{Ab}(z)\subset B_{(2A+5)b_j}(z_j)
  \qquad\text{for some }j .
\]
By \eqref{k:106.1}, monotonicity of ball masses and disjointness,
\begin{equation}\label{k:115.3}
\begin{aligned}
 \sigma_i\left(\bigcup_{(z,b)\in\mathcal A_i} B_{Ab}(z)\right)
 &\le \sum_j\sigma_i(B_{(2A+5)b_j}(z_j))\\
 &\le C_A\sum_j b_j^{n-2}/\Theta_{z_j}(b_j)
 \le C_A\zeta_i^{-1}\int E(u)\,\dd m_i=o(1).
\end{aligned}
\end{equation}
For the mass estimate we use the two original families to define
\[
 \begin{gathered}
 \mathcal N_i=\{x\in B_4:h_x\le\epsilon_0q_x\},\\
 F_i=B_1\setminus\left(
   \bigcup_{(z,b)\in\mathcal A_i}B_{100b}(z)
   \ \cup\!\bigcup_{x\in\mathcal N_i}B_{q_x/4}(x)\right).
 \end{gathered}
\]
In particular the first union is covered by the selected
$B_{205b_j}(z_j)$, and the second by the previously selected $B_{q_j}(x_j)$.

For each dyadic $d$, let $F_i(d)$ denote the layer $d\le J_x(q_x)<2d$ of $F_i$. We
have $v'=v_i/d=o(1)$ uniformly on nonempty layers by \eqref{k:114.2}. To choose the
parent balls we use $s_x=\max\{s\in[q_x,16]:J_x(s)\le4d\}$, so that
$J_x(s_x)\asymp d$. For $s_x\ge10^{-2}$ the parameter $d$ has a dimensional lower
bound and a single fixed unit parent suffices, with $G=I$. In the remaining case we
select disjoint parent balls $B_s(x)$ at $s=s_x$ whose concentric $5$-dilates
cover the layer, and put $G=G_x(s)$. By \eqref{k:114.1},
\begin{equation}\label{k:115.4}
 \sum_{\text{parents at }d}d s^{n-2}\le C(n,\tau,c).
\end{equation}
In the parent metric $s^{-2}g_i$ set $w=G^{-1/2}(u-u(x))/s$ and
$\dd V^{\mathrm{sc}}=s^{-n}\dd V_i$, with $s=1$ for the fixed parent.
On each required fixed enlargement we have
\begin{equation}\label{k:115.5}
 |\dd w|\le C,\qquad \int E(w)\,\dd V^{\mathrm{sc}}=o(v'),\qquad
 |B_{Cs}(x)|\le C'v's^n,
\end{equation}
uniformly throughout the layer by \eqref{k:114.2}--\eqref{k:114.4}.
Here $|B_{Cs}(x)|$ is measured in the original metric. In rescaled units
$\dd V^{\mathrm{sc}}=v_i\Theta_x(s)\,\dd m_{x,s}\asymp v'\,\dd m_{x,s}$
since $J_x(s)\asymp d$. We take
$B_{20s},B_{5s}$ as the outer and target balls, respectively, or $B_4,B_1$ for the fixed parent.

Within a fixed layer, every center $z$ in the outer ball satisfies
\begin{equation}\label{k:116.1}
 q_z\le Cs,\qquad G_z(q_z)\le CG .
\end{equation}
If $q_z/s\to\infty$, the parent center would lie at distance $o(q_z)$ and satisfy
$q_x\le s$. The height comparison would then put $z$ near the axis, contradicting
$x\in F_i$. The matrix bound follows from the gradient estimate for harmonic
functions. For the fixed parent both estimates are immediate.

At centers with $J_z(q_z)<a_0d$ for a small dimensional constant $a_0$, there is a
radius $b_z\in[q_z,s]$ with $J_z(b_z)=a_0d$. For small $a_0$, \eqref{k:116.1} and
\eqref{k:114.4} exclude $q_z$ comparable to $s$. Continuity then gives a crossing, and
\eqref{k:114.4} gives $b_z=o(s)$. For the fixed parent use
$J_z(1)\to1$. Select a disjoint subfamily whose fivefold dilates cover
these centers. Comparing the lower bound
$\omega_{n-2}\tau a_0d b_z^{n-2}$ for the second measure of each ball with the upper
bound $Cd\,s^{n-2}$ for the parent gives
\begin{equation}\label{k:116.2}
 \sum b_j^{n-2}\le Cs^{n-2} .
\end{equation}
The concentric $20$-dilates of these balls remain disjoint from the
retained layer. For a point $y$ in an enlarged ball with $q_y\le b_z$, the gradient
bound gives $J_y(q_y)\le C(n,20)a_0d<d$. For comparable radii the same conclusion
follows from \eqref{k:114.4}, whereas if $b_z=o(q_y)$, the relative height of $y$
tends to zero, which is impossible in $F_i$.

For centers satisfying $J_z(q_z)\ge a_0d$, the matrix $G^{-1/2}G_z(q_z)G^{-1/2}$ has
uniform two-sided bounds by the determinant estimate and \eqref{k:116.1}. As before
we select disjoint balls of one hundredth the stopping radius among the near-axis
centers. In the parent coordinates the corresponding ellipsoids have volumes bounded
below by a fixed multiple of $q_j^{n-2}$ and lie in a ball of radius $Cs$, so
$\sum q_j^{n-2}\le Cs^{n-2}$. The balls of one quarter the stopping radius are
disjoint from $F_i$.

Our aim is to prove the following estimate on the part of the layer inside the
target ball,
\begin{equation}\label{k:116.3}
 \int_{F_i(d)\cap\text{target}}R_i^+\,\dd V_i
 \le Cs^{n-2}(v')^{-1/2}.
\end{equation}
In the outer ball remove the closed balls of radii $5b_j$ and $q_j/20$
about the respective centers selected for this parent. The fivefold
cover removes every center with $J_z(q_z)<a_0d$. By the Vitali selection,
each unselected near-axis center with $J_z(q_z)\ge a_0d$ lies within
$3q_j/100<q_j/20$ of a selected center.

For $\delta_0>0$ chosen sufficiently small as below and $z$ in a bounded
region, let $t=t(z)$
be the smallest radius with $\Vrat_t(z)=\delta_0$, where
$\Vrat_r(z)=|B_r(z)|/V_{-\lambda_i/(n-1)}(r)$ uses the actual Riemannian
volume. Such radii exist for large $i$ by smoothness and collapse.
At each center remaining after the two deletions, put $D=h_z\asymp q_z$.
Then $|B_D|\asymp v'D^n$ and $t=o(D)$.
At distances much larger than both stopping radii the two centers lie on the model
axis. Since $G_z(q_z)\le C G_z(r)$ for $q_z\le r\le16$ by the harmonic gradient
estimate, the smallest singular value of the limiting horizontal map in parent
coordinates has a uniform positive lower bound. Both the local normalizations and
their inverses are uniformly bounded.

For $s_0\le D\le 2s_0$, it follows that the number of disjoint balls of radius
$a s_0$ in $B_R$ is at most $C_a(R/s_0)^{n-2}$ whenever $R\ge s_0$. We partition the
horizontal image into sets of diameter $s_0$. Two centers projecting
to the same set must be at distance $O(s_0)$, since otherwise rescaling at their
mutual distance would give distinct points of height zero with the same horizontal
projection. Doubling bounds the number of centers in each set.

\paragraph{The cylinder scale}\label{k:cylinder}
In parent units temporarily write $u$ for the projection after
normalization at the individual center $x$. In particular, we can
subtract its value there and apply the inverse square root of the Gram
average of $w$ at $q_x$. The bounds following \eqref{k:116.2} and
\eqref{k:116.1} control this matrix and its inverse. This constant
change preserves harmonicity and the fibers. By concavity, the density in the stopping model
\eqref{k:114.3} has oscillation of order $O(b)$ relative to its central value on
$B_{bD}$. Suppose that $a=o(D)$ and that for every $a\le r\le bD$ we have
\begin{equation}\label{k:91.1}
 \fint_{B_r}|\dd u\,\dd u^*-I|+e^{\mathrm{av}}_x(r;u)=o(1).
\end{equation}
We claim that every rescaling with $a\le r=o(D)$ and $\Vrat_r(x)\to0$
converges, after normalizing the mass of the unit ball, to measured $\R^l$.
For each fixed $A\ge1$ we can apply \eqref{k:91.1} at $Ar$. The projection
argument of Section~\ref{k:max} gives an $\R^{n-2}$ factor with the prescribed
projection, and collapse leaves at most one further dimension. In units of
$D$ the center is an interior point of the half-space model with continuous
positive density. Taking successively smaller fixed fractions of $D$ and
diagonalizing, choose $q=o(D)$ with $q/r\to\infty$ such that every fixed
enlargement at $q$ tends to measured Euclidean space.

If the approximation fails at $r$, choose a small positive threshold for
the pointed measured Gromov--Hausdorff distance of the normalized unit ball from the
Euclidean one. Take the last bad dyadic radius $r_*\in[r,q]$ in the
increasing chain starting at $r$. Then $r_*/q\to0$ and
$\Vrat_{r_*}\le\Vrat_r\to0$. In the limit at $r_*$ every larger dyadic
scale is close to measured $\R^l$. A point, compact interval or circle as
remaining factor gives only $\R^{n-2}$ at infinity, and a ray gives a
half-space based at a boundary point. Both metric models are uniformly
separated from $\R^l$. By \cite{cKL} only a line remains, and its density
is constant by concavity. This contradicts failure at the unit scale.

Fix $\epsilon>0$ smaller than these separation gaps and small
enough for the volume comparisons below. For all sufficiently small
$\delta_0>0$, any limit at $a$ with $\Vrat_a(x)\le\delta_0$ is within $\epsilon$ of
measured $\R^l$ on every enlargement by a fixed factor $A\ge1$, after normalization at
that scale. Otherwise we could take $\delta_j\downarrow0$ and choose in each such limit a
factor $A_j$ for which the approximation fails. With $A_j$ fixed, we choose an
approximating index $i_j$ so large that
\[
 r_j=A_j a_{i_j},\qquad r_j/D_{i_j}<1/j,\qquad
 \Vrat_{r_j}\le\Vrat_{a_{i_j}}\le 2\delta_j ,
\]
the errors in \eqref{k:91.1} tend to zero and the discrepancy is at least
$\epsilon/2$. This contradicts the preceding vanishing-ratio assertion.
We now fix $\delta_0$ and claim that if $\Vrat_a(x)=\delta_0$, the limit
at scale $a$ is
\begin{equation}\label{k:91.2}
 \R^l\times S^1(L).
\end{equation}
At scale $a$ we first pass to the limit with respect to the actual volume. The lower
bound $\delta_0>0$ identifies the limit measure as $\HH^n$ by
\cite[Theorem~1.2]{kDPG}, while \eqref{k:91.1} and the splitting theorem
\cite{cGigli} identify the limit as $\R^{n-2}\times Y$, where $Y$ satisfies
$\RCD(0,2)$. By \cite[Proposition~2.15]{kDPG} a constant rescaling of the factor
measure gives $\HH^2$, so \cite[Theorem~1.1]{kLSt} implies that $Y$ is a surface of
nonnegative Alexandrov curvature. If $\alpha$ denotes the asymptotic
area ratio of $Y$, integration over the Euclidean factor and dominated
convergence give
\[
 \lim_{R\to\infty}\frac{\HH^n(B_R)}{\omega_nR^n}
 =\omega_n^{-1}\int_{|z|<1}\alpha\pi(1-|z|^2)\,\dd z
 =\alpha\le\delta_0 .
\]
For $\alpha>0$ a blow-down of $Y$ with rescaled area is noncollapsed
and has the same volume ratio at all radii. By \cite{kCone} its link has
length $2\pi\alpha$, hence diameter at most $2\pi\delta_0$. Its unit cone ball
is too close to a ray for the chosen separation. For $\alpha=0$, compact
$Y$ would leave only $\R^{n-2}$ at infinity. A noncompact $Y$ has a ray,
so a blow-down is nontrivial, and \cite[Theorem~1.2(ii)]{kDPG} bounds its
dimension by one. The separation argument at large scales again forces a line.

There are therefore pairs of segments from the base point of equal lengths tending
to infinity with the ratio of their endpoint distance to their length tending to
two. Toponogov comparison preserves this limit when the segments are restricted to
any fixed length, yielding a line in $Y$ by a diagonal limit. Splitting off
this line leaves a one-dimensional factor. It is compact since a ray in
that factor would give a second unbounded direction in the blow-down. The exclusion of codimension-one singularities in
noncollapsed Ricci limits \cite{CJN} rules out a boundary, so this factor is a
circle. Since $\delta_0<1$, we have $L<2$, and the unit ball volume
\[
 \omega_{n-1}\int_{-L/2}^{L/2}(1-v^2)^{(n-1)/2}\,\dd v
 \qquad (0<L<2)
\]
is strictly increasing in $L$, which determines the circumference uniquely.

Given $0<\gamma\le1/4$, we choose first the accuracy of the approximation and then
$\delta_0$ so that
$2^{l-\gamma}\le |B_{2r}|/|B_r|\le 2^{l+\gamma}$ for
$a\le r\le bD/2$ when $\Vrat_a(x)\le\delta_0$.
For $r=o(D)$ the preceding approximation applies with $r$
as the lower endpoint in \eqref{k:91.1}, since $\Vrat_r\le\Vrat_a$.
When $r/D$ stays positive the stopping model gives the same bound
by taking $b$ small, using its $O(b)$ relative density oscillation.
Iteration and $|B_{bD}|\asymp v'D^n$ give, for $a\le r\le bD$,
\begin{equation}\label{k:91.3}
 \frac{|B_r|}{|B_{bD}|}\ge c(r/D)^{l+\gamma},\qquad
 \Vrat_r(x)\ge c v'(D/r)^{1-\gamma},\qquad
 a/D\ge c(v')^{1/(1-\gamma)} .
\end{equation}

Choose $\xi_i\downarrow0$ slowly enough that $\zeta_i=o(\xi_i)$, the
parent energy in \eqref{k:115.5} is $o(\xi_i v')$ and the normalized
energies at fixed positive fractions of $D$ are $o(\xi_i)$. For the last
condition we diagonalize over dyadic fractions and use doubling between
them. Our stopping radius is the largest $a\in[t(x),bD]$ satisfying
\begin{equation}\label{k:92.1}
 e^{\mathrm{av}}_x(a;u)\ge\xi_i(a/D)^{1/2},
\end{equation}
with $a=t(x)$ if no such radius exists. Whenever the energy criterion is met, $a$ is
$o(D)$. By the Poincar\'e inequality, adjacent Gram averages differ by at most
$C\sqrt{e^{\mathrm{av}}_x(2r;u)}$. Above $a$ these differences
sum to at most
$C\sqrt{\xi_i}\sum_{2^ja\le bD}(2^ja/D)^{1/4}\le C'\sqrt{\xi_i}$,
using the adjacent larger ball for the last incomplete interval. Whenever the energy
criterion determines $a$, continuity gives equality in the defining inequality. The
fixed-fraction Gram approximation
and Poincar\'e on each ball now give \eqref{k:91.1}. At every radius selected by
the energy criterion we therefore have
$\int_{B_a}E(u)\,\dd V\ge c\xi_i(a/D)^{1/2}\Vrat_a(x)a^{n-2}
\ge c\xi_i v'a^{n-2}$. Selecting disjoint balls whose fivefold dilates cover all centers
satisfying the energy criterion gives
\begin{equation}\label{k:92.2}
 \sum a_j^{n-2}=o(1)
\end{equation}
in parent units. The local affine changes satisfy
$E(A_j w+b_j)\le\|A_j\|^2E(w)$ with uniformly bounded $\|A_j\|$,
so the sum over the disjoint balls is controlled by the parent energy in \eqref{k:115.5}.
We obtain $G_i$ by removing from the outer ball both the preceding closed balls of radii
$5b_j$ and $q_j/20$ and the closed balls of radii $5a_j$ about the selected centers
satisfying the energy criterion.
Here $b_j$ and $q_j$ are also expressed in parent units.
For fixed $i$ each selection is finite by disjointness and the positive
lower bounds for $q_z$ and $t(z)$ on the outer ball. Thus $G_i$ is open.
The fivefold dilates cover all centers satisfying the energy criterion, so
$a=t(y)$ at every $y\in G_i$. The cylinder limit gives
\begin{equation}\label{k:92.3}
 t(y)\ge c(v')^{4/3}D(y),\qquad
 \sup_{d(x,y)\le Ct(y)}|t(x)/t(y)-1|=o_C(1).
\end{equation}
On the cylinder the actual volume ratio is strictly decreasing
through $\delta_0$ at radius one and is independent of the center. In
units of $t(y)$, volume convergence at the moving centers brackets the
threshold radius between $1-\epsilon$ and $1+\epsilon$ for each
$\epsilon>0$ small, proving the second assertion uniformly by compactness.

Fix $1000c_1$ less than the injectivity radius of the cylinder.
In units of $t(y)$ the ball of radius $200c_1$ converges to a Euclidean
ball by \eqref{k:91.2}. Keep the prescribed $n-2$ harmonic components,
which converge to orthonormal horizontal coordinates after the local
constant normalization. Approximate just the two complementary linear
coordinates by harmonic functions using \cite[Corollary~4.12]{uAH}.
On smaller balls strong gradient convergence and polarization give
vanishing Gram error for the full map $U_y$. Testing Bochner with a
cutoff and subtracting the constant limiting squared gradient gives
vanishing scaled Hessian energy. The subsolution mean value estimate
for the positive excess of squared gradient lengths, applied to a finite
net of unit linear combinations, gives the required splitting gradient
bounds. Volume convergence and comparison give almost maximal volume
at all smaller interior scales. Thus the argument for \eqref{d:inverse}
applies to this very map on $B_{20c_1t(y)}$. In particular it is injective,
and the lower image distance bound of order $r^{3/2}$ in chart units
excludes a kernel of the differential, which would give $O_i(r^2)$
along a geodesic. Taking exponent two in \eqref{d:inverse} gives
\begin{equation}\label{k:92.4}
 \fint_{B_{10c_1t(y)}}\!
 \left(\sigma_{\min}(\dd U_y)^{-2}+(c_1t(y))^2|\nabla^2U_y|^2\right)
 \le C .
\end{equation}
In particular, \eqref{t:directional} applies on fixed smaller fractions
of these balls to the first $n-2$ components, which are the original
parent projection up to a uniformly invertible constant affine change.
Here the local normalization also gives the required mean squared Gram
error by the gradient bound.

\begin{lemma}\label{k:leaf}
For all sufficiently large $i$, $G_i$ contains no compact connected
component without boundary of a regular fiber of the parent projection $w$.
\end{lemma}
\begin{proof}
Suppose that such a component $\Sigma$ exists. Throughout this proof
$u=w$ denotes the single parent projection of \eqref{k:115.5}.
For $y\in\Sigma$ and $c_1t(y)\le s\le d_0 D(y)$,
where $0<d_0<\min\{1/12,b/8\}$ is fixed sufficiently small, we
consider
\[
 s^{-1}\max_{p\in\overline B_s(y)}
       \{d(p,\Sigma)-|L_y^{-1}(u(p)-u(y))|\},
\]
where $L_y$ is the positive square root of the average Gram matrix of
$u$ at radius $t(y)$. In the chart $U_y$ the first $n-2$ components are
$A_y(u-u(y))$. By \eqref{k:91.1},
$A_yL_yL_y^* A_y^*=I+o(1)$, so replacing $A_y$ by $L_y^{-1}$
changes horizontal lengths by a factor $1+o(1)$. At the lower
endpoint and at each smaller fixed multiple the expression is $o(1)$.
After translating the image of $y$ to zero, set $r=c_1t(y)$. The image of
$\partial B_{6r}(y)$ is at distance at least $6r-o(r)$ from
zero by uniform metric approximation. Since the chart is a diffeomorphism
on a neighborhood of the closed ball, the boundary of the image of
$B_{6r}(y)$ lies in the image of its boundary. Thus the image contains
the Euclidean $4r$-ball. For $p\in B_r(y)$ set the first $n-2$ coordinates
of $U_y(p)$ to zero and join the result to zero by a segment in the
coordinate fiber. Its lift lies in $\Sigma$, and the distance from $p$
to the lifted endpoint is at most the horizontal displacement plus $o(r)$. If the expression
ever takes a value at least $\eta<1/20$, we choose a point and radius at which
this occurs with $s/D(y)$ within a factor $1+o(1)$ of the infimum over all such
pairs.

By the preceding classification, the limit on $B_5$ is a ball in Euclidean space of
dimension $l$ or in a flat cylinder. When $s\gg t(y)$ and $s=o(D)$, comparison with
$At(y)$ followed by $A\to\infty$ forces the volume ratio to vanish. When $s$ is
comparable with $D$, the metric limit on
$B_5$ is an interior Euclidean ball in the half-space by the choice of $d_0$. In all cases the normalized map is the
horizontal projection.

Let $y_i,s_i$ denote these centers and scales. After rescaling by the reciprocal of
$s_i$, the local closed limit $K$ of $\Sigma$ lies in a model fiber $F$. For
$z\in K\cap B_3$ let $z_i\in\Sigma$ be points converging to it. We first show that
$q_{z_i}$ and $q_{y_i}$ are comparable. If $q_{z_i}/q_{y_i}\to0$, the height
comparison following \eqref{k:114.3} would put $z_i$ on the axis of the limiting
model at $y_i$, contrary to $D(y_i)\asymp q_{y_i}$ and
$d(y_i,z_i)\le(3+o(1))d_0D(y_i)$. Interchanging the centers excludes convergence of
the reverse ratio to zero. The two model boundaries therefore give the same height
up to $o(D(y_i))$, and since distance to the boundary is $1$-Lipschitz, we have
\[
 |D(z_i)-D(y_i)|\le3s_i+o(D(y_i)),\qquad D(z_i)\ge D(y_i)/2 .
\]
For each fixed $0<r<1/8$ it follows that
\[
 \frac{rs_i}{D(z_i)}\le 2r\,\frac{s_i}{D(y_i)} .
\]
If $rs_i\ge c_1t(z_i)$, the new pair is admissible and its ratio is strictly below
the infimum of the ratios at which the estimate fails. If $rs_i<c_1t(z_i)$, then
$d(y_i,z_i)=O_r(t(z_i))$, so $t(y_i)/t(z_i)\to1$ by \eqref{k:92.3}.
As $s_i\ge c_1t(y_i)$, the ratio $rs_i/t(z_i)$ is bounded away from zero,
and we can project in the completed chart. Because the parent map $u$ is fixed
throughout and the matrices $L_{y_i},L_{z_i}$ and their inverses are uniformly
bounded, horizontal displacements tending to zero on $F$ do so in both
normalizations. We conclude that $d(p,K)\le\eta r$ for $p\in F\cap B_r(z)$.

For $p$ sufficiently close to $z$ in $F$ we may take $r=2d(p,z)$ and repeat the
argument with a closer point of $K$ as center. Each step reduces the distance by a
factor of at most $2\eta<1$, and all centers can be kept in $B_3$, so $p\in K$. It
follows that $K$ is both open and closed in the connected set $F\cap B_3$. Since the
orthogonal projection onto $F$ of every point of $B_1$ lies in $B_3$, the limiting
distance to $\Sigma$ equals the horizontal projection distance, contrary to the
choice of the sequence.

Finally, at a point of the component whose height is within a relative error $o(1)$
of the supremum, we take $s=d_0D$. Moving up by $s/2$ in the model while keeping the
projection fixed, we obtain by the estimate just proved a point of $\Sigma$ within
$2\eta s$ of the new position. Its height exceeds the initial height by a fixed
fraction, contradicting the choice of the point. Taking an approximate supremum here
allows the heights to vary discontinuously.
\end{proof}

\paragraph{Boundary terms in the off-axis estimate}\label{k:boundary}
We first return to the original metric $g_i$ and projection $u$.
For the choice of $\xi_i$ in \eqref{k:92.1} with $\zeta_i=o(\xi_i)$,
the estimate \eqref{k:92.2} obtained from \eqref{k:115.5} becomes
$\sum a_j^{n-2}=o(s^{n-2})$ in these units. The two normalizations of the energy satisfy
\[
 e_z^{\mathrm{stop}}(a;u)=\omega_n\Theta_z(a)^2e_z^{\mathrm{av}}(a;u).
\]
Taking $\gamma=1/5$ in \eqref{k:91.3} allows us to use the weaker lower bound
$\Theta_z(a)\ge c'd^{-1}(D/a)^{3/4}$.
Since the smallest eigenvalue of $G$ is at least $c'd^2$, the energy criterion for the
normalized coordinates implies
\[
 e_z^{\mathrm{stop}}(a;u)\ge c'd^2\Theta_z(a)^2\xi_i(a/D)^{1/2}
                 \ge c''\xi_i D/a\ge\zeta_i .
\]
Here $a$ is in the original metric. As $D\asymp q_z\le16$
and $a=o(D)$ whenever the energy criterion holds, we have $a\le16$ for large $i$.
Thus $(z,a)\in\mathcal A_i$ even if $a<q_z$, and
$B_{20a}(z)\subset B_{100a}(z)$ is disjoint from $F_i$.
The mass of the entire excluded family is bounded by \eqref{k:115.3}.

Take a smooth cutoff compactly supported in the outer ball and equal
to one on a fixed neighborhood of the target ball. Multiply it by
cutoffs at the three families of selected centers, with respective
pairs of radii $(6b_j,10b_j)$, $(q_j/10,q_j/5)$ and $(6a_j,10a_j)$.
Each of these factors vanishes on the inner ball and equals one
outside the outer ball of its pair. The inner radii strictly exceed
the radii of the closed balls removed in defining $G_i$, so the
product $\psi$ satisfies $\operatorname{supp}\psi\Subset G_i$.
The outer radii are strictly smaller than $20b_j$, $q_j/4$ and $20a_j$,
respectively, so $\psi=1$ on $F_i(d)\cap\text{target}$.

For the boundary estimates we return to the parent metric $s^{-2}g_i$,
keeping the same notation for lengths divided by $s$. Let $R_j$ be
$b_j$, $q_j$ or $a_j$ in these units and $P_j$ the corresponding
outer cutoff ball. At the first two types of centers $t\le CR_j$ by
\eqref{k:114.2}, and at the third $t\le a_j$ by construction.
Including the outer ball with $R_j=1$, we have
$\sum R_j^{n-2}\le C$. The individual cutoffs have gradients of order $O(R_j^{-1})$
and Laplacians of order $O(R_j^{-2})$, and Bochner's formula bounds the integral of
the squared Hessian by $O(R_j^{n-4})$. Within each family the balls of comparable
radii have bounded overlap. Summing from the smallest radius at a point
bounds $|\nabla\psi|^2+|\Delta\psi|$ by
$C\sum R_j^{-2}\mathbf1_{P_j}$ and $|\nabla^2\psi|$ by the same
sum plus the individual Hessian norms.

Cover $\operatorname{supp}\psi$ by $Q_\alpha=B_{\rho_\alpha}(y_\alpha)$
with $y_\alpha\in\operatorname{supp}\psi$, $\rho_\alpha=c_1t(y_\alpha)$
and the concentric balls of one fifth the radius pairwise disjoint. Fixed enlargements have bounded overlap by \eqref{k:92.3}. For
$I_j=\{\alpha:2Q_\alpha\cap P_j\ne\varnothing\}$ one has
$\rho_\alpha\le CR_j$ since the three kinds of centers have
$t\le CR_j$, and an unbounded ratio would contradict the homogeneity of the cylinder
at scale $t(y_\alpha)$. Disjointness and the chart volume bounds yield
$\sum_{I_j}\rho_\alpha^n\le CR_j^n$. For the corresponding sum with exponent $(n-1)$, we use
$\gamma=1/5$ in both volume comparisons leading to \eqref{k:91.3}, obtaining
\begin{equation}\label{k:97.2}
 t\ge c(v')^{1/(1-\gamma)}D,\qquad
 |B_r(y)|\le C r^n(t/r)^{1-\gamma}\quad(t\le r\le bD).
\end{equation}
The second estimate extends to fixed multiples of $D$ after changing $C$. For
$D\ge R_j$ we group the balls according to $\rho_\alpha\asymp u$. A ball of radius
$CR_j$ about any center of a nonempty layer contains the entire layer, so the
contribution is bounded by $Cu^{-1}|B_{CR_j}|\le C R_j^{n-1}(R_j/u)^\gamma$, where
$u\ge c(v')^{1/(1-\gamma)}R_j$. For $D\asymp s\le R_j$, the
counting argument above uses at most $C(R_j/s)^{n-2}$ balls of volume
$\le Cv's^n$ each. By disjointness the corresponding $\sum\rho_\alpha^n$
is at most $Cv'R_j^{n-2}s^2$. Dividing by the lower bound
$c(v')^{1/(1-\gamma)}s$ for $\rho_\alpha$ gives a contribution at most
$C(v')^{-\gamma/(1-\gamma)}R_j^{n-2}s$. Both geometric sums, first
over $u$ in the first case and over $s$ in the second, are therefore
bounded by $C(v')^{-1/4}R_j^{n-1}$ since $\gamma/(1-\gamma)=1/4$.
In particular this gives
\begin{equation}\label{k:94.2}
 \sum_{I_j}\rho_\alpha^{n-1}\le C(v')^{-1/3}R_j^{n-1}.
\end{equation}
We now use the single parent projection $u=w$ of \eqref{k:115.5}.
In each chart the local projection is $Au+b$. The matrix comparison
after \eqref{k:116.1} and the choice of coordinates in \eqref{k:92.4}
bound both the constant matrix $A$ and its inverse uniformly.
The fibers agree, $J_{Au+b}=|\det A|J_u$, and
$|\nabla^2(Au+b)|\asymp|\nabla^2u|$. We may therefore transfer the local estimates
to $u$ and apply coarea over the entire support with this single projection. If
necessary, we rescale $u$ by a fixed constant to meet the gradient bound in
\eqref{d:gauss} and then restore the original normalization. By Sard's theorem, for almost every
$(z,h)$ with $0<h<1$, $z$ is a regular value of $u$ and $h$ is a
regular value of $\psi$ on the fiber. The compact surface
$u^{-1}(z)\cap\{\psi\ge h\}$ lies in $G_i$. Any component without
boundary would be open and closed in the fiber, contrary to
Lemma~\ref{k:leaf}. Thus the coarea and circle-counting argument
in the proof of Lemma~\ref{d:boundary} applies. In $2Q_\alpha$ the squared fiber second
fundamental form integrates against $J_u$ to at most
$C\rho_\alpha^{n-2}$ by \eqref{d:gauss}. Keep the individual factor
$|\nabla\chi_j|\le C/R_j$ in each count. A circle of length at least
$\rho_\alpha/2$ meeting $Q_\alpha$ contributes at most a constant times
its length in $2Q_\alpha$ divided by $\rho_\alpha$. A shorter circle lies
in $2Q_\alpha$ and its image in the coordinate fiber has total curvature
at least $2\pi$. The estimate \eqref{k:92.4} and the Cauchy--Schwarz inequality for the
derivative of the unit tangent, as in Lemma~\ref{d:boundary}, bound the first derivative
terms in both counts by $CR_j^{-1}\sum_{I_j}\rho_\alpha^{n-1}$.
The Hessian and cross terms contribute at most
\[
 C\left(\sum_{I_j}\rho_\alpha^n\right)^{1/2}R_j^{(n-4)/2}
       +CR_j^{-2}\sum_{I_j}\rho_\alpha^n .
\]
With $s$ again denoting the original parent radius, write
$R=s^2R_i$ and $\lambda'=s^2\lambda_i$ in the parent metric.
Dividing both distances and the values of the normalized projection by
$s$ leaves its Jacobian unchanged, while
$R^+\,\dd V^{\mathrm{sc}}=s^{2-n}R_i^+\,\dd V_i$.
Summing over the boundary balls in these units gives
\begin{equation}\label{k:94.1}
 \int\psi J_u R^+\,\dd V^{\mathrm{sc}}\le C(v')^{-1/3}.
\end{equation}
Still in parent units, let $T=F_i(d)\cap\text{target}$, so that
$\psi=1$ on $T$. Fix the threshold $\tau_0=1/4$ in \eqref{t:directional}
independently of the stopping parameter $\tau$. In each $Q_\alpha$
choose a bounded number of centers $p_k$ so that the balls of radius
$b_0r_k$, $r_k=\rho_\alpha/2$, cover $Q_\alpha$. The energy balls
$B_{r_k}(p_k)\subset 2Q_\alpha$ have bounded overlap. On these balls
take the normalized projection $v=A_\alpha u+b_\alpha$ from the same
chart. The cylinder limit, the fixed scale ratios and \eqref{k:92.4}
give near-Euclidean volume and mean square Gram error tending to zero.
In each inner ball the good set satisfies
$J_u=J_v/|\det A_\alpha|\ge c'>0$. On the bad set apply
\eqref{t:directional} with $E(v)\le C E(u)$ by positivity of the
shifted Ricci tensor. The union of the good sets in $T$ lies in $\{\psi=1,J_u\ge c'\}$, so
we integrate over this union once, regardless of multiplicity. This gives, also for outer
integrals,
\[
 \int_T^{*} R^+\,\dd V^{\mathrm{sc}}
 \le C\int\psi J_u R^+\,\dd V^{\mathrm{sc}}
   +C\sum_k\int_{B_{r_k}(p_k)}(E(u)+\lambda')\,\dd V^{\mathrm{sc}} .
\]
The weighted term is bounded by $C(v')^{-1/3}$ by \eqref{k:94.1}.
The remaining sum is $o(v')+O(\lambda'v')$ by \eqref{k:115.5}.
Weakening $1/3$ to $1/2$ and restoring the factor $s^{n-2}$ proves
\eqref{k:116.3}.

Since $R_i+n\lambda_i
\le R_i^++n\lambda_i$, summation by \eqref{k:115.4} gives
\[
\begin{aligned}
 \sigma_i(F_i)
 &\le \frac{n\lambda_i |B_1|}{S_i}
   +\frac{C}{S_i}\sum_d (v_i/d)^{-1/2}
                 \sum_{\text{parents at }d}s^{n-2}\\
 &\le o(1)+\frac{C}{M_i}\sum_d(v_i/d)^{1/2}=o(1).
\end{aligned}
\]
The shift is counted once on $B_1$, and the sum decreases geometrically
from the smallest nonempty layer, where $v_i/d=o(1)$.
Since $\sigma_i(B_1)\to\omega_{n-2}$, we first choose
$\tau$ so that $C_n\tau<\omega_{n-2}/4$. For every sufficiently small fixed $c>0$ we
then obtain a finite family of near-axis stopping balls satisfying
\begin{equation}\label{k:117.1}
\begin{gathered}
 J_{x_j}(q_j)\Theta_{x_j}(q_j)=c,\qquad
 d(x_j,x_m)\ge(q_j+q_m)/100\quad(j\ne m),\\
 \liminf_i\sum_j J_{x_j}(q_j)q_j^{n-2}\ge c_2c,\qquad
 \max_j q_j\to0 .
\end{gathered}
\end{equation}
The full family selected in \eqref{k:115.2} covers the second union in the definition of
$F_i$. The balls satisfying $e^{\mathrm{stop}}=\zeta_i$ belong to the first union, whose
mass is $o(1)$. We discard these balls first, then those still present with $H=\tau J$.
The remaining balls
cover a set of mass at least $\omega_{n-2}/2$, and each has mass at most
$C J_{x_j}(q_j)q_j^{n-2}/c$ by \eqref{k:106.1}. A radius bounded below
along a subsequence would give $J\to1$ and $\liminf\Theta\ge1$, precluding
equality in the determinant condition. Thus the disjoint ellipsoids have total volume with
lower
limit at least $c_3c$, where $c_3>0$ depends only on the dimension and
the growth constant fixed in \eqref{k:106.1}.

From now on we use only the centers in \eqref{k:117.1}. After subtracting $u(o_i)$
from the projection, we write, for $q_j\le s\le16$,
\[
 z_j=u(x_j),\quad L_j(s)=G_{x_j}(s)^{1/2},\quad
 \mathcal{B}_j(s,R)=z_j+s L_j(s)B_R,\quad m_j(s)=J_{x_j}(s)s^{n-2} .
\]
The quantity $m_j(s)$ measures volume in the projected domain. Put
$P=\bigcup_j\mathcal{E}_j$ with
$\mathcal E_j=\mathcal{B}_j(q_j,a)$. In $B_6^{n-2}(0)$ assign to each
$z\in\mathcal E_j$ the index $j(z)=j$ and radius $q(z)=q_j$.
For $z\notin P$ set
\[
 q(z)=\min\{s:\ \text{some }j\text{ satisfies }q_j\le s\le16,\
                     |L_j(s)^{-1}(z-z_j)|\le s\}.
\]
Take $j(z)$ to be the least index attaining this minimum. In both cases put
$x(z)=x_{j(z)}$. The set of admissible radii is nonempty since $|z_j|\le4+o(1)$ and
$L_j(16)\to I$ uniformly. For each fixed index, positivity and continuity of the Gram
averages make the constraint closed in $(z,s)$. Projection over a compact interval of
radii gives closed sublevel sets for the least admissible radius of each index, taken to
be $+\infty$ if the corresponding set is empty. Taking the minimum over finitely many
indices and choosing the least minimizing index, we obtain Borel functions $q(z)$ and
$j(z)$.
In particular
\[
 q_{j(z)}\le q(z),\qquad
 |G_{x(z)}(q(z))^{-1/2}(z-u(x(z)))|\le q(z).
\]
All scales from $q(z)$ to $16$ are thus at least as large as the stopping radius of
$x(z)$.
We use $J\Theta=c$ at $q(z)$ on $P$ and only \eqref{k:114.2} elsewhere.
Set $h(z)=(\eta+\mathbf1_P)\mathbf1_{B_6^{n-2}(0)}$, $0<\eta\le1$ fixed.

For intersecting closed ellipsoids of parameters $(j,s,R),(m,t,R)$
with $s\le t$, one has for any $\gamma>0$
\begin{equation}\label{k:118.1}
 d(x_j,x_m)\le C_R t,\qquad
 \|L_m(t)^{-1}L_j(s)\|+\|L_j(s)^{-1}L_m(t)\|
            \le C_{R,\gamma}(t/s)^\gamma .
\end{equation}
If the centers were much farther apart, rescaling at their distance $D$ would give,
by \eqref{k:115.1}, a separation of at least $1/2$, while both radii would be
$O_R((t/D)^{1/2})$. The matrix estimate follows by comparing at scale $t$ and then
applying \eqref{k:114.5}. For the operator norm we use
$\|A^{-1/2}B^{1/2}\|^2=\|A^{-1/2}BA^{-1/2}\|$ for positive definite
$A,B$, so no commutation of square roots is required. In particular, for separated centers at the same scale,
every fixed enlargement of the ellipsoids has bounded overlap. For
$z\in\overline{\mathcal{B}}_j(s,R)\cap B_6^{n-2}(0)$,
\begin{equation}\label{k:118.2}
 q(z)\le C_R s,\quad d(x(z),x_j)\le C_R s,\qquad
 s^{-1}|L_j(s)^{-1}(z-u(x(z)))|\le C_R(q(z)/s)^{1/2}.
\end{equation}
For $z\notin P$ we can enlarge the radius to $2(R+1)s$ by
\eqref{k:114.4}, taking $16$ instead whenever the new radius would exceed $16$.
For $z\in P$, if $q(z)\gg s$, normalization
by the larger of $q(z)$ and the center distance leaves separation
at least $1/200$, whereas the radii are $o(1)$ and at most $2a$.
The remaining bounds follow from \eqref{k:118.1}.

At each sufficiently small dyadic scale $s$ we consider a family of centers
separated by a fixed positive multiple of $s$ with $q_j\le s$. We write
$\mathcal{P}=(j,s)$ and $m_{\mathcal{P}}=m_j(s)$, restricting the largest scale so
that $\overline{\mathcal{B}}_j(s,2R+2)\subset B_6^{n-2}(0)$. For fixed $0<\xi<1$,
\begin{equation}\label{k:118.3}
 \sum_{\mathcal{P}:\ \sup_{\overline{\mathcal{B}_j(s,R)}}q>\xi s}m_{\mathcal{P}}\le C_{R,\xi}.
\end{equation}
Around any point satisfying the strict inequality in the sum there is a neighborhood
of fixed relative radius in $L_j(s)$ coordinates on which $c_{R,\xi}s\le q\le C_R s$.
If the original point lies outside $P$, a sufficiently close point $z'$ with
$q(z')\ll\xi s$ would place the original point in the ellipsoid of index $j(z')$ at scale
$\xi s/2$, contradicting minimality. The normalized displacement of $z'$ from $z_{j(z')}$
is $O((q(z')/(\xi s))^{1/2})$, and
\eqref{k:118.1} allows us to take the neighborhood radius arbitrarily small. For a point
in $P$ the separation argument of \eqref{k:118.2} applies with radius
parameter $2a$. Each such chart therefore accounts for a set of measure at least
$c_{R,\xi}m_{\mathcal{P}}$. Since each point belongs to sets at only boundedly many
scales and overlap at each scale is bounded, we obtain \eqref{k:118.3}.

In a chart put $y_z=L_j(s)^{-1}(z-z_j)/s$,
$b_z=L_j(s)^{-1}(u(x(z))-z_j)/s$ and
\[
 \mathcal O_{\mathcal{P}}=
 \sup_{\varphi}m_{\mathcal{P}}^{-1}\left|\int\varphi(y_z)h(z)\,\dd z\right|,
 \qquad
 \mathcal L_{\mathcal{P}}=m_{\mathcal{P}}^{-1}\int_{|y_z|\le R}|b_z-y_z|\,\dd z ,
\]
where the tests are supported in $B_R$, have zero integral and
$\|\varphi\|_\infty+\operatorname{Lip}\varphi\le1$. Then
\begin{equation}\label{k:119.1}
 \sum_{\mathcal{P}}m_{\mathcal{P}}(\mathcal O_{\mathcal{P}}^2+\mathcal L_{\mathcal{P}}^2)\le C_R .
\end{equation}
For $\mathcal L^2$ the averages of $C_R q(z)/s$ can be summed first in $s$ by
\eqref{k:118.2}. To estimate $\mathcal O$ we choose a test function in each chart
and write $K_{\mathcal{P}}(z)=\varphi(y_z)/m_{\mathcal{P}}$. When the supports
intersect and $s\le t$, cancellation and \eqref{k:118.1} give
$|\langle K_{\mathcal{P}},K_{\mathcal{Q}}\rangle|\le C_R(s/t)^{1/2}/m_{\mathcal{Q}}$.
Each small chart meets boundedly many charts at scale $t$.
Conversely the intersecting charts at one smaller scale have total
parameter at most $C_Rm_{\mathcal{Q}}$ by containment in a fixed enlargement
and bounded overlap. Schur's test with weights $m_{\mathcal{P}}$ and
independent approximation of the suprema give \eqref{k:119.1}.

We measure the distance to the selected centers by $\ell(y)=\min_j(d(y,x_j)+q_j)$.
In chart coordinates let
$w=w_{x_j,s}$, $m'=m_{x_j,s}$, $E'=E(w)$,
$U_{\mathcal{P}}=\int_{B_R}E'\,\dd m'$. For $0<a\le1$ and $0<\xi<1$,
\begin{equation}\label{k:119.2}
 m'(B_R(x_j)\cap\{\ell\le as\})\le C_{R,\xi}a^{2-\xi}.
\end{equation}
For a family of $as$-separated centers with $q_m\le as$, the interior gradient bound
places their projections in a fixed enlargement of the parent ellipsoid. The
ellipsoids at scale $as$ have bounded overlap and each has volume at least
$c_{R,\xi}a^{n-2+\xi/2}m_{\mathcal{P}}$ by \eqref{k:114.5} and \eqref{k:118.1}.
Since each ball of radius $3as$ has normalized mass at most $C_{R,\xi}a^{n-\xi/2}$,
the desired estimate follows. For $0<\beta<1$ and $1<p_0<2$ we have
\begin{equation}\label{k:119.3}
\begin{gathered}
 \sup_{\mathcal{P}}U_{\mathcal{P}}=o(1),\quad
 \sum_{\mathcal{P}}m_{\mathcal{P}}\int_{B_R}(\ell/s)^\beta E'\,\dd m'=o(1),\\
 \sum_{\mathcal{P}}m_{\mathcal{P}}\left(U_{\mathcal{P}}^2+
   \|\nabla^2 w\|_{L^{p_0}(B_R,m')}^2+
   \|\dd w\,\dd w^*-I\|_{L^2(B_R,m')}^2+\lambda_i s^2\right)=o(1).
\end{gathered}
\end{equation}
The supremum estimate follows from the splitting for $q_j\le s\le16$. In the original
units
\eqref{k:114.2} yields
\[
 m_{\mathcal{P}}E'\,\dd m'\le (J/\Theta)\|G^{-1}\|E(u)\,\dd m_i
                \le CE(u)\,\dd m_i .
\]
Each point $y$ contributes only at scales $s\ge\ell(y)/(R+1)$ with bounded overlap
at each scale, which proves weighted summability. Choose an auxiliary exponent
$0<\beta'<1$ satisfying $\beta' p_0/(2-p_0)<2-\xi$. With
$w_0=(\ell/s)^{\beta'}$, H\"older's inequality gives
\[
 \|\nabla^2w\|_{L^{p_0}(B_R,m')}^2\le
 \int_{B_R}w_0 E'\,\dd m'
 \left(\int_{B_R} w_0^{-p_0/(2-p_0)}\,\dd m'\right)^{(2-p_0)/p_0}.
\]
The last factor is uniformly bounded by dyadic summation in
\eqref{k:119.2}. Apply the weighted estimate with exponent $\beta'$ to
the first factor to obtain the Hessian bound. The Gram estimate follows from Sobolev--Poincar\'e with an
exponent in $(2n/(n+2),2)$ and the exact Gram average on the unit ball. The
normalized local inequality
follows by summing adjacent ball averages via the segment Poincar\'e
inequality and splitting at the radius where the local maximal
function of $|\nabla F|^{p_0}$ equals the global normalized
$p_0$-energy times $r^{-n}$. The weak $L^1$ bound for the maximal
function gives every exponent below $np_0/(n-p_0)$. Finally, integrating the Bochner formula
by parts once with a cutoff in $B_{2R}$ gives
$U_{\mathcal{P}}\le C_R(\|\nabla^2w\|_{L^1(B_{2R},m')}+\lambda_i s^2)$.
The sum of $m_{\mathcal{P}}$ at each scale is bounded by overlap, so the
last terms are summable.

\subsection{Green flux and the Gram determinant}\label{k:endpoint}
A single Green function relates the determinant loss to the change in volume ratio. Let
$N=n\omega_n$. On a smooth connected domain
containing $B_{100}$ and compactly contained in $B_{200}$, the Dirichlet Green
function relative to $m_i$ defines a radius by $-\Delta b_a^{2-n}=(n-2)N\delta_a$,
with zero boundary values for $b_a^{2-n}$, for each pole $a=x_j$. With
$\mathcal R_a(s)=s\Theta_a(s)^{1/(n-2)}$ we have, for $q_j\le s\le1$,
\begin{equation}\label{k:120.1}
\begin{gathered}
 \sup_{B_s(a)}b_a\le C_n\mathcal R_a(s),\qquad
 \inf_{\text{domain}\setminus B_s(a)}b_a\ge c'\mathcal R_a(s),\\
 |\nabla b_a(y)|\le C_n b_a(y)/d(a,y)\quad(0<d(a,y)\le2).
\end{gathered}
\end{equation}
Write $k=n-2$ and $V_s=m_i(B_s(a))$. Both heat kernels below are
densities with respect to $m_i$. On the chosen domain $D$ we have
$b_a^{-k}=kN\int_0^\infty p_D(\sigma,a,\cdot)\,\dd\sigma$.
The first bound also holds below $q_j$. In $B_{10s}(a)$ we compare
$b_a^{-k}/(kN)$ with the integral of the full heat kernel up to
$T=2\epsilon s^2$ minus the time integral of its supremum on
$\partial B_{10s}(a)$. The latter difference is nonpositive on the
boundary and its negative Laplacian is
$\delta_a-p_M(T,a,\cdot)\le\delta_a$. By the Gaussian bounds with
denominators $4\pm1$ in \cite[Theorem~1.2]{kJLZ} and volume comparison,
the contribution on $B_s$ from $[T/2,T]$ is at least
$c_n\epsilon e^{-1/(3\epsilon)}s^2/V_s$, whereas the subtracted term
is at most
\[
 C_n(s^2/V_s)\int_0^{2\epsilon}u^{-n/2}e^{-20/u}\,\dd u .
\]
Choose a small dimensional $\epsilon$ so the latter is less than
half the former. The maximum principle after cancellation of the
point sources gives the first bound. The gradient estimate follows
from the Cheng--Yau estimate \cite{cCY} for the positive harmonic
function $b_a^{-k}$ on $B_{d(a,y)/2}(y)$, as stated in
\cite[(1.1)]{fSoupletZhang}.

For the reverse inequality we bound the Dirichlet heat kernel by the heat kernel of
the whole manifold. The time integral of the Dirichlet kernel from time one onward
is uniformly bounded. In fact, at a fixed large time the probability of reaching a
fixed exterior ball is bounded away from zero by \eqref{k:106.2}, doubling and the
heat kernel lower bound, so the semigroup law gives geometric decay of the mass
remaining in the domain. Up to time $s^2$ we use Gaussian tails on $\partial B_s$,
and from there to time one we sum over dyadic radii $r\ge s$. The sum is bounded by
$C\sum_{r\ge s}r^{2-n}/\Theta_a(r)\le C's^{2-n}/\Theta_a(s)$ by \eqref{k:114.5} with
exponent less than $n-2$. The exterior maximum principle completes the estimate,
whose constant $c'$ may depend on the stopping parameters.

Suppressing the subscript $a$, we write $\lambda=|\nabla b|^2$, $F=b^2/2$,
$T=\nabla^2 F-\lambda g$ and $Q=|T|^2+P_i(\nabla F,\nabla F)$. We denote the flux
average by
$\langle h\rangle_r=(Nr^{n-1})^{-1}\int_{b=r}h|\nabla b|\,\dd A_{m_i}$
where $\dd A_{m_i}=\dd A/v_i$, and use a dot for $\partial_{\log r}$.
Then
\begin{equation}\label{k:120.2}
\begin{gathered}
 \langle1\rangle_r=1,\qquad
 \dot{\langle h\rangle}_r=\frac{r^{2-n}}{N}\int_{b<r}\Delta h\,\dd m_i,
 \qquad\langle u\rangle_r=u(a),\\
 A(r)=\langle\lambda\rangle_r,\qquad B(r)=A(r)-\dot A(r)/(n-2),\\
 -\dot B(r)=\frac{2r^{1-n}}{(n-2)N}
      \int_{b=r}\frac{Q}{|\nabla b|}\,\dd A_{m_i}
                    -\frac{2}{n-2}\lambda_i r^2 .
\end{gathered}
\end{equation}
For $h$ smooth across the pole, the first derivative formula follows from
$\Delta b=(n-1)\lambda/b$, which gives
$\partial_r\langle h\rangle_r=(Nr^{n-1})^{-1}
\int_{b=r}\partial_\nu h\,\dd A_{m_i}$. Since $\Delta F=n\lambda$,
Bochner gives
\[
 \dd\lambda=2b^{-2}T(\nabla F,\cdot),\qquad
 \Delta\lambda-2(n-2)b^{-1}\langle \dd b,\dd\lambda\rangle
       =2b^{-2}(Q-\lambda_i b^2\lambda).
\]
For $\lambda$ the calculation applies on annuli away from the pole. If
$D_\lambda(r)=\int_{b=r}\partial_\nu\lambda\,\dd A_{m_i}$,
then $\dot A=r^{-k}D_\lambda/N$, and coarea gives
\[
 D_\lambda'(r)=\frac{2k}r D_\lambda(r)
 +\frac2{r^2}\int_{b=r}\frac{Q}{|\nabla b|}\,\dd A_{m_i}
 -2\lambda_iNr^{n-1}.
\]
This yields the last identity in \eqref{k:120.2}. The critical set
of the nonconstant harmonic Green function has zero volume by
unique continuation. Between two regular levels the change in
$D_\lambda$ is the integral of $\Delta\lambda$ over the intervening
annulus, hence is absolutely continuous in the levels by coarea.
Applying the same argument to the divergence of
$h b^{1-n}\nabla b$ gives locally absolutely continuous representatives
for the flux averages, and thus also for $B$.

We can choose dyadic scales $s_i\downarrow0$ so slowly that
$\max_j(q_j+\mathcal R_{x_j}(q_j))=o(s_i)$ and both $\Theta_{x_j}\to1$ and
$G_{x_j}\to I$ uniformly over radii ranging from any fixed positive multiple of
$s_i$ to one. At a fixed positive limiting height $h_0$,
$\Theta_{x_j}(r)\asymp h_0/r$ for fixed $r\ll h_0$ and large $i$,
whereas $G_{x_j}(r)\to I$. This contradicts \eqref{k:114.2} for
small fixed $r$, since $\max_j q_j\to0$. Thus all centers approach
the axis. By \eqref{k:106.2} and convergence of the splittings,
the two convergences are uniform on every compact subinterval
of $(0,1]$. Moreover \eqref{k:114.5} gives
$\mathcal R_{x_j}(q_j)\le C q_j^{1-\kappa/k}=o(1)$ for $0<\kappa<k$.
A diagonal choice gives the required $s_i$.
For $a=x(z)$ and $q=q(z)$ let
\[
 r_-=K_n\mathcal R_a(q),\quad r_+=s_i,\quad
 Z_i=\{z\in B_6^{n-2}(0):r_-<s_i/4,\ q<1\},\quad
 \Omega_a(q)=\{r_-<b_a<r_+\}.
\]
For a sufficiently large dimensional $K_n$ we have $P\subset Z_i$ and
\begin{equation}\label{k:121.1}
\begin{gathered}
 B(r_+)\ge c_n,\quad B(r_-)\le C_n\Theta_a(q)^{2/(n-2)},\quad
 B(r)\ge c_n/2\quad (r_-\le r\le r_+),\\
 \mathcal W(z)=\frac1N\int_{\Omega_a(q)}
       \frac{Q}{B(b_a)b_a^n}\,\dd m_i
       \le\log\Theta_a(q)+C_n+o(1).
\end{gathered}
\end{equation}
Set $\widetilde B(r)=B(r)-\lambda_i r^2/k$. This is nonincreasing.
Choose $K_n$ greater than twice the dimensional upper constant in
\eqref{k:120.1}. The levels $r_-/2\le b_a\le r_-$ lie outside $B_q$.
They are in $B_1(a)$ for large $i$ by the exterior estimate at scale one.
Thus $A\le C_n(r_-/q)^2$ there. In this use of the exterior estimate
only the starting index depends on the stopping parameters.

At every fixed positive multiple of $s_i$ the exterior estimate has
a dimensional constant for large $i$, since all outward dyadic
terms have $\Theta=1+o(1)$ uniformly and the large-time tail is
negligible compared to $s_i^{-k}$. Consequently on
$[s_i,2^M s_i]$ the distance to the pole is comparable to the Green
radius with dimensional constants, and $A\le C_n$, for any fixed
positive integer $M$. On every dyadic subinterval $[R,2R]$ put
$D_R=\{R<b_a<2R\}$. Unit flux gives
$\int_{D_R}\lambda\,\dd m_i=N\int_R^{2R}r^{n-1}\,\dd r$.
As $m_i(D_R)\le C_nR^n$, Cauchy--Schwarz gives
\[
 \int_R^{2R} A\,\dd\log r
 =\frac1N\int_{D_R}\lambda^2 b_a^{-n}\,\dd m_i\ge c_n .
\]
Averaging $\widetilde B$ to the left at the inner end and to the
right at the outer end gives
\[
 \begin{aligned}
 \widetilde B(r_-)&\le
 \frac1{\log 2}\left(\int_{r_-/2}^{r_-}A(r)\,\dd\log r
              +\frac{A(r_-/2)-A(r_-)}k\right),\\
 \widetilde B(s_i)&\ge\frac1{M\log 2}
 \left(\int_{s_i}^{2^M s_i} A(r)\,\dd\log r
             -\frac{A(2^M s_i)}k-\frac{\lambda_i4^Ms_i^2}{2k}\right).
 \end{aligned}
\]
First take $M=M(n)$ so that $Mc_n$ dominates the bounded outer
boundary term, then take $i$ large. These bounds give the first
line of \eqref{k:121.1} by corrected monotonicity, since
$\lambda_i r_-^2=o(1)\Theta_a(q)^{2/k}$. Coarea and \eqref{k:120.2} give
\[
 \mathcal W(z)=\frac{n-2}{2}\log\frac{B(r_-)}{B(r_+)}
       +\int_{r_-}^{r_+}\frac{\lambda_i r^2}{B(r)}\,\dd\log r .
\]
The prefactor $(n-2)/2$ cancels the exponent $2/(n-2)$ of $\Theta_a(q)$ upon taking
logarithms. We therefore obtain \eqref{k:121.1} with coefficient one and with
an additive constant independent of $c,\tau,\eta$. The integral
of the correction is $O_n(\lambda_i s_i^2)$ regardless of the
logarithmic length of the interval.

For $q\le s\le1$ and $r\asymp\mathcal R_a(s)$ in $[r_-,r_+]$,
on $b_a=r$ we also have
\begin{equation}\label{k:121.2}
 d(a,y)\asymp s,\qquad \lambda\le C\Theta_a(s)^{2/(n-2)},\qquad
 B(r)\asymp\Theta_a(s)^{2/(n-2)}.
\end{equation}
The local constants may depend on the stopping parameters. We first
prove the distance and gradient bounds on the larger interval
$[r_-/2,4s_i]$. By \eqref{k:120.1} its levels satisfy $q\le t=d(a,y)\le1$.
For $q\le u_1\le u_2\le1$, volume comparison and \eqref{k:114.5} give
\[
 c'\frac{u_1}{u_2}\le
 \frac{\mathcal R_a(u_1)}{\mathcal R_a(u_2)}
 \le C\left(\frac{u_1}{u_2}\right)^{1-\kappa/k},\qquad 0<\kappa<k .
\]
Since $b_a(y)\asymp\mathcal R_a(t)$, this gives $t\asymp s$ and
the gradient bound. The exterior estimate also gives
$\{b_a<r\}\subset B_{Cs}(a)$. Now take $r\in[r_-,r_+]$.
Averaging $A-\dot A/k$ on $[r/2,r]$ bounds $B(r)$ from above.
The annulus $r<b_a<2r$ has mass at most $C\Theta_a(s)s^n$.
As above, Cauchy--Schwarz and the unit flux identity give
$\int_r^{2r} A\,\dd\log r\ge c'\Theta_a(s)^{2/(n-2)}$.
Integrating $\dot A= (n-2)(A-B)$ out to $R=4s_i$ gives
$A(t)\le(t/R)^{n-2} A(R)+B(r)+C\lambda_i R^2$ for $r\le t\le2r$.
Combining this estimate with $A(R)\le C_n$ and $B(r)\ge c_n/2$ proves the lower
bound.

We next use the Green flux to estimate the logarithmic determinant. For a fixed
$2n/(n+2)<p_0<2$ let
$\mathcal G(r)=\langle \dd u\,\dd u^*\rangle_r$,
$\mathcal H_j=(\nabla^2 u^j,P_i^{1/2}\nabla u^j)$ and
$\mathbf E_{jm}=\langle\mathcal H_j,\mathcal H_m\rangle$, using
the nonnegative square root in an orthonormal frame.
For $t=d(a,y)$ define
\[
 \mathcal D(z)=\frac1{(n-2)N}\int_{\Omega_a(q)}
 b_a(y)^{2-n}\tr(G_a(t)^{-1}\mathbf E(y))\,\dd m_i(y).
\]
Then
\begin{equation}\label{k:122.1}
 \int_{Z_i}h(z)[-\log J_{x(z)}(q(z))]\,\dd z
       \le\int_{Z_i}h(z)\mathcal D(z)\,\dd z+o(1).
\end{equation}
Let $\mathcal S_q$ consist of the dyadic scales $q\le s\le Cs_i$,
adjoining the two endpoints if necessary.
Denote by $\varepsilon_a(s)$ the sum of $U_{\mathcal{P}}$, the $p_0$ norm
of the Hessian, the $L^2$ Gram error and $\sqrt{\lambda_i}s$ in \eqref{k:119.3},
with the normalization at $a,s$ on a sufficiently large fixed enlargement. We claim
\begin{equation}\label{k:122.2}
 \sup_{a,s}\varepsilon_a(s)=o(1),\qquad
 \int_{Z_i}\sum_s\varepsilon_a(s)^2\,\dd z=o(1).
\end{equation}
At each dyadic $s$ choose a maximal $s$-separated family of
centers with $q_j\le s$. Assign each pole $a=x(z)$ with $q=q(z)\le s$
to such a center $x_j$ within distance $s$. By the definition of $q(z)$ and $x(z)$,
$|G_a(q)^{-1/2}(z-u(a))|\le q$. Consequently
\[
 |y_z|=\frac{|L_j(s)^{-1}(z-z_j)|}{s}
 \le |w_{x_j,s}(a)|+\frac qs\|L_j(s)^{-1}G_a(q)^{1/2}\|\le C .
\]
Here the parent map has bounded gradient on a fixed enlargement,
and $G_a(q)\le CG_{x_j}(s)$ by the bound following \eqref{k:114.5}.
The same argument works for $d(a,x_j)\le C's$ with a constant
depending on $C'$. Thus the horizontal parameters assigned to each center lie in a fixed
enlargement of the parent ellipsoid and form a set of Euclidean measure at most
$Cm_\mathcal P$.

Let $W_j=\dd w_{x_j,s}\,\dd w_{x_j,s}^*$ in the rescaled metric,
define $W_a$ likewise and set $T_s=G_a(s)^{-1/2}L_j(s)$. In the
original ball notation we have the exact identity
\[
 W_a-I=T_s\left(W_j-\fint_{B_s(a)}W_j\,\dd m_i\right)T_s^* .
\]
By \eqref{k:114.4} and doubling, the $L^2$ error is bounded by the
parent error on a fixed enlargement. The same bounded change of
coordinates controls the Hessian and the nonnegative energy.
For a nondyadic endpoint use the dyadic scale immediately above it,
centering the Gram matrix on the actual ball as before. This adds at
most two terms for each horizontal parameter at each level. The uniform splitting
estimates
and the weighted square sum in \eqref{k:119.3} prove \eqref{k:122.2}.

Every $r$ in the integration interval is comparable to
$\mathcal R_a(s)$ for one such $s$, and the logarithmic length
per scale is bounded by \eqref{k:114.5}. We have
\begin{equation}\label{k:122.3}
 |G_a(s)^{-1/2}\mathcal G(r)G_a(s)^{-1/2}-I|
               \le C\varepsilon_a(s).
\end{equation}
Use $I_r=[r/2,r]$ for $r\ge2r_-$ and $I_r=[r,2r]$ otherwise.
Since $4r_-<r_+$, both choices stay in $[r_-,r_+]$. With
$H_s(\rho)=G_a(s)^{-1/2}\mathcal G(\rho)G_a(s)^{-1/2}$, coarea gives
\[
 \frac1{\log 2}\int_{I_r}|H_s(\rho)-I|\,\dd\log\rho
 \le\frac1{N\log 2}\int_{b_a\in I_r}
 |W_a-I|\,\lambda b_a^{-n}\,\dd m_i
 \le C\varepsilon_a(s).
\]
Here \eqref{k:121.2} applies throughout $I_r$ and the volume factor
cancels since $\Theta^{1+(2-n)/(n-2)}=1$.
The oscillation in $r$ is controlled by the identity
\[
 \dot{\mathcal G}(r)=\frac{2r^{2-n}}N
            \int_{b_a<r}(\mathbf E-\lambda_i \dd u\,\dd u^*)\,\dd m_i .
\]
Since the domain lies in $B_{Cs}(a)$ and $r^{2-n}\asymp
(\Theta_a(s)s^{n-2})^{-1}$,
we get $\sup_{I_r}|\dot H_s|\le C\varepsilon_a(s)$ and thus
\eqref{k:122.3}. The same averaging argument controls the relative
errors between neighboring Gram averages on a fixed enlargement.
In particular the flux matrices are positive definite. At $r_-$
take $s=q$, and at $r_+$ take $s=s_i$. Taking determinants after
normalization gives $\log\sqrt{\det\mathcal G(r_-)}=\log J_a(q)+o(1)$
and $\mathcal G(r_+)=I+o(1)$ uniformly, even if $J_a(q)$ tends to zero.

Integrating $\tfrac12\tr(\mathcal G^{-1}\dot{\mathcal G})$ and dropping the
nonpositive term yields
\begin{equation}\label{k:122.4}
 -\log J_a(q)\le\frac1N\int_{r_-}^{r_+}r^{2-n}
       \int_{b_a<r}\tr(\mathcal G(r)^{-1}\mathbf E)\,\dd m_i\,\dd\log r+o(1).
\end{equation}
The inner region $b_a\le r_-$ lies in $B_{Cq}$ and contributes at most
$C\sum_{s\ge q}(q/s)^{(n-2)/2}\varepsilon_a(q)=o(1)$ by \eqref{k:114.5}. On the
remaining dyadic shells $l'\le t<2l'$, with $q\le t\le Cs$, the error in replacing
$\mathcal G(r)^{-1}$ by $G_a(t)^{-1}$ is bounded for each pair of scales by
\[
 C(l'/s)^{(n-2)/2}\varepsilon_a(l')
            \sum_{l'/C\le j\le Cs}\varepsilon_a(j).
\]
All scale sums are over the set $\mathcal S_q$ of \eqref{k:122.2}, including $q$. We take
consecutive scales as shell endpoints, truncating the first and last shells when
necessary. In the sum over $j$ it suffices to include
the chain joining $l'$ to $s$ and its immediate neighbors within
$\mathcal S_q$. Write $G_j=G_a(j)$. For adjacent $j<j'$, conjugating $G_{j'}$ by
$G_j^{-1/2}$ before inversion gives, by the relative error estimate,
\[
 -C\varepsilon_a(j)G_j^{-1}
 \le G_{j'}^{-1}-G_j^{-1}\le C\varepsilon_a(j)G_j^{-1}.
\]
We sum these inequalities by telescoping, using \eqref{k:122.3} at $s$ and
the same comparison at $l'\le t<2l'$. Positivity of $\mathbf E$
permits taking the trace term by term. Passing to $G_a(l')$
coordinates introduces a factor of at most $C(s/l')^{C_n\kappa}$, while
$r^{2-n}\Theta_a(l')(l')^{n-2}\le C(l'/s)^{n-2-\kappa}$.
Take $\kappa$ small enough to retain the displayed exponent
$(n-2)/2$. For $2^d\le s/l'<2^{d+1}$, $d\ge0$, the inequality
$2uv\le u^2+v^2$ bounds the sum at this separation by
\[
 C(1+d)2^{-dk/2}\sum_{j\in\mathcal S_q}\varepsilon_a(j)^2 .
\]
There are only boundedly many offsets with $l'>s$. Thus the
absolute error on the shells, integrated over the horizontal parameters, is bounded by
\[
 C\left(1+\sum_{d\ge0}(1+d)2^{-dk/2}\right)
       \int_{Z_i}h(z)\sum_{s\in\mathcal S_q}\varepsilon_a(s)^2\,\dd z=o(1).
\]
We apply the square sum in \eqref{k:122.2} over $\mathcal S_q$, including both endpoints,
before removing the scale cutoffs. A uniform error of $o(1)$ per shell would not suffice.
For the positive term left after replacement, Tonelli's theorem gives
\[
 \int_{b_a}^{r_+} r^{2-n}\,\dd\log r
 =\frac{b_a^{2-n}-r_+^{2-n}}{n-2}
 \le\frac{b_a^{2-n}}{n-2}.
\]
The resulting coefficient in \eqref{k:122.1} is exactly $1/((n-2)N)$.

\paragraph{Comparison of the two flux integrals}\label{k:square}
We seek the estimate $\int h\mathcal D\le\int h\mathcal W+o(1)$ with coefficient
one. A multiplicative error in a comparison at each scale could change the final
exponent. We therefore keep the square of the difference intact and estimate the remaining
mixed and trace terms only after integrating in the horizontal parameter $z$.

For $z\in Z_i$, $a=x(z)$ and $y\in\Omega_a(q)$ let $t=d(a,y)$. With $F=b_a^2/2$ and
$\lambda=|\dd b_a|^2$ as in the Gram flux calculation we define
\[
 \begin{gathered}
 \dd\pi=\frac{h(z)\,\dd z\,\dd m_i(y)}{N b_a^n B(b_a)},\qquad
 \mathbf{T}=(\nabla^2 F-\lambda g,P_i^{1/2}\nabla F),\\
 \mathbf{Y}=B(b_a)\sum_j
      [G_a(t)^{-1}(u(y)-u(a))]_j\mathcal H_j,\qquad
 \mathscr A=\iint|\mathbf{T}-\mathbf{Y}|^2\,\dd\pi,\\
 \mathscr W=\int_{Z_i}h\mathcal W\,\dd z,\qquad
 \mathscr D=\int_{Z_i}h\mathcal D\,\dd z.
 \end{gathered}
\]
Since the horizontal space has codimension two, the exact difference is
\begin{equation}\label{k:123.1}
 \begin{aligned}
 \mathscr W-\mathscr D=\mathscr A
 &+\iint\big(2\langle\mathbf{T}-\mathbf{Y},\mathbf{Y}\rangle+
                    |\mathbf{Y}|^2\big)\,\dd\pi\\
 &-\iint \frac{b_a^2 B(b_a)}{n-2}
          \tr\big(G_a(t)^{-1}\mathbf{E}\big)\,\dd\pi .
 \end{aligned}
\end{equation}
We shall denote by $\mathrm{err}_i$ any term bounded in absolute value by
$o_i(1)(1+\sqrt{\mathscr A})$ for fixed parameters, allowing $\mathscr A$ to be
unbounded.

In a chart $\mathcal P=(j,s)$ put $G=G_{x_j}(s)$,
$\theta=\Theta_{x_j}(s)$, $g'=s^{-2}g$,
$w=w_{x_j,s}$ and $m'=m_{x_j,s}$. Suppose
$d(a,x_j)\le Rs$, $q(z)\le\xi s$, $s\le\xi s_i$.
For every fixed $L>2$, taking $\xi$ sufficiently small ensures that the annulus
$s/L\le t\le Ls$ lies in $\Omega_a(q)$. In fact,
$\Theta_a(s)\asymp\theta$, and \eqref{k:114.5} together with \eqref{k:120.1} gives
\[
 \frac{\mathcal R_a(q)}{\mathcal R_a(s)}
 \le C(q/s)^{1/2},\qquad
 \mathcal R_a(s)\le C(s/s_i)^{1/2}s_i,\qquad
 b_a\asymp_L s\theta^{1/(n-2)}.
\]
In particular $z\in Z_i$. The Green radii used in the average
below, as well as their fixed dilates, lie strictly between $r_-$
and $r_+$ once $\xi$ is sufficiently small. By \eqref{k:120.1}
and the power bounds for $\mathcal R_a$, their level sets lie
at distances comparable to $s$. In each chart put
\[
 \begin{gathered}
 C_a=\theta^{-2/(n-2)}\frac1{\log 2}
      \int_{s\theta^{1/(n-2)}}^{2s\theta^{1/(n-2)}} A(r)\frac{\dd r}{r},
 \qquad D_a=\theta^{2/(n-2)}C_a,\qquad
 f_a=\frac{F}{s^2D_a},\\
 \lambda_a=\frac{\lambda}{D_a},\qquad
 B_a=\frac{B(b_a)}{D_a},\qquad
 X_a=w(y)-w(a),\qquad M_a=G^{1/2}G_a(t)^{-1}G^{1/2}.
 \end{gathered}
\]
The flux averages and \eqref{k:121.2} bound $C_a,B_a,f_a$ above and away from zero
on these annuli and give $|\dd f_a|_{g'}+\lambda_a\le C$. Taking norms and derivatives
with respect to $g'$, we write
\[
 \begin{gathered}
 \mathbf{T}'_a=(\nabla^2 f_a-\lambda_a g',P_i^{1/2}\nabla f_a),
 \quad H_j=(\nabla^2 w^j,P_i^{1/2}\nabla w^j),\quad
 \mathbf{Y}'_a=B_a\sum_j[M_a X_a]_jH_j,\\
 \mathbf{E}'_{jm}=\langle H_j,H_m\rangle,\qquad E'=\tr\mathbf{E}'.
 \end{gathered}
\]
The tensor $P_i$ stays fixed as a covariant tensor, with its square
root taken relative to the current metric. In corresponding
orthonormal frames its square root acquires a factor $s$. Hence
\[
 \mathbf T'_a=D_a^{-1}\mathbf T,\qquad
 \mathbf Y'_a=D_a^{-1}\mathbf Y,\qquad
 \mathbf E'=s^2 G^{-1/2}\mathbf E G^{-1/2}.
\]
The integrand of $\mathscr A$ becomes
\begin{equation}\label{k:123.2}
 \frac{h(z)\,\dd z}N C_a^{1-n/2}
 \frac{|\mathbf{T}'_a-\mathbf{Y}'_a|^2}{B_a(2 f_a)^{n/2}}\,\dd m'.
\end{equation}
The squared norm in the original metric contributes $D_a^2$, while
$b_a^n=(s^2D_a)^{n/2}(2f_a)^{n/2}$ and $\dd m_i=\theta s^n\,\dd m'$ leave the scalar
factor $\theta D_a^{1-n/2}=C_a^{1-n/2}$. The corresponding integrand of $\mathscr D$
is
\[
 \frac{h(z)\,\dd z}{(n-2)N}C_a^{1-n/2}(2f_a)^{1-n/2}
                  \tr(M_a\mathbf{E}')\,\dd m'.
\]

Write $v_\mathcal P$ for the sum of $U_\mathcal P$,
$\|\nabla^2w\|_{p_0}$, $\|\dd w\,\dd w^*-I\|_2$ and $\sqrt{\lambda_i}s$
on the requisite fixed enlargement as in \eqref{k:119.3}, with
$2n/(n+2)<p_0<2$. On $\mathcal P^*=\{|y_z|\le R,\ q(z)\le\xi s\}$
use
\[
 \begin{gathered}
 r_a^2=\int_{s/L<t<Ls}|\mathbf{T}'_a-\mathbf{Y}'_a|^2\,\dd m',
 \qquad\delta_a=v_\mathcal P+r_a,\\
 \Delta_\mathcal P^2=v_\mathcal P^2+
      m_\mathcal P^{-1}\int_{\mathcal P^*}h(z)r_a^2\,\dd z .
 \end{gathered}
\]
Enlarging the spatial range as needed by \eqref{k:118.2}, we obtain
\begin{equation}\label{k:123.3}
 \sup_\mathcal P v_\mathcal P=o(1),\quad
 \sum_\mathcal P m_\mathcal P v_\mathcal P^2=o(1),\quad
 \sum_\mathcal P m_\mathcal P\Delta_\mathcal P^2
       \le C\mathscr A+o(1).
\end{equation}
For the last estimate we use \eqref{k:123.2} and observe that each pair $(z,y)$
occurs at only boundedly many dyadic scales, since $t\asymp s$, with bounded overlap
at each scale. In particular,
$\sum m_\mathcal P v_\mathcal P\Delta_\mathcal P=\mathrm{err}_i$. The argument
covers any fixed finite number of additional annuli by taking $L$ large and then
$\xi$ small.

\subsection{Horizontal cancellation across scales}\label{k:poles}
We separate the horizontal quadratic part of the Green potential from the part that varies
little with the pole. This decomposition allows us to use cancellation in the horizontal
parameter $z$. For any fixed $0<l_0<L_0$, on the annulus $l_0s<t<L_0s$ we have
\begin{equation}\label{k:124.1}
 \begin{gathered}
 \|\lambda_a-1\|_2+\|B_a-1\|_\infty
     +\|\dd w(\nabla f_a)-X_a\|_2\le C\delta_a,\\
 \Psi_a=f_a-\tfrac12|X_a|^2,\qquad
 \|\dd w(\nabla\Psi_a)\|_2+
 \left\|\nabla^2\Psi_a-
       \left(g'-\sum_j\dd w^j\otimes \dd w^j\right)\right\|_2
 \le C\delta_a .
 \end{gathered}
\end{equation}
Take $L$ sufficiently large for this range and its fixed
enlargements. For the comparison of different centers the
definition of the ball averages gives, with $B_t(a)$ in the
original distance and differentials measured in $g'$,
\[
 M_a^{-1}-I=G^{-1/2}G_a(t)G^{-1/2}-I
   =\fint_{B_t(a)}(\dd w\,\dd w^*-I)\,\dd m' .
\]
The ball lies in a fixed enlargement and has $m'$-mass bounded
below by doubling. Cauchy--Schwarz gives
$|M_a^{-1}-I|\le C v_\mathcal P$. Inverting for large $i$ yields
$|M_a-I|\le C v_\mathcal P$. Since
$f_a\dd\lambda_a=(\nabla^2 f_a-\lambda_a g')(\nabla f_a,\cdot)$,
subtracting $\mathbf Y'_a$ from $\mathbf T'_a$ and using $p_0<2$
gives
\begin{equation}\label{k:124.2}
 \|\dd\lambda_a\|_{p_0}
 \le C\|\nabla^2 f_a-\lambda_a g'\|_{p_0}
 \le C(r_a+\|\nabla^2 w\|_{p_0})\le C\delta_a .
\end{equation}
The $L^2$ oscillation on each annulus is controlled by the $L^{p_0}$ norm of the
differential on a slightly larger annulus. In the half-space model \eqref{k:114.3}
the height comparison at the stopping scale bounds the height of the pole by $2\xi$
for small $\xi$. A slight enlargement of the annulus allows us to connect it by a
finite chain of small balls of fixed radius whose successive intersections have
uniformly positive normalized volume. This chain persists under approximation, so we
can apply the normalized Sobolev--Poincar\'e estimate underlying \eqref{k:119.3} on
each ball and compare the averages on the overlaps.

Let $I$ be the interval defining $C_a$. Coarea gives
\[
 \dd\sigma=\frac{\mathbf1_{\{b_a\in I\}}\lambda b_a^{-n}}
                    {N\log 2}\,\dd m_i,\qquad
 \int\dd\sigma=1,\qquad \int\lambda_a\,\dd\sigma=1 .
\]
By \eqref{k:121.2} its density relative to $m'$ is bounded.
Connecting its support to the annulus by the same ball chain fixes
the constant in the oscillation estimate.

Choose a fixed enlarged Green interval $I'$ containing $I$ and all radii under
consideration at a fixed positive logarithmic distance from either endpoint. On
$D'=\{b_a\in I'\}$ we have $b_a\asymp s\sqrt{D_a}$.
The normal flux formula for $\dot A$, coarea and \eqref{k:124.2} give
\[
 \begin{aligned}
 \int_{I'}|\dot A|\,\dd\log r
 &\le N^{-1}\int_{D'} b_a^{1-n}|\dd b_a|_g|\dd\lambda|_g\,\dd m_i\\
 &\le C D_a\,\theta D_a^{(2-n)/2}
             \int_{D'}|\dd\lambda_a|_{g'}\,\dd m'
 \le C D_a\delta_a .
 \end{aligned}
\]
Here $\theta D_a^{(2-n)/2}=C_a^{-k/2}$ is bounded. Since $D_a$
is the logarithmic average of $A$ on $I$, we have
$A/D_a=1+O(\delta_a)$ on $I'$. Integrating $B=A-\dot A/k$
gives the same estimate for the averages of $B/D_a$ on intervals
of fixed logarithmic length. The left and right averages of
$(B-\lambda_i r^2/k)/D_a$ bound its value from above and below,
respectively. The correction is $O(\lambda_i s^2)$, giving the
claimed uniform bound for $B_a-1$.

For $V=\dd w(\nabla f_a)-X_a$ we have
\[
 \dd V_j=\nabla^2w^j(\nabla f_a,\cdot)+
       (\nabla^2f_a-\lambda_a g')(\nabla w^j,\cdot)
       +(\lambda_a-1)\dd w^j,
\]
which gives $\|\dd V\|_{p_0}\le C\delta_a$. For any nonnegative, nonzero smooth
function $\chi$ supported in a fixed compact subinterval of $(0,\infty)$, the mean
value formula for harmonic functions in \eqref{k:120.2} and the identity
$\Delta w=0$ yield
\begin{equation}\label{k:124.3}
 \int\chi(f_a)\lambda_a X_a\,\dd m'=0,\qquad
 \int\chi(f_a)\dd w(\nabla f_a)\,\dd m'=0 .
\end{equation}
For the second equality we test with a primitive of $\chi$ that vanishes at high
values and is constant near the pole. By coarea and the unit flux identity,
\begin{equation}\label{k:124.4}
 \int\chi(f_a)\lambda_a\,\dd m'
 =N C_a^{(n-2)/2}\int_0^\infty\chi(u)(2u)^{(n-2)/2}\,\dd u .
\end{equation}
In particular $\int\chi(f_a)\,\dd m'$ has a positive lower bound,
since $\lambda_a$ is bounded above. By \eqref{k:124.3},
$\int\chi(f_a)V\,\dd m'=\int\chi(f_a)(\lambda_a-1)X_a\,\dd m'=O(\delta_a)$.
The ball chain estimate for $V$ now proves the first line of
\eqref{k:124.1}. For the second line we use
\[
 \nabla^2\Psi_a=\lambda_a g'-\sum_j \dd w^j\otimes \dd w^j+
 (\nabla^2 f_a-\lambda_a g')-\sum_j (X_a)_j\nabla^2w^j.
\]
The last two terms together have $L^2$ norm at most
$r_a+C\delta_a\|\nabla^2w\|_2$ by the uniform bound for $B_a M_a-I$.
The horizontal differential is controlled in the same way, using also the $L^2$ Gram
error.

We now compare the residual potentials at two poles. Let $Q_0=p_0/(p_0-1)$, so that
$2<Q_0<2n/(n-2)$. For two poles $a,b$ in the same chart, on any fixed small ball
containing a neighborhood of a boundary patch in the limiting half-space we have
\begin{equation}\label{k:125.1}
 \|\Psi_a-\Psi_b\|_{W^{1,Q_0}}\le C(\delta_a+\delta_b),
\end{equation}
provided that the distances from points in a slightly enlarged ball to both
poles are bounded above and bounded away from zero in chart units. The estimate
also holds on a connected fixed annulus containing such a boundary
patch and avoiding both poles, using a slightly larger domain on
the right.

For the difference $v=\Psi_a-\Psi_b$ we have
$\|\nabla^2v\|_2+\|\dd w(\nabla v)\|_2\le C(\delta_a+\delta_b)$ by \eqref{k:124.1}. To
show that these quantities control $\|\dd v\|_2$ on the interior region, suppose to the
contrary that we can normalize the latter norm to one along a sequence on which both
the Hessian and the horizontal derivatives tend to zero on the
enlargement. Since $|\dd|\dd v||\le|\nabla^2v|$, Poincar\'e on
the balls of a finite chain and the positive mass of their overlaps
show that $|\dd v|$ approaches a single constant in $L^2$ on an
intermediate connected domain. The inner region has mass bounded
above and below, so this constant has a positive finite limit after
passing to a subsequence. Subtracting a mean from $v$ gives a local
$H^{1,2}$ bound, and $|\Delta v|\le\sqrt n|\nabla^2v|$ gives
$\Delta v\to0$ in $L^2$. On strictly smaller metric balls,
\cite[Theorems~4.4 and 4.6]{uAH} give strong $H^{1,2}$ convergence
and convergence of the mixed gradient products with $w$.
The latter are bounded in $L^2$ since $|\dd w|$ is bounded.
These balls may meet the boundary of the limiting half-space.

The limit is harmonic for $f(t)\,\dd z\,\dd t$ and has zero
horizontal derivatives. On a product neighborhood of the boundary
patch it depends only on the normal variable, so $f(t)v'(t)=c_*$
in the weak equation. If $c_*\ne0$, the energy per unit horizontal
volume contains a positive multiple of
$c_*^2\int_0^\epsilon f(t)^{-1}\,\dd t=\infty$ since $f(t)\asymp t$.
Thus the gradient vanishes there, contradicting the positive
constant obtained by strong convergence. This proves the interior
$L^2$ gradient bound. Applying the normalized Sobolev inequality
to $|\dd v|$ on a slightly smaller region yields the $L^{Q_0}$
gradient estimate.

The following identity determines the additive constant.
\[
 2\lambda_a f_a=|\dd f_a|^2
   =|\dd\Psi_a|^2+2 X_a\cdot \dd w(\nabla\Psi_a)
                   +X_a^*(\dd w\,\dd w^*)X_a .
\]
Equivalently,
\[
 2\Psi_a-|\dd\Psi_a|^2=2(1-\lambda_a)f_a+
 2 X_a\cdot\dd w(\nabla\Psi_a)+X_a^*(\dd w\,\dd w^*-I)X_a .
\]
The right side has $L^2$ norm at most $C\delta_a$. Subtracting
the identities for the two poles and bounding the difference
of squared gradient norms by $C|\dd v|$ gives
$\|v\|_2\le C(\delta_a+\delta_b)$ for the original difference.
Sobolev applied to $v$ now completes \eqref{k:125.1}.

Consider charts of sizes $s$ and $s'=s/K$ with fixed $K$ and centers within $Cs$ of one
another. On a common boundary ball separated from both poles by a fixed positive distance
in the larger units, the same proof gives
\begin{equation}\label{k:125.2}
 \|\Psi_a-K^{-2}\Psi'_b\|_{W^{1,Q_0}}
             \le C_K(\delta_a+\delta'_b).
\end{equation}
In fact $K^{-1}\dd w'=L\,\dd w$ for a constant matrix.
Averaging $\dd w\,\dd w^*$ over the smaller chart ball as in the
proof of \eqref{k:124.1} gives
$|L^*L-I|\le C_K(v_\mathcal P+v_{\mathcal P'})$.
Consequently $K^{-2}\sum_j\dd w'^j\otimes\dd w'^j$ differs from
$\sum_j\dd w^j\otimes\dd w^j$ by at most the same order.
The smaller chart metric is $K^2g'$, so in the larger metric
$K^{-2} f'_b$ satisfies the same gradient identity with $\lambda'_b$
and the scalar Hessian term is $\lambda'_b g'$. These comparisons
give the two bounds for the difference used above, with constants
allowed to depend on the fixed ratio $K$.

For two poles at bounded distance from one chart center we also have
\begin{equation}\label{k:125.3}
 |C_a-C_b|\le C(\delta_a+\delta_b).
\end{equation}
For this comparison we use \eqref{k:124.4} on a distant annulus containing a
boundary patch. If $\rho=d(x_j,y)/s$ is sufficiently large but
within the prescribed fixed range, \eqref{k:114.5} with
$\kappa\le k/4$ and \eqref{k:120.1} imply
$f_a,f_b\ge c'\rho^{2-2\kappa/k}\ge c'\rho^{3/2}$. The limiting
projection gives $|X_a|+|X_b|\le C\rho$, and $X_a-X_b$ is a bounded
constant vector. For the interpolation $X_\theta=(1-\theta)X_b+\theta X_a$ with
$0\le\theta\le1$ let $F_\theta=\Psi_b+|X_\theta|^2/2$. Since
$|F_\theta-f_b|\le C(1+\rho)$, we may choose the annulus as follows. Its inner ball
contains both poles, and the support of $\chi$ lies above all values of
$F_\theta,f_a$ on the closed inner ball. We then choose the outer radius large
enough that all these functions exceed the support on the outer boundary. The
maximum principle for the Green functions confines the corresponding level sets of
$f_a,f_b$ to this annulus. On extending $\chi(F_\theta)$ from the annulus by zero,
we have
\[
 \begin{aligned}
 \frac{\dd}{\dd\theta}\int\chi(F_\theta)\,\dd m'
    &=\int\chi'(F_\theta)X_\theta\cdot(X_a-X_b)\,\dd m',\\
 \int\chi'(F_\theta)\dd w(\nabla F_\theta)\,\dd m'&=0 .
 \end{aligned}
\]
By \eqref{k:124.1} and the Gram bound,
$\dd w(\nabla F_\theta)=X_\theta+O_{L^2}(\delta_b)$.
Since $F_1-f_a=\Psi_b-\Psi_a$ is controlled by \eqref{k:125.1}, the two integrals of
$\chi(f)$ differ by at most $C(\delta_a+\delta_b)$. Restoring the factors
$\lambda_a,\lambda_b$ by \eqref{k:124.1} and applying \eqref{k:124.4} gives
\eqref{k:125.3}.

We localize the mixed terms near the axis using a smooth nonnegative function
$\varpi$ supported in $(1/2,2)$ and satisfying $\sum_{s\in2^\Z}\varpi(r/s)=1$ for
$r>0$. For a small dimensional constant $0<\beta<10^{-4}$ and each dyadic scale
$s\le\xi s_i$ we take a maximal $\beta s/20$-separated family among the centers with
$q_j\le\beta s/20$.
For the resulting charts $\mathcal P=(j,s)$ we choose Lipschitz cutoffs
$\chi_\mathcal P$ supported in $B_{\beta s}(x_j)$ with
$|\dd\chi_\mathcal P|\le C_n/(\beta s)$. At each scale their sum is at most one and
equals one on $\{\ell\le\beta s/40\}$. Such cutoffs are obtained by dividing
distance cutoffs equal to one on the half-balls by the maximum of one and their sum.
With $R=100$, we call a chart good if
\begin{equation}\label{k:126.1}
 q(z)\le\xi s\qquad\text{for all }z\in\overline{\mathcal B_j(s,R)}.
\end{equation}
The remaining charts have bounded total $m_\mathcal P$ by \eqref{k:118.3}. Once all
the enlargements have been fixed, we take $\xi$ sufficiently small and set
\[
 \Phi_\mathcal P(z,y)=\mathbf1_{\{|y_z|\le R\}}
             \chi_\mathcal P(y)\varpi(|X_a|),\qquad
 \Phi=\sum_{\mathcal P\ {\mathrm{good}}}\Phi_\mathcal P .
\]
On the support of each summand we have $s/4\le t=d(a,y)\le4s$ and $1/4\le|y_z|\le4$.
For the second bound, $b_z=w(a)$ differs from $y_z$ by at most $C_R\sqrt\xi$ by
\eqref{k:118.2}. Both the pole and the chart
center have limiting heights at most $2\xi$ in units of $s$ by
\eqref{k:126.1} and the height comparison after \eqref{k:114.5}.
The point $y$ has height at most $\beta+2\xi$ in the model.
The limiting horizontal projection in \eqref{k:114.3} now gives the claimed ranges,
so that $z\in Z_i$ and $y\in\Omega_a(q)$.

For the measure
\[
 \dd\mu=\big(|\mathbf{Y}|^2+
        b_a^2B(b_a)\tr(G_a(t)^{-1}\mathbf{E})\big)\,\dd\pi
\]
we claim
\begin{equation}\label{k:126.2}
 \iint|1-\Phi|\,\dd\mu=o(1),\qquad \|\Phi\|_\infty\le C .
\end{equation}
For $t\asymp s$, the rescaling in \eqref{k:123.2} and the bounds
\eqref{k:121.2} give
$\dd\mu\le C h(z)\,\dd z\,E'\,\dd m'$ in the chart of the pole, or
any chart at distance $O(s)$ with $q_j\le s$. The same estimate holds up to the endpoints
of the original Green annulus, since only \eqref{k:121.2} is needed there. For each
horizontal parameter $z$, the integral at this scale is bounded by $C\varepsilon_a(s)$ in
the notation of \eqref{k:122.2}. For fixed $z$ the number of levels where $q>\xi t/100$ or
$t>\xi s_i/100$ is uniformly bounded, so their total contribution
is $o(1)$.
On the remaining levels the pairs with $\ell(y)>\beta t/400$ also contribute $o(1)$.
At $s\asymp t$ we cover the poles by charts from a maximal $s$-separated family with
$q_j\le s$. By the parent ellipsoid inclusion proved in \eqref{k:122.2}, the horizontal
parameters of each chart form a set of Euclidean measure at most $Cm_\mathcal P$. We
integrate first over this set. Since $\ell/s$ is bounded below here, the weighted estimate
in \eqref{k:119.3} applies.

For the remaining pairs we have $q\le\xi t/100$,
$t\le\xi s_i/100$ and $\ell(y)\le\beta t/400$. Put
\[
 \mathcal I(t)=2^\Z\cap[t/8,8t],\qquad
 \mathcal C_s(y)=\{\mathcal P=(j,s):\chi_\mathcal P(y)>0\}.
\]
For each $s\in\mathcal I(t)$ we have $s\le\xi s_i$ and
$\ell(y)\le\beta s/40$, so the cutoffs over $\mathcal C_s(y)$ sum
to one before any charts are discarded. Each of these charts has
$d(a,x_j)\le9s$ and $q\le s$. Remove the set $\mathcal N_i^{\rm exc}$ of
pairs for which \emph{some} chart in these finitely many families
fails \eqref{k:126.1}. For each discarded chart the possible horizontal parameters
lie in a fixed enlargement of the parent ellipsoid, by the argument
for \eqref{k:122.2}. The estimate for $\dd\mu$ at $t\asymp s$
and \eqref{k:118.3} give
\[
 \mu(\mathcal N_i^{\rm exc})
 \le C\sum_{\mathcal P\ {\rm discarded}}m_\mathcal P U_\mathcal P
 \le C\sup_\mathcal P U_\mathcal P
         \sum_{\mathcal P\ {\rm discarded}}m_\mathcal P=o(1).
\]
The support bound $s/4\le t\le4s$ and the cutoff sum at each
scale give $\|\Phi\|_\infty\le C$ everywhere. Thus the excluded pairs contribute $o(1)$ to
the integral of $|1-\Phi|$.

Off this set every chart in the displayed families is good.
The normalized projection at $x_j$ gives $|w(a)|\le9+o(1)$,
and the gradient estimate following \eqref{k:114.5} gives
$|y_z-w(a)|\le Cq/s$. Thus $|y_z|\le R$ for every such chart.
The height bounds for $a,y$ in these charts and the limiting
horizontal projection give
$t/2\le l=|G_a(t)^{-1/2}(u(y)-u(a))|\le2t$.
The length $l$ depends only on the pair. All scales contributing
to either cutoff now lie in $\mathcal I(t)$, so we have the identity
\[
 1-\Phi(z,y)=
 \sum_{s\in\mathcal I(t)}
 \sum_{\mathcal P\in\mathcal C_s(y)}
 \chi_\mathcal P(y)\big[\varpi(l/s)-\varpi(|X_a|)\big].
\]
In each summand $(l/s)^2=X_a^*M_aX_a$ and the ball average estimate
for $M_a$ gives $\big||X_a|-l/s\big|\le C v_\mathcal P$.
Integrating first in $z$ on each chart, we bound the absolute error by
\[
 C\sum_\mathcal P m_\mathcal P v_\mathcal P U_\mathcal P
 \le C\sum_\mathcal P m_\mathcal P v_\mathcal P^2=o(1).
\]
This proves \eqref{k:126.2}.

By Cauchy--Schwarz and \eqref{k:126.2}, localizing the two integrals on the
right-hand side of \eqref{k:123.1} by $\Phi$ introduces an error $\mathrm{err}_i$.
The mixed part of this error is bounded by
\[
 2\sqrt{\mathscr A}
    \left(\|1-\Phi\|_\infty\iint |1-\Phi|\,\dd\mu\right)^{1/2}.
\]
The positive square $\mathscr A$ remains integrated over the whole original domain.

Horizontal cancellation on each good chart results from integrating against
$\dd\nu_\mathcal P=h(z)\,\dd z/m_\mathcal P$ over $|y_z|\le R$.
Since $\dd z=m_\mathcal P\,\dd y_z$ and $h\ge\eta$ there, the
annulus $1\le|y_z|\le3/2$ has $\nu_\mathcal P$-mass at least $c_n\eta$.
Averaging $\delta_a^2$ over this annulus gives a reference parameter
$z_*$ in it with $\delta_{a_*}\le C_\eta\Delta_\mathcal P$,
where $a_*=x(z_*)$.
For the reference potential $\Psi_*=\Psi_{a_*}$ we claim
\begin{equation}\label{k:127.1}
 |\mathscr W-\mathscr D-\mathscr A|
 \le |\mathrm{err}_i|+
 C\sum_{\mathcal P\ {\mathrm{good}}} m_\mathcal P
             \int_{B_\beta(x_j)} E'|\Psi_*|\,\dd m'.
\end{equation}
The balls on the right-hand side are measured at the scale of the corresponding
chart.

In the localized integrals we use \eqref{k:123.2} and replace $M_a,B_a$ by $I,1$ in
the coefficients. Apart from the factor $m_\mathcal P/N$, the resulting integrand
with respect to $\dd\nu_\mathcal P\,\dd m'$ is
\begin{equation}\label{k:127.2}
 \begin{aligned}
 &\chi_\mathcal P\varpi(|X_a|) C_a^{1-n/2}(2f_a)^{-n/2}
 \bigg\{X_a^*\mathbf{E}' X_a-\frac{2f_a}{n-2} E'\\
 &\hspace{22mm}
 +2\sum_j (X_a)_j\Big[
 E(w^j,\Psi_a)+
       \nabla^2w^j:\sum_m \dd w^m\otimes \dd w^m\Big]\bigg\}.
 \end{aligned}
\end{equation}
In this formula $E(v,w)$ denotes the polarization of the scalar energy in the
rescaled metric, and the colon denotes tensor contraction. The identity follows by
expanding
$2\langle\mathbf{T}'_a,\sum_j (X_a)_jH_j\rangle-
|\sum_j(X_a)_j H_j|^2$, substituting
$f_a=\Psi_a+|X_a|^2/2$ and using $\Delta w=0$ to eliminate $-\lambda_a g'$. The
factor $B_a$ cancels exactly against the denominator in the mixed term, while
replacing it in the square introduces an error at most $C\delta_a U_\mathcal P$ by
\eqref{k:124.1}.
Writing $\mathbf T'_a$ as the difference plus $\mathbf Y'_a$, we see that replacing $M_a$
introduces an error of at most $C v_\mathcal P(U_\mathcal P+\sqrt{U_\mathcal P}\,r_a)$.
After integration in $z$, the error on each chart is at most
$C v_\mathcal P\Delta_\mathcal P$ before
multiplication by $m_\mathcal P$, so the total error is $\mathrm{err}_i$.

For the cancellation argument let
\[
 p_a=\varpi(|X_a|)C_a^{1-n/2}(2f_a)^{-n/2},\qquad
 L_a=p_a X_a,\qquad
 U_a=p_a(X_a X_a^*-|X_a|^2 I/(n-2)).
\]
On $B_{2\beta}(x_j)$ we have
\begin{equation}\label{k:127.3}
 \left\|\int L_a\,\dd\nu_\mathcal P\right\|_{W^{1,Q_0}}
  +\left\|\int U_a\,\dd\nu_\mathcal P\right\|_{W^{1,Q_0}}
 \le C\big(\Delta_\mathcal P+\mathcal O_\mathcal P+
                           \mathcal L_\mathcal P\big).
\end{equation}
Only the range $1/4\le|y_z|\le4$ contributes. We replace $C_a$ by $C_{a_*}$,
$\Psi_a$ by $\Psi_*$ and $X_a=w-b_z$ by $w-y_z$, using $f_a=\Psi_a+|X_a|^2/2$. Below
the common positive lower bound for $f_a$ on the supports, we extend the negative
power smoothly with bounded derivatives. Since the first derivatives of the factors
are bounded there, \eqref{k:125.1}, \eqref{k:125.3} and the definition of
$\mathcal L_\mathcal P$ bound the averaged $W^{1,Q_0}$ error by
$C(\Delta_\mathcal P+\mathcal L_\mathcal P)$.
The remaining functions of the horizontal parameter are products of a radial function
centered at
$w$ with either a linear vector or a trace-free quadratic tensor. Their Lebesgue
integrals vanish identically, as do the integrals of their spatial derivatives. As
functions of $y_z$ they are supported in $B_R$ and have bounded Lipschitz norms, so
the definition of $\mathcal O_\mathcal P$ gives \eqref{k:127.3}.

For the term involving $E(w^j,\Psi_a)$ in \eqref{k:127.2}, one integration by parts
using $\Div\nabla^2w^j=\Ric(\nabla w^j,\cdot)$ gives
\[
 -\int\nabla^2w^j\big(\nabla(\chi_\mathcal P L_{a,j}),
                  \nabla\Psi_a\big)\,\dd m'
 +s^2\lambda_i\int\chi_\mathcal P L_{a,j}
                  \langle \dd w^j,\dd\Psi_a\rangle\,\dd m' .
\]
The second term is directly summable. In the first term we replace $\dd\Psi_a$ by
$\dd\Psi_*$. By \eqref{k:125.1} and the identity $1/p_0+1/Q_0=1$, the error after
averaging in $z$ is bounded by $C v_\mathcal P\Delta_\mathcal P$. The remainder
is controlled by pairing \eqref{k:127.3} with $\|\nabla^2w\|_{p_0}\le v_\mathcal P$.
The explicit Hessian contraction in \eqref{k:127.2} admits the same estimate. For
the trace-free term we use
\[
 \mathbf{E}'_{jm}=\tfrac12\Delta\langle \dd w^j,\dd w^m\rangle
                          +s^2\lambda_i\langle \dd w^j,\dd w^m\rangle
\]
tested against the corresponding entry of
$\chi_\mathcal P\int U_a\,\dd\nu_\mathcal P$. One integration by
parts and \eqref{k:127.3} suffice. By \eqref{k:119.1},
\eqref{k:123.3} and Cauchy--Schwarz, these errors sum to
$\mathrm{err}_i$.

For the remaining trace term $-2p_a\Psi_a E'/k$, write
$v=\Psi_a-\Psi_*$ and use $|\Psi_a|\le|\Psi_*|+|v|$.
Throughout the contributing range of horizontal parameters, fix a single cutoff $\chi$
equal to
one on $B_\beta$ and supported in $B_{2\beta}$. Test the scalar
Bochner identity $E'=\tfrac12\Delta|\dd w|^2+\lambda_i s^2|\dd w|^2$
against $\chi(\sqrt{v^2+\epsilon^2}-\epsilon)$. The derivative of
the scalar approximation has modulus at most one. Since
$|\dd|\dd w|^2|\le C|\nabla^2 w|$ and $v$ is bounded here,
one integration by parts and H\"older's inequality with
$1/p_0+1/Q_0=1$ give, on letting $\epsilon\downarrow0$,
\[
 \int\chi E'|v|\,\dd m'
 \le C_\beta\|\nabla^2w\|_{p_0}\|v\|_{W^{1,Q_0}}
      +C\lambda_i s^2 .
\]
By \eqref{k:125.1} the average in $z$ is at most
$C v_\mathcal P\Delta_\mathcal P+C\lambda_i s^2$.
Since $E'\ge0$, the bounded weight $p_a$ changes only the constant in this estimate.
The remaining reference term is bounded by the sum in \eqref{k:127.1}
times a fixed constant.

It remains to absorb the reference potentials by comparing two scales. Let
\[
 S=\sum_{\mathcal P\ {\mathrm{good}}}m_\mathcal P
                         \int_{B_\beta(x_j)}E'|\Psi_*|\,\dd m' .
\]
To prove $S\le o_i(1)(1+\sqrt{\mathscr A})$, we fix a large dyadic integer $K$ and
compare scale $s$ with $s'=s/K$. Since $\Psi_*$ is uniformly bounded on the inner
ball of each larger chart, the region $\ell(y)\ge\beta s'/40$ contributes $o(1)$ by
the weighted energy estimate in \eqref{k:119.3}. The remaining points are covered by
the balls $B_{\beta s'}(x_m)$ at the smaller scale.
Write $\mathcal P\sim\mathcal Q$ for intersecting cutoff balls
of radii $\beta s,\beta s/K$, respectively. For fixed $K$,
\eqref{k:114.4} gives $m_\mathcal P\le C K^k m_\mathcal Q$ for
all large $i$. Each smaller ball meets boundedly many larger balls.
Hence \eqref{k:118.3} gives
\[
 \sum_{\mathcal P\sim\mathcal Q,\ \mathcal Q\ {\rm discarded}}
 m_\mathcal P U_\mathcal P
 \le C_K\sup_\mathcal P U_\mathcal P
       \sum_{\mathcal Q\ {\rm discarded}}m_\mathcal Q=o(1).
\]
The reference potentials are uniformly bounded on these larger balls.
We may therefore sum the remaining nonnegative terms over intersecting
good pairs, using the whole smaller ball for each pair.

For each pair of intersecting good charts $\mathcal P,\mathcal Q$ at the two scales,
we have on the smaller ball
\[
 |\Psi_{*,\mathcal P}|
 \le |\Psi_{*,\mathcal P}-K^{-2}\Psi_{*,\mathcal Q}|
         +K^{-2}|\Psi_{*,\mathcal Q}|.
\]
The doubled smaller ball stays a fixed positive distance from each reference pole in
the corresponding chart coordinates. Both centers are within $2\xi$ of the model
boundary in their respective coordinates by \eqref{k:126.1} and the height
comparison. The common boundary neighborhood required in \eqref{k:125.2} is
therefore available for $\xi\ll\beta/K$. To estimate the difference, we choose a
cutoff of the smaller ball in its double, with gradient and Laplacian bounded in the
larger chart by $C K/\beta$ and $C K^2/\beta^2$. Testing the Bochner formula in the
larger chart as in the trace estimate above, we bound the contribution of this pair
by
\[
 C_{K,\eta}m_\mathcal P
 \left(v_\mathcal P(\Delta_\mathcal P+\Delta_\mathcal Q)
                       +\lambda_i s^2\right).
\]
For fixed $K$ each chart meets only boundedly many charts at the
other scale, and $m_\mathcal P\asymp_K m_\mathcal Q$. In particular
the cross terms are bounded by
\[
 C_{K,\eta}\Big(\sum_\mathcal P m_\mathcal P v_\mathcal P^2\Big)^{1/2}
             \Big(\sum_\mathcal Q m_\mathcal Q\Delta_\mathcal Q^2\Big)^{1/2}.
\]
Thus \eqref{k:119.3} and \eqref{k:123.3} bound the errors by
$\mathrm{err}_i$.

For the second term we need a comparison independent of $K$.
Using $m_\mathcal P=J_\mathcal P s^{n-2}$,
$\dd m'_\mathcal P=\dd m_i/(\Theta_\mathcal P s^n)$ and
$E'_\mathcal P=s^2\tr(G_\mathcal P^{-1}\mathbf E)$, at the same
point in the original metric we have
\[
 m_\mathcal P E'_\mathcal P\,\dd m'_\mathcal P
 =\frac{J_\mathcal P}{\Theta_\mathcal P}
               \tr(G_\mathcal P^{-1}\mathbf{E})\,\dd m_i
 \le C_{\mathrm{cmp}}\, m_\mathcal Q E'_\mathcal Q\,\dd m'_\mathcal Q .
\]
For each fixed $K$, \eqref{k:114.4} gives
$G_\mathcal P/2\le G_\mathcal Q\le2G_\mathcal P$ once $i$ is large
enough, with the starting index allowed to depend on $K$.
Using both bounds in \eqref{k:114.2}, we get
\[
 \frac{J_\mathcal P/\Theta_\mathcal P}{J_\mathcal Q/\Theta_\mathcal Q}
 =\frac{\det G_\mathcal P}{\det G_\mathcal Q}
   \frac{J_\mathcal Q\Theta_\mathcal Q}{J_\mathcal P\Theta_\mathcal P}
 \le 2^{n-2}C_0/c .
\]
Positive semidefiniteness of $\mathbf E$ bounds the first trace
by twice the second. Thus $C_{\mathrm{cmp}}=2^{n-1}C_0/c$
works for every fixed $K$. Fix a smaller chart. All intersecting
larger charts have centers within $2\beta s$ of its center and
separated by at least $\beta s/20$. Doubling bounds their number
by $C_n$ independently of $K$. Summing the two contributions yields
\[
 S\le o_i(1)(1+\sqrt{\mathscr A})+C_n C_{\mathrm{cmp}}K^{-2}S.
\]
We choose $K^2>2C_n C_{\mathrm{cmp}}$ after fixing $c,\tau,\eta,\beta$, then determine
the necessary annuli and $L$, and finally take $\xi$ sufficiently small. For each
$i$ there are only finitely many levels because $\min_j q_j>0$, so we can absorb the
last term before passing to the limit. Combining this bound with \eqref{k:127.1}
gives
\begin{equation}\label{k:128.1}
 \mathscr W-\mathscr D\ge
     \mathscr A-o_i(1)(1+\sqrt{\mathscr A})\ge-o_i(1).
\end{equation}
The inequality $A-\epsilon(1+\sqrt A)\ge-\epsilon-\epsilon^2/4$ for $A\ge0$
justifies the last step without a uniform bound on the square. The positive background in
$h$ supplies a reference pole in every good chart, even when the required horizontal
annulus contains no selected ellipsoid. The size of this background affects only the
constants in the errors that tend to zero.

\begin{proof}[Conclusion of the proof of Theorem~\ref{k:sharp}]
For fixed $c,\tau,\eta$, applying \eqref{k:122.1}, \eqref{k:128.1}
and \eqref{k:121.1} in order gives
\[
 \begin{aligned}
 \int_{Z_i}h(-\log J_{x(z)}(q(z)))\,\dd z
 &\le \mathscr D+o(1)\le \mathscr W+o(1)\\
 &\le \int_{Z_i}h\log\Theta_{x(z)}(q(z))\,\dd z
       +C_n\int_{Z_i}h\,\dd z+o(1).
 \end{aligned}
\]
Thus both logarithms occur with coefficient one, and
\begin{equation}\label{k:129.3}
 \int_{Z_i} h(z)\log
 \frac{1}{J_{x(z)}(q(z))\Theta_{x(z)}(q(z))}\,\dd z
 \le C_n\int_{Z_i}h(z)\,\dd z+o(1).
\end{equation}
The constant on the right-hand side comes entirely from the endpoint estimates and
is therefore independent of the stopping parameters. The logarithm is bounded below
by $-\log C_0$ throughout the domain by \eqref{k:114.2} and equals $\log(1/c)$ on
$P\subset Z_i$. We first fix $\tau$ as in \eqref{k:117.1} and then choose
$\log(1/c)>C_n+1$. Since $h=\eta+\mathbf1_P$ on this set, \eqref{k:129.3} implies
\[
 |P|(\log(1/c)-C_n)
       \le\eta |B_6^{n-2}|(C_n+|\log C_0|)+o(1).
\]
Since $\liminf|P|\ge c_3c$, we may choose $\eta$ so small that the fixed term on the
right-hand side is less than $c_3 c/2$. Letting $i\to\infty$ now gives a
contradiction and proves the unit ball estimate.

More generally, let $r>0$ and $\Lambda r^2\le L$. For
$\widetilde g=r^{-2}g$ we have
$\Ric_{\widetilde g}\ge-\Lambda r^2\widetilde g\ge-L\widetilde g$.
Since $\widetilde R=r^2R$ and $\dd\widetilde V=r^{-n}\dd V$, the
unit ball estimate with parameter $L$ gives
\[
\begin{aligned}
 r^{2-2n}|B_r(x)|\int_{B_r(x)}(R+n\Lambda)\,\dd V
 &=|\widetilde B_1(x)|\int_{\widetilde B_1(x)}
       (\widetilde R+n\Lambda r^2)\,\dd\widetilde V\\
 &\le|\widetilde B_1(x)|\int_{\widetilde B_1(x)}
       (\widetilde R+nL)\,\dd\widetilde V\le C(n,L).
\end{aligned}
\]
This proves \eqref{intro:bound} at every such radius, including all
$r>0$ when $\Lambda=L=0$. Taking $L=\Lambda$ for $r\le1$ yields
\eqref{k:129.1}. Dividing by the unit ball volume gives the upper bound in \eqref{k:129.2}.
The spheres in Theorem~\ref{b:sharp} give the matching lower bound.
\end{proof}
\section{Prescribed singular densities and equatorial collapse}\label{sec:prescription}
Inside a shrinking tube, the transverse radius changes slope and
the metric along the axis changes length. Prescribing the geometry
at the two ends leaves the order of these changes undetermined.
For flat torus orbits we compute the entire range of scalar mass
that this freedom permits. By varying the order from point to point
along a single circle, we can then prescribe the limiting density.

\subsection{Density bounds on torus-invariant tubes}\label{sec:axis}
Writing $F_0=1-a^2s^2$ and using the coordinate $s=a^{-1}\sin(ar)$, we can express the
space in \eqref{eq:model} as the completion of
\[
 g_0=F_0^{-1}\,\dd s^2+a^{-2}F_0\,\dd\phi^2+a^2s^2\,\dd\theta^2,
 \qquad 0<s<1/a .
\]
The two circles collapse at opposite ends, giving the usual join
description of $S^3$. At $s=0$ the $\theta$-circle collapses, leaving a
circle with length element $\dd\HH^1_\Gamma=\dd\phi/a$, while the metric is smooth at
$s=1/a$. The change of variables also shows that the sectional
curvature is constant and equal to $a^2$ off $\Gamma$.

Inside the tube we vary the metric and its two-dimensional base metric within the family
\[
 g=h+j^2\,\dd\theta^2,\qquad h=F^{-1}\,\dd s^2+a^{-2}F\,\dd\phi^2,
 \qquad F=F(s,\phi),\quad j=j(s,\phi).
\]
In the orthonormal frame $\sqrt F\partial_s,a\partial_\phi/\sqrt F$ let $A=-j^{-1}\nabla_h^2 j$.
The tensor $\Ric$ has horizontal block $K_h I+A$ and vertical entry $\tr A$,
with all other entries zero. For the later construction we need
the full dependence on the angular variable. With $D=-F_sj_s/(2j)$ the
components are
\begin{align}
 K_h&=-\tfrac12 F_{ss}-\tfrac12 a^2(F^{-1})_{\phi\phi},\notag\\
 A_{11}&=D-Fj_{ss}/j+\frac{a^2 F_\phi j_\phi}{2F^2j},
 & A_{22}&=D-\frac{a^2}{Fj}
       \left(j_{\phi\phi}-\frac{F_\phi j_\phi}{2F}\right),\label{eq:A}\\
 A_{12}&=-\frac a j\left(j_{s\phi}
          +\frac{F_\phi}{2F}j_s-\frac{F_s}{2F}j_\phi\right).
 \notag
\end{align}
The first line follows from the curvature formula for an orthogonal
metric of constant determinant, since the area form of $h$ is $a^{-1}\,\dd s\,\dd\phi$.
In the last line the two Christoffel symbols are $-F_\phi/(2F)$ and $F_s/(2F)$.
Taking the trace, or equivalently using $Rj=2K_h j-2\Delta_h j$, gives
\begin{equation}\label{eq:scalarform}
 \begin{split}
 aR\,\dd V_g={}&\big[-F_{ss}j-2(Fj_s)_s\\
 &\qquad{}-a^2\{j(F^{-1})_{\phi\phi}+2(F^{-1}j_\phi)_\phi\}\big]
             \dd s\,\dd\phi\,\dd\theta .
 \end{split}
\end{equation}

We first relate the scalar mass on the axis to the volume of the
torus that survives there. For $m=n-1$ consider a tube over $[0,r_*)$ with
\begin{equation}\label{b:metric}
 g=\dd r^2+\sum_{i,j=1}^mG_{ij}(r)\,\dd\theta_i\,\dd\theta_j,
 \qquad \T^m=\R^m/(2\pi\Z^m).
\end{equation}
Here $G$ is symmetric and positive definite on the interior.
The first standard basis vector of $\Z^m$, denoted by $v$, generates
a circle that closes smoothly at unit speed at the left end. Write $\varphi$ for the
remaining angles. With a dot denoting radial covariant differentiation,
put
\[
 J=(\det G)^{1/2},\qquad P=\tfrac12 G^{-1}G',\qquad
 H=\tr P=J'/J .
\]
The radial curvature endomorphism is $-\dot P-P^2$. The Gauss equation gives $-\bigwedge^2P$ on
tangential two-planes, in the convention of positive curvature on
the sphere. The components with exactly one radial index vanish by
Codazzi since $P$ is parallel along each flat orbit. Contracting gives
\begin{align}
 \Ric_{rr}&=-H'-\tr P^2,\qquad
 \Ric^\top=-\dot P-HP, \label{b:ric}\\
 J''&=-J\tr\Ric^\top,\qquad
 RJ=-2J''-DJ,\qquad D=\tr P^2-H^2 .\label{b:j}
\end{align}
Let $u=|v|$, $E=v/u$ and $S=J/u$. The quotient metric is the Schur
complement of $G_{11}=u^2$. Since the $G_{1j}$ for $j>1$ are smooth
even functions vanishing to second order, this metric is smooth
and even, $u=r+O(r^3)$, and $S(0)=J'(0)>0$ is the volume density
of the surviving torus. We project to $(r,\varphi)$ by integrating
out the first angle.
\begin{theorem}\label{thm:tube}
Let $\Ric_{g_i}\ge-\Lambda g_i$ on these tubes. Suppose $u_i,S_i$
converge locally uniformly on $(0,r_*)$ to positive functions $u,S$
with
\begin{equation}\label{eq:tubedata}
 \lim_{r\downarrow0}u(r)/r=a>0,\qquad
 \lim_{r\downarrow0}S(r)=B>0 .
\end{equation}
Then $a\le1$, the ratios $S_i(0)/B$ are bounded, and the projected
scalar measures are locally relatively compact on $[0,r_*)\times
\T^{m-1}$.
Along any subsequence on which both converge, let $x$ denote the
limiting ratio and $\xi\delta_0\otimes B\,\dd\varphi$ the restriction of the limiting measure
to the axis. They satisfy
\begin{equation}\label{eq:tubeinterval}
 1\le x\le1/a,\qquad
 2\pi(x+x^{-1}-2a)\le\xi\le2\pi(2x-ax^2-a).
\end{equation}
Every value in this range occurs. The density is taken with respect
to $B\,\dd\varphi$, and hence is a Hausdorff density whenever the coordinate
identifications give metric convergence and the reference measure
agrees with area on the axis.
\end{theorem}

The hypotheses give convergence of two scalar functions but no
control on convergence of the derivatives of the orbit matrices.
The one-sided differential inequalities nevertheless determine
the two boundary fluxes.

\begin{lemma}\label{lem:traces}
In the iterated limit $i\to\infty$ followed by $\rho\downarrow0$,
\[
 J_i'(\rho)=aB+o(1),\qquad J_i(\rho)U_i(\rho)=o(1),
 \qquad U_i=(\log S_i)' .
\]
Here and below $o(1)$ means that the limsup in $i$ of the absolute
error tends to zero as $\rho\downarrow0$.
\end{lemma}

\begin{proof}
The inequality $J''\le m\Lambda J$ allows backward comparison with a model
vanishing at $r_*/2$. This gives $H\ge-C$ near zero and consequently
$J(t)\le e^{C(r-t)}J(r)$ for $0<t\le r$ in this region. For fixed small $\rho$ and all sufficiently
large $i$ we obtain
\[
 \sup_{[0,2\rho]}J_i\le C\rho,\qquad
 c\rho\le J_i\le C\rho\quad\text{on }[\rho/2,2\rho].
\]
Since $J_i''\le m\Lambda J_i$, the derivative at $\rho$ is bounded below by the forward
secant slope on $[\rho,2\rho]$ minus $C\rho^2$ and above by the backward slope
on $[\rho/2,\rho]$ plus $C\rho^2$. Both slopes have iterated limit $aB$.

For the unit vector $E$ in the collapsing direction write $\alpha=u'/u$ and
$Q=|PE|^2-\alpha^2$, and let $T$ be the compression of $P$ to $E^\perp$ in the orbit.
Then $U=\tr T$. Substituting $\nabla_r E=PE-\alpha E$ in \eqref{b:ric} gives
\begin{equation}\label{eq:JU}
 (JU)'=-J\{\tr_{E^\perp}\Ric^\top+2Q\}\le(m-1)\Lambda J .
\end{equation}
Smoothness at the axis gives $JU(0)=0$ and hence $J_iU_i(\rho)\le C\rho^2$, where $J_iU_i(\rho)$
denotes the product evaluated at $\rho$. On $[\rho,2\rho]$ the product is
bounded above by its value at $\rho$ plus $C\rho^2$. Dividing by $J_i$
and integrating yields
\[
 (J_iU_i)(\rho)\ge
 \frac{\log(S_i(2\rho)/S_i(\rho))}
      {\int_\rho^{2\rho}J_i^{-1}\,\dd r}-C\rho^2 .
\]
The denominator stays separated from zero and the numerator tends
to zero in the stated order.
\end{proof}

\begin{proof}[Proof of Theorem~\ref{thm:tube}]
For $w=J'/S^2$ the radial and scalar equations take the form
\begin{align}
 w'&=-\frac{J}{S^2}\big(\Ric_{rr}+U^2+\tr T^2+2Q\big),\label{eq:axisw}\\
 RJ/2&=-J''+u'S'+\tfrac12 J(U^2-\tr T^2-2Q).\label{eq:axisR}
\end{align}
These identities follow from $H=\alpha+U$ and $\tr P^2=\alpha^2+2Q+\tr T^2$.
An upper bound for $T$ follows by considering a nonzero constant angular covector $\zeta$
annihilating $v$. We normalize its dual by setting
$N=\zeta^\sharp/|\zeta^\sharp|$. Since $\nabla_r\zeta^\sharp=-P\zeta^\sharp$, we have
\[
 \beta=-(\log|\zeta|_{G^{-1}})'=\langle PN,N\rangle,\qquad
 (J\beta)'=-J\{\Ric(N,N)+2(|PN|^2-\beta^2)\}\le\Lambda J .
\]
Smoothness of the quotient gives $J\beta\to0$ at the axis.
Integration using $H\ge-C$ yields $\beta\le Cr$. The vectors $N$
exhaust the unit sphere of $E^\perp$, whence $T\le Cr I$. In particular
$U\le Cr$ and $S_i(r)\ge e^{-C\rho^2}S_i(\rho)\ge c$ on $[0,\rho]$.
By \eqref{eq:axisw},
\[
 w_i(\rho)-C\rho^2\le w_i(r)\le 1/S_i(0)+C\rho^2 .
\]
Lemma~\ref{lem:traces} gives $w_i(\rho)=a/B+o(1)>0$ for small
$\rho$ and large $i$. Thus $S_i(0)$ is bounded above, and every
limiting ratio satisfies $1\le x\le1/a$. This also gives $a\le1$.

On $[0,\rho]$ we now have $c\le S_i\le C$, $\int|U_i|\,\dd r\le C$ and $\int(S_i')^+\,\dd r\le C\rho^2$.
The integral bound for $|U_i|$ follows by subtracting the change in
the logarithm between the endpoints from twice its positive variation.
Integrating \eqref{eq:JU} from both ends and using the second
trace gives
\[
 \sup_{[0,\rho]}|J_i U_i|+\int_0^\rho J_iQ_i\,\dd r=o(1).
\]
The eigenvalue bound for $T$ gives $\tr T^2\le C(U^2+r^2)$, and
$\int JU^2\le\sup|JU|\int|U|$. Consequently the last term in
\eqref{eq:axisR} has integral $o(1)$. Since $u'=Sw-uU$,
\[
 \int_0^\rho u'S'\,\dd r=\tfrac12\int_0^\rho w(S^2)'\,\dd r+o(1).
\]
The positive variation of $S^2$ is $O(\rho^2)$ and $w$ is bounded.
For $\Delta_i=S_i(0)^2-S_i(\rho)^2$ this yields
\begin{equation}\label{eq:axisint}
 -\frac{\Delta_i}{2S_i(0)}-o(1)\le
 \int_0^\rho u_i'S_i'\,\dd r\le
 -\frac{w_i(\rho)\Delta_i}{2}+o(1).
\end{equation}

To retain any atom at the axis, we consider the positive radial measures
$\nu_i=(R_i+n\Lambda)J_i\,\dd r$ on the interval $[0,r_*)$. The preceding
estimates and \eqref{eq:axisR} bound their masses near zero.
On compact interior intervals, comparison from both sides bounds
$H_i$ and $J_i'$, so $R_iJ_i\le-2J_i''+H_i^2J_i$ gives the required local mass bound.
Moreover, $J_i\to uS$ in $L^1_{\mathrm{loc}}([0,r_*))$ by the tube volume estimate
$\limsup_i\int_0^\rho J_i\,\dd r\le C\rho^2$.

Along a convergent subsequence we may therefore pass to the limit
in $\nu_i([0,\rho])$ at every continuity radius of the positive limiting measure
and then subtract $n\Lambda uS\,\dd r$. This correction has no atom at zero, and
the only boundary point of $[0,\rho]$ in the relative space is $\rho$.

The integral of $-J_i''$ is $S_i(0)-J_i'(\rho)$. We combine
\eqref{eq:axisR} and \eqref{eq:axisint}, first passing to the limit along the
subsequence and then letting the continuity radii tend to zero.
The mass at $r=0$ of the weak limit of $\tfrac12 R_iJ_i\,\dd r$ lies between
\[
 B\left(x-a-\frac{x^2-1}{2x}\right)
 \quad\text{and}\quad
 B\left(x-a-\frac{a(x^2-1)}2\right).
\]
The desired density is $4\pi/B$ times this mass, proving
\eqref{eq:tubeinterval}.

For $a<1$ the construction in Theorem~\ref{thm:joint} with constant
data realizes the prescribed pair. The radial coordinate is now
arc length $\int_0^s F^{-1/2}\,\dd t$, which differs from the limiting coordinate by
$O_a(\varepsilon)$ on the exterior. Thus \eqref{eq:tubedata} holds with $B=1/a$.
For $a=1$ the round sphere suffices. Products with a fixed flat
torus supply the higher-dimensional examples. A constant rescaling
of the surviving angular metric in a local tube adjusts $B$ and
multiplies both measures by the same factor.
\end{proof}

\begin{corollary}\label{cor:rigid}
In Theorem~\ref{thm:tube} one has
\[
 \frac{(x-1)^2}{x}\le \frac{\xi}{2\pi}-2(1-a),\qquad
 a(x-1/a)^2\le a^{-1}-a-\frac{\xi}{2\pi}.
\]
Thus either endpoint of \eqref{eq:interval} determines the limiting
axis ratio, even if convergence of the ratio was not assumed. In the
interior the range at a given ratio has width
$2\pi(x^2-1)(1/x-a)$.
\end{corollary}

\begin{proof}
The first inequality in \eqref{eq:tubeinterval} gives the gap
above the lower endpoint by subtraction, and the second gives the
gap below the upper endpoint. If the scalar measures converge along
a subsequence with either outer endpoint as density, the
corresponding gap vanishes at every cluster point of the bounded
ratios, so all these cluster points coincide.
\end{proof}

\subsection{Smooth metrics with a uniform Ricci lower bound}
\begin{theorem}\label{thm:joint}
Let $x,b$ be measurable functions of $\phi$ with
\begin{equation}\label{eq:admissible}
 1\le x\le a^{-1},\qquad a\le b\le 1/x .
\end{equation}
One can choose the smooth metrics of Theorem~\ref{thm:main} so that
the intrinsic length measures of the marked fixed circles converge
in total variation to $x\,\dd\phi/a$, and the limiting scalar density is
\begin{equation}\label{eq:joint}
 \xi=2\pi\{2x-2a-b(x^2-1)\}.
\end{equation}
If $x$ is smooth with $\min x>1$, the induced metric on the marked
circle can be taken to be $x^2\,\dd\phi^2/a^2$ for every member of the
sequence. For constant data the metrics can be chosen invariant under
both circles.
\end{theorem}

The marking refers to the angular coordinate on the common
topological space. Two points on the marked circle may be closer
in the ambient metric than in the intrinsic metric of the circle.
Its intrinsic length measure can therefore vary while the ambient
limit stays fixed.
We begin with smooth $x,b$ satisfying $\min x>1$ and write $c=1/x$. Although
the constants in the construction may depend on the smooth data,
the final Ricci lower bound will be independent of their derivatives.
Let $\psi$ be a smooth nonincreasing function on $[0,\infty)$ taking values
in $[0,1]$ and equal to one on $[0,1]$ and zero on $[2,\infty)$. For small $\varepsilon>0$ let
\[
 h_*=\varepsilon^4,\qquad d=h_*^5,\qquad
 \eta=\exp(-d^{-4}),\qquad \delta=\eta^5 .
\]
Here $h_*$ is a number, distinct from the surface metric $h$.
Define
\begin{align*}
 \lambda(s,\phi)&=a+(b-a)\psi(s/d)+(c-b)\psi(s/\delta),\\
 j_*(s,\phi)&=\int_0^s\lambda(t,\phi)\,\dd t,\qquad
 j=as+\psi(2s/h_*)\,(j_*-as).
\end{align*}
Thus $as\le j\le s$. Until $h_*/2$ the function $j$ is concave
in $s$, with initial slope $c$ and intermediate slope $b$. On
$[2d,h_*/2]$ it is $as$ plus a function of $\phi$ of $C^2$ norm
$O(d)$. The cutoff removes this constant before $h_*$.

We encode the change in $F$ by writing $-s(F_s+2a^2s)=f$. The part of $f$
that produces a finite change in length is a small multiple of
\[
 \chi(s)=(1-\psi(s/\eta))\psi(4s/d),\qquad
 L_\chi=\int_0^\infty\chi(s)\frac{\dd s}{s}
       =d^{-4}+O(|\log d|).
\]
We control the mixed entry $A_{12}$ by adding a nonnegative correction $m$ whose amplitude
$M\ge1$ will be fixed independently of $\varepsilon$.
With $q(t)=t^2/\sqrt{t^2+\delta^2}$ we set
\begin{equation}\label{eq:buffer}
 m(s)=M\psi(2s/\varepsilon)\int_0^s \psi(t/h_*)q'(t)\,\dd t,
 \qquad I_m=\int_0^\infty m(t)\frac{\dd t}{t}.
\end{equation}
In particular $m=Mq$ up to $h_*$, $0\le m\le C M\min(s,h_*)$,
and $I_m=O(Mh_*(1+|\log\varepsilon|))=o(1)$. Finally put
\begin{equation}\label{eq:fluxF}
 \beta=\frac{x^2-1-I_m}{L_\chi},\quad f=m+\beta\chi,\qquad
 F=F_0+\int_s^\infty f(t,\phi)\frac{\dd t}{t}.
\end{equation}
For each fixed $M$ and all sufficiently small $\varepsilon$,
$\beta\ge0$ and $\|\beta\|_{C^2}\le C d^4$.
We have $F(0,\phi)=x^2$, $F\ge F_0$, $F_s\le0$ and $g=g_0$ for
$s\ge\varepsilon$. Near zero, $j=cs$ and $F$ is a smooth function
of $s^2,\phi$. In the normal disk the metric is the sum of
$c^2(\dd s^2+s^2\,\dd\theta^2)$, a smooth multiple of
$(s\,\dd s)^2$, and the smooth $\phi$ term. This proves smoothness at
the fixed circle and gives its asserted metric. The other end has
not been changed.
We next establish a uniform lower bound for the Ricci tensor.
On $s\le\varepsilon$ the functions $F,F^{-1}$ are bounded in terms of $a$.
The first two angular derivatives are bounded independently of
$M$ and $\varepsilon$ because $\int_s^\infty\chi(t)\,\dd t/t\le L_\chi$. In the estimates below $C_0$ may depend
on $a,\psi,x,b$ but is independent of $M$, provided $\varepsilon$ is sufficiently
small for that choice of $M$.

On $0<s\le h_*/2$ put $p=sj_s/j$. Then $a\le p\le1$ and
$|j_\phi|+|j_{\phi\phi}|\le C_0s$, $|j_{s\phi}|\le C_0$.
The diagonal entries of $A$ are at least $D-C_0$ by concavity.
The two terms to compare are
\begin{align}
 D&=p\left(a^2+\frac{f}{2s^2}\right),\notag\\
 K_h+D&=a^2(1+p)+\frac{f'-(1-p)f/s}{2s}
                     -\tfrac12a^2(F^{-1})_{\phi\phi}.\label{eq:cancel}
\end{align}
Here the prime means $\partial_s$. On the support of $\chi$ we have
$j=bs+O(\delta)$ and $j_s=b$. The negative part of $\chi'$ is
supported in $[d/4,d/2]$ and is at most $C/d$. Consequently
\[
 \frac{\beta}{2s}\{\chi'-(1-p)\chi/s\}
 \ge -C_0d^4(d^{-2}+\delta\eta^{-3})= -o(1).
\]
Since $q'\ge q/s$, the contribution of $m$ to the middle term of
\eqref{eq:cancel} is at least $aM/(2\sqrt{s^2+\delta^2})$. Both $K_h+D$ and $D$ are therefore bounded below by
\begin{equation}\label{eq:reserve}
 \frac{aM}{2\sqrt{s^2+\delta^2}}-C_0 .
\end{equation}

We claim that
\begin{equation}\label{eq:mixedA}
 |A_{12}|\le C_0/\sqrt{s^2+\delta^2}.
\end{equation}
For $s\ge\delta$ this follows from \eqref{eq:A} since
$s|F_s|\le 2a^2s^2+m+\beta\chi\le C_0$. For $s<\delta$ use $j=cs$,
$F_\phi=(x^2)_\phi$ and the cancellation
$c_\phi+c(x^2)_\phi/(2x^2)=0$. On this interval
\[
 F=x^2-a^2s^2-M\big(\sqrt{s^2+\delta^2}-\delta\big),
\]
which implies
\[
 |F-x^2|+s|F_s|\le C(a^2+M/\delta)s^2 .
\]
The bracket in $A_{12}$ is bounded by $C_0(a^2+M/\delta)s^2$, which after division by
$j$ gives at most $C_0/\delta$ whenever $M\delta\le1$. We can now fix $M$ sufficiently
large in terms of $a,C_0$ and then decrease $\varepsilon$. By \eqref{eq:reserve}
and \eqref{eq:mixedA} we obtain $K_hI+A\ge a^2 I$ and $\tr A\ge a^2$.

It remains to check the two cutoffs outside this region. For
$h_*/2\le s\le\varepsilon$ the function $F$ is radial, and
\[
 |j-as|+h_*|j_s-a|+h_*^2|j_{ss}|\le C_0d ,
\]
also after up to two angular derivatives of the differences.
These differences vanish for $s\ge h_*$. On $[h_*/2,h_*]$,
$|F_s|\le C(1+M)$. Replacing $j$ by $as$ in \eqref{eq:A} therefore
changes the entries by at most $C_0(1+M)d/h_*^3=o(1)$. With $j=as$
the horizontal eigenvalues are $2a^2+m'/(2s)$ and the vertical
eigenvalue is $2a^2+m/s^2$. Only the cutoff on
$[\varepsilon/2,\varepsilon]$ can give $m'<0$, and there
$m'/s\ge-CMh_*/\varepsilon^2$, with $Mh_*/\varepsilon^2=o(1)$.
The unmodified metric $g_0$ satisfies $\Ric=2a^2g_0$. We have proved
\begin{equation}\label{eq:ricprescribe}
 \Ric_g\ge a^2g
\end{equation}
on the entire sphere, including both circles by smoothness.

\subsection{Measurable densities and collapse to a hemisphere}
For both $g$ and $g_0$, a radial segment from $s<\varepsilon$ to $s=\varepsilon$ has
length $O_a(\varepsilon)$. In comparing distances we may first reduce the total variation
of $\theta$ along any competing path to at most $\pi$.
If the path avoids the fixed circle, we distribute the shortest
signed increment in proportion to the absolute angular speed.
The speed can only decrease since the coefficients are independent
of $\theta$. A path meeting the circle can make the entire angular
change there.

Replacing $s$ by $\max(s,\varepsilon)$ thus adds at most $\pi a\varepsilon$ in angular length,
including the length corresponding to any such jump. The $\phi$ contribution decreases
because $F_s\le0$ for each $\phi$, and the radial contribution cannot
increase. Since the exterior metrics agree, comparison in both
directions, including the moves at the endpoints, gives $\|d_g-d_{g_0}\|_\infty\le C_a\varepsilon$.
The volume element $j\,\dd s\,\dd\phi\,\dd\theta/a$ yields convergence of the volumes to $2\pi^2/a^2$.
Together with the diameter bound, Bishop--Gromov comparison now
gives a positive lower bound for all unit ball volumes depending
only on $a$.

The angular terms of \eqref{eq:scalarform} have integral $O(C_0
\varepsilon^2)$ over $0<s<\varepsilon$, uniformly in $\phi$.
For the radial terms, integration by parts at each $\phi$ gives
\begin{align*}
 \int_0^\varepsilon[-F_{ss}j-2(Fj_s)_s]\,\dd s
   &=[-F_sj-2Fj_s]_0^\varepsilon
       +\int_0^\varepsilon F_sj_s\,\dd s\\
   &=2x-2a-b(x^2-1)+o(1).
\end{align*}
In fact, $Fj_s=x$ at zero and $j_s=b$ throughout the support of $\chi$,
while the remaining integral has absolute value at most $C(\varepsilon^2+I_m)$
after subtraction of $-b\beta L_\chi$. By \eqref{eq:ricprescribe} the scalar
measures are positive. The uniform mass bound therefore allows us
to replace a continuous test function on the shrinking tube by its
value at $(0,\phi)$ with an error tending to zero. Integration in $\theta$
gives \eqref{eq:joint}, and the exterior measures converge to $6a^2\HH^3_{X_a}$.

\begin{proof}[Completion of the proof of Theorem~\ref{thm:joint}]
For measurable data we write $b=a+t(1/x-a)$ with $0\le t\le1$, setting $t=0$ wherever
$1/x=a$. We smooth $x$ and $t$ by nonnegative periodic convolution
and, if necessary, move the smoothed $x$ slightly towards $(1+a^{-1})/2$ so
that it is strictly greater than one. Defining $b$ by the same
formula gives smooth pairs satisfying \eqref{eq:admissible}
and converging in $L^1$ to the original pair. A prescribed smooth
$x>1$ can be kept fixed throughout.

For the $i$-th pair we choose $\varepsilon<1/i$ sufficiently small that
\eqref{eq:ricprescribe} holds and the uniform error in the integrated
density is at most $1/i$. No uniform derivative bounds on the smooth
pairs are needed, since the density in \eqref{eq:joint} is Lipschitz
on the compact parameter range. The distance comparison and the
argument with continuous test functions now apply to this diagonal
sequence. For constant data all choices can be made independently
of $\phi$.
\end{proof}
\begin{proof}[Proof of the first assertion of Theorem~\ref{thm:main}]
Taking $b=a$ gives the increasing function $U_a(x)=2\pi(2x-ax^2-a)$ on $[1,1/a]$ with the
two endpoints of \eqref{eq:interval}, so we may set $x=U_a^{-1}(\xi)$.
For fixed $x$ the affine dependence on $b$ in \eqref{eq:joint}
gives the entire interval between the values at $b=1/x$ and $b=a$.
\end{proof}
\begin{proof}[Proof of the hemisphere assertion of Theorem~\ref{thm:hemisphere}]
Take $a\downarrow0$ and, at each $a$, prescribe
\[
 \xi_a=(1-h)\,4\pi(1-a)+h\,2\pi(a^{-1}-a).
\]
At fixed $a$ we first pass to the limit of the smooth approximations
after rescaling the metrics by $a^2$. By \eqref{eq:ricprescribe}
the Ricci tensors dominate the rescaled metrics. In the coordinate
$t=ar$ the resulting limit is
\[
 \dd t^2+\cos^2 t\,\dd\phi^2+a^2\sin^2 t\,\dd\theta^2.
\]
The projection $\pi_a$ that forgets $\theta$ maps this space onto $H$
with distortion at most $\pi a$, since paths lift at constant $\theta$
and the fibers have diameter at most $\pi a$. The rescaled volume is
$V(a)=2\pi^2a$, so integration in $\theta$ followed by normalization gives the
first measure in \eqref{eq:hemisphere}.
In dimension three the scalar measure scales by $a$. The rescaled
limit has regular scalar curvature $6$ and equator length element
$\dd\phi$, so its projected scalar measure times $V(a)$ is
\[
 6V(a)^2\pi^{-1}\sin t\cos t\,\dd t\,\dd\phi+
                 2\pi^2a\,\xi_a\,\dd\phi .
\]
The first term tends to zero, while $a\xi_a\to2\pi h$ uniformly off a null
set. For any sequence $a_i\downarrow0$ we choose a smooth approximation at
each $a_i$ sufficiently far along that the relative volume error,
the distance error and both measure errors on $H$ are less than
$1/i$. Here the measure errors are taken in bounded Lipschitz
distance. Composing the projections with the common polar
identifications gives the required convergence. The circle actions
are preserved by construction. On the principal orbit set for the $\theta$ action,
the horizontal planes are tangent to the local levels of $\theta$
by the block form of the metric.
\end{proof}

\section{Diffuse singular curvature and collapsing spheres}\label{sec:diffuse}
\subsection{Diffuse singular curvature on regular \texorpdfstring{$C^1$}{C\string^1} limits}
On closed surfaces of bounded integral curvature one can prescribe
nonatomic curvature measures subject to the total mass condition,
as explained by Troyanov \cite[Theorem~8.1 and Corollary~8.3]{Tro}.
Dima, Popp, Strichartz and Wiese \cite{DPSW} constructed a convex
surface whose curvature is supported on a fractal. In the sphere
example below we also require a uniform positive lower bound on
the sectional curvature of the smooth approximations, while the
nonzero singular part of the limit must vanish on every set of
$\sigma$-finite $\HH^{n-1}$ measure.

Singular mass can arise even in the absence of a conical
singularity. We realize it as the singular part of a distributional
second derivative of a $C^1$ metric. In both constructions we may
start with any even nonatomic probability measure $\nu$ supported
on a compact null set $C\subset(-1/2,1/2)$, for instance the symmetric Cantor
measure on a rescaled middle-thirds set.
\begin{proof}[Proof of the second assertion of Theorem~\ref{thm:diffuse}]
Let $\rho_\varepsilon$ be the rescaling of a smooth even nonnegative
mollifier of integral one supported in $[-1,1]$. On $[-1,1]$ take
\[
 f(t)=1-\int|t-s|\,\dd\nu(s),\qquad
 f_i(t)=1-\int(|\cdot|*\rho_{\varepsilon_i})(t-s)\,\dd\nu(s),
 \qquad 0<\varepsilon_i\downarrow0.
\]
For $\varepsilon_i<1/4$, evenness implies that all the radii agree with $1-|t|$
on $|t|\ge3/4$. They are concave and positive in the interior.
Continuity of the distribution function of $\nu$ gives $f_i\to f$ in $C^1$,
and differentiation in the sense of distributions yields $-f_i''=2\rho_{\varepsilon_i}*\nu$.

On $S^2\times\T^{n-2}$ we take the metric $\dd t^2+f_i^2\,\dd\theta^2+g_{\T^{n-2}}$, where the fixed flat factor
has volume measure $\dd z$. Near either end the metric is the product
of a smooth polar disk with this flat factor. The sectional
curvatures are nonnegative, and the scalar curvature measures satisfy
\[
 R_i\,\dd V_i=-2f_i''\,\dd t\,\dd\theta\,\dd z
 \ \rightharpoonup\ 4\,\dd\nu(t)\,\dd\theta\,\dd z.
\]
The total mass is $8\pi\Vol(\T^{n-2})$.

Averaging the radius with a round profile gives a positive lower curvature bound on the
sphere. Let $l=n-1$, $F(t)=(2/\pi)\cos(\pi t/2)$ and $w_i=(F+f_i)/2$.
The metrics
\[
 g_i=\dd t^2+w_i^2 g_{S^l(1)}
\]
close smoothly at both poles since there the two radii in the
average are smooth odd functions of distance with derivative one.
Write $w=(F+f)/2$. The sectional curvatures in radial and tangential
planes are
\[
 -w_i''/w_i,\qquad (1-(w_i')^2)/w_i^2 .
\]
The radial curvature is bounded below by $(\pi^2/8)F/w_i$. The ratio $w_i/F$
is uniformly bounded because concavity and the endpoint tangents
give $f_i(t)\le1-|t|$. For the tangential curvature, $|f_i'|\le1$ and convexity of
the square give $1-(w_i')^2\ge(1-(F')^2)/2=\pi^2 F^2/8$. Since the curvature operator is diagonal
in the adapted basis of two-forms, these estimates give a common
positive lower bound for all sectional curvatures.

With $\dd\sigma$ the unit sphere measure one has
\[
 R_i\,\dd V_i=\big[-2l w_i^{l-1}w_i''
        +l(l-1)w_i^{l-2}(1-(w_i')^2)\big]\,\dd t\,\dd\sigma .
\]
By $C^1$ convergence and the formula for $f_i''$, the singular part of
the limiting measure is precisely $2l w^{l-1}\,\dd\nu(t)\,\dd\sigma$. All remaining terms have
densities with respect to $\dd t\,\dd\sigma$ and carry no mass at the poles.

In both constructions the metrics are fixed near the poles and
converge uniformly as positive forms elsewhere to a $C^1$ metric.
The identity maps are therefore asymptotically isometric, every
tangent cone of the limit is Euclidean, and unit ball volumes have
a uniform positive lower bound.

It remains to check the size of sets charged by the singular
measures. They are supported over $C$ and hence on sets of zero $\HH^n$
measure. If $\HH^{n-1}(E)<\infty$, at most countably many of the disjoint slices
$E\cap\{t=t_0\}$ have positive $\HH^{n-1}$ measure. On the central band, slice area
is uniformly comparable to the angular product measure. Fubini's
theorem and the absence of atoms in the transverse measure therefore
give zero singular mass to $E$, and the same conclusion holds for
countable unions of such sets.
\end{proof}

For comparison, taking $\nu=\delta_0$ in the first construction gives two
flat disks glued along their boundary circle, times a torus.
The metric is continuous across the equator and has Euclidean
tangent cones there, but its scalar measure is carried by a
hypersurface, as in \cite[Example~2.22]{Naber}. Passing from the
atom to a Cantor measure is what makes the singular part diffuse.

\subsection{Collapsing spheres with positive Ricci curvature}\label{b:sec-sharp}
\begin{theorem}\label{b:sharp}
For each $n\ge3$ there exist $a_n,c_n,C_n>0$ such that for
every $0<v\le a_n$ there is a smooth metric on $S^n$ with
\begin{equation}\label{b:sphere}
 \Ric_g\ge(n-1)g,\qquad
 \diam_g S^n<\tfrac12,\qquad
 \Vol_g S^n=v,\qquad
 \frac{c_n}{v}\le\int_{S^n}R_g\,\dd V_g\le\frac{C_n}{v}.
\end{equation}
\end{theorem}
Every unit ball in these examples contains the whole sphere, so
the local integral is the total scalar curvature. Hao and Zhu
\cite[Proposition~2.1]{HZ} constructed a Ricci-positive three-ball
whose scalar curvature integral grows at least as fast as the
reciprocal of a waist radius. Our starting point is the logarithmic
function of Xu \cite[(2.13)]{Xu}. With $p=1$ and $\epsilon=0$ the formulas
below recover the coefficients of the metric $\Gamma$ before the
conformal change in \cite[(3.7)]{Xu}. We use full periods for both
angles and add a quadratic term to keep the Ricci tensor uniformly
bounded below by a positive multiple of the metric.

We begin in dimension three. For a real parameter $p\ge1$ and the
fixed value $\epsilon=1/16$ let
\[
 d=1-e^{-p},\qquad \sigma(t)=e^{-p}+d\,t^2,\qquad
 f(t)=-\log\sigma(t)+\epsilon(1-t^2).
\]
With $h=p+\epsilon=f(0)$ and $c=(d+\epsilon)^{-1}$, the metric on $0<t<1$ is defined by
\begin{equation}\label{b:example}
 g_p=\frac{\dd t^2}{f(t)}
       +c^2 f(t)\,\dd\theta^2+\frac{t^2}{h}\,\dd\phi^2 ,
 \qquad \theta,\phi\in\R/2\pi\Z.
\end{equation}

\begin{lemma}\label{b:three}
The metric \eqref{b:example} extends smoothly to $S^3$ and satisfies
$\Ric_{g_p}\ge 2\epsilon g_p$. The length $L_p$ of the orbit interval
is continuous in $p$ and bounded above and away from zero. Moreover
$\diam_{g_p} S^3\le3L_p$, and
\begin{equation}\label{b:exact}
 \Vol_{g_p} S^3=\frac{2\pi^2 c}{\sqrt h},\qquad
 \int_{S^3} R_{g_p}\,\dd V_{g_p}
 =4\pi^2 c\sqrt h+\frac{8\pi^2}{\sqrt h}.
\end{equation}
\end{lemma}

\begin{proof}
In radial distance $r(t)=\int_0^t f(y)^{-1/2}\,\dd y$ the circle radii are $u=t/\sqrt h$ and $B=c\sqrt f$.
At the left endpoint $u$ is odd in $r$ with derivative one,
while $B$ is even and positive. At the right endpoint $f(1)=0$
and $f_t(1)=-2/c$, so distance from that endpoint is a smooth odd function
of $\sqrt{1-t}$ with derivative $\sqrt{2c}$ at zero. In this distance $B$ is
odd with derivative one and $u$ is even. These two polar
identifications realize the join of the circles.

Primes on the radii denote $r$ derivatives. We have
\[
 u'=\sqrt{f/h},\qquad u''=\frac{f_t}{2\sqrt h},\qquad
 B'=\tfrac12 cf_t,\qquad B''=\tfrac12 c\sqrt f\,f_{tt}.
\]
Using the sectional curvatures $-u''/u,-B''/B,-u'B'/(uB)$ gives
the Ricci eigenvalues
\begin{equation}\label{b:eigen}
 \begin{aligned}
 \lambda_r=\lambda_\theta
 &=-\tfrac12(f_{tt}+f_t/t)
   =2\epsilon+2de^{-p}/\sigma^2,\\
 \lambda_\phi&=-f_t/t=2\epsilon+2d/\sigma .
 \end{aligned}
\end{equation}
This proves the lower bound, including the endpoints by continuity.
The volume element is $ct\,\dd t\,\dd\theta\,\dd\phi/\sqrt h$ and
\[
 \int_0^1 tR_{g_p}\,\dd t
 =[-tf_t-f]_0^1=h+2/c ,
\]
which gives \eqref{b:exact}. Since $f(t)\ge(d+\epsilon)(1-t^2)$, dominated convergence
gives continuity of $L_p=r(1)$ and a uniform upper bound. On $[1/2,3/4]$ the
estimate $f\le\log4+\epsilon$ also bounds $L_p$ away from zero. A path through
both ends allows each angle to be reset where its circle closes,
so three radial segments suffice for the diameter bound.
\end{proof}

\paragraph{The higher-dimensional construction}
Replacing one of the two circles by a sphere, we will construct
smooth metrics $\widehat g_p$ on $S^n$ for all sufficiently large $p$
such that, with constants independent of $p$,
\begin{equation}\label{b:target}
 \begin{aligned}
 \Ric_{\widehat g_p}&\ge \eta_n\widehat g_p,\qquad
 \diam_{\widehat g_p} S^n\le D_n,\\
 \Vol_{\widehat g_p} S^n&\asymp_n p^{-1/2},\qquad
 \int_{S^n} R_{\widehat g_p}\,\dd V_{\widehat g_p}\asymp_n p^{1/2},
 \end{aligned}
\end{equation}
where $\eta_n>0$. Lemma~\ref{b:three} gives these estimates in dimension
three. For $n\ge4$ we retain the interval $0\le t\le t_0=e^{-1/2}$ of the preceding
construction and, with $r_0=r(t_0)$, use the metric
\begin{equation}\label{b:join}
 \dd r^2+u^2\,\dd\phi^2+b^2 g_{S^{n-2}(1)},\qquad b=B^{1/(n-2)}.
\end{equation}
This choice preserves the orbit volume factor $uB$ and gives a
smooth left axis. In the radial, circle and sphere directions the
Ricci eigenvalues are
\begin{align}
 \widehat\lambda_r
 &=-u''/u-(n-2)b''/b
   =\lambda_r+(1-1/(n-2))(B'/B)^2,\notag\\
 \widehat\lambda_\phi
 &=-u''/u-(n-2)u'b'/(ub)=\lambda_\phi,\label{b:joinric}\\
 \widehat\lambda_S
 &=(n-3)(1-(b')^2)/b^2-b''/b-u'b'/(ub)
   =(n-3)b^{-2}+\lambda_\theta/(n-2).\notag
\end{align}
The last eigenvalue has multiplicity $n-2$. The identities $(n-2)b'/b=B'/B$
and $(n-2)b''/b=B''/B-(1-1/(n-2))(B'/B)^2$ cancel the squared logarithmic derivatives in the sphere
directions. Symmetry eliminates the mixed components, so all
eigenvalues are at least $2\epsilon/(n-2)$.

The construction of the cap depends on the limiting slopes at the joining orbit. At $t_0$
we have $f(t_0)\to f_*=1+\epsilon(1-e^{-1})$, which implies
\[
 b(r_0)\longrightarrow b_*=
 \left(\frac{\sqrt{f_*}}{1+\epsilon}\right)^{1/(n-2)}<1,\qquad
 \frac{u'(r_0)}{u(r_0)}\longrightarrow \sqrt{e f_*}>1,
\]
and
\[
 b'(r_0)\longrightarrow
 -\frac{b_*}{(n-2)\sqrt{f_*}}\bigl(\sqrt e+\epsilon/\sqrt e\bigr)>-0.85 .
\]
We take $\gamma=\arccos(0.9)$, $D=b(r_0)/\sin\gamma$ and $\ell_0=D\gamma$, so both $D$ and $\ell_0$ stay bounded
above and away from zero. In the coordinate $\ell=r_0+\ell_0-r$ on the cap
the radii are given by
\[
 b_{\mathrm{cap}}=D\sin(\ell/D),\qquad
 u_{\mathrm{cap}}=\frac{u(r_0)\cos(\kappa\ell)}{\cos(\kappa\ell_0)}
 \quad (0\le\ell\le\ell_0).
\]
A single choice of $\kappa>0$ independent of $p$ ensures that
$\kappa\ell_0<\pi/4$ and $\kappa\tan(\kappa\ell_0)<1$ for all large $p$. The cap closes smoothly at $\ell=0$.
In a frame adapted to the factors the radial and sphere sectional
curvatures belong to $\{\kappa^2,D^{-2}\}$. In the remaining angular planes they equal
\[
 (\kappa/D)\tan(\kappa\ell)\cot(\ell/D),
\]
with limit $\kappa^2$ at zero. These values have uniform upper and
positive lower bounds since $D$ stays in a compact subinterval of
$(0,\infty)$.
At $r=r_0$ both radii are continuous and their derivatives with respect to $r$
jump strictly downwards, since $b'_+=-0.9$ and
$u'_+/u=\kappa\tan(\kappa\ell_0)<1$. The pieces
$D^2\times S^{n-2}$ and $S^1\times D^{n-1}$ meet along their product
boundary by the identity, giving $S^n$.

For the smoothing argument it is convenient to work with $w=\sqrt h\,u$
and $b$. This normalization leaves the Ricci formulas in
\eqref{b:joinric} unchanged, since $u$ enters only through
$u'/u$ and $u''/u$. On a fixed small neighborhood of $r_0$ the functions
$w,b$ and their reciprocals are uniformly bounded, as are their
one-sided derivatives through order two. On the original side
this follows from smooth convergence of $f$ to a positive function
near $t_0$, and on the other side it follows from the cap formulas.
We take the neighborhood disjoint from $t\le t_0/2$ and from the right axis.

For fixed $p$ we convolve the two functions in this neighborhood
with $\rho_\delta=\delta^{-1}\rho(\,\cdot\,/\delta)$, where $\rho$ is a smooth probability density supported
in $[-1,1]$ and positive on $(-1,1)$. A fixed smooth cutoff in $r-r_0$, equal
to one near zero and with bounded first and second derivatives,
returns the functions to their original values in the outer part
of the neighborhood. For $z=w,b$ the second derivative near the joining orbit is
\[
 (z''_{\mathrm{pw}}*\rho_\delta)(r)
 -(z'_- -z'_+)\rho_\delta(r-r_0),
\]
where $z''_{\mathrm{pw}}$ is the piecewise classical second derivative.
The downward jumps ensure that the last term contributes with
the favorable sign in each Ricci component in which it occurs.

Let $\eta_n>0$ be less than half the common lower bound on the two
pieces. If a Ricci eigenvalue were smaller than $\eta_n$ along a
sequence $\delta\downarrow0$, we could pass to a subsequence on which $(r-r_0)/\delta$
converges in the extended real line. For a limit in $(-1,1)$,
each eigenvalue has at least one positive contribution of order
$\delta^{-1}$, while the terms other than the positive contributions from
the jumps stay bounded. At either endpoint the mass of the kernel
on the opposite side tends to zero, so the first derivatives and
the convolved bounded parts of the second derivatives converge to
their corresponding one-sided values. Outside $[-1,1]$ we have
one-sided $C^2$ approximation, including in the cutoff region.
All three cases contradict the assumed loss of the lower bound.
For sufficiently small $\delta=\delta(p)$, returning to $u=w/\sqrt h$ therefore gives
a smooth metric with the required curvature bound.

We finish by estimating the volume and the total scalar curvature.
The uniform bound on radial lengths gives the diameter bound by
passing through both axes as in Lemma~\ref{b:three}. On the
unchanged core $ub^{n-2}\,\dd r=ct\,\dd t/\sqrt h$, whereas on the cap and in the smoothing
region the radial length is bounded, $u=O_n(h^{-1/2})$ and $b$ stays bounded.
The total volume is therefore comparable to $h^{-1/2}$. For the scalar
integral the unchanged core alone gives the lower bound, since
\[
 \int_0^{r(t_0/2)}\widehat\lambda_\phi ub^{n-2}\,\dd r
 =\frac{c}{\sqrt h}\bigl(h-f(t_0/2)\bigr)\ge c_n\sqrt h .
\]
For the upper bound, the trace in \eqref{b:joinric} is
\[
 R_{g_p}+(1-1/(n-2))(B'/B)^2+(n-2)(n-3)b^{-2}.
\]
The integral of the first term is $O_n(\sqrt h)$ by \eqref{b:exact} and
positivity, and the last term is bounded on the core. For the
middle term the estimate $0\le-tf_t\le 2+2\epsilon$ gives
\[
 \int_0^{r_0}(B'/B)^2 uB\,\dd r
 =\frac{c}{4\sqrt h}\int_0^{t_0}\frac{tf_t^2}{f}\,\dd t
 \le \frac{C}{\sqrt h}\log\frac{h}{f(t_0)} .
\]
Away from the joining orbit the cap has bounded curvature. In the
smoothing neighborhood the second derivatives of $w,b$ have
uniformly bounded $L^1(\dd r)$ norms by the convolution formula and
the bounds on the jumps. Since the first derivatives and
reciprocals are also uniformly bounded, the Ricci formulas bound
the scalar integral there by $C_n/\sqrt h$ independently of the smoothing
scale. This proves \eqref{b:target}.
\begin{proof}[Proof of Theorem~\ref{b:sharp}]
A fixed rescaling of lengths in \eqref{b:target}, depending
only on $n$, ensures that $\Ric\ge(n-1)g$ and $\diam<1/2$. For some constants
$A_n,B_n>0$ the new volume lies in $[A_n/\sqrt p,B_n/\sqrt p]$. Given sufficiently small $v$,
we choose $p=(A_n/v)^2$ and denote the resulting volume by $V$.
Multiplying lengths by $(v/V)^{1/n}\in[(A_n/B_n)^{1/n},1]$ gives volume exactly $v$ and preserves
both the Ricci and diameter bounds. Since the scalar integral
scales by the $(n-2)$-nd power of this factor, \eqref{b:sphere}
follows after decreasing $a_n$.
\end{proof}

\section{Decomposition of limiting curvature measures}\label{sec:mixed}
\subsection{Vanishing at points with nonunique tangent cones}
On a noncollapsed pointed Ricci limit $(X,p)$, we denote the volume measure by
$m=\HH^n_X$ and the set of points with nonunique tangent cones by $\mathcal N(X)$.
For $1\le q\le n-2$, the subset $M_q(X)$ consists of those points at which one
tangent cone splits isometrically as $\R^q\times Y$ while another admits no such
splitting. Vanishing on these sets follows from the behavior of the local integral
estimate under changes of center and scale.

\begin{proposition}\label{prop:mixed}
Let $\mathcal F$ be a class of complete smooth $n$-manifolds,
$n\ge3$, closed under changes of center and the rescalings
$g\mapsto r^{-2}g$ for $0<r\le1$. Suppose that for every $\Lambda\ge0$ and $v>0$
the integral $\int_{B_1(p)}R^+\,\dd V$ is bounded throughout this class by a
constant depending only on $n,\Lambda,v$ whenever \eqref{eq:assume} holds with
$v_0=v$. If a sequence in $\mathcal F$ satisfying the common bounds
\eqref{eq:assume} converges in the pointed Gromov--Hausdorff sense to $(X,p)$,
then the measures $R_i\,\dd V_i$ admit subsequential weak limits on bounded sets,
and every such Radon measure $\mu$ satisfies
\[
 |\mu|\ll\HH^{n-2},\qquad |\mu|(\mathcal N(X))=0,\qquad
 |\mu|(M_q(X))=0\quad(1\le q\le n-2).
\]
\end{proposition}

\begin{proof}
For fixed $D>0$, any $y_i\in B_D(p_i)$ and $0<r\le1$, volume comparison with
$B_{D+1}(y_i)\supset B_1(p_i)$ gives
$r^{-n}\Vol B_r(y_i)\ge v_D(n,\Lambda,v_0)>0$. Since the rescaled metrics still
satisfy the lower Ricci bound with the original $\Lambda$, the assumed estimate at
the volume threshold $v_D$ combines with the bound on $R_i^-$ to give
\[
 \int_{B_r(y_i)}|R_i|\,\dd V_i
 \le C(n,\Lambda,v_D)r^{n-2}+C(n,\Lambda)r^n .
\]
Volume comparison also bounds the covering numbers on each fixed ball, so in a
common realization of the pointed convergence we may pass to a diagonal
subsequence along which both the scalar curvature measures and their total
variations converge weakly on bounded sets. The limit of the total variations
dominates $|\mu|$. Approximating $y$ by centers $y_i$ and allowing an arbitrarily
small enlargement of the radius, we obtain from the open-set inequality for
positive measures that $|\mu|(B_r(y))\le C_Dr^{n-2}$ for $y\in B_D(p)$ and
$0<r\le1/2$. A Hausdorff covering argument now gives $|\mu|\ll\HH^{n-2}$. After a
fixed rescaling, volume comparison allows us to invoke the tangent cone uniqueness
theorem of Cheeger, Jiang and Naber \cite[Theorem~1.15]{CJN},
which gives $\HH^{n-2}(\mathcal N(X))=0$. Both vanishing assertions follow since
$M_q(X)\subset\mathcal N(X)$.
\end{proof}

Since Theorem~\ref{g:local} applies to all complete smooth manifolds,
Proposition~\ref{prop:mixed} covers every limiting measure considered below,
regardless of the precise dependence of the local bound on the volume lower bound.

\subsection{Regular points and codimension-two density}\label{u:regular}
We next separate the contribution of the regular set $\mathcal R$ from that of the
top stratum $\mathcal S_*=\mathcal S^{n-2}\setminus\mathcal S^{n-3}$, where
$\mathcal S^j$ consists of the points at which no tangent cone splits off
$\R^{j+1}$.

\begin{corollary}\label{cor:decomp}
Under the hypotheses of Proposition~\ref{prop:mixed}, every
subsequential limit of the scalar curvature measures has a unique decomposition
\begin{equation}\label{eq:decomp}
 \mu=f_\mu m+\tau_\mu+c_\mu\HH^{n-2}\restr\mathcal S_* .
\end{equation}
Here $f_\mu\ge-n\Lambda$ is locally integrable, $\tau_\mu$ is a
nonnegative measure singular to $m$ and carried by $\mathcal R$,
and $c_\mu$ is nonnegative and locally essentially bounded.
\end{corollary}

\begin{proof}
Noncollapsed volume convergence makes $\sigma=\mu+n\Lambda m$ a positive measure.
As recalled by Cheeger, Jiang and Naber \cite[p.~4, (1.4)--(1.7)]{CJN},
the singular set is precisely $\mathcal S^{n-2}$. Their Theorem~1.12 gives
countable $(n-2)$-rectifiability of this set and, with $k=n-3$, implies
$\HH^{n-2}(\mathcal S^{n-3})=0$. Covering Borel sets by balls and using the
preceding estimate gives $\sigma(E)\le C_D\HH^{n-2}(E)$ on $B_D(p)$. Since the
restriction of $\HH^{n-2}$ to the top stratum is $\sigma$-finite, we can take the
Radon--Nikodym derivative there and use the Lebesgue decomposition on
$\mathcal R$. Mutual singularity of the resulting three terms gives uniqueness up
to the respective null sets.
\end{proof}

On the regular set we use the following tensor and energy density
associated with a harmonic map $U$
\[
 P=\Ric+\Lambda g,\qquad
 E(U)=|\nabla^2U|^2+\sum_jP(\nabla U^j,\nabla U^j).
\]
A full harmonic frame bounds the scalar curvature integral on a smaller ball linearly in the energy.

\begin{proposition}\label{u:energy}
There are $\epsilon,b>0$ and $C<\infty$ such that if
$\Ric\ge-\Lambda g$, $\Lambda r^2<\epsilon$ and $B_{4r}(p)$ is
$\epsilon r$-close to the Euclidean ball in Gromov--Hausdorff distance,
then every sufficiently accurate full harmonic splitting $U$ on
$B_{2r}(p)$ satisfies
\begin{equation}\label{u:130.1}
 \int_{B_{br}(p)} (R+n\Lambda)\,\dd V
 \le C\int_{B_r(p)}\big(E(U)+\Lambda\big)\,\dd V .
\end{equation}
In particular, along sequences converging to Euclidean space on every
fixed multiple of the scale $r$, with $\Lambda r^2\to0$,
\begin{equation}\label{u:130.2}
 r^{2-n}\int_{B_r(p)} (R+n\Lambda)\,\dd V\longrightarrow0.
\end{equation}
\end{proposition}

\begin{proof}
Take $r=1$. Volume convergence supplies the near-Euclidean volume
hypothesis on $B_1$, and the splitting error and interior gradient bound
give the required mean square Gram bound. Use \eqref{t:directional}
with $k=n$ and $\tau=1/4$. On the good set $\dd U^*\dd U\ge I/2$,
so positivity of $P$ gives
\[
 R+n\Lambda=\tr P\le 2\tr(\dd U\,P\,\dd U^*) .
\]
On the bad set \eqref{t:directional} controls the whole shifted mass. Adding these bounds yields \eqref{u:130.1}.

To prove \eqref{u:130.2}, we choose splittings with errors tending to zero at the
enlarged scale $r/b$. At this scale we test the Bochner identity
$\Delta|\nabla U^j|^2=2E(U^j)-2\Lambda|\nabla U^j|^2$ against a cutoff $\chi$ on
the ball of twice the radius, with $\Lambda$ denoting the rescaled Ricci error.
Since $\int\Delta\chi=0$, the energy is bounded by
$C\int\big||\nabla U^j|^2-1\big|$ plus a constant multiple of that error, both of
which tend to zero.

Apply \eqref{u:130.1} on the enlarged scale and restore the original units.
\end{proof}

\begin{proposition}\label{d:vanishing}
At every $z\in\mathcal R$ we have $|\mu|(B_r(z))=o(r^{n-2})$.
Consequently $\tau_\mu$ vanishes on every set of $\sigma$-finite
$\HH^{n-2}$ measure.
\end{proposition}

\begin{proof}
If the first assertion fails, there exist $r_j\downarrow0$ and $c>0$ such that
$\sigma(B_{r_j}(z))\ge c r_j^{n-2}$ for $\sigma=\mu+n\Lambda m$, since
$|\mu|\le\sigma+n\Lambda m$ and $m(B_{r_j}(z))=O(r_j^n)$. For each $j$ the
open-ball inequality for the positive shifted measures provides a smooth
approximant with center approaching $z$ and shifted mass at least $cr_j^{n-2}/2$
on the corresponding ball. Regularity at $z$ allows a diagonal choice for which
rescaling distances by $r_j^{-1}$ gives convergence to Euclidean space on every
fixed ball, yet the shifted mass on the unit ball is at least $c/2$, contradicting
\eqref{u:130.2}.

Any subset of $\mathcal R$ of finite $\HH^{n-2}$ measure is exhausted by the sets
on which $|\mu|(B_r(z))\le\epsilon r^{n-2}$ for all $r<1/j$. Centered Hausdorff
coverings bound the mass of each such set by $C_{n-2}\epsilon$ times the measure
of the original subset. Letting $j\to\infty$ and then $\epsilon\downarrow0$ proves
the claim for finite measure. Since $\tau_\mu$ is carried by $\mathcal R$, the
general case follows by taking countable unions.
\end{proof}

The remaining question is whether the density of the full measure along the top
stratum recovers the coefficient in the decomposition, even when the stratum has
infinite measure in every neighborhood.
\begin{theorem}\label{u:decomp}
Under \eqref{eq:assume} every noncollapsed pointed limit admits
subsequential weak limits $\mu$ of $R_i\,\dd V_i$ on bounded sets.
Each has the unique decomposition \eqref{eq:decomp}, with all the
properties of Corollary~\ref{cor:decomp}. Moreover
\begin{align}
 \lim_{r\downarrow0}r^{2-n}|\mu|(B_r(x))&=0
        &&(x\in\mathcal R),\label{u:regularzero}\\
 c_\mu(x)&=\lim_{r\downarrow0}
              \frac{\mu(B_r(x))}{\omega_{n-2} r^{n-2}}
        &&(\HH^{n-2}\text{-a.e. }x\in\mathcal S_*).\label{u:density}
\end{align}
The measure $\tau_\mu$ vanishes on every set of $\sigma$-finite
$\HH^{n-2}$ measure, and $|\mu|(M_q)=0$ for $1\le q\le n-2$.
In fact $|\mu|(\mathcal N(X))=0$.
\end{theorem}

\begin{proof}
The compactness, decomposition and regular-point assertions follow
from Proposition~\ref{prop:mixed}, Corollary~\ref{cor:decomp} and
Proposition~\ref{d:vanishing}. It remains to differentiate the
positive measure $\sigma=\mu+n\Lambda m$ along $\mathcal S_*$.

Up to a null set the rectifiable stratum is a countable disjoint union of pieces
of finite measure. On each piece $E$ the measure $\rho=\HH^{n-2}\restr E$ has
density one $\rho$-a.e.\ by \cite[Theorem~9]{uKir} and is therefore asymptotically
doubling at almost every point. Differentiation gives the asserted density for
$c_\mu\rho$.
To estimate the contribution of $\gamma=\sigma\restr(X\setminus E)$, let $H$ be a
compact subset of the density-one points in $E$. The points of $H$ where
$\limsup_{r\downarrow0}
\gamma(B_r(x))/r^{n-2}>\delta$ can be covered by choosing disjoint balls
$B_j$ and taking their concentric $5$-dilates. We can take the disjoint balls in
any prescribed open neighborhood $V$ of $H$. We may choose the radii so that
$\rho(5B_j)\le C_{n-2}\operatorname{rad}(B_j)^{n-2}
\le C_{n-2}\gamma(B_j)/\delta$.
The total $\rho$-measure of the covering balls is then at most
$C_{n-2}\gamma(V)/\delta$, which can be made arbitrarily small by outer regularity
since $\gamma(H)=0$. Exhaustion and the $O(r^n)$ volume bound give
\eqref{u:density} without any local finiteness assumption on the entire stratum.
\end{proof}

The sharp volume--curvature product bound also gives
$c_\mu(z)\le C_n/\Theta(z)$ at $\HH^{n-2}$-almost every $z\in\mathcal S_*$.
At approximating centers we rescale distances by $r^{-1}$ with $\Lambda r^2\le1$.
Theorem~\ref{k:sharp} with lower bound $-1$ controls the smaller shift
$\Lambda r^2$, so volume convergence and the open-ball inequality give
\[
 \sigma(B_r(z))\le C_n r^{n-2}
       \left(\frac{m(B_r(z))}{r^n}\right)^{-1}.
\]
Dividing by $\omega_{n-2} r^{n-2}$ and applying \eqref{u:density} proves the
bound. The sharp density bounds in Section~\ref{u:cone} will use the local
bound and \eqref{t:directional} without this consequence of the product bound.

Removing exceptional balls from a slice creates new boundary circles. To count
them, we need a packing estimate for balls with a volume deficit at a smaller
scale. We use the notation $\Vrat_s(x)=|B_s(x)|/V_{-\Lambda/(n-1)}(s)$, where
$V_\kappa$ denotes the volume of a ball in the simply connected space form.

\begin{lemma}\label{u:packing}
For $n\ge3$, $\Lambda\ge0$, $v>0$ and $0<\beta<1$ there is an
$\epsilon\in(0,1)$ such that, under \eqref{eq:assume} with $v_0=v$,
disjoint balls $B_{r_j}(x_j)$, $x_j\in B_1(p)$, $0<r_j\le1$, satisfy
\begin{equation}\label{u:133.1}
 \sum_j r_j^{n-2}\le C(n,\Lambda,v,\beta)
 \qquad\text{if}\qquad \Vrat_{\epsilon r_j}(x_j)\le1-\beta .
\end{equation}
\end{lemma}

\begin{proof}
On each member of a finite cover of $B_{3/2}(p)$ by small balls of fixed radius we
apply the smooth neck decomposition from the proof of Theorem~\ref{d:cover} with
$k=n-2$. By \cite[(2.18)--(2.19)]{CJN}, the inner radii $R$ of the neck and
symmetric pieces satisfy $\sum R^{n-2}\le C$.
For a sufficiently small fixed $c>0$, points in the inner half of
a symmetric piece have volume ratio $>1-\beta/4$ at radius $cR$.
On the inner part of a neck the flat neighborhoods constructed in that proof give
the corresponding conclusion at radius $c\,d(y,\mathcal C)$. We choose the
symmetry threshold before $c$, which in turn determines how small to take the neck
error and the initial radius. With $\epsilon\ll\alpha\ll c$, Bishop--Gromov
comparison at $x_j$ up to radius $(c/100+\alpha)r_j$, ball inclusion and
continuity of the model volume ratios imply that every $y\in B_{\alpha r_j}(x_j)$
satisfies $\Vrat_{cr_j/100}(y)<1-\beta/3$.

If this smaller ball meets a piece with $R\ge r_j$, the piece must be a neck and
the intersection point must satisfy $d(y,\mathcal C)<r_j/100$. For a nearest
center $x$ we have $s_x\le d(y,\mathcal C)$, so \eqref{d:packing} bounds the neck
measure of $B_{r_j/10}(x)$ from below by $c_n r_j^{n-2}$. The ball lies in
$B_{r_j}(x_j)$, and all contributing centers lie within the concentric region of
radius $3R/2$ of the neck. A fixed-scale covering and \eqref{d:packing} bound the
total neck measure there by $O_n(R^{n-2})$, with the larger stopping balls counted
by disjointness after shrinking. Assigning one such piece to each $j$, we may sum
these bounds by disjointness.

If all the pieces meeting the smaller ball have smaller radii, volume comparison
gives $c' r_j^n\le C\sum R^n$ with the sum over these pieces. Each piece occurs
only a bounded number of times. For $r_j>4R$ its center lies in the original ball,
while for $R<r_j\le4R$ the bound follows from doubling and disjointness. Dividing
by $r_j^2$ and summing proves the claim.
\end{proof}

The need for the factor $\epsilon$ can already be seen on a cone. In
$\R^{n-2}\times C(S^1_{2\pi a})$, for $r=4^{-j}$ small, consider a maximal
$3r$-separated net in a fixed small horizontal box at normal radius $2r$ on a
fixed ray. Each level supplies at least $c r^{2-n}$ disjoint $r$-balls whose
normal ranges $[r,3r]$ are disjoint across levels and whose volumes are at most
$C_n a r^n$. For sufficiently small positive $a$, any finite collection of levels
persists under smooth approximations of the cone with nonnegative curvature and a
common positive lower bound for the volume of unit balls. Such approximations are
obtained by decreasing the slope of the radial warping function from one to $a$ on
a shrinking interval and keeping it constant thereafter. Each level contributes a
fixed amount to the sum, so a separate estimate at each scale would not suffice.

\section{Fiber topology and codimension-two densities}\label{u:cone}
\subsection{Axial stopping scales and the Jacobian}
The density problem on the top stratum reduces to a sequence of smooth
pointed manifolds with $\Ric_i\ge-\lambda_i g_i$ and $\lambda_i\to0$. On every
bounded ball the sequence converges to the product cone
\[
 \mathcal C_a=\R^{n-2}\times C(S^1_{2\pi a}),\qquad
 \mathcal A_a=\R^{n-2}\times\{0\},\qquad 0<a<1,
\]
based at the origin. Throughout this section we use unnormalized Riemannian
volume. The splitting theorem
and the Bochner identity with a cutoff provide harmonic splittings $u=u_i$ on
$B_{200}(o_i)$ converging to the horizontal projection, with $u(o_i)=0$,
$|\dd u|\le2\sqrt n$ and $\int_{B_{100}}E(u)=o(1)$, where $\Lambda=\lambda_i$. We
write
\[
 G_x(s)=\fint_{B_s(x)}\dd u\,\dd u^*\,\dd V_i,\quad
 J_x(s)=\sqrt{\det G_x(s)},\quad J=|\textstyle\bigwedge^{n-2}\dd u| .
\]
In $J_x(s)$ the average of the Gram matrix precedes the determinant.
Recovering the axial density requires a comparison between $J_x(s)$ and the
pointwise Jacobian $J$ where the scalar curvature measures concentrate.

We introduce a stopping scale for this comparison. For fixed $0<\beta<(1-a)/4$ and
$0<\eta<1/4$, let $\zeta_i\downarrow0$ sufficiently slowly that
$\int_{B_{100}}E(u)=o(\zeta_i)$. At $x\in B_4$, if $\Vrat_{16}(x)\ge1-\beta$, we
set $q_x=16$. Otherwise, as $s$ decreases from $16$, we stop at the first radius
at which equality holds in at least one of the inequalities
\begin{equation}\label{u:stop}
 \Vrat_s(x)\le1-\beta,\qquad
 s^{2-n}\int_{B_s(x)}E(u)\,\dd V_i\le\zeta_i,\qquad
 J_x(s)\Vrat_s(x)\ge(1-\eta)a .
\end{equation}
The three equalities define the regular, energy, and determinant stopping
conditions, respectively. More than one condition may hold at the same radius.
Convergence and the volume ratios of the model
make the last two inequalities strict at the initial scale. Although smoothness
gives $\inf_{B_4}q_x>0$ for each $i$, volume convergence and comparison in the
Euclidean neighborhoods off the axis force the centers satisfying either the energy or the determinant condition to
approach the axis with radii tending uniformly to zero.

For $q_x\le s\le16$, both $G_x(s)$ and its inverse are bounded in
terms of $n,a$. On any fixed concentric dilate contained in the domain, the energy
satisfies $s^{2-n}\int E(u)=o(1)$ by \eqref{u:stop} at a larger
scale or by convergence at fixed radii. Poincar\'e's inequality
therefore bounds the change of the average Gram matrix by $o(1)$
when the center moves by $O(s)$ or the scale changes by a bounded
factor, even down to a fixed positive fraction of $q_x$. At scale $s$, the maps
\begin{equation}\label{u:w}
 w_{x,s}=G_x(s)^{-1/2}(u-u(x))/s
\end{equation}
are harmonic splittings with errors tending to zero. When $s\to0$, the pointed
limit splits globally as $\R^{n-2}\times Y^2$. As in the proof of \eqref{k:91.2},
we take the noncollapsed limit with respect to the Riemannian volume measures. By
\cite[Theorem~1.2 and Proposition~2.15]{kDPG}, the measure on the two-dimensional
factor in the splitting \cite{cGigli} can then be normalized to $\HH^2$. It
follows that $Y$ is an Alexandrov surface of nonnegative curvature by
\cite[Theorem~1.1]{kLSt}.

\begin{lemma}\label{u:separation}
There are $b,c_*>0$ and $A_0<\infty$ depending on $n,a,\beta$
such that, for all sufficiently large $i$ and $A\ge A_0$,
any disjoint family of $B_{Aq_x}(x)$
centered at points satisfying the determinant condition contains a subfamily $\mathcal J$ with
\begin{equation}\label{u:134.2}
 \sum_{j\in\mathcal J}q_j^{n-2}\ge c_*\sum_x q_x^{n-2},\qquad
 |u(x_j)-u(x_m)|\ge b\,d(x_j,x_m)\quad(j,m\in\mathcal J).
\end{equation}
Here $q_j=q_{x_j}$.
\end{lemma}

\begin{proof}
We take $b$ smaller than a quarter of the uniform lower bound for the least
singular value of $G_x(s)^{1/2}$. A dyadic scale $r\le8$ is marked at $x$ if
$\Vrat_{r/D}(x)-\Vrat_{Dr}(x)>1/D$, so monotonicity bounds the number of marks at
each center by $C D(1+\log D)$. We claim that for sufficiently large $D$ and
$A\ge\max(D^2,4/b)$, any pair with $r\le d(x,y)<2r$ that violates separation must
be marked at both points.

If the claim failed, we could let $D\to\infty$ along a sequence of such pairs with
one point unmarked. When $r$ stays bounded below, both limiting points lie on the
axis. When $r\to0$, rescaling at scale $r$ makes the unmarked point a cone vertex
by volume rigidity \cite{cCC,kCone}. The limiting product is a flat cone times
$\R^{n-2}$ with angle ratio in $[a,1-\beta]$ by \eqref{u:stop} and
\cite[proof of Theorem~1.15]{CJN}. The other point has limiting volume ratio at
most $1-\beta$ at every fixed positive radius since $q_y/r\to0$, so it too lies on
the axis. In either case the limiting map is the axial projection followed by a
uniformly invertible linear map, contradicting the choice of $b$.

At each scale we assign every center to a nearest point of a maximal
$r/10$-separated net. Doubling allows us to color the net with a bounded number of
colors so that points less than $3r$ apart have distinct colors. We choose one
color uniformly and independently at each scale and retain a center if its color
is chosen at every scale marked there. The bound on the number of marks gives each
center a uniformly positive probability of being retained, whereas the two members
of any pair violating separation have distinct colors at a common marked scale.
Taking the expectation of the sum over the retained centers proves
\eqref{u:134.2}.
\end{proof}

The comparison with the determinant depends on the normalization at both ends of a
Green annulus. We use the Green radius $b_x$, the fluxes $A_x,B_x$ and the
nonnegative quantity $Q_x$ of \eqref{k:120.2} with reference measure $\dd V_i$. In
this normalization $-\Delta b_x^{2-n}=(n-2)N\delta_x$, where $N=n\omega_n$, and
$b_x^{2-n}$ vanishes on the outer boundary. For $x\in B_4$ and $d(x,y)\le1$ the
uniform local lower bound for the volume ratio gives the Green estimates
$b_x(y)\asymp_{n,a}d(x,y)$ and $|\dd b_x|\le C(n,a)$ at every scale.

\begin{lemma}\label{u:flux}
Let $x_i\in B_4(o_i)$ and $s_i\downarrow0$. Suppose that the spaces based at
$x_i$, with distances rescaled by $s_i^{-1}$, converge to a metric cone based at
its vertex. If the volume
ratio of the cone is $\theta>0$, then
\begin{equation}\label{u:135.1}
 B_{x_i}(s_i t)\longrightarrow\theta^{2/(n-2)}
 \quad\text{locally uniformly for }0<t<\infty .
\end{equation}
\end{lemma}

\begin{proof}
Interior estimates for harmonic functions and \cite[Theorem~4.4]{uAH} give
subsequential convergence of $s_i^{n-2} b_{x_i}^{2-n}$ on compact annuli, locally
uniformly and strongly in $H^{1,2}$. The positive harmonic limit is bounded above
and below by multiples of $r^{2-n}$ at both ends. In its spectral expansion on the
compact connected link, each positive eigenvalue contributes powers
$r^\gamma,r^{2-n-\gamma}$ with $\gamma>0$. The bounds at the two ends force both
coefficients to vanish, leaving only $c r^{2-n}$ from the constant mode. Testing
the flux against a radial cutoff equal to one near the vertex and varying on a
fixed annulus gives $c(n-2)N\theta=(n-2)N$, whence $c=\theta^{-1}$. The distance
gradients converge strongly in this test because they have norm one almost
everywhere.

The gradient norms of the rescaled $b_{x_i}$ therefore converge to
$\theta^{1/(n-2)}$ in every finite $L^p$ on compact annuli. The coarea formula
gives distributional convergence of $A_{x_i}(s_i\,\cdot)$ to $\theta^{2/(n-2)}$
and hence the same convergence for $B=A-\dot A/(n-2)$, where the dot denotes
differentiation with respect to the logarithm of the radius. Monotonicity of
$B_x(r)-\lambda_i r^2/(n-2)$ upgrades the
latter convergence to \eqref{u:135.1}.
\end{proof}

For a nonempty separated subfamily, write $z_j=u(x_j)$ and set
\[
 q(z)=\min_j(q_j+|z-z_j|),\qquad
 x(z)=x_{j(z)},\qquad
 P_0=\bigcup_j B^{n-2}_{b' q_j}(z_j),
\]
where $j(z)$ is the first minimizing index and $0<b'\ll b$.
The centers lie in $B^{n-2}_{9/2}$, and disjointness together with \eqref{u:134.2}
gives $|z_j-z_m|\ge bA(q_j+q_m)\ge4(q_j+q_m)$ for $m\ne j$. On $|z-z_j|\le b'q_j$
the term indexed by $m$ in the minimum is at least
$q_m+4(q_j+q_m)-b'q_j>(1+b')q_j$, so these balls in the parameter space are
disjoint and the minimizing index on each
ball is the index of its center. In particular, $q(z_j)=q_j$
and $q_j\le q(z)\le(1+b')q_j$ throughout the ball. The function $q$ is
$1$-Lipschitz. For arbitrary parameter values the inequality $q_{j(z)}\le q(z)$
suffices,
since all scales starting at $q(z)$ are then admissible for the corresponding
pole.

We let $s_i\downarrow0$ slowly enough that $\max_j q_j=o(s_i)$ and that, on every
fixed multiple of $s_i$, we still have uniform convergence to $\mathcal C_a$ based
at each $x_j$ together with $G_{x_j}\to I$. Our weight is
$h=(\rho+\mathbf1_{P_0})\mathbf1_{B_6^{n-2}(0)}$ with $0<\rho<1$ fixed.

Given $\varepsilon>0$, we can choose constants $1\ll K_0<K_1$ and a measurable
radius $K_0 q(z)\le r_-(z)\le K_1 q(z)$ on
$Z_i=\{z\in B_6^{n-2}(0):q(z)<s_i/(4K_1)\}$ such that, for $x=x(z)$,
\begin{equation}\label{u:135.2}
 \mathcal W(z)=\frac1N\int_{r_-<b_x<s_i}
       \frac{Q_x}{b_x^n B_x(b_x)}\,\dd V_i
 \le\log\frac{\Vrat_{q(z)}(x)}{a}+\varepsilon+o(1).
\end{equation}
Put $k=n-2$. At the outer endpoint \eqref{u:135.1} gives
$B_x(s_i)=a^{2/k}+o(1)$ uniformly. For fixed $\varepsilon$ choose
$D_0>2$ and $\gamma_0>0$ so that for all large $i$, at the
selected centers and for $0<r\le s_i$,
\[
 \Vrat_{r/D_0}(x)-\Vrat_{D_0r}(x)\le\gamma_0
 \quad\Longrightarrow\quad
 \left|\frac{k}{2}\log B_x(r)-\log\Vrat_r(x)\right|<\varepsilon .
\]
Otherwise one could take $D_0\to\infty$ and $\gamma_0\to0$
along counterexamples with $i\to\infty$. On scaling by $r^{-1}$
the volume ratios on every fixed interval would have a common
positive limit. Volume rigidity and Lemma~\ref{u:flux} contradict
the failure of the conclusion.

Choose $K_0>D_0$ large enough that $B_q(x)\subset\{b_x<K_0q/2\}$.
With $m=\lceil1/\gamma_0\rceil+1$, consider the radii
\[
 r_j=K_0q(z)D_0^{2j}\quad(0\le j\le m),\qquad
 K_1=K_0D_0^{2m}.
\]
For $z\in Z_i$ these radii are less than $s_i/4$. The intervals
$[r_j/D_0,D_0r_j]$ meet end to end. Their total volume drop is at
most one, so at least one index satisfies the pinching condition.
Take the first such index to define $r_-$. This is a Borel choice,
since there are finitely many centers and the volume functions are
continuous in radius. The constants $D_0,\gamma_0,K_0,K_1$ are fixed
before the chart parameters below. From \eqref{k:120.2} and coarea,
\[
 \mathcal W(z)=\frac{k}{2}\log\frac{B_x(r_-)}{B_x(s_i)}
       +\int_{r_-}^{s_i}\frac{\lambda_i r^2}{B_x(r)}\frac{\dd r}{r}.
\]
Corrected monotonicity and the limit of $B_x(s_i)$ give a uniform positive lower
bound for $B_x$ throughout the interval, making the integral $O(\lambda_i s_i^2)$.
The endpoint exponent $2/k$ cancels the prefactor $k/2$ exactly. Since
$r_-\ge q(z)$, monotonicity of the volume ratio now yields \eqref{u:135.2}, and
for all sufficiently large indices $P_0\subset Z_i$.

The next lemma bounds the logarithmic loss in the Jacobian by the flux integral
with coefficient one.
\begin{lemma}\label{u:compare}
For these choices, with all parameters fixed before $i\to\infty$,
\begin{equation}\label{u:136.2}
 \int_{Z_i} h(z)\big[-\log J_{x(z)}(q(z))\big]\,\dd z
 \le\int_{Z_i} h(z)\mathcal W(z)\,\dd z+o(1).
\end{equation}
\end{lemma}

\begin{proof}
With the endpoint normalizations in \eqref{u:135.2} now fixed, we adapt the
integral comparison of Sections~\ref{k:endpoint} and~\ref{k:poles} to the noncollapsed cone.
Write $k=n-2$. For $q_j\le s\le s_i$ set $G_\mathcal P=G_{x_j}(s)$.
By \eqref{u:stop}, the gradient bound and volume comparison, we can
fix constants depending only on $n,a$ such that
\[
 g_- I\le G_\mathcal P\le g_+ I,\qquad
 \theta_-\le\theta_\mathcal P=\frac{|B_s(x_j)|}{\omega_n s^n}\le\theta_+,
 \qquad g_-,\theta_->0 .
\]
In particular, $J_{x_j}(s)\ge3a/4$ bounds the product of the eigenvalues
of $G_\mathcal P$ from below. The upper bound on the other eigenvalues
then gives the required lower bound on the smallest one. Fix the relative
cutoff radius $0<\alpha<10^{-4}$ and choose the dyadic integer $K$
using
\[
 C_*=\frac{\theta_+}{\theta_-}
           \left(\frac{g_+}{g_-}\right)^{1+k/2},
 \qquad C_n C_* K^{-2}<\tfrac12 .
\]
Here $C_n$ bounds the number of $\alpha s$-balls with
$\alpha s/20$-separated centers meeting one $\alpha s/K$-ball,
by doubling. Below we first fix the annular enlargements for this
$K$, then the accuracy of approximation to a product cone, and
finally the parameters $D,\gamma,\xi$ for discarding charts.
All local comparison constants may depend on these fixed choices
and on $\beta,\rho,\varepsilon$. Only $C_n C_*$ multiplies the
rescaled reference sum in Step~5.

\paragraph{Step 1. Summation over charts}
At each dyadic scale
$s\le s_i$ we take a maximal subfamily of the centers with $q_j\le s$ separated by
a fixed small multiple of $s$. For $\mathcal P=(j,s)$ we write
\[
 L_j=G_{x_j}(s)^{1/2},\quad m_\mathcal P=s^{n-2}\det L_j\asymp s^{n-2},\quad
 y_z=L_j^{-1}(z-z_j)/s,\quad b_z=L_j^{-1}(u(x(z))-z_j)/s .
\]
For $|y_z|\le R$, using the term indexed by $j$ in the minimum gives $q(z)\le q_j+C_Rs$ and hence
$|b_z-y_z|\le Cq(z)/s$. Combining $|u(x(z))-z_j|\le q(z)+|z-z_j|$ with
\eqref{u:134.2} gives $d(x(z),x_j)\le C_Rs$. The enlarged charts have bounded
overlap at each scale. For $\mathcal L_\mathcal P$, Jensen's inequality reduces
the estimate at fixed $z$ to summing $(q(z)/s)^2$ over $s\ge q(z)/C_R$, a
uniformly bounded geometric series. For $\mathcal O_\mathcal P$, the kernel at the
smaller scale has mean zero, so the bounds on $L_j^{\pm1}$ give an inner product
bound of
$C(s/t)/m_\mathcal Q$ when $s\le t$ and $\mathcal Q$ is the larger chart. Schur's
test as in the proof of \eqref{k:119.1} gives the same estimate here.
For $\ell(y)=\min_j(d(x_j,y)+q_j)$ the normalized volume of
$\{\ell\le v s\}\cap B_{Rs}(x_j)$ is at most $C_Rv^2$ for $0<v\le1$. To see this,
observe that at most $C_Rv^{2-n}$ centers with $q_m\le vs$ can be $vs$-separated
in this region by \eqref{u:134.2} and the Lipschitz bound for $u$. The volume
upper bound on their $3vs$-balls gives the claim. The energy summation
\eqref{k:119.3} and the integrated square error estimate \eqref{k:122.2} therefore
hold with Riemannian volume and $\theta=|B_s(x_j)|/(\omega_n s^n)$, which differs
from $\Vrat_s(x_j)$ by a factor of $1+O_n(\lambda_i s^2)$. The uniform energy
estimate applies only to centers with $q_j\le s$. The bounded
number of additional levels up to $2Cs_i$ needed for
$\mathcal S_q$ and endpoint rounding satisfy the same bounds by
$\max_j q_j=o(s_i)$ and convergence at fixed multiples of $s_i$.

\paragraph{Step 2. Discarded scales}
For fixed $R,D>2$ and
$0<\xi,\gamma<1$, the sum of $m_\mathcal P$ is bounded over the charts satisfying
at least one of the conditions
\begin{equation}\label{u:136.1}
 \sup_{|y_z|\le R}q(z)>\xi s,\qquad
 \Vrat_{s/D}(x_j)-\Vrat_{Ds}(x_j)>\gamma .
\end{equation}
In the first family the Lipschitz bound gives $q\asymp s$ on a fixed fraction of
the enlarged ellipsoid. For a chart in the second family with $q_j\ge c s$ we can
use the same argument at $z_j$ with a smaller threshold. In the remaining case,
$|z-z_j|\le c s$ implies $|u(x(z))-z_j|\le2cs+q_j$ and $d(x(z),x_j)\le3cs/b$. By
ball inclusion the volume drop at $x(z)$ is at least $\gamma/2$ once $c$ is
sufficiently small in terms of $n,D,b,\gamma$. For each $z$ the center $x(z)$ is
independent of scale. The intervals $[\log(s/D),\log(Ds)]$ have overlap at most
$2+2\log_2D$, and the total drop is at most one, so there are at most
$2(2+2\log_2D)/\gamma$ such dyadic scales. Integrating in $z$ and using bounded
overlap at each scale proves the assertion.

\paragraph{Step 3. Flux and Gram matrices}
The gradient bound on
$b_x$ controls $A_x$. Averaging the defining relation for $B_x$ over $[r/2,r]$ and
using corrected monotonicity gives an upper bound for $B_x$, while its value at
$s_i$ gives a positive lower bound. We can therefore use \eqref{k:122.3}
throughout $[r_-,s_i]$. For $\mathcal G(r)=\langle \dd u\,\dd u^*\rangle_r$ we have the endpoint estimates
\[
 \log\sqrt{\det\mathcal G(r_-)}=\log J_x(q(z))+o(1),\qquad
 \mathcal G(s_i)=I+o(1).
\]
At the lower end the level and the averaging interval are contained
in $B_{C K_1 q}(x)$, and the normalization by $G_x(q)$ has
$L^2$ Gram error $o(1)$ on this fixed enlargement in $q$ units.
Thus the variable selection of $r_-$ introduces no new averaging
constant in the logarithm. With $\mathscr D$ defined by integrating
$\mathcal D$ over the horizontal parameters as in Section~\ref{k:endpoint}, use
$\dd V_i$ and the domain $r_-<b_x<s_i$. The part $b_x\le r_-$ in
\eqref{k:122.4} contributes at most $C_{K_1}\varepsilon_x(q)$ by the geometric
sum of $(q/s)^k$. On the remaining shells use the inverse matrix
telescoping estimate following \eqref{k:122.4}. The bounds for
$G_\mathcal P$ remove any power loss in changing frames.
The two errors together are bounded by
\[
 C_{K_1}\int_{Z_i}h(z)\left[
 \varepsilon_x(q(z))+
 \sum_{d\ge0}(1+d)2^{-dk/2}
       \sum_{s\in\mathcal S_{q(z)}}\varepsilon_x(s)^2\right]\dd z=o(1).
\]
The first term uses the supremum in \eqref{k:122.2}, the second
its integrated square sum. The factor $1/2$ in the logarithmic
derivative cancels the Bochner factor $2$, and integration in
$r$ gives $b_x^{-k}/k$ as an upper bound for the kernel. Hence
the left side of \eqref{u:136.2} is bounded by $\mathscr D+o(1)$.
We retain the single square $\mathscr A$ of \eqref{k:123.1}
over the full domain. For fixed $L>2$, the inequalities
$q(z)\le\xi s$, $s\le\xi s_i$ imply
$r_-<b_x<s_i$ on $s/L<d(x,y)<Ls$ if $\xi\ll (C L K_1)^{-1}$,
so \eqref{k:123.3} applies.

\paragraph{Step 4. Exclusion of a transverse differential}
In the
localization of \eqref{k:126.2} we denote the small relative chart radius by
$\alpha$, take $R=100$ and discard the charts in \eqref{u:136.1}.
On the remaining charts $q_j=q(z_j)\le\xi s$ and
$q_{j(z)}\le q(z)\le\xi s$ for $|y_z|\le R$. Every fixed dilate of these charts
can be made arbitrarily close to a
product cone $\mathcal C_d$, $a\le d\le1-\beta$, with $w_{x_j,s}$
close to the horizontal projection and the relevant poles close to
the axis. Otherwise take
$D\to\infty$, $\gamma,\xi\downarrow0$. The volume cone theorem,
\eqref{u:stop} and the deficit at the stopping scale of each pole
give precisely this product and place all poles on its axis.

The annular chains used for \eqref{k:124.1} exist uniformly on
these products by compactness of the angle interval. For
\eqref{k:125.1} the possible obstruction after normalizing the
gradient of the difference of two residual potentials would be
a harmonic limit of nonzero constant gradient norm and vanishing
horizontal derivatives. To rule this out, normalize the interior $L^2$ gradient to one as in
\eqref{k:125.1}. On a finite chain of enlarged balls the Hessian
and the horizontal gradient then tend to zero in $L^2$. Poincar\'e
applied to the gradient length and strong interior $H^{1,2}$
convergence give a positive constant gradient length in the limit.
On the flat regular part of a ball meeting the axis, Bochner
forces the limiting differential to be parallel. A loop about the
axis acts on its transverse component by a rotation $\mathsf R$ with
\[
 \|(\mathsf R_{2\pi(1-d)}-I)v_\perp\|
 =2\sin(\pi d)|v_\perp|
 \ge 2\min_{a\le u\le1-\beta}\sin(\pi u)\,|v_\perp| .
\]
The last coefficient is strictly positive. Parallel transport fixes
the differential, hence $v_\perp=0$. The horizontal components
already vanish, contradicting the normalization. This uses the fixed
angle gap. In Section~\ref{k:poles} it was the divergent integral
of $1/f$ at the boundary that gave the contradiction.

If no fixed accuracy gave a uniform estimate, take charts with
accuracy tending to zero and ratios of the gradient norm to the
error tending to infinity. Along a subsequence $d$ converges in
$[a,1-\beta]$, so the same contradiction applies. The resulting
constant may depend on the angle gap.

For adjacent scales $s,s/K$ the same argument applies with $K$ fixed in advance.
Since the stopping scale at the center of the smaller good chart is at most
$\xi s/K$, this center also approaches the axis, and the common ball in
\eqref{k:125.2} contains an axial segment in the limit. As before,
$2\Psi_x-|\dd\Psi_x|^2=O_{L^2}(\delta_x)$ controls the additive constant.

For the flux normalization in \eqref{k:125.3}, let $r$ denote the distance to
the center in the rescaled chart. On a distant annulus
$b_x\asymp d(x,\cdot)$ gives $f_x,f_{x'}\ge c r^2$. Set
\[
 X_\sigma=(1-\sigma)X_{x'}+\sigma X_x,\qquad
 F_\sigma=\Psi_{x'}+|X_\sigma|^2/2,\quad 0\le\sigma\le1 .
\]
Since $X_x-X_{x'}$ is a bounded constant vector,
$|F_\sigma-f_{x'}|\le C(1+r)$. Thus the supports of $\chi(F_\sigma)$
can be confined uniformly to the interior of the annulus as in the
proof of \eqref{k:125.3}. Harmonicity and \eqref{k:124.1} give
\[
 \int\chi'(F_\sigma)\,\dd w(\nabla F_\sigma)\,\dd m'=0,\qquad
 \dd w(\nabla F_\sigma)=X_\sigma+O_{L^2}(\delta_{x'}).
\]
Pairing the first identity with $X_x-X_{x'}$ and integrating in $\sigma$ bounds
the difference between the endpoint cutoff integrals by $O(\delta_{x'})$. We
return to $F_1-f_x=\Psi_{x'}-\Psi_x$ using $f_x$ and \eqref{k:125.1}, then restore
the weight in \eqref{k:124.4} to obtain
$|C_x^{k/2}-C_{x'}^{k/2}|\le C(\delta_x+\delta_{x'})$ with $k=n-2$. The two-sided
positive bounds on the constants now imply \eqref{k:125.3}.

\paragraph{Step 5. Localization and absorption}
At scale $s\le\xi s_i$ use the cutoff family of
Section~\ref{k:poles} with $\beta$ there replaced by $\alpha$.
In particular the admissible centers have $q_j\le\alpha s/20$.
The estimates of Steps~1 and~2 hold for every such separated
subfamily. We form $\Phi$ using only those charts for which neither strict
inequality in \eqref{u:136.1} holds.
As in \eqref{k:126.2} use the measure $\mu$ with the present flux
normalization. The fixed end ranges $q>\xi t/100$ or
$t>\xi s_i/100$ have $\mu$-mass $o(1)$ by \eqref{k:122.2}
and $q\le t\le C s_i$. The part with $\ell(y)>\alpha t/400$
on the remaining levels has mass $o(1)$ by \eqref{k:119.3}.

With $\mathcal I(t),\mathcal C_s(y)$ as in Section~\ref{k:poles},
exclude every remaining pair incident to a discarded chart at any
$s\in\mathcal I(t)$. For each such chart we have $d(x,x_j)\le9s$
and $|z-z_j|\le q(z)+C s$, so the Euclidean measure of these parameters is at most
$C m_\mathcal P$. Steps~1 and~2 give
\[
 \mu(\mathcal N_i^{\rm exc})\le C\sup U_\mathcal P
             \sum_{\mathcal P\ {\rm discarded}}m_\mathcal P=o(1).
\]
This estimate requires no cone approximation on a discarded chart.
On a retained chart the normalized projection is close to the
axial projection, $|b_z-y_z|\le Cq(z)/s$, and the center and
relevant poles are close to the axis. Thus on the support of
each summand of $\Phi$ we have $s/4\le t\le4s$, giving a
uniform bound for $\Phi$ even on the excluded set. Conversely,
for pairs left after exclusion and $s\in\mathcal I(t)$,
$d(x,x_j)\le9s$ gives $|y_z|\le R$. Both points are close to the
axis in this chart, since $d(y,x_j)\le\alpha s$. With the fixed
accuracy sufficiently small, the projection and relative Gram
bounds give $t/2\le l=|G_x(t)^{-1/2}(u(y)-u(x))|\le2t$.
Hence the cutoffs at each such scale sum to one, and all scales
supporting $\varpi(l/s)$ occur. Using $\|M_x-I\|\le C v_\mathcal P$
from the ball average comparison gives
\[
 \begin{aligned}
 (l/s)^2&=X_x^*M_x X_x,\qquad
 M_x=G_\mathcal P^{1/2}G_x(t)^{-1}G_\mathcal P^{1/2},\\
 |1-\Phi|&\le C\sum_{s\in\mathcal I(t)}
       \sum_{\mathcal P\in\mathcal C_s(y)}\chi_\mathcal P(y)v_\mathcal P .
 \end{aligned}
\]
After integration this term is bounded by
$C\sum m_\mathcal P v_\mathcal P U_\mathcal P=o(1)$.
Thus the error in the mixed term is $o(1)\sqrt{\mathscr A}$
by the Cauchy--Schwarz estimate after \eqref{k:126.2}, without
summing the fixed geometric approximation error over the levels.

The mean-zero identity for the Euclidean parameters used in the proof of
\eqref{k:127.3} still holds exactly. Set $\mathfrak v_i^2=\sum m_\mathcal P v_\mathcal P^2=o(1)$.
By \eqref{k:119.1}, \eqref{k:123.3} and Cauchy--Schwarz the mixed
terms after integration by parts are controlled by
\[
 \begin{aligned}
 &\sum_\mathcal P m_\mathcal P v_\mathcal P
     (\Delta_\mathcal P+\mathcal O_\mathcal P+\mathcal L_\mathcal P)\\
 &\qquad\le \mathfrak v_i\big((C\mathscr A+o(1))^{1/2}+C\big)
     =o(1)(1+\sqrt{\mathscr A}).
 \end{aligned}
\]
Let $S$ denote the reference sum of \eqref{k:127.1} with radius
$\alpha$. The annulus $1\le|y_z|\le3/2$ has normalized mass in the horizontal
variables at least $c_n\rho$, so its reference pole can be chosen with
$\delta_{x_*}\le C_\rho\Delta_\mathcal P$. The trace term is
bounded by $C S+o(1)(1+\sqrt{\mathscr A})$ by the absolute-value
test following \eqref{k:127.3}. We estimate $S$ itself before
multiplying by this constant.

In a chart $\mathcal P$ of size $s$, the part of $S$ on
$\ell\ge\alpha s/(40K)$ contributes $o(1)$ in total by the weighted
bound in \eqref{k:119.3}, with $K$ fixed. The rest is covered by
cutoff balls at scale $s/K$. Larger charts meeting discarded
smaller ones have total weight at most $C_K$ times the discarded
weight by Step~2 and doubling. Their contribution tends to zero since
$\sup U_\mathcal P=o(1)$. For intersecting retained charts
$\mathcal P,\mathcal Q=(m,s/K)$, Step~4 gives
\eqref{k:125.2} on the doubled smaller ball. Both reference poles
are separated from it in their respective units by the choice of
the annulus of horizontal parameters. As in the trace test, apply the scalar Bochner
formula in the larger coordinates to a cutoff times a smooth
approximation of the absolute difference. The cutoff derivative
is bounded by $C K/\alpha$. With $1/p_0+1/Q_0=1$ this gives
\[
 \begin{aligned}
 \int_{B_{\alpha s/K}(x_m)} E'_\mathcal P
   |\Psi_{*,\mathcal P}-K^{-2}\Psi_{*,\mathcal Q}|\,\dd m'_\mathcal P
 \le C_{K,\rho}\big[v_\mathcal P
    (\Delta_\mathcal P+\Delta_\mathcal Q)+\lambda_i s^2\big].
 \end{aligned}
\]
Here and below constants in errors may also depend on the fixed
angle gap and chart ranges. Multiplication by $m_\mathcal P$
and summation give $o(1)(1+\sqrt{\mathscr A})$ by the preceding
square sums, since $m_\mathcal P\asymp_K m_\mathcal Q$ and the
number of neighbors in either direction is bounded for fixed $K$.

For the part containing $K^{-2}|\Psi_{*,\mathcal Q}|$, use
$J_\mathcal P=\det L_j$ and positivity of $\mathbf E$. In the
original metric the bounds of the first paragraph give
\[
 \frac{g_-^{k/2}}{\theta_+g_+}\tr\mathbf E\,\dd V_i
 \le m_\mathcal P E'_\mathcal P\,\dd m'_\mathcal P
 =\frac{J_\mathcal P}{\theta_\mathcal P}
       \tr(G_\mathcal P^{-1}\mathbf E)\,\dd V_i
 \le\frac{g_+^{k/2}}{\theta_-g_-}\tr\mathbf E\,\dd V_i .
\]
The ratio of these two constants is precisely $C_*$. Counting
larger neighbors of each smaller chart therefore gives
\[
 S\le o(1)(1+\sqrt{\mathscr A})+C_n C_* K^{-2}S .
\]
For the $K$ fixed at the start of the proof the last coefficient
is less than $1/2$. There are finitely many levels for each $i$.
Absorbing before taking limits and then estimating the trace term
as above yields
\[
 \int_{Z_i}h\mathcal W\,\dd z-\mathscr D
 \ge\mathscr A-o(1)(1+\sqrt{\mathscr A})\ge-o(1).
\]
This proves \eqref{u:136.2}.
\end{proof}

The flux comparison shows that the energy and determinant stopping balls
carry vanishing scalar curvature mass.
\begin{proposition}\label{u:exceptions}
Fix $\beta,\eta$ and $A\ge A_0$. For every disjoint family of balls
$B_{Aq_x}(x)$ whose centers satisfy the determinant condition,
$\sum q_x^{n-2}=o(1)$.
For each fixed $A'>1$ the union of the $A'$-dilates of all stopping balls
defined by the determinant or energy condition admits a finite ball cover for which the sum of the radii raised to the
power $n-2$ is $o(1)$.
\end{proposition}

\begin{proof}
If the first assertion failed, \eqref{u:134.2} would yield a subfamily with
$|P_0|\ge c_1>0$ independently of $\rho,\varepsilon$. On the $j$-th ball in the
union defining $P_0$, we have $x(z)=x_j$ and $1\le q(z)/q_j\le1+b'$, so
$J_{x_j}(q(z))=J_{x_j}(q_j)+o(1)$ while $\Vrat_{q(z)}(x_j)\le\Vrat_{q_j}(x_j)$.
The determinant stopping equality then gives
$J_{x(z)}(q(z))\Vrat_{q(z)}(x(z))\le(1-\eta)a+o(1)$. On $Z_i$ the product is
bounded by $C_n$, whereas \eqref{u:135.2} and \eqref{u:136.2} imply
\[
 \int_{Z_i}h(z)\log
 \frac{a}{J_{x(z)}(q(z))\Vrat_{q(z)}(x(z))}\,\dd z
 \le\varepsilon\int_{Z_i}h(z)\,\dd z+o(1).
\]
Taking $\rho |B_6^{n-2}(0)|\log(C_n/a)<c_1\eta/4$ and then
$\varepsilon<c_1\eta/(8|B_6^{n-2}(0)|)$ gives a contradiction. For centers satisfying the energy condition
with disjoint original balls, the energy bound yields
$\sum q_x^{n-2}\le\zeta_i^{-1}\int E(u)=o(1)$. Take $A\ge\max(A_0,A')$ and apply
the $5r$-covering lemma to the
$A$-dilates of both families. The concentric $5$-dilates of the selected
disjoint balls cover the entire family.
\end{proof}

\begin{proposition}\label{u:jacobian}
The pointwise Jacobian satisfies
\begin{equation}\label{u:137.2}
 \int_{B_2(o_i)}\big((a-J)^++(J-1)^+\big)(R_i+n\lambda_i)\,\dd V_i\to0 .
\end{equation}
\end{proposition}

\begin{proof}
The mean value inequality for the positive part of the gradient excess and
Hadamard's inequality give $\sup_{B_{50}}J\le1+o(1)$. By Theorem~\ref{g:local} the
shifted mass is bounded by $C(n,a)$ on $B_{50}$ and by $C(n,a)r^{n-2}$ on small
interior balls, so the exceptional balls of Proposition~\ref{u:exceptions} have
negligible mass.

Fix $0<\epsilon<1/4$. Use \eqref{t:directional} with $\tau=\epsilon$
and $b=\min(b_0,1/200)$. Choose $2\beta<\min(c_0\epsilon/4,(1-a)/4)$.
On $B_4$ define
\[
 T_\beta(y)=\max\{s\le16:\Vrat_s(y)\ge1-\beta\},\qquad
 l(y)=\inf_{z\in B_4}(T_{2\beta}(z)+d(y,z)).
\]
The function $l$ is $1$-Lipschitz and satisfies
$c(n,\beta)T_\beta(y)\le l(y)\le T_{2\beta}(y)$. To see the lower bound, let
$r=T_\beta(y)$. By inclusion and model volume comparison, centers within $cr$ have
volume ratio at least $1-2\beta$ at radius $r$, while for more distant centers the
distance term alone suffices.

Every remaining $y$ satisfies $q_y=T_\beta(y)$. When $q_y=16$ the initial Gram convergence applies directly. With $s=l(y)/4$ we obtain
$J_y(s)\ge(1-\eta)a-o(1)$ from \eqref{u:stop} if $s\ge q_y$ and by comparison at a
fixed scale ratio in the other case. For the normalized map $G_y(s)^{-1/2}u$, the
mean squared deviation of the Gram
matrix from the identity is $o(1)$ on $B_s$. Applying the Bochner formula on the
concentric double ball bounds the norm of each component gradient on the smaller
ball by $1+o(1)$.

Write $s_y=l(y)/4$, $v_y=G_y(s_y)^{-1/2}(u-u(y))$. By the lower
bound for $J_y(s_y)$ and the gradient bound the normalizations have
uniformly bounded norms and inverses. Select disjoint balls $B_{bs_y/5}(y)$
whose fivefold dilates cover the remaining points of $B_2$. Assign each
such point to the first covering ball, giving disjoint pieces
$U_y\subset B_{bs_y}(y)$. Intersecting $B_{s_y}(y)$ have radius ratio
at most $5/3$ by the Lipschitz bound for $l$. Disjointness and doubling
bound their overlap by $C(n,b)$. With $\dd\Sigma_i=(R_i+n\lambda_i)\dd V_i$,
put $F_y=\det G_{v_y}$. On the good set $|1-F_y|\le C_n\epsilon$.
The choice of $\beta$ and the uniform Gram error allow \eqref{t:directional}
on every ball for large $i$. Hence
\[
\begin{aligned}
 \sum_y\int_{U_y}|1-F_y|\dd\Sigma_i
 &\le C_n\epsilon\Sigma_i(B_2)
   +C_\epsilon\sum_y\int_{B_{s_y}(y)}(E_P(v_y)+\lambda_i)\dd V_i\\
 &\le C(n,a)\epsilon+o_i(1).
\end{aligned}
\]
The last step uses the vanishing energy of $u$ on a fixed ball. For
$s=s_y$ and $F=F_y$, the inequality $|1-t|\le|1-t^2|$ for $t\ge0$ gives
\[
 F=J^2/J_y(s)^2,\qquad
 (a-J)^+\le (a-J_y(s))^++J_y(s)|1-F| .
\]
Using the lower and upper bounds on $J_y(s)$, we may sum to obtain
\[
 \limsup_i\int_{B_2}(a-J)^+ (R_i+n\lambda_i)\,\dd V_i
 \le C(n,a)(\eta+\epsilon).
\]
The coefficient is independent of $\beta$ since the $U_y$ are disjoint. Let $\eta,\epsilon\downarrow0$.
\end{proof}

\subsection{Planarity and Gauss--Bonnet on fibers}\label{u:slices}
We determine the limit of $J (R_i+n\lambda_i)\,\dd V_i$ by applying the
Gauss--Bonnet formula to the fibers, keeping track of the signs of the boundary
terms. Excising the exceptional balls creates inner boundary terms whose average
tends to zero. The outer boundary term records the cone angle. To control the Euler
characteristic in this formula, we prove that every nonempty compact subsurface in
the remaining region is
planar with nonempty boundary.

For the rest of this subsection let $\eta=1/8$. For each fixed $\beta$ we set
$h_0(x)=q_x$ when the energy or determinant condition holds and zero elsewhere in $B_4$, and
define
\[
 L(x)=\sup_{p\in B_4}(h_0(p)-10^{-5}d(x,p))_+,\qquad
 A_\beta=\max(10^5,A_0(n,a,\beta)).
\]
By construction $L\ge h_0$ on $B_4$ and $\operatorname{Lip}L\le10^{-5}$. Applying
the $5r$-covering lemma to both families of stopping balls, we obtain
disjoint balls $B_{A_\beta q_{p_j}}(p_j)$ whose concentric $5$-dilates cover the
family. For $r_j=10A_\beta q_{p_j}$ we have
\begin{equation}\label{u:138.1}
 \overline{\{L>0\}}\subset\bigcup_j B_{r_j}(p_j),\qquad
 B_{r_j/20}(p_j)\ \text{disjoint},\qquad
 \sum_j r_j^{n-2}=o(1).
\end{equation}
For each $i$ the selected family is finite. Since $A_\beta\ge10^5$, the
$5$-dilates cover $\{L>0\}$ and the $10$-dilates cover its closure. For fixed $\beta$ the sum is
controlled by Proposition~\ref{u:exceptions} for the determinant condition and by the
energy estimate for the remaining balls.

The counting constant $C_\beta=C(n,a,\beta/4)$ in Lemma~\ref{u:inner} may depend
on the fixed parameters. We therefore make the choices in the order
\[
 \beta^{(m)}\downarrow0
 \ \longrightarrow\ (A_{\beta^{(m)}},C_{\beta^{(m)}})
 \ \longrightarrow\ i_m\uparrow\infty
 \ \longrightarrow\ \beta_i=\beta^{(m)}\quad(i_m\le i<i_{m+1}).
\]
For $\beta=\beta^{(m)}$ we arrange that for every $i\ge i_m$ the Gromov--Hausdorff
approximations place the selected centers within $1/m$ of the model axis and that
$(1+C_\beta)(10A_\beta)^{n-2}\sum_j q_{p_j}^{n-2}<1/m$. It follows that
\begin{equation}\label{u:diag}
 (1+C(n,a,\beta_i/4))(10A_{\beta_i})^{n-2}\sum_j q_{p_j}^{n-2}\to0,
\end{equation}
without assuming any uniform bound on the enlargement required for
separation as $\beta\downarrow0$.

\begin{lemma}\label{u:every}
If $x_i\in B_3$, $s_i\downarrow0$ and $h_0(x_i)\le C s_i$, the
maps \eqref{u:w}, after rescaling distances by $s_i^{-1}$, are harmonic
splittings on each fixed ball with errors tending to zero and uniformly bounded
differentials. For fixed $0<b<B$, $y_i\in B_{Bs_i}(x_i)$,
$b s_i\le t_i\le B s_i$,
\begin{equation}\label{u:138.2}
 G_{x_i}(s_i)^{-1/2}G_{y_i}(t_i)G_{x_i}(s_i)^{-1/2}=I+o(1).
\end{equation}
Every pointed limit is $\R^{n-2}\times Y$ with $Y$ a complete simply
connected Alexandrov surface of curvature at least zero and without
boundary. The limit of $w$ is the horizontal projection.
\end{lemma}

\begin{proof}
The argument following \eqref{u:stop} applies unless $s_i/q_{x_i}\to0$ along a
subsequence, in which case the regularity condition must hold at the stopping radius. At scale $q_{x_i}$ the
concentric ball of half the radius converges to a
Euclidean ball, and the normalized components converge to an orthogonal projection
in orthonormal coordinates. As in the proof of Theorem~\ref{d:cover}, we complete this
projection on a smaller ball to a full harmonic splitting $U$, retaining the first
$n-2$ components up to a constant invertible matrix and translations. On each
fixed multiple of $s_i$, the full transformation $T$ from the proof of
\eqref{d:inverse} yields a splitting $TU$ with error tending to zero. Up to
translation, the original map $u$ is a linear combination $C_iTU$ with coefficient
matrix of full row rank.
On this ball and on each subball of fixed relative radius the mean Gram matrix
lies between $(1\pm o(1))C_iC_i^*$ in the sense of quadratic forms. The rows of
$G_{x_i}(s_i)^{-1/2}C_i$ are therefore nearly orthonormal, proving the splitting
assertion and \eqref{u:138.2} even when the inverse matrix in the normalization
has large norm. At scales bounded away from zero, the same estimates follow from
the original interior convergence. The full harmonic coordinates show that $u$ is
a submersion near each regular
stopping point.

As above, the remaining factor $Y$ is an Alexandrov surface. It has no boundary,
since a regular boundary point would give a codimension-one singularity in the
noncollapsed limit, excluded by \cite{CJN}. The lower volume bound $c(n,a)R^n$ on
every fixed ball passes to the limit and yields $\HH^2(B_R^Y)\ge c(n,a)R^2$, so
$Y$ is a noncompact topological surface. Its universal cover with the lifted
length metric is complete and has nonnegative curvature by Alexandrov
globalization.

Using countably many local inverse branches of the covering map, we obtain a
measurable section over $B_R^Y$ with image in the lifted $(R+1)$-ball. Its
translates under any fixed $N$ distinct
deck transformations are disjoint and lie in the $(R+1+C_N)$-ball. Area comparison
gives $N c(n,a)R^2\le\pi(R+1+C_N)^2$, which bounds the number of deck
transformations upon letting the radius tend to infinity. The fundamental group
also has no torsion, since a loop and a null homotopy of one of its powers lie in
a compact subsurface with nonempty boundary, whose fundamental group is free. The
surface is therefore simply connected.
\end{proof}

Thickening the level sets near exceptional points preserves the transverse
surface in the limit. For a sequence $\delta_i\downarrow0$ to be chosen below,
define
\[
 Z_z=\left\{y\in\overline B_2:
 \begin{array}{ll}
 u(y)=z &\text{if }L(y)=0,\\
 |G_y(L(y))^{-1/2}(u(y)-z)|\le\delta_i L(y)&\text{if }L(y)>0
 \end{array}\right\}.
\]
Unique continuation and linear independence of the components at large scales give
positive definiteness of the matrices at every positive radius. The uniform
gradient bound then ensures that $Z_z$ is closed, including at points where the
thickening vanishes.

\begin{lemma}\label{u:filled}
One may choose $\delta_i$ so that whenever $p_i\in Z_{z_i}\cap B_1$,
$s_i\downarrow0$ and $L(p_i)\le C s_i$, the sets $Z_{z_i}$ in
units of $s_i$ converge locally in Hausdorff distance to the whole
transverse surface through the base point in Lemma~\ref{u:every}.
At fixed scale the same holds on compact interior sets for the
corresponding fiber of the limiting projection.
\end{lemma}

\begin{proof}
By Lemma~\ref{u:every} and convergence at fixed scales there are
$\alpha_i\downarrow0$ positive such that, for $y\in B_2$,
$0<r\le1/8$, $L(y)\le r$ and $|v|\le1/4$, there exists $y'$ with
\begin{equation}\label{u:139.1}
 d(y,y')\le (|v|+\alpha_i)r,\qquad
 |w_{y,r}(y')-v|\le\alpha_i .
\end{equation}
A failure of this assertion would contradict the existence of horizontal
translations in the limiting product. We take $\delta_i=\sqrt{\alpha_i}$. For
$y\in Z_{z_i}\cap B_{A s_i}(p_i)$ the bound $L(y)\le(C+10^{-5}A)s_i$ allows us to
use the differential estimate in normalized coordinates to control
$G_{p_i}(s_i)^{-1/2}G_y(L(y))G_{p_i}(s_i)^{-1/2}$ whenever $L(y)>0$. Applying the
same estimate at the base point gives $w_{p_i,s_i}(y)=o(1)$.

Conversely, if $y_i$ approaches a point of the transverse surface, then in the
coordinates at the base point
\[
 s_i^{-1}|G_{p_i}(s_i)^{-1/2}(u(y_i)-z_i)|=o(1).
\]
With $r=C's_i$ chosen large enough that $L(y_i)\le r$, we apply \eqref{u:139.1}
with $v=G_{y_i}(r)^{-1/2}(z_i-u(y_i))/r$. By \eqref{u:138.2} the first
displacement is $o(s_i)$. If $L(y')\ge r/2$, then $L(y')\le2r$ and the new error
at scale $L(y')$ is at most $3\alpha_i<\delta_i$. In the other case we repeat the
construction from $y'$ at radius $r/2$. Every subsequent target vector has norm at
most $3\alpha_i$ by the uniform comparison \eqref{u:138.2} for fixed ratios of
radii, so the remaining displacements total at most $4\alpha_i r$. If the
iteration continues indefinitely, the points converge to a point with $L=0$ and
$u=z_i$. At a fixed scale we may start with any sufficiently small fixed interior
radius since $\sup L=o(1)$.
\end{proof}

\begin{lemma}\label{u:discrete}
There are $C<\infty$ and $s_*>0$ such that, for all large $i$,
every $z$ and $0<s\le s_*$, the following hold for vertices in
$Z_z\cap B_1$.
\begin{enumerate}
\item If $d(x,y)\le s$ and $L(x),L(y)\le s$, some $p\in Z_z$
has $d(x,p),d(y,p)\le3s/5$.
\item A cyclic list of at most six vertices with adjacent distances
at most $3s/5$ and $L\le2s$ bounds a finite mod-two chain of triangles with
vertices in $Z_z$, edges of length at most $3s/4$,
and all vertices within $Cs$ of the initial vertex. Edges are formal
unordered pairs, with repeated endpoints giving zero.
\end{enumerate}
\end{lemma}

\begin{proof}
A midpoint in the limiting surface proves the first assertion. If the second
failed, we could take counterexamples with $s\to0$, $i\to\infty$ and the allowed
constant $C\to\infty$. At scale $s$, minimizing segments joining successive
vertices form a loop in the limiting surface. Simple connectivity gives a
continuous filling by a disk, which admits a triangulation so fine that the image
of each small triangle has diameter less than $1/20$. Fans from the endpoints of
the original edges replace the subdivided boundary segments by those edges and
have mesh at most $3/5$. By Lemma~\ref{u:filled} the finitely many vertices lift
back to $Z_z$ with the prescribed original vertices and edge lengths less than
$3/4$ in these units. The lifted vertices remain in a bounded region,
contradicting the choice of counterexamples.
\end{proof}

We use these discrete fillings to exclude closed components and nontrivial
intersection pairings on the smooth part of each fiber.
\begin{proposition}\label{u:topology}
For $O=B_1\setminus\overline{\{L>0\}}$ there is $r_*>0$ such that
for all large $i$ and every $z$, each nonempty connected smooth
compact subsurface of $u^{-1}(z)\cap O\cap B_{r_*}$ has nonempty
boundary and is a sphere with disks removed. For a nonempty finite
union of such components with $N$ boundary circles,
\begin{equation}\label{u:140.1}
 \chi=2\,\#\{\text{components}\}-N,\qquad 2-N\le\chi\le N .
\end{equation}
\end{proposition}

\begin{proof}
Let $r_*<\min(s_*/50,1/(1000+1000C))$ with the constants of
Lemma~\ref{u:discrete}. Since the map is a submersion on $O$, a boundaryless
component $\Sigma$ would be both open and closed in $Z_z$. The fixed-scale
assertion in Lemma~\ref{u:filled} provides another point of $Z_z$ at distance
about $4r_*$ from a point of $\Sigma$. The minimum distance $s$ between $\Sigma$
and its complement in $Z_z$ is therefore positive and at most $6r_*$. A minimizing
pair has $L=0$ at one end and $L\le10^{-5}s$ at the other, so the midpoint
property contradicts minimality.

Suppose now that two transverse closed curves $\Gamma,\Gamma'$ in the interior of
$\Sigma$ have mod-two intersection number one, with $\Gamma'$ embedded. For fixed
$i$ let $s_j=(3/4)^j\,3r_*$. Given a finite terminal index $J_0$, a cyclic
sampling of $\Gamma$ of mesh less than $s_{J_0}/10$ yields, by taking a fan from
the first vertex, a formal two-chain of mesh at most $s_0$ in $Z_z$.

At step $j$ every occurrence of a given edge receives the same subdivision. Edges
of length $\le s_j/2$ remain unchanged. On each longer edge with both endpoint
values $L\le s_j$ we insert a point as in part (i) of Lemma~\ref{u:discrete},
leaving the other edges unchanged. If all vertices of a triangle satisfy
$L\le s_j$, the resulting boundary has at most six edges, each of length
$\le3s_j/5$, and satisfies $L\le2s_j$ at all vertices. Part (ii) supplies a
filling of this boundary at mesh $s_{j+1}$. We discard all other triangles. The
vertices stay in $B_1$ since $\sum_j(C+2)s_j=12(C+2)r_*$, and the original polygon
remains unchanged.

By cancellation modulo two, each new boundary edge comes from an edge
shared with a discarded triangle, or from the subdivision of a
previous extra boundary. In the first case a vertex of the discarded
triangle had $L>s_j$, so both endpoints of the new edge have
$L\ge0.99s_j$ by the Lipschitz bound. All future subdivisions of
that edge move vertices by at most $\sum_{\ell\ge j}2s_\ell=8s_j$,
and hence keep $L>0$. An unsubdivided long edge with an endpoint
having $L>s_j$ belongs only to discarded triangles. Inductively
the final boundary consists of the original polygon and additional
edges with vertices in $\{L>0\}$.

For this fixed $i$, consider two nested compact neighborhoods of $\Gamma'$ in the
smooth level set inside $O$, the inner one contained in the relative interior of
the outer one. The outer neighborhood has positive distance from
$\overline{\{L>0\}}$. We cover it by small coordinate disks whose closures lie in
larger coordinate disks and take a Lebesgue number of the cover. By compactness
and local embeddedness, points close in ambient distance can be joined by surface
arcs of uniformly small diameter. We can therefore choose $J_0$ so large that
$s_{J_0}$ and the diameters of these arcs are less than a tenth of the Lebesgue
number, the positive distance above and the separation of the two boundaries.

Each unordered edge is represented by the same arc at every occurrence.
For every triangle that can contribute an intersection, all three arcs lie in one
coordinate disk. Arcs in the outer collar avoid $\Gamma'$, and distant edges have
intersection number zero by definition. First perturb $\Gamma'$ to avoid the
finite set of vertices. Perturb each shared arc once relative to its endpoints
to achieve transversality, using the same perturbation at each occurrence. Each
triangle boundary then has mod-two intersection number zero with $\Gamma'$. Shared
edges cancel in pairs, and separation eliminates the additional boundary. Yet once
$J_0$ is fixed, we may sample $\Gamma$ finely enough to use its original short
arcs, so the initial polygon has intersection number one, a contradiction. A
compact orientable surface of positive genus admits two curves with intersection
number one. A nonorientable surface admits a one-sided curve with mod-two
self-intersection number one.
By the classification of compact surfaces each component is planar
with nonempty boundary. For $c$ components we have $1\le c\le N$,
hence $\chi=2c-N$ and $|\chi-1|\le N-1$.
\end{proof}

To estimate the inner boundary terms, let $\chi_j$ vanish on $B_{2r_j}(p_j)$ and
equal one outside $B_{3r_j}(p_j)$, with $0\le\chi_j\le1$, and set
$\psi_i=\prod_j\chi_j$.
The cutoff estimates and the Bochner formula give
\[
 |\dd\chi_j|\le C_n/r_j,\quad |\Delta\chi_j|\le C_n/r_j^2,\quad
 \int|\nabla^2\chi_j|^2\,\dd V_i\le C_n r_j^{n-4},\qquad
 \int|\dd\psi_i|^2\,\dd V_i=o(1).
\]
The balls $B_{3r_j}(p_j)$ have bounded overlap at each dyadic level, and
\[
 (\sum_j r_j^{-1}\mathbf1_{B_{3r_j}(p_j)})^2\le C_n\sum_j r_j^{-2}\mathbf1_{B_{3r_j}(p_j)}.
\]
This follows by summing a geometric series over the dyadic scales. In $B_1$ the
support of $\psi_i$ lies in $O$.

\begin{lemma}\label{u:inner}
For almost every $(z,t)\in\R^{n-2}\times(0,1)$, let $N_{\mathrm{in}}$ count the
circle components of $\{u=z,\ \psi_i=t\}$ contained in $B_{r_*}$,
with intrinsic geodesic curvature $\kappa$ in the fiber. Then
\begin{equation}\label{u:141.1}
 \int_{\R^{n-2}}\int_0^1
 \left(N_{\mathrm{in}}(z,t)+\int_{\mathrm{in}}|\kappa|\,\dd s\right)\,\dd t\,\dd z=o(1).
\end{equation}
\end{lemma}

\begin{proof}
For $\beta_*=\beta_i/4$ let $l_*$ denote the Lipschitz radius in the proof of
Proposition~\ref{u:jacobian} with $\beta=\beta_*$. The original volume deficit
gives $l_*(p_j)\le q_{p_j}\le r_j$. We cover
$B_{r_*}\cap\operatorname{supp}\dd\psi_i$ by balls $B_{\rho_y}(y)$ with
$\rho_y=c l_*(y)$, choosing a sufficiently small dimensional constant $c>0$ so
that the balls can be taken disjoint after shrinking by a factor of five and have
bounded overlap after enlargement by a factor of ten. Whenever $B_{2\rho_y}(y)$
meets $B_{3r_j}(p_j)$, we have $\rho_y\le c(4r_j+2\rho_y)\le5cr_j$, so the radii
tend to zero.

At every center $h_0(y)=0$. By Lemma~\ref{u:every} the normalization of $u$ gives a splitting on the
required concentric dilates, and $\Vrat_{l_*(y)}(y)\ge1-2\beta_*$. We can
therefore complete it in the interior to a full harmonic chart $U_y$, preserving
the first $n-2$ components up to a constant invertible transformation. On
$B_{4\rho_y}(y)$ we have
\begin{equation}\label{u:141.2}
 \int\big(\sigma_{\min}(\dd U_y)^{-2}+\rho_y^2|\nabla^2U_y|^2\big)
 \dd V_i\le C_n\rho_y^n,\qquad
 \int J|A_{\mathrm{fib}}|^2\,\dd V_i\le C_n\rho_y^{n-2} .
\end{equation}
The estimates follow from \eqref{d:inverse} and Lemma~\ref{d:horizontal} with a
cutoff on a larger ball. Returning to $u$ multiplies the normalized Jacobian by
$J_y(\rho_y)\le C_n$, and the argument requires only that the center lie in $O$.

For each fixed $j$ the charts meeting $B_{3r_j}(p_j)$ after doubling satisfy
\[
 \sum_{B_{2\rho_y}(y)\cap B_{3r_j}(p_j)\ne\varnothing}\rho_y^n\le C r_j^n,\qquad
 \sum_{B_{2\rho_y}(y)\cap B_{3r_j}(p_j)\ne\varnothing}\rho_y^{n-1}
                  \le C(n,a,\beta_*)r_j^{n-1}.
\]
The first estimate follows from disjointness and the volume lower bound. For the
second, at a scale $\rho_y\asymp s\ll r_j$ the inequality
$l_*\ge c(n,\beta_*)T_{\beta_*}$ gives a volume deficit of at least $\beta_*$ at
radius $C(n,\beta_*)s$. We apply Lemma~\ref{u:packing} in a fixed multiple of the
parent ball to balls of radius $C(n,\beta_*)s/\epsilon$, which doubling allows us
to partition into a bounded number of disjoint families. Their number is at most
$C(n,a,\beta_*)(r_j/s)^{n-2}$. Doubling suffices for the bounded number of larger
scales, and summing $C(n,a,\beta_*)r_j^{n-2} s$ over the dyadic scales proves the
estimate.

We count circles by the coarea argument of Lemma~\ref{d:boundary}. A circle
meeting $B_{\rho_y}(y)$ with length at least $\rho_y/2$ contributes at least a
fixed positive amount to the integral of $1/l_*$ along it. Shorter circles lie in
$B_{2\rho_y}(y)$ and can be counted by Fenchel's inequality. The coarea formula
also controls the geodesic curvature term since
$|\kappa||\nabla_{\mathrm{fib}}\psi_i|\le|\nabla^2\psi_i|+
|A_{\mathrm{fib}}||\dd\psi_i|$. By
\eqref{u:141.2} the first derivative terms for each $j$ contribute at most
\[
 C r_j^{-1}\sum_{B_{2\rho_y}(y)\cap B_{3r_j}(p_j)\ne\varnothing}
\rho_y^{n-1}.
\]
For the second derivatives, the Cauchy--Schwarz inequality together with the
first bound on the radii and
$\|\nabla^2\chi_j\|_2\le C r_j^{(n-4)/2}$ gives a bound of $C r_j^{n-2}$. The
cross terms in the product obey the same bound by the pointwise geometric sum
above. The total contribution is therefore at most $C(n,a,\beta_*)\sum_j r_j^{n-2}=o(1)$
by \eqref{u:diag}.
\end{proof}

At the outer boundary we need the sign of the geodesic curvature as well as the
winding number. In coordinates $(z,r,\vartheta)$ on $\mathcal C_a$, the metric is
$|\dd z|^2+\dd r^2+a^2r^2\,\dd\vartheta^2$ with angular period $2\pi$. For $0<b<r_*/20$ let
$\chi$ be a smooth function equal to one on $[0,b]$, zero on $[2b,\infty)$ and
satisfying $\chi'<0$ on $(b,2b)$. On a slightly larger open annulus containing the
region $|z|\le2b$, $3b/4\le r\le9b/4$, we choose smooth functions
$r_i,\vartheta_i$ approximating $r,\vartheta$, with $\vartheta_i$ circle-valued.
We extend $\varphi_i=\chi(r_i)$ by the respective constants on either side in
$\{|u|<2b\}\cap B_{r_*}$, so that it vanishes near the outer sphere.

\begin{lemma}\label{u:outer}
The approximating functions may be chosen so that
$|\dd\varphi_i|+|\Delta\varphi_i|\le C_{a,b}$. For almost every
$|z|<b$, $0<t<1$, let $N_{\mathrm{out}}$ count circles of
$\{u=z,\ \varphi_i=t\}$ and use the Gauss--Bonnet sign of the
superlevel set for $\kappa_{\mathrm{out}}$. Then $N_{\mathrm{out}}\ge1$ and
\begin{align}
 \int_{|z|<b}\int_0^1(N_{\mathrm{out}}-1)\,\dd t\,\dd z&\to0,\label{u:142.1}\\
 \int\phi(z)\int_0^1\int_{\mathrm{out}}\kappa_{\mathrm{out}}\,\dd s\,\dd t\,\dd z
 &\to2\pi a\int\phi(z)\,\dd z \label{u:142.2}
\end{align}
for every $\phi\in C_c^\infty(B_b^{n-2})$.
\end{lemma}

\begin{proof}
On a finite cover of the closed annulus by nested flat charts we complete $u$ to
harmonic coordinates $U_\alpha$ converging to local orthonormal coordinates, with
$\int|\nabla^2 U_\alpha|^2\to0$ and $\int\sigma_{\min}(\dd U_\alpha)^{-4}\le C$ on
the interior charts. After alignment by the limiting rigid motions, the coordinate
differences on overlaps are uniformly small harmonic functions and hence have
small interior gradients. Fixed smooth cutoffs in these coordinates, supported
away from the chart boundaries and normalized by their sum, which is bounded
below, allow us to patch $r$ and $(\cos\vartheta,\sin\vartheta)$. We normalize the
latter once more to take values in the circle.

The Hessians converge strongly in $L^2$ in the local limiting frames. In the chain
rule, terms containing $\nabla^2U_\alpha$ tend to zero in $L^2$, while all other
contractions converge by boundedness and strong Gram convergence. Taking the trace
eliminates the terms containing $\Delta U_\alpha$ and gives the required Laplacian
bound.

For $|z|<b$, $b<r<2b$ and any $\vartheta$, the map $(u,r_i,\vartheta_i)$ has
degree one modulo two at $(z,r,\vartheta)$. In a smaller fixed chart about the
target
point, its expression in $U_\alpha$ coordinates is uniformly close to the
invertible model change of coordinates. Boundary separation allows a homotopy to
that model, while injectivity of the limiting triple and compactness place all
preimages in the chart. The nested finite cover gives uniform margins.

By Sard's theorem and Fubini's theorem, for almost every $(z,t)$ at least one
circle winds nontrivially under $\vartheta_i$. Its length is at least
$2\pi a r(t)-o(1)$ uniformly, where $r(t)=\chi^{-1}(t)$. To obtain the bound we
lift the angle and divide one turn into equal angular steps. For each fixed number
$m$ of steps, distance convergence gives the lower bound
$2m r(t)\sin(\pi a/m)-o_i(1)$, and we may then let $m\to\infty$.

By the coarea formula, the integral of the total length of the circles equals
$\int_{|u|<b}J|\nabla_{\mathrm{fib}}\varphi_i|\,\dd V_i$ on the annulus
and converges to $\int_{|z|<b}\int_0^1 2\pi a r(t)\,\dd t\,\dd z$.
After removing one circle of nonzero winding number for almost every pair, the
integral of the remaining length tends to zero. In particular, for each fixed
$\rho>0$, the integral of the number of remaining circles longer than this
threshold tends to zero. Choose $\rho$ smaller than both the chart margin and $\pi
ab/2$. Each shorter
circle then lies in a single chart, and the integral of the total length of these
circles tends to zero.

By \eqref{d:gauss}, $\int J|A_{\mathrm{fib}}|^2=o(1)$ on this annulus.
By Fenchel's inequality and the coarea formula, the integral of the number of
short circles is bounded by the sum, over the charts, of the integrals of the
following expression on the regions swept out by these circles
\[
 C J\sigma_{\min}(\dd U_\alpha)^{-1}
 \big(|\nabla^2\varphi_i|+|\dd\varphi_i|
                   (|\nabla^2U_\alpha|+|A_{\mathrm{fib}}|)\big).
\]
The last two terms vanish even on the whole annulus. Outside
$b+\delta\le r_i\le2b-\delta$ the first term contributes at most
$O_{a,b}(\delta^{1/4})+o(1)$ by the fourth inverse moment, the
$L^2$ Hessian bound and the volume of the two transition strips.
On the inner band the coarea factor $J|\nabla_{\mathrm{fib}}\varphi_i|$
is bounded below outside a set of vanishing volume, since its
model value $|\chi'|$ has a positive minimum there. The swept
volume thus tends to zero by the length bound. The same H\"older
estimate proves \eqref{u:142.1}. The length conditions are measurable
by local triviality over regular values of the compact fibers.

With $T$ the unit tangent and the conormal pointing into the
superlevel set, we have
$\kappa_{\mathrm{out}}|\nabla_{\mathrm{fib}}\varphi_i|=
-\nabla^2_{\mathrm{fib}}\varphi_i(T,T)$. The second fundamental form
term tends to zero in $L^1$ after coarea. On the inner band the
remaining contraction tends to $-\chi'(r)/r$ by convergence of the
Gram matrices and Hessians, with $T$ tending up to sign to the unit
angular direction. The contribution of the two outer strips again tends to zero as
$\delta\downarrow0$. Integration against
$ar\,\dd r\,\dd\vartheta$ gives $2\pi a$, proving \eqref{u:142.2}.
\end{proof}

The boundary estimates and planarity of the compact subsurfaces determine the
Jacobian-weighted curvature measure in terms of the angle deficit.
\begin{theorem}\label{u:angle}
On each fixed interior ball of a cone approximation as above,
with the initial domain of the splitting enlarged if necessary,
\begin{equation}\label{u:143.1}
 J (R_i+n\lambda_i)\,\dd V_i\rightharpoonup4\pi(1-a)\HH^{n-2}\restr\mathcal A_a .
\end{equation}
\end{theorem}

\begin{proof}
For nonnegative $\phi\in C_c^\infty(B_b^{n-2})$ we test \eqref{d:gauss} with
$\chi_i=\phi(u)\psi_i\varphi_i$. Its support is compactly contained in
$B_{r_*}\cap O$ and $\int|\dd\chi_i|^2\le C_\phi+o(1)$, so the bound
$\int E(u)=o(1)$ yields
\[
 \int\chi_i J (R_i+n\lambda_i)\,\dd V_i=2\int\chi_i J K_{\mathrm{fib}}\,\dd V_i+o(1).
\]
For $|u|<b$ the two transition regions are disjoint, since the centers of the
inner balls approach the axis and their radii tend to zero, placing the inner
transition where $\varphi_i=1$. For almost every $(z,t)$ the compact surface
$\Sigma_{z,t}=\{u=z,\ \psi_i\varphi_i\ge t\}\cap B_{r_*}$ has
$N=N_{\mathrm{out}}+N_{\mathrm{in}}\ge1$ boundary circles. By \eqref{u:140.1} we have
$|\chi_{\mathrm{top}}(\Sigma_{z,t})-1|\le N-1$, and the integral of the bound is $o(1)$
by \eqref{u:141.1} and \eqref{u:142.1}. With both conormals pointing into the
retained region, the Gauss--Bonnet formula reads
\[
 \int_{\Sigma_{z,t}}K_{\mathrm{fib}}\,\dd A
 =2\pi\chi_{\mathrm{top}}(\Sigma_{z,t})
    -\int_{\mathrm{out}}\kappa_{\mathrm{out}}\,\dd s
    -\int_{\mathrm{in}}\kappa_{\mathrm{in}}\,\dd s .
\]
The absolute curvature bound suffices on the inner boundary,
whereas the sign of the outer term matters. The layer-cake representation and the
coarea formula now give
\[
 2\int\chi_i J K_{\mathrm{fib}}\,\dd V_i
 =2(2\pi-2\pi a)\int\phi(z)\,\dd z+o(1).
\]
By \eqref{u:138.1} and the local estimate in Theorem~\ref{g:local},
\[
 \Sigma_i\left(\bigcup_j B_{3r_j}(p_j)\right)\le C(n,a)\sum_j r_j^{n-2}=o(1).
\]
Thus we may drop $\psi_i$. On fixed interior flat balls off the axis,
\eqref{u:130.1} and full harmonic approximation give zero limiting
mass. The tests $\phi(u)\varphi_i$ therefore determine the entire limit
near the origin. Repeat at interior points of the axis and take a finite
cover. Prior knowledge of support on the axis dispenses with the
off-axis test. The estimate for the removed balls is still needed.
\end{proof}

\begin{corollary}\label{u:rough}
For $\HH^{n-2}$-almost every $x\in\mathcal S_*$, with $a=\Theta(x)$, one has
\begin{equation}\label{u:143.2}
 4\pi(1-a)\le c_\mu(x)\le4\pi(1-a)/a .
\end{equation}
\end{corollary}

\begin{proof}
At a point satisfying \eqref{u:density} with unique tangent cone $\mathcal C_a$,
consider any sequence of radii tending to zero. For each radius we choose a
sufficiently late smooth approximant on expanding multiples of the rescaled ball.
Rescaling divides the scalar curvature mass by the radius raised to the power
$n-2$. The term contributed by the curvature shift tends to zero. Squeezing
between adjacent radii shows
that every resulting limit $\gamma$ of the shifted measures satisfies
$\gamma(B_s(0))=c_\mu(x)\omega_{n-2} s^{n-2}$ at each continuity radius. By
\eqref{u:137.2} and \eqref{u:143.1},
\[
 a\gamma\le4\pi(1-a)\HH^{n-2}\restr\mathcal A_a\le\gamma .
\]
Evaluating on these balls proves the inequalities. The measure comparison itself
holds for every cone approximation, even when its unweighted density varies along
the axis.
\end{proof}

\subsection{Angle deficits and the upper density bound}\label{u:sharp}
We normalize the measures by $\dd\sigma_i=(4\pi)^{-1}(R_i+n\lambda_i)\,\dd V_i$ so
that a cone of angle ratio $a$ has weighted density $1-a$. The upper bound in
\eqref{u:143.2} exceeds the largest value in Theorem~\ref{thm:main} by a term of
second order in $1-a$. To eliminate this excess, we count \emph{all} transverse branches over each
horizontal parameter at the scale where the square root of the determinant of
the averaged Gram matrix reaches a prescribed value. We first show how the angle
deficits of distinct branches are
related to the asymptotic volume ratio.

\begin{lemma}\label{u:sum}
Suppose a sequence with $\lambda_i\to0$ converges on every fixed
ball to $\R^{n-2}\times Y^2$, with all limit volume ratios at least
$a>0$, and has harmonic splittings $w_i$ on exhausting domains
converging to the horizontal projection. Write $\theta(y)$ for the
point density at $(0,y)$ and $\theta_\infty$ for the asymptotic
volume ratio of the product. Then for any distinct points $y_1,\ldots,y_m\in Y$,
\begin{equation}\label{u:144.1}
 \sum_{j=1}^m(1-\theta(y_j))\le1-\theta_\infty\le1-a .
\end{equation}
\end{lemma}

\begin{proof}
Theorem~\ref{g:local} and the interior gradient estimates allow us to take a local
weak limit $\nu$ of $|\bigwedge^{n-2} \dd w_i|\,\dd\sigma_i$. We use the same measure
in two limits, blowing up the product about $(z,y_j)$ and blowing it down at
infinity. By the volume cone theorem and the codimension-two classification, the
resulting cones have angle ratios $\theta(y_j)$ and $\theta_\infty$, respectively.
In both cases the limiting maps are still horizontal projections.

To justify the use of a common $\nu$, consider any sequence $r_m\downarrow0$ or
$r_m\to\infty$. For fixed $m$ we divide distances by $r_m$ and subtract the base
value of the splitting map before dividing the map by $r_m$. This leaves the
Jacobian unchanged and multiplies the weighted measure by $r_m^{2-n}$, so the weak
limit at this scale is the corresponding rescaling $r_m^{2-n}\nu$. In common
isometric embeddings we choose a countable dense family of compactly supported
continuous test functions on bounded balls. From the subsequence defining $\nu$ we
can choose $i(m)$ so that the errors in the first $m$ tests and the geometric,
coordinate, Gram and energy errors on the required balls are less than $1/m$, with
$\lambda_{i(m)}r_m^2<1/m$. Local mass bounds ensure that this diagonal sequence
and the rescalings of $\nu$ have the same local weak limits.
Theorem~\ref{u:angle}, or \eqref{u:130.2} when the angle ratio is one, now gives
\[
 \lim_{r\downarrow0}\frac{\nu(B_r(z,y_j))}{\omega_{n-2} r^{n-2}}
   =1-\theta(y_j),\qquad
 \lim_{r\to\infty}\frac{\nu(B_r(0,y_1))}{\omega_{n-2} r^{n-2}}
   =1-\theta_\infty .
\]
In passing to ball masses we can bound the indicator of the unit ball above and
below by continuous cutoffs because the limiting axial measure gives its boundary
zero mass. No assumption on the mass of individual spheres for the original
measure is needed. Differentiation on each plane as in Theorem~\ref{u:decomp}
shows that $\nu\restr(\R^{n-2}\times\{y_j\})=(1-\theta(y_j))\,\dd z$. Since the
planes are disjoint and each intersects the large ball in volume
$(1+o(1))\omega_{n-2} r^{n-2}$, positivity yields \eqref{u:144.1}.
\end{proof}

In the comparison of the endpoints, $\sigma$ ranges over
all weak limits of $\sigma_i$ for smooth approximations of $\mathcal C_a$ as in
Section~\ref{u:cone} and define
\begin{equation}\label{u:C}
 C(a)=\sup_\sigma\frac{\sigma(B_1(0))}{\omega_{n-2}(1-a)},\qquad
 F(a)=\frac{1+a}{2a}.
\end{equation}
Corollary~\ref{u:rough} gives
$(1-a)\HH^{n-2}\restr\mathcal A_a\le\sigma\le(1-a)a^{-1}\HH^{n-2}\restr\mathcal A_a$.
For the reverse comparison with the upper endpoint in Theorem~\ref{thm:main}, we
blow up the corresponding example at an axial point and take a diagonal sequence
of smooth approximations, adding a flat factor in higher dimensions. Together the
two comparisons give
\begin{equation}\label{u:144.2}
 F(a)\le C(a)\le1/a .
\end{equation}
The supremum allows the density to vary along the axis. To prove that $C$ is upper
semicontinuous on $(0,1)$, suppose $a_i\to a$. We choose one smooth approximant
from each nearly extremal sequence so that the geometric errors on expanding
balls, the lower Ricci error and the error in the unit ball mass tend to zero. The
limiting measure is supported on the axis and is absolutely continuous there.
Consequently the unit sphere has zero mass even when $n=3$, and the unit ball
masses converge. The same diagonal argument realizes the supremum at each fixed
$a$. For $0<a_0<1$ we measure the excess over the proposed sharp bound by
\begin{equation}\label{u:excess}
 K=\sup_{a_0\le t<1}t^2(C(t)-F(t)).
\end{equation}
If $K>0$ it is attained at some $a<1$, since
$1/t-F(t)=(1-t)/(2t)\to0$ as $t\uparrow1$.

To control this excess, we select balls close to metric cones on which the square
root of the determinant of the averaged Gram matrix is close to a prescribed value.
\begin{lemma}\label{u:cones}
Fix $a_0\le a<d<1$ and a cone approximation of angle ratio $a$. Suppose
\[
 0<\eta<\min(1/4,1-d),\qquad b=(1-\eta)a/d>a,\qquad
 0<\omega<d/4,\qquad \epsilon>0.
\]
From $B_1$ we can remove an exceptional set whose outer measure with respect
to $\sigma_i$ has limit superior at most $\epsilon$. To each remaining point $x$
with $J(x)<d-\omega$ we can assign a radius $r_x>0$ such that
$\sup_x r_x\to0$ and every sequence of such points has a
subsequence satisfying
\begin{equation}\label{u:145.1}
 \begin{gathered}
 (M_i,r_x^{-1}d_{g_i},x)\longrightarrow(\mathcal C_t,0),
 \qquad b\le t\le1-\beta,\\
 G_x(r_x)\to G>0,\qquad \sqrt{\det G}=d,
 \end{gathered}
\end{equation}
for a fixed $\beta>0$ depending on the chosen parameters.
The normalized maps \eqref{u:w} converge to the horizontal projection.
For any $s_i\ge r_x$ tending to zero, the normalized maps at $s_i$
split on all fixed multiples, $G_x(s_i)$ is uniformly positive
definite and $s_i^{2-n}\int_{B_{R s_i}(x)}E(u)\,\dd V_i\to0$ for each
fixed $R$.
\end{lemma}

\begin{proof}
Fix $\omega>0$, then choose a sufficiently small $\tau=c(n,a)\omega$
and take $\beta$ as in Proposition~\ref{u:jacobian} with $\epsilon=\tau$.
Remove the exceptional balls of Proposition~\ref{u:exceptions}, of total
mass $o(1)$. Use the preceding cover with centers restricted to the set
where $J(x)<d-\omega$ and $J_x(s_x)\ge d-\omega/2$, $s_x=l(x)/4$.
At every point of this set covered by the ball of a selected center $x$,
\[
 \left|1-J^2/J_x(l(x)/4)^2\right|\ge c_n\omega .
\]
The denominator is constant on each selected ball. Lipschitz continuity
of the determinant on bounded matrices puts these points in the bad
Gram set of $v_x=G_x(s_x)^{-1/2}(u-u(x))$. By \eqref{t:directional}
and the bounded overlap of the energy balls, their outer mass is at most
\[
 C_{\omega,n,a}\sum_x\int_{B_{s_x}(x)}(E_P(v_x)+\lambda_i)\dd V_i=o_i(1).
\]
Here only $s_x\ge c(n,\beta)q_x$ is needed.

At each remaining point with $J(x)<d-\omega$ we have $J_x(\max(q_x,l(x)/4))<d-\omega/3$, where
comparison at a fixed scale ratio is needed only if $l(x)/4<q_x$. Starting at $16$
and decreasing the radius, we let $l_x$ be the first radius for which
$J_x(l_x)=d$. Convergence at fixed scales implies that these radii tend uniformly
to zero. We also have $q_x/l_x\to0$ uniformly, since otherwise comparison at
bounded scale ratios would contradict the strict gap above.

For a fixed large integer $D$ we consider the $2D$ intervals centered
geometrically at $D^{2j}l_x$, $1\le j\le2D$, with endpoints obtained by
multiplying the central radius by $D^{-1}$ and $D$. On at least one interval the
volume ratio drops by at most $1/D$. For fixed $D$ the largest radius tends to
zero and all the Gram averages differ from $G_x(l_x)$ by $o(1)$. We let $D$ tend
to infinity slowly enough to retain both properties and take $r_x$ to be the
central radius of the first interval with the required drop bound. Volume rigidity
gives a cone at $x$, while \eqref{u:stop} gives $t\ge(1-\eta)a/d$ and
$t\le1-\beta$. The splitting and energy conclusions on all larger scales tending
to zero follow from the same effective range of \eqref{u:stop}.
\end{proof}

The conclusions remain valid if we move the center by a bounded multiple of $r_x$
to a point approaching the axis in the rescaled metric and multiply the radius by any
factor in a fixed compact subinterval of $(0,\infty)$. This follows from cone
convergence at comparable scales and Gram comparison at much larger scales. In
particular, the volume ratio changes by $o(1)$. For a ball $B_r(y)$ obtained in
this way we use the function
\[
 f_K(m)=\frac{m^2}{2(1-m)}+\frac{K m}{(1-m)^2},\qquad 0\le m<1.
\]
For every fixed $\lambda>0$ we have uniformly
\begin{equation}\label{u:145.2}
 \begin{aligned}
 \frac{\int_{B_{\lambda r}(y)}J\,\dd\sigma_i}{\omega_{n-2}(\lambda r)^{n-2}}
      &=d(1-\Vrat_r(y))+o(1),\\
 \frac{\sigma_i(B_{\lambda r}(y))}{\omega_{n-2}(\lambda r)^{n-2}}
      &\ge1-\Vrat_r(y)-o(1),\\
 \frac{\int_{B_{\lambda r}(y)}(d-J)^+\,\dd\sigma_i}{\omega_{n-2}(\lambda r)^{n-2}}
      &\le d f_K(1-\Vrat_r(y))+o(1).
 \end{aligned}
\end{equation}
The first line follows from Theorem~\ref{u:angle} since the normalized Jacobian is
$J/J_y(r)$. The Bochner formula and strong Gram convergence give
$\sup_{B_{\lambda r}(y)}J\le d+o(1)$, which proves the second line. For the third
line, the normalized loss equals $d$ times the normalized mass minus
$d(1-\Vrat_r(y))+o(1)$. In any subsequential limit, rescaling by $\lambda r$
bounds this mass by $(1-t)C(t)$, where $t=\lim \Vrat_r(y)$. As $t\ge b>a_0$, the
desired bound follows from \eqref{u:excess}. Continuity of $f_K$ makes the
estimate uniform.

A disjoint family covering all but a set of small measure allows us to
sum the estimates without changing the leading coefficient.
\begin{lemma}\label{u:disjoint}
Let $E_i\subset B_1$ consist of the remaining points with
$J<d-\omega$ in Lemma~\ref{u:cones}. For every $\epsilon'>0$
there are finitely many
disjoint balls $B_{r_j}(p_j)$ satisfying \eqref{u:145.1},
\eqref{u:145.2} and the larger-scale splitting conclusion, with
\begin{equation}\label{u:146.1}
 \limsup_i\sigma_i^*\left(E_i\setminus\bigcup_j B_{r_j}(p_j)\right)
 \le\epsilon',\qquad
 \sum_j r_j^{n-2}\le C(n,a,\beta),\quad
 p_j\in B_{1+o(1)},\quad\max_j r_j\to0.
\end{equation}
Here $\sigma_i^*$ denotes outer measure.
\end{lemma}

\begin{proof}
We choose disjoint balls $D_j$ from the original family whose concentric
$5$-dilates cover $E_i$. The lower bound for the stopping radius at each $i$ makes
this family finite, and \eqref{u:145.2} together with the local bound gives
$\sum_j\operatorname{rad}(D_j)^{n-2}\le C(n,a,\beta)$. We order the balls by
decreasing radius and set $U_j=5D_j\setminus\bigcup_{h<j}5D_h$.

For small $\tau,\epsilon_1>0$, consider the Euclidean ball of radius five in
dimension $n-2$. A
Vitali covering, followed by finite truncation and a small reduction of the radii,
gives finitely many strictly separated closed balls in its interior, of radii at
most $\tau$, leaving Lebesgue volume less than $\epsilon_1$ uncovered. For
$s=\operatorname{rad}(D_j)$ we place these centers on the model axis in units of
$s$ and use the cone approximations to lift them to centers of disjoint ambient
balls in $5D_j$. The relative radii have a fixed positive lower bound, so the
preceding observation about changes of center applies.

The uncovered $\sigma_i$ mass in $5D_j$ is uniformly bounded by
$(C(n,a)\epsilon_1+o(1))s^{n-2}$. Otherwise a sequence violating the bound would
have a cone limit whose measure is supported on the axis with density at most
$1/a$ by Corollary~\ref{u:rough}. Since the finitely many limiting spheres have
zero mass, this would contradict the bound on uncovered volume.

We retain only the balls contained in $U_j$. Any discarded ball containing a point
of $U_j$ meets some earlier $5D_h$, so the point lies outside $5D_h$ at distance
at most $2\tau s\le2\tau\operatorname{rad}(D_h)$ from it. The same comparison of
axial densities bounds the additional loss by
\[
 \sum_h\sigma_i\big((5+3\tau)D_h\setminus5D_h\big)
 \le (C(n,a)\tau+o(1))\sum_h\operatorname{rad}(D_h)^{n-2}.
\]
Each earlier annulus enters this bound only once. Taking $\tau,\epsilon_1$
sufficiently small and then letting
$i\to\infty$ proves the coverage estimate. Disjointness and \eqref{u:145.2} give
the final bound on the sum of the powers of the radii.
\end{proof}

We now count the branches over each horizontal parameter. For the disjoint balls of
Lemma~\ref{u:disjoint} and a fixed $0<\xi<1/2$, set
\[
 G_j=G_{p_j}(r_j),\qquad t_j=\Vrat_{r_j}(p_j),\qquad
 m_j=1-t_j,\qquad
 P_j=u(p_j)+G_j^{1/2}B^{n-2}_{(1-\xi)r_j}(0).
\]
Since the ellipsoids are defined by averages, the map need not attain a given
horizontal parameter on the corresponding ball.

\begin{lemma}\label{u:label}
With the preceding parameters fixed,
\begin{equation}\label{u:147.1}
 \sup_{z\in\R^{n-2}}\sum_{j:\ z\in P_j}m_j\le1-a+o(1).
\end{equation}
\end{lemma}

\begin{proof}
We begin with a fixed number $N$ of ellipsoids containing a common horizontal parameter. After passing to
a subsequence we have $t_j\to\bar t_j$ for each $j$. By volume comparison the
deficit forces the centers to approach the original axis. Their pairwise distances
$L=d(p_j,p_h)$ tend to zero because the limiting projection restricts to an
isometry on this axis. We claim that for $j\ne h$,
\begin{equation}\label{u:147.2}
 r_j+r_h=o(L).
\end{equation}
If this fails, we may assume $r_j\ge r_h$ and rescale by $r_j$ to obtain the cone
in \eqref{u:145.1}. When $r_h/r_j\to0$, volume comparison shows that $p_h$ has
limiting volume ratio at most $1-\beta$ at each fixed radius, so its limit lies on
the axis. When the ratio has a positive limit, cone convergence about the other
center gives the constant limiting volume ratio $\bar t_h<1$ at every radius. This
center is again axial and $G_h-G_j=o(1)$. In either case,
\[
 L=|G_j^{-1/2}(u(p_j)-u(p_h))|+o(r_j)
 \le(1-\xi)(r_j+r_h)+o(r_j).
\]
When $r_h/r_j\to0$, the uniform bounds on the matrices and their
inverses make the smaller ellipsoid's contribution $o(r_j)$.
This contradicts $L\ge r_j+r_h$ and proves \eqref{u:147.2}.

For a group $H$ of at least two centers, rescaling by its diameter $D_H$ gives, by
\eqref{u:147.2} and the splitting property at larger scales, a global product
$\R^{n-2}\times Y_H$. After normalization by a common Gram matrix, $u$ converges
to the horizontal projection. All the centers have the same limiting horizontal
coordinate because their ellipsoids meet and $r_j=o(D_H)$. We partition the
centers into groups $H_\ell$ according to their distinct transverse limit points
$y_\ell$. There are at least two groups, and each nonsingleton group has diameter
$o(D_H)$. Repeating the construction within these groups requires only finitely
many passages to subsequences.

Let $a_H$ be the asymptotic volume ratio of this product, with
$a_{\{j\}}=\bar t_j$ for a singleton. Lemma~\ref{u:sum} and the Bishop--Gromov
comparison theorem give
\[
 \sum_\ell(1-\theta_H(y_\ell))\le1-a_H,\qquad
 a_{H_\ell}\ge\theta_H(y_\ell).
\]
For the second inequality we compare, at a common center, a fixed large multiple
of the child scale with a fixed small multiple of the parent scale. For a
singleton the child scale is the ball radius. After taking the limit of the smooth
sequence, we let these multipliers tend to infinity and zero, respectively. At the
root, comparison with the original axis gives $a_H\ge a$. Induction from the
leaves now yields, at each nonsingleton node,
\[
 \sum_{j\in H}(1-\bar t_j)
 \le\sum_\ell(1-a_{H_\ell})
 \le\sum_\ell(1-\theta_H(y_\ell))\le1-a_H .
\]
At the root this proves the bound $1-a$, which also holds immediately for a
singleton.

For large $i$ we have $m_j\ge\beta/2$ uniformly. To bound the multiplicity, fix an
integer $N>2/\beta$. If an $N$-fold intersection persisted, we could choose $N$
ellipsoids in each such configuration and obtain $N\beta/2\le1-a$ by the argument
for fixed cardinality, a contradiction. Only finitely many multiplicities remain,
so any sequence violating the uniform bound \eqref{u:147.1} would have a
subsequence of fixed multiplicity, again contradicting that argument.
\end{proof}

We can now estimate the extremal function. The geometric parameters must remain
fixed while we pass to the limit in the covering estimates. We take the successive
limits in the order
\[
 i\to\infty\ \longrightarrow\ \xi\downarrow0\
 \longrightarrow\ \epsilon'\downarrow0\
 \longrightarrow\ \epsilon\downarrow0\
 \longrightarrow\ \omega\downarrow0\
 \longrightarrow\ \eta\downarrow0\
 \longrightarrow\ \delta\downarrow0 .
\]
In the first limit, $\beta$, the multiplicity bound and the lower
bound on the relative radii in the cover are all fixed.

\begin{theorem}\label{u:extreme}
For every $0<a<1$ the supremum \eqref{u:C} equals
\begin{equation}\label{u:148.1}
 C(a)=\frac{1+a}{2a}.
\end{equation}
\end{theorem}

\begin{proof}
Suppose that $K>0$ for some $a_0$ in \eqref{u:excess}. We choose a maximizing $a$
and a sequence realizing the supremum there. For $0<\delta<\min(a,1-a)/4$ set
\[
 d=\frac{a}{a+\delta},\qquad b=(1-\eta)(a+\delta),\qquad
 0<\eta<\min(1/4,1-d).
\]
With $\omega,\epsilon,\epsilon',\xi$ fixed as above, we integrate $d\le J+(d-J)^+$
on $B_1$ against $\sigma_i$. The weighted term tends to $\omega_{n-2}(1-a)$ by
Theorem~\ref{u:angle}. Outside the exceptional sets and the selected balls, the
loss is at most $\omega$ per unit mass. Since the loss is nonnegative, we may
integrate over each selected ball in full. Using \eqref{u:145.2} and
\eqref{u:146.1} and writing $e=C(n,a)(\omega+\epsilon+\epsilon')$, we obtain
\begin{equation}\label{u:148.2}
 \begin{aligned}
 d(1-a)C(a)
 &\le1-a+e+\limsup_i d\sum_j r_j^{n-2} f_K(m_j)\\
 &\le1-a+e+\frac{(1-\xi)^{2-n}}{\omega_{n-2}}
 \limsup_i\int_{\R^{n-2}}\sum_{j:\ z\in P_j} f_K(m_j)\,\dd z .
 \end{aligned}
\end{equation}
For the second inequality we used
$|P_j|=(d+o(1))\omega_{n-2}(1-\xi)^{n-2} r_j^{n-2}$ and the fact that all $P_j$
lie in $B_{1+o(1)}^{n-2}$. With the parameters fixed, the bound on the sum of the
powers of the radii absorbs all uniform $o(1)$ errors.

By Lemma~\ref{u:label} each limiting deficit over a common horizontal parameter
satisfies $0\le m\le1-b$, and the sum is at most $1-a$. The function $f_K$ is
increasing and convex on $[0,1)$ with $f_K(0)=0$. Given two positive deficits
below their upper bound, transfer mass from the
smaller to the larger until the smaller vanishes or the larger reaches the bound. By
convexity, this operation cannot decrease the sum of the function values. Since
$0<b-a<1-b$, we obtain
\[
 \sum f_K(m)\le f_K(1-b)+f_K(b-a)
 \le f_0(1-b)+f_0(b-a)+K(1-a)/b^2 .
\]
Bounded multiplicity makes this estimate uniform up to $o(1)$ in \eqref{u:148.2}.
Taking the successive limits through $\eta\downarrow0$ and multiplying by
$b_*=a+\delta$, we find
\[
 \begin{aligned}
 \frac{1-a^2}{2}+\frac{K(1-a)}a
 &\le b_*\big(1-a+f_0(1-b_*)+f_0(\delta)\big)
                              +\frac{K(1-a)}{b_*}\\
 &=\frac{1-a^2}{2}+\frac{\delta^2}2+
       \frac{b_*\delta^2}{2(1-\delta)}+\frac{K(1-a)}{b_*}.
 \end{aligned}
\]
After canceling the common term, we use $a^{-1}-b_*^{-1}=\delta/(ab_*)$ and divide
by $\delta>0$ to obtain
\[
 \frac{K(1-a)}{a(a+\delta)}
 \le\frac{\delta}{2}\left(1+\frac{a+\delta}{1-\delta}\right).
\]
Letting $\delta\downarrow0$ would imply $K(1-a)/a^2\le0$, a contradiction. Hence
$K=0$ for every $a_0$, which proves \eqref{u:148.1}.
\end{proof}

\begin{theorem}\label{u:interval}
For every limiting scalar curvature measure in Theorem~\ref{u:decomp} and
$\HH^{n-2}$-almost every $x\in\mathcal S_*$,
\begin{equation}\label{u:148.3}
 4\pi(1-a)\le c_\mu(x)\le2\pi(a^{-1}-a),\qquad a=\Theta(x).
\end{equation}
For each fixed $a\in(0,1)$ every value in this interval occurs
on the same compact limit in the family of Theorem~\ref{thm:main}.
\end{theorem}

\begin{proof}
Applying Theorem~\ref{u:extreme} to the diagonal cone sequence of
Corollary~\ref{u:rough} gives the upper bound $4\pi(1-a)C(a)=2\pi(a^{-1}-a)$ in
the original scalar normalization. The lower bound follows from \eqref{u:143.2},
and the construction in \eqref{eq:target}, extended by taking products with flat
tori, realizes the entire interval. In particular,
\[
 0\le c_\mu-4\pi(1-\Theta)\le
                2\pi\frac{(1-\Theta)^2}{\Theta}.
\]
The coefficient is optimal. Prescribing the density on an arbitrary fixed limit
remains an open problem.
\end{proof}

\section{Mixed tangent cones and nonsplitting balls}\label{mt:section}

\subsection{Curvature concentration on polar rays}\label{mt:tangents}\label{mt:blowup}
Proposition~\ref{prop:mixed} gives zero scalar curvature mass to points with nonunique
tangent cones. At the points of $E$ in the three-dimensional example of
\cite[Sections~2--7]{HHL}, the distribution of mass in small balls
depends on the scale. We derive the common sequences of radii for
the metric cones of \cite[Proposition~4.2]{MT} from the explicit
link profiles and compute the curvature on the two polar rays
as well as on their complement.

\begin{proof}[Proof of Theorem~\ref{intro:MT}]
We take the finite-stage metrics $g_i$ of \cite[Proposition~4.1]{HHL}
with $\Ric_{g_i}\ge0$. The constants of the neck construction are
fixed first. We then choose the initial index $i_0$ large enough for
the slope matching below, using \cite[(2.4), (4.1)--(4.6)]{HHL}. We denote the small slope parameter by $b_i$ and reserve
$b$ for the limiting angle ratio. Thus
\[
\begin{gathered}
 b_i=i^{-2},\qquad J_i=128\log i,\qquad \varepsilon_i=e^{-J_i},
 \qquad m_i=\lceil e^{i^{16}}\rceil,\\
 T_{1,i}=C_0J_i/b_i,\qquad T_{2,i}=C_0J_i^2/b_i,\qquad
 T_i=T_{1,i}+T_{2,i}.
\end{gathered}
\]
Each row contains $m_i$ identical caps. Write $S_i$ for the scale of the row, $d_i$ for
the scaled coordinate spacing and $H_i$ for the inner neck scale denoted by $h_i$ in \cite[(4.5)]{HHL}. The
excision radius $t_i$ and the number $N_i$ of sites satisfy
\[
\begin{gathered}
 d_i=S_i/(16m_i),\qquad H_i=d_i e^{-2T_i},\qquad
 t_i=\varepsilon_iH_i,\qquad N_i=\prod_{k=i_0}^i m_k,\\
 S_{i+1}\asymp t_i e^{-T_{i+1}},\qquad
 \frac{N_{i+1}t_{i+1}}{N_it_i}\asymp\varepsilon_{i+1}e^{-3T_{i+1}}.
\end{gathered}
\]
The excision sphere has radius comparable to $t_i$, and the matching
sphere on the next reverse neck has radius comparable to $e^{T_{i+1}}$
before scaling. This gives the first comparison and hence the second.
For the slopes, write $p_i=1-2\varepsilon_i+2b_i$ and
\[
 \sigma_i=(1-\gamma_i)(1-2\varepsilon_i+b_i\varepsilon_i^2)
                -b_i(2-\varepsilon_i^2),\qquad
 \gamma_i=C_*\varepsilon_i[1+\log(32m_i/\varepsilon_i)] .
\]
Here $C_*$ is the fixed constant in \cite[(4.2)]{HHL}.
Starting with $a_{i_0}=1/4$, the matching condition is
$\sqrt{a_i}\,\sigma_i=\sqrt{a_{i-1}}\,p_{i-1}$ for $i>i_0$.
Since $\gamma_i=O(i^{-112})$, we have $0<2\log(p_{i-1}/\sigma_i)
\le C i^{-2}$ for large $i$. Taking $i_0$ so that this upper bound
sums to less than $\log 2$ gives $a_i\uparrow a\in(1/4,1/2)$,
as in \cite[(4.3)--(4.4)]{HHL}. At every $x\in E$ the round and split cones of
\cite[Proposition~6.1]{HHL} both have density $a$, so volume convergence identifies $a$
with $\Theta(x)$. Also $\dim_{\mathrm H}E=1$ by \cite[Proposition~7.1]{HHL}.

To estimate the distortion at step $j$, collapse each of the $N_j$
closed regions undergoing replacement to a separate point on either
side of the gluing, as in \cite[Lemma~5.1 and (5.1)--(5.2)]{HHL}.
The two quotient length metrics coincide because the exterior curve
lengths agree. After deleting loops, a chain approximating the quotient
distance visits each collapsed point at most once. Lifting it on either
side adds at most $Ct_j$ per visit by the intrinsic diameter bound
for one replacement. The correspondence therefore has distortion at most
$CN_jt_j$, summable by the ratio estimate.
Thus the diameters are bounded, and a fixed open set of positive volume in the outer cap
survives all replacements. Volume comparison gives a uniform lower bound on the unit ball
volumes.

We first compare the curvature measures in the common compact space $Z$, writing
$\nu_j=(\iota_j)_\#(R_{g_j}\,\dd V_{g_j})$. Bishop--Gromov comparison gives a
uniform positive lower bound for $r^{-3}|B_r(y)|$ when $0<r\le1$. Since dividing
lengths by $r$ multiplies the scalar curvature integral over the ball by $r^{-1}$,
Theorem~\ref{g:local} yields the first estimate below.
For the second estimate, the diameter bound and volume comparison give a
cover by a uniformly bounded number of unit balls. We obtain
\[
 \nu_j\big(B_r(\iota_j y)\big)\le Cr\qquad(0<r\le1),
 \qquad \sup_j\nu_j(Z)<\infty .
\]
By \cite[(5.2)]{HHL}, at a single site of generation $j$, the number of later replacements
at step $\ell$ is $N_\ell/N_j$. The intrinsic diameters of both the excised region and its
entire filling at any stage $k>j$ are therefore bounded by
\[
 Ct_j+C\sum_{\ell>j}(N_\ell/N_j)t_\ell\le C't_j.
\]
The ball estimate bounds the total mass of all affected regions by $CN_jt_j$ at either
stage.

On the remaining open set the identity correspondence preserves the local metric
and the scalar curvature measure. The gluing interfaces have zero volume. Let
$e_\ell$ bound the distance in $Z$ between paired points at stages $\ell$ and
$\ell+1$, with $\sum_\ell e_\ell<\infty$. For $\|f\|_\infty\le1$ and
$\operatorname{Lip}(f)\le1$, comparison along the correspondences on the unchanged
set gives, uniformly in $k>j$,
\[
 \left|\int_Z f\,\dd\nu_j-\int_Z f\,\dd\nu_k\right|
 \le C\sum_{\ell\ge j}e_\ell+CN_jt_j \longrightarrow0 .
\]
Since Lipschitz functions separate measures, the estimate and weak precompactness
imply convergence of the entire sequence to a measure supported on $\iota(X)$,
which we write as $\iota_\#\mu$. For $x\in X$ we choose points with
$\iota_j y_j\to\iota x$. Applying the open-set inequality for weak convergence to
balls of slightly larger radius and letting the enlargement tend to zero, we
obtain $\mu(B_r(x))\le Cr$. Each cylinder, consisting of points with a common
address through generation $j$,
has diameter at most $Ct_j$, so $\mu(E)\le CN_jt_j\to0$. All the blow-ups below are
taken with respect to this same measure $\mu$.

Let $Z_b$ denote the completion of the link with metric $h_b$ in
Theorem~\ref{intro:MT}, $o_b$ the cone vertex and $\mu_b$ the measure in
\eqref{intro:measure}. For each $b\in[a,1]$, we choose scales $\ell_i\downarrow0$ independent of
the address and prove that, simultaneously for all
$x\in E$,
\begin{equation}\label{mt:blowupformula}
 (X,\ell_i^{-1}d,x,\ell_i^{-1}\mu)
   \longrightarrow (C(Z_b),d_{C(Z_b)},o_b,\mu_b).
\end{equation}
Convergence here means pointed Gromov--Hausdorff convergence of the spaces and
weak convergence of the measures on bounded balls.

The full outgoing neck survives at each site by \cite[Proposition~3.1(1)]{HHL}, except for
the later replacement inside $t_i$. In coordinates $\xi=-\cos\vartheta$, $v=1-\xi^2$, the
metric there is
\[
 \dd\varrho^2+A_i(\varrho)^2h_i(\varrho),\qquad
 h_i=a_i(\mathcal P_i^{-1}\,\dd\xi^2+\mathcal P_i\,\dd\varphi^2).
\]
For $w\in[\varepsilon_i^2,1]$ put
$\mathcal P_{w,i}=a_i v+(1-a_i)vw/(w+v)$.
Evaluating the logarithmic average in \cite[(2.1)--(2.2)]{HHL},
as in \cite[(4.6)]{MT}, gives
\[
\begin{aligned}
 \mathcal P_i^-&=v,\qquad
 \mathcal P_i^+=a_i v+(1-a_i)\frac{v\varepsilon_i^2}{\varepsilon_i^2+v},\\
 \mathcal P_{\diamond,i}&=\frac v2+\frac1{4J_i}
    \int_{\varepsilon_i^2}^1\mathcal P_{w,i}\,\frac{\dd w}{w}\\
 &=\frac{1+a_i}{2}v+
 \frac{(1-a_i)v}{4J_i}\log\frac{1+v}{\varepsilon_i^2+v}.
\end{aligned}
\]
On closed bands away from the poles the quotients of $\mathcal P_i^-,\mathcal
P_{\diamond,i},\mathcal P_i^+$ by $v$ converge in $C^2_\xi$ to $1,b_*=(1+a)/2,a$,
respectively. With $u=\log(\varrho/H_i)$, the two intervals in the proof of
\cite[Lemma~2.1]{HHL} have profiles
\[
\begin{aligned}
 \mathcal P_i&=\mathcal P_i^-+\chi(u/T_{1,i})^2
       (\mathcal P_{\diamond,i}-\mathcal P_i^-)
       &&(0\le u\le T_{1,i}),\\
 \mathcal P_i&=\mathcal P_i^++\beta_i(u)
       (\mathcal P_{\diamond,i}-\mathcal P_i^+)
       &&(T_{1,i}\le u\le T_i),\\
 \beta_i(u)&=\exp\bigl(-2J_i\zeta((u-T_{1,i})/T_{2,i})\bigr).
\end{aligned}
\]
Both cutoffs are nondecreasing from zero to one and constant near
the endpoints. On each closed band, $\mathcal P_i/v$ differs from
$1-(1-b_*)\chi^2$ on the first interval and from
$a+(b_*-a)\beta_i$ on the second by $o(1)$ uniformly in $u$. For fixed $b$, we therefore set $\ell_i=H_i e^{u_i}$ with
\[
\begin{array}{ll}
 b=1       & u_i=0,\\
 b_*<b<1   & \chi(u_i/T_{1,i})^2=(1-b)/(1-b_*),\\
 b=b_*     & u_i=T_{1,i},\\
 a<b<b_*   & \beta_i(u_i)=(b-a)/(b_*-a),\\
 b=a       & u_i=T_{1,i}+\tau T_{2,i},\quad \zeta(\tau)=1/2 .
\end{array}
\]
At $b=1$ the scale is the initial radius of the forward neck.
For $a<b<b_*$ the prescribed value lies between $\varepsilon_i^2$ and $1$ for large $i$.
For $b=a$ the coefficient is $\varepsilon_i$. This last choice realizes the split endpoint
within the neck, so the same curvature formula applies there. All choices are independent
of the address and satisfy
\[
 t_i/\ell_i\le\varepsilon_i\to0,\qquad
 H_i\le\ell_i\le H_i e^{T_i}=d_i e^{-T_i}\to0.
\]
The matching relation gives $H_{i+1}e^{T_{i+1}}=o(H_i)$. For $b<1$ we have
$u_i,T_i-u_i\to\infty$ by the constant end intervals of the cutoffs. For $b=1$ the inner
round collar extends from $t_i$ at least to $H_i e^{T_{1,i}/8}$ by \cite[proof of
Lemma~2.1]{HHL}. Thus for fixed $0<\eta<L$ the annulus $\eta\ell_i\le\varrho\le L\ell_i$
eventually has an open neighborhood left untouched by every later gluing. Its compact
subsets have positive distance from the replaced regions. Testing in this neighborhood and
first taking the limit in the number of gluings identifies $\mu$ there with the scalar
curvature measure at stage $i$.

Put $s=\varrho/\ell_i$, $W_i(s)=A_i(\ell_i s)/\ell_i$ and $U_i=\tfrac12
h_i^{-1}\partial_{\log s}h_i$, with the link quantities evaluated at $\ell_i s$. On
$\eta\le s\le L$ we have
\begin{equation}\label{mt:profile}
 W_i\to s,\qquad W_i'\to1,\qquad sW_i''\to0,\qquad
 \sup |U_i|\to0,\qquad
 \mathcal P_i\to b(1-\xi^2).
\end{equation}
The last convergence is in $C^2_\xi$ on each closed band away from the poles, uniformly in
$s$. The coefficients change by at most $C|\log s|(T_{1,i}^{-1}+J_i/T_{2,i})$
between $u_i$ and $u_i+\log s$, even for the moving choice of $u_i$ in the second
interval. Since $\mathcal P_i\ge a_i v$ and the profile differences are $O(v)$, the same
speed bound gives $\sup|U_i|=o(1)$ on the whole link. By the proof of \cite[Lemma~2.1,
pp.~5--6]{HHL}, $A_i'$ starts on the inner collar at $1-2\varepsilon_i+2b_i$, has
$u$-derivative $O(b_i/T_{1,i})$ on the first interval and equals
$1-2\varepsilon_i+b_i\beta_i$ on the second. Hence $|sW_i''|\le
Cb_i(T_{1,i}^{-1}+J_i/T_{2,i})$. Integrating from the cap of radius $\varepsilon_i^2 H_i$
gives
\[
 |A_i(\varrho)/\varrho-1|\le C(b_i+\varepsilon_i+\varepsilon_i^2H_i/\varrho).
\]

These bounds imply metric convergence for every $b$. The links at $s=1$ converge to $Z_b$
since the limiting profile $bv$ gives $h_b$ and each polar cap of angular radius $\kappa$
has intrinsic diameter at most $2\kappa$ by meridian travel through the pole. Collapsing
the two caps separately changes distances by at most $4\kappa$ since a path without loops
visits each collapsed point at most once. On the intervening band use \eqref{mt:profile},
then send $\kappa\downarrow0$. The bound on $U_i$ compares all links on the annulus to the
one at $s=1$ within factors $1+o(1)$, enlarging the annulus to contain $1$ if necessary.
The cone cosine law gives convergence for the corresponding cones.

For the ambient distances, fix $R\ge1$, take $0<\eta<1$ and use
the comparison up to $L=4R$. Inside $s=\eta$ the marked point lies
in a region of diameter at most $2\eta+Ct_i/\ell_i$ by radial travel
and the bound for the descendants of one site. A path from the marked
point to a sphere $s$ in the neck has length at least $s-t_i/\ell_i$.
Consequently a minimizing segment with endpoints in the $R$-ball
cannot reach $s=4R$, since every point on the segment is within $3R$
of the marked point. The same restriction holds in the model cone.
Collapsing the inner region on each side thus introduces an error of
$O(\eta+t_i/\ell_i)$ in the comparison of distances. Points just outside
a ball may be moved to its boundary along minimizing segments with
error at most their radial excess. First letting $i\to\infty$ and
then $\eta\downarrow0$ proves pointed convergence uniformly in the address.

The links vary continuously with $b$ by direct comparison of $h_b$.
Their diameter is $\pi\sqrt{a/b}$, attained by the poles, since the
two routes through the respective poles have total length
$2\pi\sqrt{a/b}$. The cone cosine law recovers the link distances
from the unit sphere about the vertex. Thus distinct parameters
give distinct pointed cones.

The area element $\dd A_i=a_i\,\dd\xi\,\dd\varphi$ is independent of $s$, so
$\tr U_i=0$. Taking the traces of the radial and tangential Ricci identities for
$\dd s^2+W_i^2h_i$ and using the linear scaling of the scalar curvature integral
with length in dimension three, we obtain
\begin{equation}\label{mt:annular}
 \ell_i^{-1}\,\dd\mu=
 \left(2K_i-2(W_i')^2-4W_iW_i''
        -\frac{W_i^2}{s^2}\tr(U_i^2)\right)\,\dd A_i\,\dd s ,
 \qquad K_i=-\frac{\partial_{\xi\xi}\mathcal P_i}{2a_i}.
\end{equation}
By \eqref{mt:profile} we have $K_i\to b/a$ away from the poles. Each link is a
smooth two-sphere with $K_i\ge0$ and total curvature $4\pi$ by Gauss--Bonnet. The
limiting curvature away from the poles has mass $4\pi b$. By reflection
symmetry, the two poles $N,S$ carry equal shares of the remaining mass. It follows that
\[
 K_i\,\dd A_i\rightharpoonup
   (b/a)\,\dd A_{h_b}+2\pi(1-b)(\delta_N+\delta_S).
\]
Replacing a continuous test function on each cap by its value at the pole
changes the integral by at most $4\pi$ times the modulus of continuity evaluated
at the cap diameter. Thus the convergence is uniform in $s$ on the annulus.
Substituting in \eqref{mt:annular}
and using $\dd\HH^3=s^2\,\dd A_{h_b}\,\dd s$ proves \eqref{intro:measure} there.

To extend the convergence to a neighborhood of the vertex, we use the bound
$\ell_i^{-1}\mu(B_{2\eta\ell_i}(x))\le C\eta$. Letting $\eta\downarrow0$ proves
\eqref{mt:blowupformula} and rules out an atom at the vertex. In the ball of radius $t$ centered at the vertex, the absolutely continuous
part and the part supported on the two rays have masses $8\pi(b-a)t$ and $8\pi(1-b)t$,
respectively.
\end{proof}

\begin{corollary}\label{mt:tube}
Let $E_h=\{x:d(x,E)<h\}$. With the original parameters
$m_i=\lceil\exp(i^{16})\rceil$, $J_i=128\log i$ and $T_i=C_0i^2(J_i+J_i^2)$ of
\cite[(2.4), (4.1)]{HHL} and a fixed initial scale, we have
\[
 \lim_{h\downarrow0}
 \frac{\log(1/\mu(E_h))}
 {(\log(1/h))^{3/17}(\log\log(1/h))^2}
 = C_0\,128^2\,17^{3/17-2}.
\]
\end{corollary}
\begin{proof}
The $N_i=\prod_{j=i_0}^i m_j$ address cylinders of generation $i$ have diameter at most
$Ct_i$ and mutual separation at least $cH_i e^{2T_i}$ since at their first distinct generation $k\le i$ any connecting curve crosses a preserved annulus of width at least $cd_k\ge cd_i$ by \cite[Proposition~3.1(1) and Section~5]{HHL}. Choosing one point in each
cylinder gives disjoint $H_i$-balls contained in $E_{H_i}$. For $b=1$ the integral
in \eqref{mt:annular} over $1/4\le s\le1/2$ has a positive limit uniformly in the
address, so each ball has mass at least $cH_i$. Since the concentric $2H_i$-balls
cover $E_{H_i}$, the ball bound yields the matching upper estimate, and we obtain
$\mu(E_{H_i})\asymp N_iH_i$.

The matching relation $H_{i+1}\asymp H_i\exp(-J_i-3T_{i+1})/(16m_{i+1})$ from \cite[(4.5)--(4.6)]{HHL} gives
\[
 \log\frac1{N_iH_i}=3\sum_{j=i_0}^i T_j+O(i\log i)
   \sim C_0\,128^2 i^3(\log i)^2,\qquad
 \log(1/H_i)\sim i^{17}/17 .
\]
The ratio of successive terms tends to one in both asymptotics, so monotonicity on
each interval $H_{i+1}\le h\le H_i$ gives the asserted limit.
\end{proof}

\subsection{Mass decay on unions of nonsplitting balls}\label{mt:balls}
We next estimate the curvature mass of unions of balls on which splitting fails at
a comparable scale. Let $X$ be a smooth complete manifold with $\Ric\ge-\Lambda g$ or a noncollapsed
Ricci limit with this common lower bound, where $n\ge3$ and $m=\HH^n$. For a
limit curvature measure we use the lower bound of the sequence producing it. We denote by $d_{n-2}(y,s)$ the infimum of the pointed
Gromov--Hausdorff distances from $(\overline B_s(y),s^{-1}d,y)$ to closed unit
balls in $\R^{n-2}\times W$ centered at $(0,w)$, where $(W,w)$ ranges over all
proper pointed length spaces.

Fix $v_*,\sigma,\delta>0$ and a reference ball $B_\rho(o)$. The constants
$C,c_*,c_0$ depend only on $n,v_*,\sigma,\delta$. We take $c_*,c_0$
sufficiently small, with $c_*\le1$ and $c_0\le1/10$. We consider the balls $B_r(z)$ with
$z\in B_\rho(o)$ and $0<r\le c_0\rho$ for which, with a common $\nu\ge0$,
\begin{equation}\label{mt:window}
\begin{gathered}
 m(B_\rho(z))\ge v_*\rho^n,\qquad \Vrat_{r/10}(z)\le1-\sigma,\\
 \Vrat_{r/10}(z)-\Vrat_{16\rho}(z)\le\nu,\qquad
 \nu+\Lambda\rho^2\le c_* .
\end{gathered}
\end{equation}
In addition, we require $d_{n-2}(y,s)\ge\delta$ for some point and scale
satisfying $d(y,z)\le5r$ and $r/4\le s\le r$, allowing $y=z$ and $s=r$. By volume
comparison, a sufficient condition is obtained by replacing both
occurrences of $\Vrat_{r/10}(z)$ in \eqref{mt:window} by $\Theta(z)$. For $0<h\le
c_0\rho$ we denote by $U_h$ the
union of all balls satisfying these conditions with $r\le h$ and write
$L(r)=1+\log(\rho/r)$.

\paragraph{Two estimates for finite families}
We adapt the capacity argument of
\cite[Lemmas~3.8--3.9 and Proposition~3.10]{MT}. The key estimate
bounds the interaction energy of every subfamily by its total weight. For a nonempty finite disjoint
family as above write $Z$ for its centers, $r_z$ for its radii, and put
\[
 q=n-2,\qquad w_z=r_z^q,\qquad W(S)=\sum_{z\in S}w_z,\qquad
 h_+=\max_{z\in Z}r_z .
\]
For $R_0=c\rho$ with $c=c(n,v_*)>0$ fixed below, we claim
\[
\begin{aligned}
 P_*&:=\max_{\varnothing\ne S\subseteq Z}
  \frac{1}{W(S)}
  \sum_{\substack{z,z'\in S\\ z\ne z'}}w_z w_{z'}
      \big(R_0^{-q}+d(z,z')^{-q}\big)\le C,\\
 W(Z)&\le C\rho^q/L(h_+).
\end{aligned}
\]
The second bound is the packing estimate in \cite[(3.10)]{MT}.
For the first bound we prove the tree estimate of \cite[(3.16)]{MT}
and the reverse comparison below, choosing the frame by a weighted mean. In the smooth case we need only
\[
 d(z,z')\ge\max(r_z,r_{z'})\qquad(z\ne z').
\]
At first $P_*$ is merely finite. If $S$ lies in a ball of radius $2R$ and $r_z\le R$ on
$S$, then
\[
 W(S)^2/R^q\le (1+4^qP_*)W(S)
\]
by separating the diagonal and using $d(z,z')\le4R$ off the diagonal.

\paragraph{Harmonic functions on a common ball}
Assume $\Lambda\rho^2\le1$. Choose $0<c<1/640$ so small that $m(B_{640R_0}(z))<v_*\rho^n$
by volume comparison. For $R\le R_0$ put $s=8R$. Every $z\in Z$ has a point at distance
$40s$, and $m(B_s(z))\ge c_n v_*s^n$. For a fixed point $x_Q$ and centers in $B_{2R}(x_Q)$
set
\[
 \lambda_s=\Lambda s^2,\qquad
 A_z(R)=\Vrat_{16s}(z)-\Vrat_{32s}(z)+\lambda_s .
\]
Use $s$ as length unit, with $d_s=d/s$, $g_s=s^{-2}g$, $m_s=s^{-n}m$ and $U=B_1(x_Q)$ in
these units. Write $f_z=d_s(z,\cdot)^2/2$. Each $z$ admits a function $b_z$ on $B_{12}(z)$
with
\[
\begin{gathered}
 \Delta b_z=c_s:=n+C_n\lambda_s,\qquad |\nabla b_z|\le C
                   \quad\text{on } B_8(z),\\
 \int_{B_6(z)}\big(|\nabla b_z-\nabla f_z|^2+
                  |\nabla^2 b_z-g_s|^2\big)\,\dd m_s\le C A_z(R).
\end{gathered}
\]
For the linear dependence on $A_z(R)$, use the distributional Laplacian, including its
singular part. Laplacian comparison makes $\xi=c_s m_s-\Delta f_z$ nonnegative on
$B_{32}(z)$ with a common $C_n$. For $V(t)=m_s(B_t(z))$, testing radially gives
$\xi(B_t(z))=c_sV(t)-tV'(t)$ for almost every $t$. Thus
\[
\begin{aligned}
 \xi(B_{16}(z))&\le C\int_{16}^{32}t^{-n-1}\xi(B_t(z))\,\dd t\\
 &\le C\big(16^{-n}V(16)-32^{-n}V(32)+C_n'\lambda_s\big)
 \le C A_z(R).
\end{aligned}
\]
The last step uses monotonicity of the model volume divided by $t^n$. Solve the stated
equation with data $f_z$ on the boundary of a smooth domain $B_{12}(z)\Subset\Omega\Subset
B_{16}(z)$. For a point $p$ at distance $40$ from $z$, $24\le d_s(p,\cdot)\le56$ there.
Laplacian comparison makes $A(1-e^{-B d_s(p,\cdot)})$ a positive supersolution of $-\Delta
T=1$ for fixed large $B$ and then large $A$. The zero boundary torsion function $T$ and
$b_z$ are bounded by the maximum principle. The interior gradient bound follows by
applying the harmonic gradient estimate to $b_z-c_st^2/2$ plus a constant on a product
with an interval. With $w=f_z-b_z\ge0$, testing $-\Delta w=\xi$ by $T$ and $w$ gives
\[
 \int_\Omega (w+|\nabla w|^2)\,\dd m_s
       =\int_\Omega(T+w)\,\dd\xi\le C A_z(R).
\]
Approximate each test by smoothing the positive part of its excess over a small positive
level, with convergence both uniformly and in $W^{1,2}_0$. Put $F=|\nabla b_z|^2-2b_z$ and
choose a smooth profile $0\le\chi\le1$ so that the Lipschitz cutoff
$\phi=\chi(f_z)$ equals one on $B_6(z)$ and is supported in $B_8(z)$. Then
\[
\begin{aligned}
 \Delta\phi&=\psi(f_z)m_s-\chi'(f_z)\xi,\qquad
       \psi(t)=c_s\chi'(t)+2t\chi''(t),\\
 F&=|\nabla w|^2+2w-2\langle\nabla f_z,\nabla w\rangle,\\
 \tfrac12\Delta F&=|\nabla^2b_z-g_s|^2+c_s-n+\Ric(\nabla b_z,\nabla b_z).
\end{aligned}
\]
In $\int F\,\dd(\Delta\phi)$ integrate the cross term against $\psi(f_z)m_s$ by parts. It
becomes
\[
 2\int w\big(\psi(f_z)\,\dd(\Delta f_z)+2f_z\psi'(f_z)\,\dd m_s\big).
\]
Since $\Delta f_z=c_s m_s-\xi$ and $F$ is bounded on the support, all terms are
$O(A_z(R))$. Testing the Bochner identity for $F$ with $\phi$ now gives the Hessian
estimate.

Regard $V_z=\nabla b_z|_U$ as a vector in the Hilbert space with norm
$\|V\|^2=\fint_U|V|^2\,\dd m_s$. If $A_z(R),A_{z'}(R)\le a_0$ and $0<t<1/4$, then
\[
 \big|\|V_z-V_{z'}\|-d_s(z,z')\big|\le C(t+t^{-n/2}\sqrt{a_0}).
\]
Poincar\'e's inequality and the Hessian bound on $2U$ give a root mean
square oscillation of at most $C\sqrt{a_0}$ for $|\nabla(b_z-b_{z'})|$ on $U$. Restriction to $B_t(z)\subset U$ increases the bound by a factor of at
most $Ct^{-n/2}$. There the two distance gradients $\nabla f_z,\nabla f_{z'}$ have lengths
at most $t$ and within $t$ of $d_s(z,z')$, respectively. Applying the gradient error
bounds there proves the comparison.

Suppose $z_0,\ldots,z_q$ are chosen so that each $V_{z_i}$ for $i\ge1$ has distance at
least $\alpha>0$ from the affine span of its predecessors. The functions
$u_i=b_{z_i}-b_{z_0}$ are harmonic. For $H_{ij}=\langle\nabla u_i,\nabla u_j\rangle$, let
$G=\fint_U H\,\dd m_s$ and $F=H-G$. Gram--Schmidt gives $\det G\ge\alpha^{2q}$, hence
$G^{-1}$ is bounded in terms of $\alpha,n,v_*$ since $\tr G\le C$. The two metric terms in
$\nabla^2u_i$ cancel. By the gradient bounds and Poincar\'e,
\[
 \int_U(|F|^2+|\nabla F|^2)\,\dd m_s\le C\sum_{i=0}^q A_{z_i}(R).
\]
There are $K,\gamma,\epsilon_*>0$ depending only on $n,v_*,\alpha,\delta$, with
$K\epsilon_*<1/8$, such that every center $z\in B_{2R}(x_Q)\cap Z$ with
$\epsilon_z=r_z/s\le\epsilon_*$ satisfies
\[
 E_z=B_{K\epsilon_z}(z)\cap\{|F|\ge\gamma\}\subset B_{1/2}(x_Q),
 \qquad m_s(E_z)\ge\gamma\epsilon_z^n.
\]
Otherwise take failures with $K=k$, $\gamma=1/k$ and $\epsilon_*=1/(16k^2)$. After
dividing lengths by $\epsilon_z$ in the current units, the functions
$G^{-1/2}(u-u(z))/\epsilon_z$ are uniformly Lipschitz and harmonic on expanding balls. On
each fixed ball their Gram matrices converge in mean to $I$ since the rescaled exceptional
volume is at most $1/k$, the gradients are bounded and the balls are noncollapsed. The
rescaled Ricci lower bounds tend to zero. The harmonic projection argument in
Section~\ref{k:project} (strong interior gradient convergence and
\cite[Lemma~1.21]{ABSsplit}) therefore gives a pointed limit $\R^q\times W$. In these last
units the balls where splitting fails have centers within distance $5$ and radii in $[1/4,1]$. After a
subsequence their closed balls converge to a ball in that product, contrary to the gap
$\delta$.

\paragraph{A tree for an arbitrary subfamily}
Fix $\varnothing\ne S\subseteq Z$. Take $R_j=R_0B^{-j}$ with $B\ge4$ large. At each level
take a maximal $R_j$-separated net of $S$ extending the preceding net. For each representative at the new level, fix one nearest parent. Stop at $J$ with
$R_J<\min_{z\in S}r_z$, when separation ensures that the net is $S$. The last-level
descendants of a representative $x_Q$ form its cell $Q\subset B_{2R_j}(x_Q)$ by geometric
summation. Its children $Q'$ partition $Q$. Returning to the original units, for $T>1$
large take $c_0\le c/T$ and set
\[
 Q^a=\{z\in Q:r_z\le R_j/T\},\quad
 m_Q=W(Q^a),\quad D_Q=m_Q^2/R_j^q,\quad
 e_Q=m_Q-\sum_{Q'\prec Q}m_{Q'} .
\]
Here $\prec$ denotes immediate descent. All centers are active at level zero, none at
level $J$, and each leaves the active set just once. Thus $\sum_Q e_Q=W(S)$. Centers lost
at $Q$ have radii in $(R_j/(BT),R_j/T]$, so separation and doubling yield $e_Q\le
C_{B,T}R_j^q$. Consequently $D_Q\le C_{B,T}e_Q$ if $e_Q\ge m_Q/10$. Also set aside cells
with $D_Q\le\frac12\sum_{Q'\prec Q}D_{Q'}$. In each remaining cell
\[
 e_Q<m_Q/10,\qquad \sum_{Q'\prec Q}m_{Q'}^2<2m_Q^2/B^q .
\]
We prove for these cells that
\[
 D_Q\le C(1+P_*)\sum_{z\in Q^a}w_z A_z(R_j).
\]
Write $R=R_j$, $s=8R$ and $\bar A=m_Q^{-1}\sum_{z\in Q^a}w_z A_z(R)$. If $4\bar A>a_0$,
the claimed bound follows from the estimate on $W(Q^a)^2/R^q$. Otherwise discard centers
with $A_z(R)>4\bar A$ and those leaving at this step. The discarded mass is at most
$m_Q/4+e_Q$. The first class has weight at most $m_Q/4$
by Markov's inequality if $\bar A>0$ and is empty if $\bar A=0$.

We claim that the retained centers give $q+1$ vectors as above with $\alpha=B^{-1}$.
We first take $t$ small and then $a_0$ small so the error in the Hilbert distance comparison
is at most $B^{-1}$. In the bounded ball containing the vectors, the $B^{-1}$-neighborhood
of an affine $k$-plane is covered by $CB^k$ balls of radius $C/B$, by covering its
orthogonal projection. The retained centers corresponding to any one ball have diameter
$O(s/B)$ in the original metric. They meet boundedly many children since the child
representatives are $R/B$-separated and within $2R/B$ of the respective centers. These
constants are independent of $B,T$. For $k<q$, Cauchy--Schwarz and the preceding sum of
squares bound the retained mass in the neighborhood by
\[
 (CB^k)^{1/2}\Big(\sum_{Q'\prec Q}m_{Q'}^2\Big)^{1/2}
 \le m_Q\sqrt{2C/B}<m_Q/4
\]
for $B$ sufficiently large. Thus after the first choice we can always choose the next
vector outside the neighborhood of the preceding affine span until we have the required
frame. In particular $\sum_{i=0}^q A_{z_i}(R)\le4(q+1)\bar A$.

\paragraph{From the Gram matrix to the cell energy}
Choose $T$ with $1/(8T)\le\epsilon_*$. For this frame take the sets $E_z$ for all $z\in
Q^a$, including discarded centers, and put
\[
 \omega=\sum_{z\in Q^a}\frac{w_z}{s^q}\,
            \frac{m_s\restr E_z}{m_s(E_z)},\qquad
 M=\omega(U)=m_Q/s^q.
\]
Even with overlap and arbitrary radius ratios we have
\[
 \iint (1+d_s(x,y)^{-q})\,\dd\omega(x)\dd\omega(y)\le C(1+P_*)M .
\]
Indeed, $M^2\le C(1+P_*)M$ by the estimate for $W(Q^a)$. For $z,z'$ put
$a=\max(\epsilon_z,\epsilon_{z'})$, say $a=\epsilon_z$. If $d_s(z,z')>4Ka$ the two sets
are separated by at least half that distance. Otherwise for any $y\in E_{z'}$ we have
$E_z\subset B_{6Ka}(y)$ and
\[
 \frac{1}{m_s(E_z)}\int_{E_z} d_s(x,y)^{-q}\,\dd m_s(x)
 \le C a^{-n}\sum_{\ell\ge0}(2^{-\ell}a)^{n-q}\le C a^{-q}
\]
by volume comparison. Hence the diagonal terms contribute at most
$C\sum_z\epsilon_z^q=CM$. For distinct centers the double average is at most $C
d_s(z,z')^{-q}$, so their total contribution is bounded by $Cs^{-q}P_*m_Q$ by the
definition of $P_*$ applied to $Q^a$.

For $x\in B_{1/2}(x_Q)$ telescope the averages of $F$ on balls centered at $x$ of radii
$2^{-\ell}/8$, $\ell\ge0$. By the $L^1$ Poincar\'e inequality each difference at radius
$t$ is bounded by $Ct^{1-n}\int_{B_{2t}(x)}|\nabla F|\,\dd m_s$. Summing gives
\[
 |F(x)|\le C\int_U\big(|F(y)|+d_s(x,y)^{1-n}|\nabla F(y)|\big)\,\dd m_s(y).
\]
For distinct poles $x,x'$ at distance $D$ in these units, the integral over $U$ of the
product of the two singular kernels is at most $CD^{2-n}$. On either $D/2$-ball one kernel
integrates to at most $CD$ and the other is bounded by $CD^{1-n}$. On the remainder dyadic
shells about the nearer pole contribute at most $C(2^\ell D)^{2-n}$ for $\ell\ge-1$. Since
$\omega\ll m_s$ the diagonal is null. Hence Fubini and Cauchy--Schwarz give
\[
\begin{aligned}
 \gamma^2 M^2&\le\left(\int |F|\,\dd\omega\right)^2\\
 &\le C\|F\|_{W^{1,2}(U)}^2
      \iint(1+d_s(x,y)^{-q})\,\dd\omega(x)\dd\omega(y)
 \le C\bar A(1+P_*)M.
\end{aligned}
\]
Dividing by $M>0$ and multiplying by $m_Q$ proves the asserted cell bound since $s=8R$.

\paragraph{Summation and reverse estimate}
Put $\mathcal D(S)=\sum_{j,Q}D_Q$. The first two classes of cells contribute at most
$CW(S)+\mathcal D(S)/2$ since each child has a unique parent. Each active center belongs
to one cell per level. Its intervals $[128R_j,256R_j]$ are disjoint and contained in
$[r_z/10,16\rho]$, so by \eqref{mt:window}
\[
 \sum_{j:\,r_z\le R_j/T} A_z(R_j)
 \le \nu+64\Lambda\sum_{j\ge0}R_j^2\le \nu+C\Lambda\rho^2.
\]
Summing the cell bound and absorbing $\mathcal D(S)/2$ gives
\[
 \mathcal D(S)\le CW(S)\big[1+(1+P_*)(\nu+\Lambda\rho^2)\big].
\]
Conversely, for any two distinct centers of $S$ with $D=d(z,z')\le R_0/(2T)$, choose the
unique $j$ with $R_{j+1}<2TD\le R_j$. Such a level exists since
$D\ge\max(r_z,r_{z'})>R_J$. Both centers are active, $D^{-q}\le(2BT)^q R_j^{-q}$, and the
representatives of their cells are within $5R_j$ of one another. Each representative has
boundedly many such neighbors by separation and doubling. Grouping the pairs at this level
by their cells, including pairs in a common cell, and using $2m_Qm_{Q'}\le m_Q^2+m_{Q'}^2$
bounds their weighted interaction by $C\sum_QD_Q$. All other pairs have $D^{-q}\le(2T)^q
R_0^{-q}$. Together with the constant kernel their contribution is at most
\[
 C R_0^{-q}W(S)^2\le C'\sum_{Q\in\mathcal Q_0}D_Q,
\]
where $\mathcal Q_0$ is the bounded collection of initial cells and all centers start
active. Thus the numerator defining $P_*$ for $S$ is at most
$C\mathcal D(S)$. Taking a maximizing $S$ and dividing by $W(S)>0$ gives
\[
 P_*\le C_1+C_2(\nu+\Lambda\rho^2)(1+P_*).
\]
For the packing step let $\epsilon$ be the constant in Lemma~\ref{u:packing} after
rescaling by $\rho^{-1}$ with Ricci lower bound $-1$ and $\beta=\sigma$ (the nonempty case
has $\sigma<1$). The required lower bound at $o$ follows from $B_\rho(z)\subset
B_{2\rho}(o)$ and comparison. The order of choices is
\[
\begin{gathered}
 (n,v_*,\sigma,\delta)\ \longrightarrow\
 (c,\epsilon,B,\alpha=B^{-1})\ \longrightarrow\
 (t,a_0,K,\gamma,\epsilon_*)\\
 \longrightarrow\ T\ge\max\{2,1/(8\epsilon_*),1/\epsilon\}
 \ \longrightarrow\ (c_0\le c/T,C_1,C_2)
 \\ \longrightarrow\ (c_*\le1,\ C_2c_*<1/2).
\end{gathered}
\]
No choice depends on $S,J$ or the smallest radius. Thus $P_*\le2C_1+1$ and $\mathcal
D(S)\le CW(S)$ for all $S$.

Take $S=Z$. At each level with $R_j\ge Th_+$ all centers are active. The balls of radius
$R_j/3$ about the representatives are disjoint, and $r_z/10\le\epsilon R_j/3$ at each
representative $z$. Monotonicity gives the required volume deficit there. In applying
Lemma~\ref{u:packing}, increase the rescaled model parameter $\Lambda\rho^2\le1$ to $1$,
which can only decrease the volume ratios. Thus the number of cells is at most
$C(\rho/R_j)^q$. By Cauchy--Schwarz
\[
 \sum_QD_Q\ge c'W(Z)^2/\rho^q .
\]
There are $1+\lfloor\log_B(R_0/(Th_+))\rfloor\ge c''L(h_+)$ such levels since $R_0=c\rho$
and $Th_+\le R_0$. Summing and using $\mathcal D(Z)\le CW(Z)$ proves the packing bound.

\paragraph{Passage to a Ricci limit}
We use the smooth constants for
$v_*/2,\sigma/2,\delta/2$, retaining the corresponding $c$ in $R_0=c\rho$ and $c_0$,
and halving the defect threshold. Fix the
finite family in the limit, including the associated pairs $(y_z,s_z)$ where splitting fails. Approximate $o,z,y_z$
simultaneously and keep $\rho,r_z,s_z$ fixed. If necessary move the point approximating $y_z$ by $o(1)$ toward its associated center along a minimizing segment to restore the
bound $5r_z$. The pointed closed balls at the fixed positive radii $s_z$ converge, so
the distance to the comparison family is eventually at least $\delta/2$. Volume
convergence at $\rho,r_z/10,16\rho$ gives the required lower bound, the density gap and a
common volume drop at most $\nu+o(1)$. For large indices the error is smaller than half the original defect threshold.

Disjointness in the geodesic limit gives $d(z,z')\ge r_z+r_{z'}$. The excess over
$\max(r_z,r_{z'})$ is at least $\min(r_z,r_{z'})>0$, so all approximating pairs eventually
satisfy the smooth separation condition. This is the only separation used for the original
balls. Each subfamily sum converges, and there are only finitely many of them. Both
estimates therefore pass to the limit, with constants independent of the configuration.

\begin{theorem}\label{mt:union}
Let $\lambda$ be a signed Radon measure and let
$\Phi\colon[1,\infty)\to[1,\infty)$ be nondecreasing with
$\int_1^\infty\Phi(t)t^{-2}\,\dd t<\infty$. If $|\lambda|(B_{5r}(z))\le A
r^{n-2}\Phi(L(r))$ for every such ball, then
\begin{equation}\label{mt:tail}
 |\lambda|(U_h)\le C A\rho^{n-2}
                 \int_{L(h)}^\infty\frac{\Phi(t)}{t^2}\,\dd t .
\end{equation}
In particular, for $\lambda=R\,\dd V$ or a limit measure as in Proposition~\ref{prop:mixed},
\begin{equation}\label{mt:scalar}
 |\lambda|(U_h)\le\frac{C\rho^{n-2}}{1+\log(\rho/h)}.
\end{equation}
\end{theorem}

\begin{proof}
The $5r$-covering lemma gives an at most countable disjoint subfamily $B_{r_i}(z_i)$ whose
concentric $5$-dilates cover $U_h$. Apply the finite packing estimate just proved
to each nonempty finite subfamily with $r_i\le b\le
h$. Its maximum radius satisfies $h_+\le b$, so $L(h_+)\ge L(b)$. An increasing limit
gives
\begin{equation}\label{mt:packing}
 \sum_{r_i\le b}r_i^{n-2}\le C\rho^{n-2}/L(b).
\end{equation}
With $T=L(h)$, we group the radii by $2^jT\le L(r_i)<2^{j+1}T$ and apply
\eqref{mt:packing} with $L(b)=2^jT$ to obtain
\[
\begin{aligned}
 |\lambda|(U_h)
 &\le CA\rho^{n-2}\sum_{j\ge0}\frac{\Phi(2^{j+1}T)}{2^jT}\\
 &\le 4CA\rho^{n-2}\int_{2T}^\infty\frac{\Phi(t)}{t^2}\,\dd t
 \le 4CA\rho^{n-2}\int_T^\infty\frac{\Phi(t)}{t^2}\,\dd t .
\end{aligned}
\]
Monotonicity bounds each summand by four times the integral over
$[2^{j+1}T,2^{j+2}T]$. The last inequality uses $\Phi\ge0$.

For scalar curvature measures, \eqref{mt:window} and volume comparison give
$m(B_t(z))\ge c_n v_*t^n$ for $0<t\le\rho$. At all these scales
$\Lambda t^2\le\Lambda\rho^2\le c_*\le1$ by \eqref{mt:window}.
In the smooth case we therefore apply Theorem~\ref{g:local} with $t$
as length unit, lower bound parameter $1$ and volume bound $c_n v_*$.
Together with $R^-\le n\Lambda$ this gives
$|\lambda|(B_t(z))\le C(n,v_*)t^{n-2}$. The same estimate holds in the limit by
halving $v_*$ on the approximating sequence and using lower semicontinuity of
total variation as in the proof of Proposition~\ref{prop:mixed}. Taking $t=5r$ and
$\Phi=1$ now proves \eqref{mt:scalar}. By Theorem~\ref{k:sharp} one can take
$C_n/v_*$ as the ball growth constant.
\end{proof}

For $\Phi(t)=t^\alpha$, $0\le\alpha<1$, the right-hand side of \eqref{mt:tail} is
$CA\rho^{n-2} L(h)^{\alpha-1}/(1-\alpha)$. The bound in \eqref{mt:scalar}
applies directly to the union $U_h$. To extend it to the full $h$-neighborhood
of a set of points with mixed tangent cones, one must show that $U_h$ covers
the neighborhood or estimate the mass of the uncovered part separately.

\subsection{Curvature integrals on unions of balls}\label{mt:joint}
In the smooth case we combine the superlevel set estimate on a single ball with
\eqref{mt:packing} to bound the integral outside a set of small volume. The
argument uses the volume lower bound only in the capacity estimate at the
reference scale and is independent of Theorem~\ref{g:local}.

\begin{theorem}\label{mt:jointthm}
On a smooth manifold, for each $0<\eta<1$ there is a measurable $F\subset U_h$ with
\begin{equation}\label{mt:jointineq}
 |F|\le\eta|U_h|,\qquad
 \int_{U_h\setminus F}(R+n\Lambda)\,\dd V
 \le \frac{C(n,v_*,\sigma,\delta,\eta)\rho^{n-2}}{1+\log(\rho/h)} .
\end{equation}
By Theorem~\ref{yg:q} we may take the constant in the numerator to be
$C(n,v_*,\sigma,\delta,q)\eta^{1-1/q}$ for $0<q<1/2$. If $R+n\Lambda\ge T>0$ on a
subset of relative volume at least $\tau$ in $U_h$, with $0<\tau\le1$, then
\[
 T|U_h|\le\frac{C(n,v_*,\sigma,\delta,\tau)\rho^{n-2}}{1+\log(\rho/h)} .
\]
\end{theorem}
\begin{proof}
Since the balls in \eqref{mt:packing} are disjoint and lie in $U_h$, doubling
gives $\sum_i |B_{5r_i}(z_i)|\le C_n|U_h|$. The threshold in the proof of
Proposition~\ref{yg:trim} determines a superlevel set $F_i$ of relative volume at
most $\eta/C_n$ in each $B_{5r_i}(z_i)$. The set $F=U_h\cap\bigcup_i F_i$ then
meets the volume requirement and
\[
 \int_{U_h\setminus F}(R+n\Lambda)\,\dd V
 \le\sum_i\int_{B_{5r_i}(z_i)\setminus F_i}(R+n\Lambda)\,\dd V
 \le C(n,\eta)\sum_i r_i^{n-2}.
\]
The bound \eqref{mt:packing} proves \eqref{mt:jointineq}, with the explicit
constant coming from \eqref{yg:trim0}. For $\eta=\tau/2$ the remaining integral is
at least $T\tau |U_h|/2$, proving the last assertion.
\end{proof}

\subsection{Exponential integrability of discrete potentials}\label{mt:potential}

For a finite disjoint family the capacity argument also controls the interaction
of the curvature masses at distinct centers. The resulting exponential estimate
gives a tail bound for the discrete potential.
\begin{proposition}\label{mt:exp}
Let $\{B_{r_i}(z_i)\}_{i\in I}$ be a finite disjoint family with
$z_i\in B_\rho(o)$ and $0<r_i\le c_0\rho$, satisfying
\eqref{mt:window} and the nonsplitting condition. For $0\le a_i\le A r_i^{n-2}$,
$A>0$, put
\[
 D_{ij}=r_i+r_j+d(z_i,z_j),\qquad
 P_i=\sum_{j\in I}\frac{a_j}{D_{ij}^{n-2}}.
\]
There are $c,C>0$ depending only on $n,v_*,\sigma,\delta$ such that
\begin{equation}\label{mt:expbound}
 \sum_{i\in I}a_i\exp(cP_i/A)\le C\sum_{i\in I}a_i.
\end{equation}
In particular one may use $a_i=|\lambda|(B_{r_i}(z_i))$ for the scalar curvature
measures in Theorem~\ref{mt:union}, with $A=C(n,v_*)$ by the ball
estimate in its proof, since $\Lambda r_i^2\le\Lambda\rho^2\le1$. If the largest radius is
$h$, then for every $t\ge0$,
\[
 \sum_{P_i>tA}a_i
 \le \frac{C A \rho^{n-2}}{1+\log(\rho/h)}e^{-ct}.
\]
\end{proposition}

\begin{proof}
The empty case is immediate. Divide the masses by $A$ and keep the same symbols for the
normalized masses and potentials. Set $w_i=r_i^{n-2}$. In the bound for $P_*$ proved in
Section~\ref{mt:balls}, we drop the constant kernel and use
$D_{ij}\ge d(z_i,z_j)$ to obtain
\[
 \sum_{\substack{i,j\in E\\i\ne j}}\frac{w_iw_j}{D_{ij}^{n-2}}
       \le C\sum_{i\in E}w_i\qquad(E\subseteq I).
\]
This estimate holds for every realization of the random subset obtained by retaining each
$i\in E$ independently with probability $a_i/w_i$. Taking expectations replaces $w_iw_j$
by $a_i a_j$ off the diagonal and $w_i$ by $a_i$ on the right. Adding the diagonal terms,
which satisfy $a_i^2/(2r_i)^{n-2}\le a_i$, gives
\begin{equation}\label{mt:test}
 \sum_{i,j\in E}\frac{a_i a_j}{D_{ij}^{n-2}}\le C_1 a(E),
 \qquad a(E)=\sum_{i\in E}a_i .
\end{equation}
For $E=\{j:D_{ij}\le b\}$, the triangle inequality gives $D_{jk}\le2b$ for
all $j,k\in E$, so \eqref{mt:test} gives $a(E)\le C_1(2b)^{n-2}$.

Let $E_t=\{i:P_i>t\}$ and fix $i\in E_t$. If the complement is nonempty,
choose an index $l$ in it minimizing $b=D_{il}$. Since $j\notin E_t$ implies $D_{ij}\ge b$
and $D_{lj}\le D_{ij}+b$, the mean value theorem gives
\[
 \sum_{j\notin E_t}\frac{a_j}{D_{ij}^{n-2}}
 \le P_l+(n-2)b\sum_{j\notin E_t}\frac{a_j}{D_{ij}^{n-1}}
 \le t+C_2 .
\]
By the preceding bound on the mass of a ball, the contribution to the error
term from $2^mb\le D_{ij}<2^{m+1}b$ is at most $C2^{-m}$. If the complement is
empty, the left-hand side vanishes. Each index
in $E_{t+C_2+2C_1}$ therefore receives potential greater than $2C_1$ from $E_t$
alone, so \eqref{mt:test} gives $a(E_{t+C_2+2C_1})\le a(E_t)/2$. Iterating this
estimate and summing over intervals of equal length with $0<c<(\log 2)/(C_2+2C_1)$
proves \eqref{mt:expbound}. Restoring $A$ and applying \eqref{mt:packing} yields
the tail bound.
\end{proof}

\appendix
\section{Static heat kernel and entropy estimates}\label{app:heat}
\subsection{Gaussian bounds and dyadic entropy estimates}\label{f:initial}
We now work with a fixed complete metric $g_0$ in dimension $n$, under a fixed Ricci
lower bound and a local volume lower bound. All derivatives in this subsection
refer to this metric. For $a\in B_3^0$ we write
$p_{a,s}=(4\pi s)^{-n/2}e^{-f_{a,s}}$ for the static heat kernel.

After slightly weakening the Ricci lower bound to a fixed negative number, we take
the Gaussian parameter equal to one in \cite[Theorem~1.2]{kJLZ}. Bishop--Gromov
comparison and the local volume lower bound give
$|B^0_{\sqrt{\tau}}(y)|\asymp\tau^{n/2}$ for $y\in B_9^0$ and small $\tau$, which
yields the Gaussian estimates below and the bound for $|f_{a,s}|$. For
$x\in B_8^0$ we have $p\le M=Cs^{-n/2}$ on $B^0_{\sqrt s}(x)\times[s/2,s]$.
Applying \cite[Theorem~1.1]{fSoupletZhang} there and using the lower bound at
$(x,s)$, we find
\[
 \sqrt s\,|\nabla f_{a,s}(x)|
 \le C\left(1+\log\frac{M}{p_{a,s}(x)}\right)
 \le C(1+d_0(a,x)^2/s).
\]
Combining the estimates, we obtain for $x\in B_8^0$ and $d=d_0(a,x)$
\begin{equation}\label{f:kernel}
 c s^{-n/2}e^{-Cd^2/s}\le p_{a,s}\le Cs^{-n/2}e^{-cd^2/s},
 \qquad |f_{a,s}|+\sqrt s|\nabla f_{a,s}|\le C(1+d^2/s).
\end{equation}
Fix $K$ so that $P_0=\Ric_0+K g_0\ge0$ and define
\[
 I_a(s)=s\int_{B_5^0}
  \left(\left|\nabla^2 f_{a,s}-g_0/(2s)\right|^2+
  P_0(\nabla f_{a,s},\nabla f_{a,s})\right)p_{a,s}\,\dd V_0,\qquad
 \mathcal D_a(l)=\int_{l^2}^{4l^2} I_a(s)\,\dd s .
\]
Consider a family of metrics with the same Ricci and local volume lower bounds,
and let $\rho\downarrow0$.
Suppose that for every choice of centers $a\in B_3^0$ the pointed measured limit
is Euclidean after rescaling lengths by $\rho^{-1}$ and volumes by $\rho^{-n}$.
For the scales $l=\rho\,2^{-j}$, $j\ge0$, we claim that
\begin{equation}\label{f:entropy}
 \sup_{a\in B_3^0}\sum_{j\ge0}\mathcal D_a(2^{-j}\rho)=o(1).
\end{equation}
For the proof we choose a cutoff $\varphi=1$ on $B_5^0$ supported in $B_7^0$ with
$|\nabla\varphi|+|\Delta\varphi|\le C$. Suppressing the dependence on $a,s$, we
set
\[
 N_a(s)=\int\varphi(f-n/2)p,\qquad
 W_a(s)=\int\varphi[s(2\Delta f-|\nabla f|^2)+f-n]p .
\]
Applying $\partial_s-\Delta$ to the product of the bracketed expression and
$p$ gives
$-2s(|\nabla^2 f-g_0/(2s)|^2+\Ric_0(\nabla f,\nabla f))p$. It follows that
$W_a'\le-2I_a+CK+Ce^{-c/s}$ and $(sN_a)'=W_a+O(e^{-c/s})$. To justify the error
bounds, we use the Li--Yau estimate on the cutoff annulus to bound $(\Delta f)^+$
by $C/s+C|\nabla f|^2$. For the negative part we integrate $\zeta\Delta f\,p$ on a
slightly wider annulus, obtaining
$\int(\zeta|\nabla f|^2-\langle\nabla\zeta,\nabla f\rangle)p$. Together with
\eqref{f:kernel} these estimates control the tails, while the shift contributes at
most $CK$ since $s\int\varphi|\nabla f|^2p\le C$.

For each smooth metric, both $N_a,W_a$ vanish in the limit as time decreases
to zero. At the largest scale
$l=\rho$, the Euclidean limit assumption, heat kernel convergence
\cite[Theorem~3.3]{fAHT} and the Gaussian tails imply $N_a(4l^2),N_a(8l^2)\to0$.
Averaging the derivative inequalities over $[4l^2,8l^2]$ therefore gives
$W_a(4l^2)\ge2N_a(8l^2)-N_a(4l^2)-Cl^2$. Integrating the bound for $W_a'$ up to
$4l^2$ with this choice of $l$ proves \eqref{f:entropy}, since the time intervals
in the sum meet only at their endpoints.

\section{Horizontal Ricci curvature on closed products}\label{mt:closed}
For a Euclidean base the horizontal Hessian cancellation appears
in \cite[Lemma~6.1, (6.5)]{MT}. We give a direct computation
for a closed base below. For each $u\ge m_0$ such that
$\Ric_g\ge-\Lambda g$, we obtain a weighted energy estimate. In general,
the right-hand side contains the term $\int_M e^t R_b\,\dd\mu_0$.
If $R_b\le0$, discarding this term gives a uniform bound depending only on
the background metrics, $\Lambda$ and $m_0$.

Let $(B^{n-2},b)$ and $(\Sigma^2,h)$ be smooth closed connected Riemannian
manifolds, with $n\ge3$. On $M=B\times\Sigma$ we write $\dd\mu_0=\dd V_b\,\dd A_h$
and denote the scalar curvatures of the factors by $R_b,R_h$. For $u\in
C^\infty(M)$ bounded below by a constant $m_0$, set
\[
 g=e^{-2u}b+e^{(n-4)u}h,\qquad t=u-m_0\ge0 .
\]

\begin{theorem}\label{mt:product}
If $\Ric_g\ge-\Lambda g$, then
\begin{equation}\label{mt:remainder}
\begin{aligned}
 &\int_M R_g^+\,\dd V_g
 +\frac{(n-2)^2}{2}\int_M e^t|\nabla_bu|^2\,\dd\mu_0\\
 &\qquad +(n-2)\int_M(e^t-1)e^{-(n-2)u}|\nabla_hu|^2\,\dd\mu_0\\
 &\le\int_M\big(e^t R_b+e^{-(n-2)u}R_h\big)\,\dd\mu_0
   +\Lambda e^{-2m_0}\int_M\big((n-2)e^{-t}+2e^{-2t}\big)\,\dd\mu_0 .
\end{aligned}
\end{equation}
In particular, if $R_b\le0$, then
\begin{equation}\label{mt:closedbound}
 \int_M R_g^+\,\dd V_g\le
 e^{-(n-2)m_0}\Vol_b(B)\int_\Sigma R_h^+\,\dd A_h
 +n\Lambda e^{-2m_0}\mu_0(M).
\end{equation}
If $R_b\le0$ and $\Lambda=0$, then $u$ is constant and $\Ric_b=0$. For $n=3,4$ the
coefficient $n$ in \eqref{mt:closedbound} is sharp even
when both factors are flat tori.
\end{theorem}

\begin{proof}
With the convention $\Delta=\Div\nabla$, we write
$D=\Delta_bu+\Div_h(e^{-(n-2)u}\nabla_hu)$ and $c_n=(n-2)(4-n)/2$. The
cancellation occurs in the horizontal Ricci block, which satisfies
\begin{equation}\label{mt:horizontal}
 \Ric_g|_{TB}=\Ric_b+Db+c_n\,\dd_B u\otimes \dd_B u ,
\end{equation}
where $\dd_B u$ is the horizontal differential. To verify this identity, first
consider $\widetilde g=b+e^{(n-2)u}h$. In normal frames on the factors the only
nonzero mixed connection coefficients are
$\widetilde\Gamma^\alpha_{i\beta}=(n-2)u_i\delta^\alpha_\beta/2$,
$\widetilde\Gamma^i_{\alpha\beta}=-(n-2)u_i\widetilde g_{\alpha\beta}/2$ and their
symmetric counterparts. Computing the traces gives
\begin{align*}
 \Ric_{\widetilde g}|_{TB}
   &=\Ric_b-(n-2)\nabla_b^2u-\tfrac12 (n-2)^2\dd_B u\otimes \dd_B u,\\
 \widetilde\Delta u&=\Delta_bu+(n-2)|\nabla_bu|^2+e^{-(n-2)u}\Delta_hu,\\
 R_{\widetilde g}&=R_b+e^{-(n-2)u}\big(R_h-(n-2)\Delta_hu\big)\\
 &\qquad -2(n-2)\Delta_bu-\tfrac32 (n-2)^2|\nabla_bu|^2 .
\end{align*}
Alternatively, the last identity follows from the Gauss equation on a vertical
surface, whose intrinsic scalar curvature is $e^{-(n-2)u}(R_h-(n-2)\Delta_hu)$ and
whose shape operator in each horizontal direction is $\pm(n-2)u_i I/2$. In the
conformal change $g=e^{-2u}\widetilde g$ the horizontal Hessians cancel, proving
\eqref{mt:horizontal}, and the volume element becomes $\dd V_g=e^{-2u}\,\dd\mu_0$.
With $S_b=|\nabla_bu|^2$ and $S_h=e^{-(n-2)u}|\nabla_hu|^2$, the same conformal
change gives
\[
 e^{-2u}R_g=R_b+e^{-(n-2)u}R_h+2\Delta_bu+
 ne^{-(n-2)u}\Delta_hu+c_n S_b-(n-2)(n-1)S_h .
\]
Integrating this identity and using
$\int_M e^{-(n-2)u}\Delta_hu\,\dd\mu_0=(n-2)\int_M S_h\,\dd\mu_0$, we obtain
\begin{equation}\label{mt:trace}
 \int_M R_g\,\dd V_g=\int_M\big(R_b+e^{-(n-2)u}R_h+c_n S_b+(n-2)S_h\big)\,\dd\mu_0 .
\end{equation}

To use the Ricci lower bound we trace \eqref{mt:horizontal} against $b$ and
multiply by $F=e^t-1\ge0$. Since $F'=1+F$, integration by parts on the closed
manifold gives
\[
 (n-2)\int_M (1+F)(S_b+S_h)\,\dd\mu_0
 \le \int_M F\big(R_b+c_n S_b+(n-2)\Lambda e^{-2u}\big)\,\dd\mu_0 .
\]
We substitute this inequality into \eqref{mt:trace} and use $n-2-c_n=(n-2)^2/2$,
$R_g^-\le n\Lambda$, and the identity
\[
 \big((n-2)F+n\big)e^{-2u}=e^{-2m_0}\big((n-2)e^{-t}+2e^{-2t}\big).
\]
This gives \eqref{mt:remainder} and hence \eqref{mt:closedbound}. When $R_b\le0$
and $\Lambda=0$, moving $c_n FS_b$ to the left-hand side of the test inequality
leaves both energy coefficients strictly positive, forcing $u$ to be constant. In
that case $\Ric_b\ge0$ and $R_b\le0$ imply $\Ric_b=0$.

For sharpness in dimensions $n=3$ and $4$, let $B=\T^{n-2}$ and $\Sigma=\T^2$ be
unit flat tori with $m_0=0$ and $\Lambda=1$. On $\R/\Z$ we choose a smooth
nonnegative function $\psi_N$ of integral one supported in an arc of length $1/N$.
The periodic solution of $\phi_N''=\psi_N-1$ normalized by $\min\phi_N=0$ exists
because the right-hand side has integral zero. The uniform $L^1$ bound on the
right-hand side gives uniform bounds on $\phi_N$ and $\phi_N'$. In surface
coordinates $y_1,y_2$ we set
\[
 u_N(y)=\frac{1-1/N}{2N^2}\big(\phi_N(Ny_1)+\phi_N(Ny_2)\big).
\]
By construction $u_N=O(N^{-2})$, $|\dd u_N|=O(N^{-1})$ and
$\nabla_h^2u_N\ge-(1-1/N)h/2$, with equality in the Hessian estimate outside
strips of total relative area at most $2/N$. Writing $u=u_N$, we view the metric
as a warped product with base metric $e^{(n-4)u}h$ and warping function $e^{-u}$.
The warped product formulas show that the mixed Ricci block vanishes. The
remaining components are
\[
\begin{array}{c|c|c}
 n&\text{Horizontal eigenvalue}&\Ric_g|_{T\Sigma}\\ \hline
 3 & e^u(\Delta_hu-|\nabla_hu|^2)
   &\nabla_h^2u+\tfrac12(\Delta_hu-|\nabla_hu|^2)h\\
 4 & \Delta_hu-2|\nabla_hu|^2
   &2\nabla_h^2u-2\,\dd u\otimes \dd u .
\end{array}
\]
We compute the eigenvalues of the surface block relative to $e^{(n-4)u}h$. All
eigenvalues are at least $-1+1/N-O(N^{-2})$, so $\Ric_g\ge-g$ for large $N$. Off
the strips the eigenvalues tend uniformly to $-1$, and $R_g^-\le n$ everywhere. It
follows that $\int_M R_g^-\,\dd V_g\to n\mu_0(M)$. On the other hand,
\eqref{mt:trace} gives $\int_M R_g\,\dd V_g=(n-2)\int_M S_h\,\dd\mu_0\to0$. Adding the
two integrals yields $\int_M R_g^+\,\dd V_g\to n\mu_0(M)$, proving sharpness.
\end{proof}

\section{Harmonic projection in codimension two}\label{ap:projection}

\begin{lemma}\label{ap:lemma}
Let $m=n-2$, $n\ge3$. Suppose that $(M^n,g)$ is complete, smooth and without boundary,
$\Ric\ge-C_*g$ on $M$, $\Ric\ge0$ on $B_2(p)$ and $\Theta_p(1)\ge1-\delta$.
Fix $0<\rho'<\rho<1$. On a neighborhood of $B_\rho(p)$ let
$h=(h_1,\ldots,h_m)$ be harmonic and let $w$ be a smooth real function. Suppose
\[
 G_h=\dd h\,\dd h^*\le(1+\tau)I,\qquad |\dd w|\le C_0
 \quad(x\in B_\rho(p)).
\]
Let $\nu$ be a nonnegative measure with $0\le\nu\le R\,\dd V$ on $B_\rho(p)$,
supported in $B_{\rho'}(p)$, with $G_h\ge(1-\tau)I$ on its support. Set
\[
 Y_i=\nabla h_i,\quad V=\nu(M),\quad H=|\nabla^2 w|+|\nabla^2 h|,
 \qquad E=\int_{B_\rho(p)}(H^2+|\dd w|^2)\,\dd V.
\]
For all sufficiently small $\tau,\delta\ge0$ and $1\le i\le m$,
\begin{equation}\label{ap:E}
 \left|\int Y_i w\,\dd\nu\right|
 \le C\sqrt{EV}+CE+C(\tau+\delta)V .
\end{equation}
The constant and the smallness thresholds depend only on $n,C_*,C_0,\rho,\rho'$.
The estimate applies to any restriction of $\nu$.
\end{lemma}

\paragraph{Interior scales}
We use \eqref{t:growth}, \eqref{t:complete} and \eqref{pol:4.9}
from Section~\ref{t:section}. After fixing $\rho<\rho_1<1$ we choose the
dilation factors, in particular $c_*B/2>K$ for the comparison on $B_K(c)$
in rescaled units. We then restrict the largest scale so that the balls
for the harmonic functions and their replacements lie in $B_\rho(p)$,
the outer comparison balls lie in $B_{\rho_1}(p)$ and the original radii
satisfy the smallness hypotheses. Throughout the argument, including on
the nested domains below, constants may depend on these fixed separations.

\subsection{Scale estimates and the local projection error}
Write $\zeta_0=\tau+\delta$. With $\mathcal A$, $\Theta_y$ and $D_y$ as in
Section~\ref{t:section}, put
\[
 e_y(r)=r^{-m}\mathcal A(h)(B_{Lr}(y)),\qquad
 \widehat D_y(r)=D_y(r)+\sum_{\ell\ge0}2^{-\ell}D_y(2^{-\ell}r).
\]
For fixed initial data and smooth kernels the choices are made in the order
\[
 \begin{gathered}
 K=5\ \text{in the pair estimate}\ \longrightarrow\ \kappa
 \longrightarrow\ C_1\ \longrightarrow\ K,\ J,\ J',\ C_1',\ L\\
 \longrightarrow\ r_0,\ T=r_0^2\ \longrightarrow\ \tau,\delta .
 \end{gathered}
\]
Here $C_1$ is the window radius in \eqref{ap:localize}. The first test
uses only the fixed comparison balls for $K=5$ to determine $\kappa$
in \eqref{ap:badpairs}. After the final choice of $K$, increase $L$
to accommodate both sets of dilations. For each radius, increasing $L$
can only increase $e_y$ by positivity and $D_y,\widehat D_y$ by volume
comparison. Hence the previous estimate persists with the same $\kappa$.
Take $C_1'\ge\max(4K,8/\kappa)$ and $r_0$ so small that all enlarged balls
used for $r\le C_1'r_0$ lie in the working domain. Put $r_j=2^{-j}r_0$.
For $y\in\operatorname{supp}\nu$,
\begin{equation}\label{ap:scales}
 \int_0^{C_1'r_0}(e_y(r)+\widehat D_y(r))\,\frac{\dd r}{r}
 +\sum_{j\ge0}(e_y(r_j)+\widehat D_y(r_j))\le C\zeta_0 .
\end{equation}
After interchanging the order of integration or summation, the weight of a
point $x$ in the energy terms is at most $C_L d(x,y)^{-m}$.
In \eqref{t:potential} the difference of the squared gradient norms is at most
$2m\tau$. The drops $D_y$ are summable by monotonicity and \eqref{t:growth},
and the additional geometric series preserves both bounds. Also
$\nu(B_s(x))\le C\delta s^m$ at the scales in use, and $V\le C\delta$
by a fixed covering. Applying the lower bound of \eqref{t:averages} to
$|\dd(\xi\cdot h)|^2$ for $|\xi|=1$ gives
$\fint_{B_s(y)}G_h\,\dd V\ge I/2$ at every such center and scale.

Define
\[
 \begin{aligned}
 a(y,r)&=\min_{b\in\R^m}\fint_{B_r(y)}|\dd w-b\cdot\dd h|\,\dd V,
 &d_\nu(y,r)&=r^{-m}\nu(B_{2r}(y)),\\
 b_q(y,r)&=r\left(\fint_{B_r(y)}H^q\,\dd V\right)^{1/q},
 &\beta(y,r)&=b_1(y,Jr).
 \end{aligned}
\]
The lower bound on the mean Gram matrix and the gradient bound give
$\fint|b\cdot\dd h|\ge c|b|$, so minimizers exist and are uniformly bounded.
For bounded $b$ the weak gradient of $|\dd w-b\cdot\dd h|$ is bounded by $CH$.
On two balls of comparable radii $r$ at distance $O(r)$, Poincar\'e on a common
enlargement bounds the difference of the averages by $Cb_1(y,J'r)$,
with $J'$ determined by the comparison constants. Taking minima gives the same
bound for $a$. The minimum over a fixed compact coefficient ball is measurable.
All uses of a minimizer below take place on a single ball before integration in $y$.

For a fixed sufficiently large $J$ we claim, suppressing $(y,r)$,
\begin{equation}\label{ap:local}
 d_\nu a^2\le C\big(e_y(r)+D_y(r)+a\beta+\beta^2\big).
\end{equation}
We measure lengths in units of $r$ and divide $w,h$ by $r$.
The growth estimate suffices when $\beta\ge c a$. In the remaining case,
let $b$ minimize the mean error on $B_1(y)$. We write $v=w-b\cdot h$
and denote by $T_v$ its harmonic replacement on a smooth
domain containing a fixed large ball and contained in $B_J(y)$. The nested
interior balls below are chosen large enough that the innermost still contains
the outer ball for \eqref{t:complete} with target $B_2(y)$.

For $z=v-T_v$ we have zero boundary values and $\|\Delta z\|_1\le C\beta$.
Testing $-\Delta|z|\le|\Delta w|$ against the bounded Dirichlet solution of
$-\Delta u=1$ gives $\|z\|_1\le C\beta$.
For the uniform bound on $u$, take a point $q$ at distance $2J$ from
$y$, available by volume comparison with the almost Euclidean outer ball.
On $B_J(y)$, Laplacian comparison gives $\Delta d_q^{4-2n}\ge c_{n,J}>0$.
A constant minus a fixed positive multiple of this power is a nonnegative
upper barrier for $u$, as in the proof of \eqref{t:poisson}. Test the equation for
$z$ against its signed truncation at height $k$ and apply the local Sobolev
inequality to the truncation extended by zero. Its squared $L^2$ norm is at
most $k\|z\|_1$, so
\[
 \int_{\{|z|<k\}}|\dd z|^2\,\dd V\le Ck\beta,\qquad
 |\{|z|\ge k\}|\le C(\beta/k)^{n/(n-2)}.
\]
By Cauchy--Schwarz the layer $2^\ell\beta\le|z|<2^{\ell+1}\beta$ contributes
at most $C\beta\,2^{-\ell/(n-2)}$ to $\|\dd z\|_1$ for $\ell\ge0$.
Including the lowest layer gives $\|\dd z\|_1\le C\beta$.
If $\beta=0$ then $z=0$.

Poincar\'e applied to $|\dd v|$, whose average on $B_1(y)$ is $a$, gives
$\int\big||\dd T_v|-a\big|\le C\beta$ on a fixed interior ball.
Subharmonicity of $|\dd T_v|$ gives $\sup|\dd T_v|\le Ca$ farther inside,
hence $\int\big||\dd T_v|^2-a^2\big|\le Ca\beta$ there. Testing the Bochner
formula for $|\dd T_v|^2-a^2$ with a cutoff of bounded Laplacian gives
$\mathcal A(T_v)\le Ca\beta$ on the required outer ball. On the averaging
ball $\Omega$ of \eqref{t:complete}, the preceding comparison of averages gives
for bounded $b'$,
\[
 \fint_\Omega|\dd T_v-b'\cdot\dd h|\,\dd V
 \ge \fint_{B_1(y)}|\dd w-(b+b')\cdot\dd h|\,\dd V-C\beta
 \ge a-C\beta .
\]
The least squares coefficient has size at most $Ca$ by the Gram lower bound.
Thus the mean squared distance of $\dd T_v/a$ from constant combinations
of the $\dd h_i$ is bounded below for small $c$. The Schur complement and
the upper bounds give a uniform positive lower bound for the mean Gram
matrix of $(h,T_v/a)$. Applying \eqref{t:complete} with $H_y$ from
\eqref{t:poisson} gives $d_\nu\le C(e_y(r)+D_y(r)+\beta/a)$.
Since $a\le C_0$, this proves \eqref{ap:local}.

\subsection{Summing the local errors}
For $1\le q<2$ and any fixed enlargement $J'$,
\begin{equation}\label{ap:embed}
 \sum_{j\ge0}\int b_q(y,J'r_j)^2\,\dd\nu(y)\le C_{J',q}\delta E.
\end{equation}
The growth bound gives $\sum_{r_j\le s}r_j^2\nu(B_s(x))\le C\delta s^n$.
Among balls $B_{J'r_j}(y)$ on which the average of $H^q$ exceeds $u$,
select disjoint balls in decreasing order of radius, so each omitted ball
meets a selected one of at least its radius. The preceding bound on enlarged
selected balls shows that the set of such $(y,r_j)$ has measure at most
$C\delta|\{\mathcal M(H^q)>cu\}|$ for the measure
$\sum_j r_j^2\,\dd\nu(y)\,\delta_{r_j}$. Here $\mathcal M$ is the local maximal
operator applied after extension by zero. Integration in $u$ and its strong
$L^{2/q}$ bound give \eqref{ap:embed}.

Use the subscript $j$ for evaluation at $r_j$. Initially use only finitely
many levels starting at $j=0$. Put
\[
 X=\sum_j\int d_{\nu,j}a_j^2\,\dd\nu,\qquad
 P=\sum_j P_j,\qquad
 P_j(x)=r_j^{1-n}\int_{B_{Jr_j}(x)}a_j(y)\,\dd\nu(y).
\]
Replacing $2r_j$ in $d_{\nu,j}$ by $2Jr_j$ defines
$\widetilde d_j$, $\widetilde X_j=\int\widetilde d_j a_j^2\,\dd\nu$ and
$\widetilde X=\sum_j\widetilde X_j$. Then
\begin{equation}\label{ap:cross}
 \widetilde X+\|P\|_2^2\le C(X+\delta^2E).
\end{equation}
For the first term compare $a_j$ with $a_{j-l}$ for a fixed $2^l\ge J$.
The squared difference contributes at most $C\delta^2 E$ in the sum by
$\widetilde d_j\le C\delta$ and \eqref{ap:embed}. At $j<l$ use $b=0$ to obtain
$a_j^2\le C_{r_0,J}E$, and use $V\le C\delta$.
For $i\le j$ the intersection volume of the two balls defining $P_i,P_j$
is at most $C_Jr_j^n$, whence
\[
 \int P_iP_j\,\dd V\le C_J2^{i-j}r_i^{-m}
 \iint_{d(y,z)<2Jr_i}a_i(y)a_j(z)\,\dd\nu(y)\dd\nu(z).
\]
On this domain $a_j(z)\le a_i(y)+C_J\sum_{k=i}^j b_1(z,J'r_k)$
by comparing the centers at scale $r_i$ and then successive scales at $z$.
With $B_k=\|b_1(\cdot,J'r_k)\|_{L^2(\nu)}$, Cauchy--Schwarz and growth give
\[
 \int P_iP_j\,\dd V\le C2^{i-j}
 \left(\widetilde X_i+\sqrt{\delta\widetilde X_i}\sum_{k=i}^jB_k\right).
\]
At fixed $j-i=l$ the sum of the mixed terms is at most
$C2^{-l}(l+1)\sqrt{\delta\widetilde X}\,\|(B_k)\|_{\ell^2}$.
Summing in $l$ and using \eqref{ap:embed} proves \eqref{ap:cross}.

Integrating \eqref{ap:local} and summing gives
$X\le C(\zeta_0 V+\delta E)+C\sum_j\int a_j\beta_j\,\dd\nu$ by
\eqref{ap:scales} and \eqref{ap:embed}. Fubini bounds the sum by
$C\int HP\,\dd V\le C\sqrt E\|P\|_2$. Absorbing with \eqref{ap:cross}
and passing to the limit by monotone convergence gives
\begin{equation}\label{ap:sum}
 X+\|P\|_2^2\le C(\zeta_0 V+E),\qquad
 \sum_j\int a_j\beta_j\,\dd\nu\le C\sqrt E\sqrt{\zeta_0 V+E}.
\end{equation}

\subsection{Radial kernels and their projection}
Let $d_y(x)=d(y,x)$, $f_y=d_y^2/2$ and
$\sigma_y=n\,\dd V-\Delta f_y\ge0$ on the balls in use.
For $\phi\in C_c^\infty([0,1/2))$ define
\[
 q_{t,y}^\phi=t^{-n/2}\phi(f_y/t),\qquad
 q_t^\phi=\int q_{t,y}^\phi\,\dd\nu(y),\qquad 0<t\le T .
\]
The kernels are Lipschitz at each positive time. Weak spatial derivatives
pass under the integral. We prove
\begin{equation}\label{ap:square}
 \int_0^T t\sum_{i=1}^m\|Y_i q_t^\phi\|_2^2\,\dd t\le C_\phi\zeta_0 V .
\end{equation}

Fix $c\in\operatorname{supp}\nu$ and use $r=\sqrt t$ as length unit,
rescaling $h$ by $r^{-1}$ and $\nu$ by $r^{-m}$. For now all objects except
the scale arguments of $D_y,\widehat D_y,e_y$ are in these units. Put
\[
 U=B_3(c),\quad I=B_K(c),\quad I_0=B_{K/2}(c),\quad N=\nu(I)\le C_K\delta .
\]
Choose $B$ large relative to $K\ge5$ so that \eqref{t:complete} covers $I$
with averaging ball $\Omega=B_{B/2}(c)$. Let $\Omega'$ contain $B_B(c)$
with a fixed margin, and set
\[
 G_0=\fint_\Omega G_h\,\dd V\ge\tfrac12 I_m,\quad
 A=\mathcal A(h)(\Omega'),\quad D_y^*=\widehat D_y(r).
\]
By Poincar\'e, $\int_\Omega|G_h-G_0|^2\,\dd V\le CA$. For $y\in I\cap\operatorname{supp}\nu$
take the Poisson replacements $H_y$ of $f_y$ on a common smooth domain
strictly containing $\overline{\Omega'}$. Since the differences are harmonic,
the maximum principle and interior gradient estimates give continuity of
$\dd H_y$ in $y$ on $\Omega'$. By \eqref{t:poisson}, $|\dd H_y|\le C$ and
\[
 \int_{\Omega'}\big(|\dd H_y-\dd f_y|^2+|\nabla^2 H_y-g|^2+
 \Ric(\nabla H_y,\nabla H_y)\big)\,\dd V\le C D_y(r).
\]
For $W_y=\dd h(\nabla H_y)$ we have
\begin{equation}\label{ap:W}
 \int_\Omega|W_y-h+h(y)|^2\,\dd V\le C(A+D_y^*).
\end{equation}
Indeed, $\dd(W_y-h)=\nabla^2h(\nabla H_y,\cdot)+\dd h\circ(\nabla^2 H_y-\mathrm{Id})$,
with an index raised. To fix the constant left by Poincar\'e, use a
nonnegative weight $\alpha(f_y)$ with $\alpha$ smooth, supported in $[0,1/2)$
and equal to one near zero. A compactly supported primitive of $\alpha$
tested against the harmonic equation gives $\int\alpha(f_y)\dd h(\nabla f_y)\,\dd V=0$.
For $v=h-h(y)$ integration of the radial mean identity gives
\[
 \left|s^{-n}\int_{B_s(y)}v\,\dd V\right|
 \le C\int_{B_s(y)} |v|\,d_y^{-n}\,\dd\sigma_y,\qquad 0<s\le1 .
\]
The derivative of the normalized integral is
$-s^{-n-1}\int_{B_s(y)}v\,\dd\sigma_y$ for almost every $s$.
With $v=1$ in the derivative formula, integration over $[s,2s]$ gives
$\sigma_y(B_s(y))\le Cs^nD_y(sr)$. Since $|h-h(y)|\le Cd_y$, each annulus
$2^{-\ell-1}<d_y\le2^{-\ell}$ contributes at most $C2^{-\ell}D_y(2^{-\ell}r)$.
Integrating the ball averages against the radial weight gives
$|\int\alpha(f_y)v\,\dd V|\le CD_y^*$. The weight has mass bounded below.
The bound on $\dd H_y-\dd f_y$ and $D_y^*\le C$ now give \eqref{ap:W}.

For $y,z\in I\cap\operatorname{supp}\nu$ set
\[
 a_{yz}^2=\min_{b\in\R^m}\fint_\Omega
 |\dd(H_y-H_z)-b\cdot\dd h|^2\,\dd V .
\]
The normal equations and \eqref{ap:W} give the minimizing coefficient
$b_{yz}=G_0^{-1}(h(z)-h(y))+O((A+D_y^*+D_z^*)^{1/2})$, which is uniformly
bounded by the gradient estimates. We have
\begin{equation}\label{ap:pair}
 a_{yz}^2 N\le C(A+D_y^*+D_z^*).
\end{equation}
If $a_{yz}>0$, the harmonic function
$(H_y-H_z-b_{yz}\cdot h)/a_{yz}$ supplies a direction of mean squared
gradient one, orthogonal in the mean to the components of $G_0^{-1/2}h$.
The Hessian of the difference cancels the common metric term. Positivity
of $\Ric$ bounds the energy of the resulting $n-1$ functions by
$Ca_{yz}^{-2}(A+D_y^*+D_z^*)$, since $a_{yz}\le C$.
Apply \eqref{t:complete} with $H_y$ on $\Omega$, using $\nu\le R\,\dd V$. Here the completed-ball argument following \eqref{pol:4.9} applies since $c_*B/2>K$ and all radii satisfy the working-ball convention.
The case $a_{yz}=0$ is immediate.

Put $v_y=h-h(y)$ and $V_y=\nabla H_y-\dd h^*G_0^{-1}v_y$. The coefficient
estimate gives the first inequality below. Expanding $|V_y|^2$ and using
$|\dd f_y|^2=d_y^2$, \eqref{ap:W} and the bound on $G_h-G_0$ gives the second.
\[
 \begin{aligned}
 \int_U |V_y-V_z|^2\,\dd V&\le C(a_{yz}^2+A+D_y^*+D_z^*),\\
 \int_U\big|d_y^2-v_y^tG_0^{-1}v_y-|V_y|^2\big|^2\,\dd V
 &\le C(A+D_y^*).
 \end{aligned}
\]
For $N>0$ set
\[
 \zeta(x)=N^{-1}\int_I|V_z(x)|^2\,\dd\nu(z),\quad
 \Phi_x(v)=\phi\big((v^tG_0^{-1}v+\zeta(x))/2\big),\quad
 \nabla_{G_0}=G_0\nabla_{\R^m}.
\]
Then
\begin{equation}\label{ap:projected}
 \begin{aligned}
 &\int_U\left|\int_I\big[\phi'(f_y)\dd h(\nabla f_y)
       -\nabla_{G_0}\Phi_x(v_y)\big]\,\dd\nu(y)\right|^2\dd V(x)\\
 &\hspace{30mm}\le C\left(NA+\int_I D_y^*\,\dd\nu(y)\right).
 \end{aligned}
\end{equation}
At each fixed $x$, $\nabla_{G_0}$ differentiates only the Euclidean
argument, so $\nabla_{G_0}\Phi_x(v_y)$ is $v_y$ times the derivative
of $\phi$ at the modified argument. Use \eqref{ap:W} and the two preceding
inequalities with Cauchy--Schwarz in $y$. In replacing $|V_y|^2$ by
$\zeta$, the factor $N$ from Cauchy--Schwarz cancels $N^{-1}$ from Jensen,
since
\[
 N\int_I\big||V_y|^2-\zeta\big|^2\,\dd\nu(y)
 \le\iint_{I^2}\big||V_y|^2-|V_z|^2\big|^2\,\dd\nu(y)\dd\nu(z).
\]
Use $|V_y|\le C$ and integrate \eqref{ap:pair} over $I^2$ to bound the
remaining integral of $a_{yz}^2$ by $C(NA+\int_I D_y^*\,\dd\nu(y))$.
All other terms satisfy the same bound since $N\le C$. Balls with $N=0$
give zero. Since $\zeta\ge0$ and $I_m/2\le G_0\le 2I_m$, the supports of
$\Phi_x$ lie in a common Euclidean ball independent of $K$ and all fixed
orders of derivatives in $v$ are bounded uniformly.

\subsection{Pairs of points and Euclidean cancellation}
Return to the original units. For points of $\operatorname{supp}\nu$ write
$y\sim z$ when $|h(y)-h(z)|\ge\kappa d(y,z)$, including the diagonal.
For a sufficiently small fixed $\kappa>0$,
\begin{equation}\label{ap:badpairs}
 \iint_{\substack{y\not\sim z\\d(y,z)\le C_1'r_0/2}}
 d(y,z)^{-m}\,\dd\nu(y)\dd\nu(z)\le C\zeta_0 V.
\end{equation}
To see this, take $s/2\le d(y,z)\le s$ and repeat the preceding argument
in units of $s$ with $c=y$ and $K=5$. The values of $f_y-f_z$ at $y,z$
differ by at least $1/4$ in these units. Uniform Lipschitz bounds near
these points and lower volume bounds on two small balls give a positive
lower bound for its $L^2$ oscillation on $\Omega$, hence for the $L^2$
norm of its differential. Unless $A+D_y^*+D_z^*$ exceeds a fixed threshold,
the same lower bound up to a factor holds for $\dd(H_y-H_z)$.
For $y\not\sim z$ the coefficient $b_{yz}$ has norm at most
$C_5(\kappa+\sqrt{A+D_y^*+D_z^*})$, with $C_5$ from these fixed
comparison balls. If the lower bound on the root mean square norm of
$\dd(H_y-H_z)$ is $c_5>0$, take $\kappa$ and then the error threshold
small enough that the projected part $b_{yz}\cdot\dd h$ has root mean
square norm at most $c_5/2$. Thus $a_{yz}\ge c_5/2$ in the small error
case, independently of the subsequent choice of $K$.
By \eqref{ap:pair}, or by growth in the other case, we obtain in the original units
\[
 s^{-m}\nu(B_s(y))\le C(e_y(s)+\widehat D_y(s)+\widehat D_z(s)).
\]
Assign each pair to the endpoint with larger $\widehat D$ at scale $s$,
repeating the estimate with that endpoint as center. One such pair suffices
to bound the entire ball there. Integrating first over the other endpoint
and then in $\dd s/s$ for $s\le C_1'r_0$ gives \eqref{ap:badpairs} by
\eqref{ap:scales}, since each distance $d$ in the stated range occurs for
$d\le s\le2d$.

Take a nonnegative radial $\omega\in C_c^\infty(B_1^{\R^m})$ of integral one.
For $a\in\R^m$, $s>0$, write
\[
 \begin{aligned}
 \dd\lambda(y)&=\mathbf 1_{\{|a-h(y)|\le s\}}\,\dd\nu(y),
 & B_y&=\nabla\omega((a-h(y))/s),\\
 N_y&=\{z:z\sim y\},\quad d_y^*=\lambda(N_y),
 & S_y&=\int_{N_y} B_z\,\dd\lambda(z),\\
 P_s(a)&=\int\frac{|S_y|^2}{d_y^*}\,\dd\lambda(y),
 & J_s(a)&=\int B_y\cdot S_y\,\dd\lambda(y).
 \end{aligned}
\]
All quotients with zero denominator are set to zero. For $M_y=S_y/d_y^*$,
symmetry gives
\begin{align}
 P_s(a)-J_s(a)
 &=\iint_{x\sim y} B_y\cdot(M_x-M_y)\,\dd\lambda(x)\dd\lambda(y)\notag\\
 &\le C\iint_{\substack{y\not\sim z\\d(y,z)\le4s/\kappa}}\dd\lambda(y)\dd\lambda(z).
 \label{ap:graph}
\end{align}
The difference of the two averages is bounded by
$2\|\nabla\omega\|_\infty\lambda(N_x\triangle N_y)/\max(d_x^*,d_y^*)$.
If $z\in N_x\setminus N_y$, then $y\not\sim z$ and their common neighbor
$x$ gives $d(y,z)\le4s/\kappa$. For fixed $y,z$, integration over $x$
contributes at most $\int_{N_y}(d_y^*)^{-1}\,\dd\lambda(x)\le1$.
Interchange $x,y$ for the other half. Edges with zero denominator have
zero product measure.

It follows that for $0<S\le r_0$,
\begin{equation}\label{ap:euclid}
 \int_0^S s^{-2m}\int_{\R^m}P_s(a)\,\dd a\,\frac{\dd s}{s}
 \le C\zeta_0 V .
\end{equation}
In \eqref{ap:graph} the error integrated in $a$ gains a factor $Cs^m$.
The integral in $s$ is then bounded by \eqref{ap:badpairs}. For the main term
\[
 s^{-2m}\int_{\R^m}J_s(a)\,\dd a
 =s^{-m}\iint_{y\sim z} k((h(y)-h(z))/s)\,\dd\nu(y)\dd\nu(z),
\]
where $k(v)=\int\nabla\omega(u)\cdot\nabla\omega(u+v)\,\dd u$ is radial,
compactly supported and of integral zero. Write $k(v)=k_0(|v|)$.
Then $K_0(u)=u^{-m}\int_0^u k_0(v)v^{m-1}\,\dd v$ extends continuously
to zero and is bounded with compact support. If $D=|h(y)-h(z)|$,
\[
 \int_b^S s^{-m}k_0(D/s)\frac{\dd s}{s}
 =b^{-m}K_0(D/b)-S^{-m}K_0(D/S),\qquad 0<b<S .
\]
On $y\sim z$ we have $D\ge\kappa d(y,z)$, so each endpoint term has
absolute integral at most $C\delta V$ by growth. Let $b\downarrow0$ and
use monotone convergence for $P_s\ge0$. This proves \eqref{ap:euclid}.

\subsection{Localization of the square function}
In the original units let $U=B_{3r}(c)$, $I=B_{Kr}(c)$ and $I_0=B_{Kr/2}(c)$.
The argument of $\Phi_x$ is now $(h(x)-h(y))/r$. We express this kernel,
which varies with $x$, in terms of the single radial function $\omega$.
Let $\alpha_l=2^{-l}$, $\omega_\alpha(v)=\alpha^{-m}\omega(v/\alpha)$ and
\[
 E_0=\Phi_x,\qquad E_{l+1}=E_l-\omega_{\alpha_l}*E_l .
\]
The supports lie in a fixed ball since $\sum_l\alpha_l=2$.
Each step at most doubles the $C^k$ norm and also satisfies
$\|E_{l+1}\|_{C^k}\le C\alpha_l\|E_l\|_{C^{k+1}}$. Using the latter
bound for the last $p+2$ steps gives $\|E_l\|_{C^1}\le C_p2^{-pl}$
for every positive integer $p$. Thus
$\nabla\Phi_x=\sum_{l\ge0} E_l*\nabla\omega_{\alpha_l}$.
At $s=\alpha_l r$ put $M_I(a,s)=\int_I B_y\,\dd\lambda(y)$, with $B_y,\lambda$
defined at $a,s$ as above. Substitution of the convolution and Cauchy--Schwarz give
\begin{equation}\label{ap:localize}
 \begin{aligned}
 &\left|\int_I\nabla_{G_0}\Phi_x((h(x)-h(y))/r)\,\dd\nu(y)\right|^2\\
 &\quad\le C_p\sum_{l\ge0}2^{-pl}r^{-m}
 \int_{|a-h(c)|\le C_1r}|M_I(a,\alpha_l r)|^2\,\dd a,\qquad x\in U.
 \end{aligned}
\end{equation}
Before application of $G_0$ each term is
$r^{-m}\alpha_l^{-m-1}\int E_l((h(x)-a)/r)M_I(a,\alpha_l r)\,\dd a$.
The rapid decay absorbs $\alpha_l^{-m-1}$. The window constant $C_1$
depends only on the uniform kernel support and the gradient bound, independently
of $K$.

With this $C_1$ and the $\kappa$ from the test at $K=5$, fix the
final $K$ so that
\[
 K/2>5+(C_1+1+5\|\dd h\|_\infty)/\kappa+2/\kappa,
\]
using $\|\dd h\|_\infty\le\sqrt{2m}$ throughout. Write
\[
 \begin{aligned}
 N_0&=\nu(B_{5r}(c)),\qquad
 \mathcal B_I=\iint_{I^2}\mathbf1_{\{y\not\sim z\}}\,\dd\nu(y)\dd\nu(z),\\
 \Lambda_I&=\nu\{z\in I\setminus I_0:|h(z)-h(c)|\le(C_1+1)r\}.
 \end{aligned}
\]
By the choice of $K$, $N_0\Lambda_I\le\mathcal B_I$. If $\Lambda_I\ge N_0$,
the support and derivative bounds of the original kernel give
\[
 r^4\int_U\sum_i|Y_i q_{r^2}^\phi|^2\,\dd V
 \le Cr^{-m}N_0^2\le Cr^{-m}\mathcal B_I .
\]
Suppose $\Lambda_I<N_0$. In the window of \eqref{ap:localize} put
$T_0=\lambda(I_0)$, $T_1=\lambda(I\setminus I_0)\le\Lambda_I$.
For $T_1\ge T_0$, $|M_I|^2\le C\Lambda_I^2\le C\mathcal B_I$.
If $T_1<T_0$, all neighbors of each contributing $y\in I_0$ in the
support of $\lambda$ belong to $I$ since their distance to $y$ is at
most $2s/\kappa$. Thus $d_y^*\le2T_0$ and
$|M_I-S_y|\le C\lambda(I\setminus N_y)$. Square and average over $I_0$
against $\dd\lambda(y)/T_0$. Using $\lambda(I)\le2T_0$ gives, in both cases,
\[
 |M_I(a,s)|^2\le C\int_{I_0}\frac{|S_y|^2}{d_y^*}\,\dd\lambda(y)+C\mathcal B_I .
\]

Take a maximal $r$-separated set of centers in $\operatorname{supp}\nu$.
The sets $U$ cover the kernel support and the balls $I$ have bounded
overlap. In \eqref{ap:projected} the normalized squared integral is
multiplied by $r^m$ to recover $r^4$ times the original squared norm.
Its error becomes at most $C\int_I(e_y(r)+\widehat D_y(r))\,\dd\nu(y)$,
since the rescaled $\Omega'$ is contained in $B_{Lr}(y)$ for each $y\in I$.
The projected term, written with the original measure as in
\eqref{ap:localize}, has factor $r^4r^{-2n-2}r^n=r^{-m}$.
Summing over the centers and using \eqref{ap:localize} with $p\ge1$ gives
\[
 \begin{aligned}
 r^4\sum_i\|Y_i q_{r^2}^\phi\|_2^2
 &\le C\int(e_y(r)+\widehat D_y(r))\,\dd\nu(y)\\
 &\quad+Cr^{-m}\iint_{\substack{y\not\sim z\\d(y,z)\le2Kr}}
                      \dd\nu(y)\dd\nu(z)\\
 &\quad+C\sum_{l\ge0}2^{-l}(\alpha_l r)^{-2m}
                \int_{\R^m}P_{\alpha_l r}(a)\,\dd a .
 \end{aligned}
\]
The bound is independent of the net. Integrate in $\dd r/r$ up to $r_0$.
Use \eqref{ap:scales} for the first term, integrate first in $r$ and apply
\eqref{ap:badpairs} for the second, and put $s=\alpha_l r$ in
\eqref{ap:euclid} for the third. Since $\dd t/t=2\dd r/r$, this proves
\eqref{ap:square}.

\subsection{Summation in spectral bands}
Fix $Y=Y_i$ and set $F_t^\gamma=Yq_t^\gamma$ for each smooth kernel
$\gamma$ supported in $[0,1/2)$. We prove convergence in $L^2(M)$ and the bound
\begin{equation}\label{ap:spectral}
 \left\|\int_0^T F_t^\phi\,\dd t\right\|_2\le C_\phi\sqrt{\zeta_0 V}.
\end{equation}
Write $\psi(u)=\frac12\int_u^\infty\phi(v)\,\dd v$,
$\varphi(u)=n\phi'(u)+2u\phi''(u)$ and define a signed measure and a vector field by
\[
 E_t^\gamma=t^{-1-n/2}\int\gamma(f_y/t)\,\dd\sigma_y\,\dd\nu(y),\qquad
 U_t^\gamma=(\nabla^2 h_i)(\nabla q_t^\gamma,\cdot)^\sharp .
\]
The identities $|\dd f_y|^2=2f_y$ and $\Delta f_y=n\,\dd V-\sigma_y$
give, in distributions,
\begin{equation}\label{ap:radial}
 \partial_t q_t^\phi=\Delta q_t^\psi+E_t^{\psi'},\qquad
 \Delta q_t^\phi=t^{-1}q_t^\varphi-E_t^{\phi'}.
\end{equation}
The commutator for a harmonic $h_i$ is the differential operator identity
\begin{equation}\label{ap:commute}
 \Delta(Yv)=Y\Delta v+2\Div\big((\nabla^2h_i)(\nabla v,\cdot)^\sharp\big).
\end{equation}
The divergence of the Hessian of $h_i$ is $\Ric(\nabla h_i,\cdot)$.
The coefficients are smooth, so \eqref{ap:commute} also holds for distributions.
Since $\Div Y=0$, $\langle YE,g\rangle=-\int Yg\,\dd E$ for a local measure $E$.
Consequently
\begin{equation}\label{ap:distribution}
 \begin{aligned}
 \Delta F_t^\phi&=t^{-1}F_t^\varphi-YE_t^{\phi'}+2\Div U_t^\phi,\\
 \partial_tF_t^\phi&=\Delta F_t^\psi-2\Div U_t^\psi+YE_t^{\psi'} .
 \end{aligned}
\end{equation}

For $r=\sqrt t$ set
\[
 B(t)^2=\delta\int(e_y(r)+D_y(r))\,\dd\nu(y),\qquad
 A_\gamma(t)=t\|F_t^\gamma\|_2.
\]
By \eqref{ap:scales} and \eqref{ap:square},
\begin{equation}\label{ap:bandsum}
 \int_0^T\big(A_\phi^2+A_\psi^2+A_\varphi^2+B^2\big)\,\frac{\dd t}{t}
 \le C\zeta_0 V.
\end{equation}
Using $|\dd q_t^\gamma(x)|\le Cr^{-n-1}\nu(B_r(x))$, bounding one mass
factor by $C\delta r^m$ and interchanging integrals gives
\[
 \|U_t^\gamma\|_2^2\le C\delta r^{-2n-2+m}
 \int\mathcal A(h)(B_r(y))\,\dd\nu(y)\le Ct^{-3}B(t)^2 .
\]

Let $\Pi$ be any spectral projection of the nonnegative self-adjoint
Laplacian $\mathcal L=-\Delta$ with range in the spectral space of $[0,2/s]$,
$0<s\le1$. Every unit $L^2$ vector $g$ in this space is smooth by local
elliptic regularity and satisfies $\|\dd g\|_2\le Cs^{-1/2}$,
$\|\nabla^2g\|_2\le Cs^{-1}$. The latter follows from the integrated
Bochner formula with the global lower Ricci bound. More explicitly, testing
with the square of a compactly supported cutoff of gradient at most $C/R_0$
and integrating the $\nabla\Delta g$ term by parts gives
\[
 \int_{B_{R_0}(p)}|\nabla^2g|^2\,\dd V
 \le C\|\Delta g\|_2^2+C(C_*+R_0^{-2})\|\dd g\|_2^2 .
\]
Let $R_0\to\infty$ and use the spectral bound. When testing the local
identities one can insert a cutoff identically one near all kernel supports.
Take a nonnegative smooth radial cutoff $\chi$ majorizing $|\gamma|$.
Integration by parts in $\sigma_y=n\,\dd V-\Delta f_y$ gives
\[
 \int\chi(f_y/t)|\dd g|^2\,\dd\sigma_y
 \le C\int_{B_{Cr}(y)}\big(|\dd g|^2+r|\dd g|\,|\nabla^2g|\big)\,\dd V .
\]
Set $\dd\eta_t=t^{-n/2}\int\chi(f_y/t)\,\dd\sigma_y\,\dd\nu(y)$.
The defect mass bound and growth give
\[
 \eta_t(M)\le C\int D_y(r)\,\dd\nu(y),\qquad
 \int |Yg|^2\,\dd\eta_t\le C\delta t^{-1}(s^{-1}+rs^{-3/2}).
\]
The projections of compactly supported distributions below are defined by
duality on the spectral space. Bounding the first pairing by
$t^{-1}\int|Yg|\,\dd\eta_t$ and the second by $\|U_t^\gamma\|_2\|\dd g\|_2$
gives
\begin{equation}\label{ap:errors}
 \|\Pi YE_t^\gamma\|_2+\|\Pi\Div U_t^\gamma\|_2
 \le Ct^{-3/2}s^{-1/2}\big(1+(t/s)^{1/4}\big)B(t).
\end{equation}

Use the orthogonal spectral bands $[1/s_k,2/s_k)$, $s_k=T2^{-k}$,
$k\ge0$, and a single low frequency projection for $[0,1/T)$.
For a band with $s=s_k\le t$, project the first identity in
\eqref{ap:distribution} and invert $\Delta$ on the band. By \eqref{ap:errors},
\[
 t\|\Pi F_t^\phi\|_2\le C\big((s/t)A_\varphi(t)+(s/t)^{1/4}B(t)\big).
\]
For $t<s$, including the low frequency projection with $s=T$, the second
identity gives
\[
 \|\partial_t\Pi F_t^\phi\|_2
 \le C\big(s^{-1}t^{-1}A_\psi(t)+t^{-3/2}s^{-1/2}B(t)\big).
\]
Compare with the value at $u\in[s/2,s]$, integrate in $0<t<s$ and
average in $u$. The derivative at $v$ receives weight at most $v$ if
$v<s/2$ and at most $2v$ otherwise. Hence
\[
 \int_0^s\|\Pi F_t^\phi\|_2\,\dd t
 \le C\int_{s/2}^s A_\phi(t)\,\frac{\dd t}{t}
 +C\int_0^s\big((t/s)A_\psi(t)+(t/s)^{1/2}B(t)\big)\,\frac{\dd t}{t}.
\]
Let $c_j$ be the square root of the integral in \eqref{ap:bandsum}
restricted to $(s_{j+1},s_j]$. Integrating also for $s\le t\le T$
and using Cauchy--Schwarz on each interval bounds
$\int_0^T\|\Pi F_t^\phi\|_2\,\dd t$ by $C\sum_j2^{-|j-k|/4}c_j$.
On the entire interval $[0,1/T)$ the estimate for $t<s$ with $s=T$
applies for almost every $t\in[0,T]$. It gives one more copy of the
bound for $k=0$, covering the zero eigenspace as well.
Discrete Young's inequality gives
\[
 \sum_\Pi\left(\int_0^T\|\Pi F_t^\phi\|_2\,\dd t\right)^2\le C\zeta_0 V .
\]
Orthogonality and dominated convergence over the projections give
\eqref{ap:spectral} for the limit of the integrals truncated away from zero.

\subsection{Radial averaging of the mixed inner product}
\begin{proof}[Proof of Lemma~\ref{ap:lemma}]
Fix $Y=Y_i$, put $f=Yw$, and choose $\phi\ge0$ with
$\int_{\R^n}\phi(|x|^2/2)\,\dd x=1$. In the first identity of
\eqref{ap:radial} test against $f$ and integrate from zero to $T$.
The initial pairing is $\int f\,\dd\nu$ by smoothness, Euclidean normalization
and dominated convergence. The terminal pairing is bounded by $C V\sqrt E$
since $T$ is fixed. The defect term is bounded by
$C\int_0^T\int D_y(\sqrt t)\,\dd\nu(y)\,\dd t/t\le C\delta V$
by \eqref{t:growth} and the gradient bounds.
For the term with $\Delta f$ use \eqref{ap:commute} with $v=w$.
Since $\Div Y=0$, the contribution of $Y\Delta w$ is bounded by
\[
 \|\Delta w\|_2\left\|\int_0^T Yq_t^\psi\,\dd t\right\|_2
 \le C\sqrt{E\zeta_0 V}
\]
by \eqref{ap:spectral}, where the first norm is local.

In the divergence term fix $y$ and $r_{j+1}<\sqrt t\le r_j$.
With a minimizer $b$ for $a_j(y)$ write $\dd w=b\cdot\dd h+\eta$.
Each coefficient is spatially constant, and
\[
 \Div\big((\nabla^2h_i)(\nabla h_l,\cdot)^\sharp\big)
 =\langle\nabla^2h_i,\nabla^2h_l\rangle+\Ric(\nabla h_i,\nabla h_l).
\]
The right side is bounded in absolute value by $C\,\dd\mathcal A(h)/\dd V$.
Since $|q_{t,y}^\psi|\le Cr_j^{-n}$, the corresponding integral over this
interval is at most $Ce_y(r_j)$. Summing and integrating gives $C\zeta_0V$
by \eqref{ap:scales}. For the remainder integrate by parts and use
$|\dd q_{t,y}^\psi|\le Cr_j^{-n-1}$ to bound its contribution by
\[
 Cr_j\fint_{B_{r_j}(y)}|\nabla^2h|\,|\eta|\,\dd V
 \le C a_j(y)\beta_j(y)+C\sqrt{e_y(r_j)}\,b_q(y,2r_j),
 \qquad \frac{2n}{n+2}<q<2 .
\]
Here $|\eta|$ has mean $a_j$ and weak gradient at most $CH$.
The second term follows by applying Sobolev--Poincar\'e to its oscillation
in $L^2$ and using Cauchy--Schwarz. The sum of the first terms integrated
against $\nu$ is bounded by \eqref{ap:sum}. For the second terms
\eqref{ap:scales} and \eqref{ap:embed} give $C\sqrt{\delta E\zeta_0 V}$.
All bounds are uniform under truncation at a positive lower time.
Since $V\le C\delta$ and $\zeta_0=\tau+\delta\le1$, combining them yields
\eqref{ap:E}.
\end{proof}

\section*{Acknowledgments}
After we had obtained Theorem~\ref{intro:U},
Jie Zhou suggested that Yau's conjecture and Gromov's conjecture
might admit a unified treatment. We thank him for inspiring our work
on the connection between the two conjectures.

\section*{Use of artificial intelligence}
The authors formulated the problem and set the direction of the
research. GPT generated the remaining mathematical content, including
proofs and arguments.


\begin{thebibliography}{99}
\setlength{\itemsep}{3pt plus .3pt minus .2pt}
\raggedright

\bibitem{uAH}
L.~Ambrosio and S.~Honda,
\href{https://doi.org/10.1016/j.na.2017.04.003}{\emph{Local spectral convergence in $\mathrm{RCD}^*(K,N)$ spaces}},
Nonlinear Anal. \textbf{177} (2018), 1--23, \arxivref{1703.04939v1}.

\bibitem{fAHT}
L.~Ambrosio, S.~Honda, and D.~Tewodrose,
\href{https://doi.org/10.1007/s10455-017-9569-x}{\emph{Short-time behavior of the heat kernel and Weyl's law on $\mathrm{RCD}^*(K,N)$ spaces}},
Ann. Global Anal. Geom. \textbf{53} (2018), 97--119, \arxivref{1701.03906v1}.

\bibitem{YGAn}
G.~Antonelli,
\emph{Universal volume growth bounds from positive intermediate curvature},
preprint (2026), \arxivref{2608.14507v2}.

\bibitem{ABSsplit}
G.~Antonelli, E.~Bru\`e, and D.~Semola,
\href{https://doi.org/10.1515/agms-2019-0008}{\emph{Volume bounds for the quantitative singular strata of non collapsed RCD metric measure spaces}},
Anal. Geom. Metr. Spaces \textbf{7} (2019), 158--178, \arxivref{1907.02735v1}.

\bibitem{kBPS}
E.~Bru\`e, E.~Pasqualetto, and D.~Semola,
\href{https://doi.org/10.5186/aasfm.2021.4627}{\emph{Rectifiability of $\mathrm{RCD}(K,N)$ spaces via $\delta$-splitting maps}},
Ann. Fenn. Math. \textbf{46} (2021), 465--482, \arxivref{2001.07911v1}.

\bibitem{tCM}
F.~Cavalletti and A.~Mondino,
\href{https://doi.org/10.1093/imrn/rny070}{\emph{Almost Euclidean isoperimetric inequalities in spaces satisfying local Ricci curvature lower bounds}},
Int. Math. Res. Not. IMRN (2020), no.~5, 1481--1510, \arxivref{1703.02119v2}.

\bibitem{kCM}
F.~Cavalletti and A.~Mondino,
\href{https://doi.org/10.2140/apde.2020.13.2091}{\emph{New formulas for the Laplacian of distance functions and applications}},
Anal. PDE \textbf{13} (2020), 2091--2147, \arxivref{1803.09687v2}.

\bibitem{cCC}
J.~Cheeger and T.~H.~Colding,
\href{https://doi.org/10.2307/2118589}{\emph{Lower bounds on Ricci curvature and the almost rigidity of warped products}},
Ann. of Math. (2) \textbf{144} (1996), 189--237.

\bibitem{CJN}
J.~Cheeger, W.~Jiang, and A.~Naber,
\href{https://doi.org/10.4007/annals.2021.193.2.2}{\emph{Rectifiability of singular sets of noncollapsed limit spaces with Ricci curvature bounded below}},
Ann. of Math. (2) \textbf{193} (2021), 407--538, \arxivref{1805.07988v1}.

\bibitem{CheegerNaber15}
J.~Cheeger and A.~Naber,
\href{https://doi.org/10.4007/annals.2015.182.3.5}{\emph{Regularity of Einstein manifolds and the codimension $4$ conjecture}},
Ann. of Math. (2) \textbf{182} (2015), 1093--1165.

\bibitem{YGCh}
H.~Cheng,
\emph{Unbounded normalized scalar curvature integrals in dimension four},
preprint (2026), \arxivref{2609.10323v1}.

\bibitem{tCheng}
L.~Cheng,
\href{https://doi.org/10.1016/j.aim.2025.110127}{\emph{Pseudolocality theorems of Ricci flows on incomplete manifolds}},
Adv. Math. \textbf{463} (2025), Paper No.~110127, \arxivref{2210.15397v5}.

\bibitem{cCY}
S.-Y.~Cheng and S.-T.~Yau,
\href{https://doi.org/10.1002/cpa.3160280303}{\emph{Differential equations on Riemannian manifolds and their geometric applications}},
Comm. Pure Appl. Math. \textbf{28} (1975), 333--354.

\bibitem{CLS}
O.~Chodosh, C.~Li, and D.~Stryker,
\href{https://doi.org/10.1090/proc/16521}{\emph{Volume growth of 3-manifolds with scalar curvature lower bounds}},
Proc. Amer. Math. Soc. \textbf{151} (2023), 4501--4511, \arxivref{2207.13806v1}.

\bibitem{YGCN}
T.~H.~Colding and A.~Naber,
\href{https://doi.org/10.4007/annals.2012.176.2.10}{\emph{Sharp H\"older continuity of tangent cones for spaces with a lower Ricci curvature bound and applications}},
Ann. of Math. (2) \textbf{176} (2012), 1173--1229, \arxivref{1102.5003v2}.

\bibitem{CNcones}
T.~H.~Colding and A.~Naber,
\href{https://doi.org/10.1007/s00039-012-0202-7}{\emph{Characterization of tangent cones of noncollapsed limits with lower Ricci bounds and applications}},
Geom. Funct. Anal. \textbf{23} (2013), 134--148, \arxivref{1108.3244v3}.

\bibitem{YGCM}
A.~Cucinotta and A.~Mondino,
\href{https://doi.org/10.1007/s00208-026-03406-8}{\emph{On manifolds with almost non-negative Ricci curvature and integrally-positive $k^{\mathrm{th}}$-scalar curvature}},
Math. Ann. \textbf{394} (2026), Paper No.~49, \arxivref{2504.06865v3}.

\bibitem{kCone}
G.~De Philippis and N.~Gigli,
\href{https://doi.org/10.1007/s00039-016-0391-6}{\emph{From volume cone to metric cone in the nonsmooth setting}},
Geom. Funct. Anal. \textbf{26} (2016), 1526--1587, \arxivref{1512.03113v1}.

\bibitem{kDPG}
G.~De Philippis and N.~Gigli,
\href{https://doi.org/10.5802/jep.80}{\emph{Non-collapsed spaces with Ricci curvature bounded from below}},
J. \'Ec. polytech. Math. \textbf{5} (2018), 613--650, \arxivref{1708.02060v3}.

\bibitem{kDeng}
Q.~Deng,
\href{https://doi.org/10.2140/gt.2025.29.1037}{\emph{H\"older continuity of tangent cones in $\mathrm{RCD}(K,N)$ spaces and applications to nonbranching}},
Geom. Topol. \textbf{29} (2025), 1037--1114, \arxivref{2009.07956v2}.

\bibitem{DPSW}
I.~Dima, R.~Popp, R.~S.~Strichartz, and S.~C.~Wiese,
\href{https://doi.org/10.1142/S0218348X20500590}{\emph{A convex surface with fractal curvature}},
Fractals \textbf{28} (2020), Paper No.~2050059, \arxivref{1907.06265v1}.

\bibitem{YGGe}
J.~Ge,
\emph{Heat kernel geometry and Gromov's volume growth conjecture},
preprint (2026), \arxivref{2608.13553v1}.

\bibitem{cGigli}
N.~Gigli,
\href{https://doi.org/10.1090/memo/1609}{\emph{The splitting theorem in non-smooth context}},
Mem. Amer. Math. Soc. \textbf{317} (2026), no.~1609, \arxivref{1302.5555v2}.

\bibitem{kGT}
N.~Gigli and L.~Tamanini,
\href{https://doi.org/10.4171/JEMS/1042}{\emph{Second order differentiation formula on $\mathrm{RCD}^*(K,N)$ spaces}},
J. Eur. Math. Soc. \textbf{23} (2021), 1727--1795, \arxivref{1802.02463v1}.

\bibitem{YGGromov}
M.~Gromov,
\href{https://doi.org/10.1007/BFb0075649}{\emph{Large Riemannian manifolds}},
in \emph{Curvature and Topology of Riemannian Manifolds} (Katata, 1985), Lecture Notes in Math. \textbf{1201}, Springer, Berlin, 1986, 108--121.

\bibitem{kHan}
B.-X.~Han,
\href{https://doi.org/10.1007/s12220-017-9863-7}{\emph{Ricci tensor on $\mathrm{RCD}^*(K,N)$ spaces}},
J. Geom. Anal. \textbf{28} (2018), 1295--1314, \arxivref{1412.0441v4}.

\bibitem{HZ}
T.~Hao and J.~Zhu,
\emph{A counterexample to Yau's conjectured asymptotic scalar-curvature integral bound},
preprint (2026), \arxivref{2609.06533v1}.

\bibitem{HHL}
X.~Hu, Z.~Huang, and Y.~Liu,
\emph{Counterexamples to Naber's conjecture on dimension estimates for sets of mixed tangent cones},
preprint (2026), \arxivref{2612.10589v1}.

\bibitem{MT}
X.~Hu, Z.~Huang, and Y.~Liu,
\emph{Maximal Hausdorff dimension and critical regularity of mixed tangent cone sets in noncollapsed Ricci limit spaces},
unpublished companion manuscript, \textit{arXiv identifier pending}.

\bibitem{kJiangHarmonic}
R.~Jiang,
\href{https://doi.org/10.1016/j.jfa.2013.11.022}{\emph{Cheeger-harmonic functions in metric measure spaces revisited}},
J. Funct. Anal. \textbf{266} (2014), 1373--1394, \arxivref{1307.1334v2}.

\bibitem{kJLZ}
R.~Jiang, H.~Li, and H.~Zhang,
\href{https://doi.org/10.1007/s11118-015-9521-2}{\emph{Heat kernel bounds on metric measure spaces and some applications}},
Potential Anal. \textbf{44} (2016), 601--627, \arxivref{1407.5289v2}.

\bibitem{JL}
W.~Jiang and G.~Liu,
\emph{An $L^1$ bound for Ricci curvature on K\"ahler manifolds},
preprint (2026), \arxivref{2610.28142v1}.

\bibitem{YGKW}
V.~Kapovitch and B.~Wilking,
\emph{Structure of fundamental groups of manifolds with Ricci curvature bounded below},
preprint (2011), \arxivref{1105.5955v2}.

\bibitem{uKir}
B.~Kirchheim,
\href{https://doi.org/10.1090/S0002-9939-1994-1189747-7}{\emph{Rectifiable metric spaces: local structure and regularity of the Hausdorff measure}},
Proc. Amer. Math. Soc. \textbf{121} (1994), 113--123.

\bibitem{cKL}
Y.~Kitabeppu and S.~Lakzian,
\href{https://doi.org/10.1515/agms-2016-0007}{\emph{Characterization of low dimensional $\mathrm{RCD}^*(K,N)$ spaces}},
Anal. Geom. Metr. Spaces \textbf{4} (2016), 187--215, \arxivref{1505.00420v3}.

\bibitem{YGKo}
R.~Koirala,
\emph{Volume growth under positive intermediate curvature and a Ricci lower bound},
preprint (2026), \arxivref{2608.17977v1}.

\bibitem{YGKZ}
B.~Kong and X.~Zhu,
\emph{Positive scalar curvature and volume growth},
preprint (2026), \arxivref{2608.14438v2}.

\bibitem{LP}
N.~Lebedeva and A.~Petrunin,
\href{https://doi.org/10.2140/gt.2024.28.3869}{\emph{Curvature tensor of smoothable Alexandrov spaces}},
Geom. Topol. \textbf{28} (2024), 3869--3907.

\bibitem{LL}
C.~Li and R.~Li,
\emph{Sharp asymptotics and rigidity of Gromov's conjecture of volume growth},
preprint (2026), \arxivref{2612.22568v1}.

\bibitem{LS}
G.~Liu and G.~Sz\'ekelyhidi,
\href{https://doi.org/10.1007/s00039-022-00594-8}{\emph{Gromov--Hausdorff limits of K\"ahler manifolds with Ricci curvature bounded below}},
Geom. Funct. Anal. \textbf{32} (2022), 236--279, \arxivref{1804.08567v2}.

\bibitem{kLSt}
A.~Lytchak and S.~Stadler,
\href{https://doi.org/10.4171/JEMS/1196}{\emph{Ricci curvature in dimension 2}},
J. Eur. Math. Soc. \textbf{25} (2023), 845--867, \arxivref{1812.08225v1}.

\bibitem{cMN}
A.~Mondino and A.~Naber,
\href{https://doi.org/10.4171/JEMS/874}{\emph{Structure theory of metric measure spaces with lower Ricci curvature bounds}},
J. Eur. Math. Soc. \textbf{21} (2019), 1809--1854, \arxivref{1405.2222v3}.

\bibitem{MW}
O.~Munteanu and J.~Wang,
\href{https://doi.org/10.1353/ajm.2026.a980770}{\emph{Geometry of three-dimensional manifolds with positive scalar curvature}},
Amer. J. Math. \textbf{148} (2026), 131--160, \arxivref{2201.05595v3}.

\bibitem{Naber}
A.~Naber,
\href{https://doi.org/10.3842/SIGMA.2020.104}{\emph{Conjectures and open questions on the structure and regularity of spaces with lower Ricci curvature bounds}},
SIGMA \textbf{16} (2020), Paper No.~104, 8~pp.

\bibitem{Petrunin}
A.~Petrunin,
\href{https://doi.org/10.1090/S1061-0022-09-01046-2}{\emph{An upper bound for the curvature integral}},
St. Petersburg Math. J. \textbf{20} (2009), 255--265.

\bibitem{YGQL}
L.~Qin,
\emph{On Gromov's volume growth theorem},
preprint (2026), \arxivref{2611.27878v1}.

\bibitem{YGQZ}
Z.~Qin,
\emph{The noncollapsing Yau conjecture in dimension three},
preprint (2026), \arxivref{2612.20438v1}.

\bibitem{YGSm}
M.~Smith,
\href{https://doi.org/10.1016/j.difgeo.2024.102214}{\emph{Integral Ricci curvature bounds for possibly collapsed spaces with Ricci curvature bounded from below}},
Differential Geom. Appl. \textbf{98} (2025), Paper No.~102214, \arxivref{1707.02031v1}.

\bibitem{fSoupletZhang}
P.~Souplet and Q.~S.~Zhang,
\href{https://doi.org/10.1112/S0024609306018947}{\emph{Sharp gradient estimate and Yau's Liouville theorem for the heat equation on noncompact manifolds}},
Bull. London Math. Soc. \textbf{38} (2006), 1045--1053, \arxivref{math/0502079v1}.

\bibitem{fStern}
D.~L.~Stern,
\href{https://doi.org/10.4310/jdg/1669998185}{\emph{Scalar curvature and harmonic maps to $S^1$}},
J. Differential Geom. \textbf{122} (2022), 259--269, \arxivref{1908.09754v2}.

\bibitem{Tro}
M.~Troyanov,
\href{https://doi.org/10.1007/978-3-031-24255-7_2}{\emph{On Alexandrov's surfaces with bounded integral curvature}},
in \emph{Reshetnyak's Theory of Subharmonic Metrics}, Springer, Cham, 2023, 9--34, \arxivref{2201.03354v1}.

\bibitem{WXZZ}
J.~Wang, Z.~Xie, B.~Zhu, and X.~Zhu,
\href{https://doi.org/10.1007/s00229-024-01596-6}{\emph{Positive scalar curvature meets Ricci limit spaces}},
Manuscripta Math. \textbf{175} (2024), 943--969, \arxivref{2212.10416v4}.

\bibitem{WXZ}
G.~Wei, G.~Xu, and S.~Zhang,
\href{https://doi.org/10.1090/tran/9280}{\emph{Volume growth and positive scalar curvature}},
Trans. Amer. Math. Soc. \textbf{378} (2025), 6109--6136, \arxivref{2405.04001v1}.

\bibitem{Xu}
G.~Xu,
\emph{Integral of scalar curvature under volume collapse},
preprint (2026), \arxivref{2609.10160v1}.

\bibitem{YGXu}
G.~Xu,
\emph{Integral of scalar curvature under volume non-collapse},
preprint (2026), \arxivref{2612.20365v1}.

\bibitem{XuZhouSplit}
G.~Xu and J.~Zhou,
\href{https://doi.org/10.1007/s00526-022-02418-x}{\emph{The construction of $\epsilon$-splitting map}},
Calc. Var. Partial Differential Equations \textbf{62} (2023),
Paper No.~75, \arxivref{2212.10759v1}.

\bibitem{Yang}
B.~Yang,
\href{https://doi.org/10.1007/s00208-012-0803-3}{\emph{On a problem of Yau regarding a higher dimensional generalization of the Cohn--Vossen inequality}},
Math. Ann. \textbf{355} (2013), 765--781, \arxivref{1104.0370v1}.

\bibitem{Yau}
S.-T.~Yau,
\emph{Open problems in geometry},
in \emph{Chern---A Great Geometer of the Twentieth Century}, International Press, Hong Kong, 1992, 275--319.

\end{thebibliography}
\end{document}